\documentclass[11pt,a4paper]{article}
\usepackage[margin=25mm,headsep=7mm,footskip=11mm]{geometry}
\usepackage[T1]{fontenc}
\usepackage{amsmath,amssymb,amsthm}
\usepackage{txfonts}
\usepackage{microtype}
\usepackage{booktabs}

\usepackage{array,xcolor}
\definecolor{ink}{HTML}{153348}
\definecolor{sea}{HTML}{075D65}
\definecolor{linecol}{HTML}{98BABC}
\usepackage{tikz}
\usepackage{fancyhdr}
\usepackage[colorlinks=true,linkcolor=sea,citecolor=sea,urlcolor=sea,
  bookmarksnumbered=true,bookmarksdepth=2,pdfdisplaydoctitle]{hyperref}
\hypersetup{pdftitle={Sharp entropy uncertainty for Haar bases},
  pdfsubject={The classical minimum, rank-constrained coherence and entanglement certification},
  pdfauthor={ Adam Bednorz, Witold Bednorz, Piotr Godlewski},
  pdfkeywords={entropic uncertainty, Haar measure, concentration of measure, quantum coherence, Schmidt number}}
\newcolumntype{Y}[1]{>{\raggedright\arraybackslash}p{#1}}
\newcommand{\runninggroup}{Main results}
\newcommand{\proofgroup}[1]{\renewcommand{\runninggroup}{#1}}
\renewcommand{\sectionmark}[1]{\markboth{\thesection}{\thesection}}
\renewcommand{\subsectionmark}[1]{}
\newcommand{\guide}[1]{\par\smallskip\noindent\textcolor{sea}{\bfseries #1}\enspace\ignorespaces}
\newcommand{\navtitle}[1]{\par\medskip{\large\bfseries\color{ink}#1\par}\smallskip}
\newcommand{\route}[2]{\par\noindent\begin{minipage}[t]{.23\linewidth}\raggedright
  \textbf{\color{sea}#1}\end{minipage}\hfill
  \begin{minipage}[t]{.745\linewidth}#2\end{minipage}\par\smallskip}
\makeatletter
\renewcommand\section{\@startsection{section}{1}{\z@}%
  {-3.4ex \@plus -1ex \@minus -.2ex}{1.6ex \@plus .2ex}%
  {\normalfont\Large\bfseries\color{ink}\raggedright}}
\renewcommand\subsection{\@startsection{subsection}{2}{\z@}%
  {-2.6ex \@plus -.8ex \@minus -.2ex}{1.1ex \@plus .2ex}%
  {\normalfont\large\bfseries\color{sea}\raggedright}}
\newcommand{\tocgroup}[1]{\addtocontents{toc}{\protect\bigskip\protect\noindent
  {\protect\color{sea}\protect\bfseries #1}\protect\par\protect\smallskip}}
\makeatother

\allowdisplaybreaks[2]
\numberwithin{equation}{section}
\newtheorem{theorem}{Theorem}[section]
\newtheorem{proposition}[theorem]{Proposition}
\newtheorem{lemma}[theorem]{Lemma}
\newtheorem{corollary}[theorem]{Corollary}
\theoremstyle{remark}
\newtheorem{remark}[theorem]{Remark}
\DeclareMathOperator{\tr}{tr}
\DeclareMathOperator{\rank}{rank}
\DeclareMathOperator{\diag}{diag}

\newcommand{\C}{\mathbb C}
\newcommand{\E}{\mathbb E}

\newcommand{\cU}{\mathcal U}
\newcommand{\op}{\mathrm{op}}
\newcommand{\HS}{\mathrm{HS}}

\newcommand{\doi}[1]{\href{https://doi.org/#1}{doi:#1}}
\newcommand{\arxiv}[1]{\href{https://arxiv.org/abs/#1}{arXiv:#1}}

\DeclareMathOperator{\SN}{SN}
\DeclareMathOperator{\SR}{SR}
\DeclareMathOperator{\supp}{supp}
\DeclareMathOperator{\id}{id}
\newcommand{\cD}{\mathcal D}

\title{Sharp entropy uncertainty for Haar bases}
\author{ Adam Bednorz\textsuperscript{2}\qquad
 Witold Bednorz\textsuperscript{1}\qquad
 Piotr Godlewski\textsuperscript{1}}
\date{29 December 2026}
\makeatletter
\renewcommand{\maketitle}{%
  \begin{center}
  \vspace*{3mm}
  {\fontsize{23}{28}\selectfont\bfseries\color{ink}\@title\par}
  \vspace{7mm}
  {\large\@author\par}
  \vspace{3mm}
  {\small
   \textsuperscript{1}Faculty of Mathematics, Informatics and Mechanics,
   University of Warsaw, Poland\par
   \textsuperscript{2}Faculty of Physics, University of Warsaw, Poland\par}
  \vspace{3mm}
  {\small\@date\par}
  \end{center}}
\makeatother

\begin{document}
\thispagestyle{plain}
\pdfbookmark[1]{Sharp entropy uncertainty for Haar bases}{cover}
\maketitle

\begin{abstract}
Let $L\ge 2$ be fixed and let $U_1,\ldots,U_L$ be independent Haar
bases of $\mathbb C^N$. We determine the minimum sum of the Shannon
entropies of the $L$ measurement outcomes when the input vector may
be chosen after observing all the bases. For two bases the expected
minimum is
\[
  \log N-(1-\gamma)-\frac{\pi^2/6-1}{\log N}
     +o\big((\log N)^{-1}\big),
\]
where $\gamma$ is Euler's constant. This identifies the limit
conjectured by Adamczak, Lata{\l}a, Pucha{\l}a and \.{Z}yczkowski.

More generally, let $\beta_k$ be the minimum sum of relative entropies
of coherence in the $L$ bases over states of rank at most $k$. For
fixed $k$ and every $1\le p<\infty$ we prove
\[
 \beta_k=(L-1)(\mathsf H_N-\mathsf H_k)
       -\frac{(L-1)\psi_1(k+1)}{\log N}
       +o_{L^p}\big((\log N)^{-1}\big),
\]
where $\mathsf H_n$ is the $n$th harmonic number and $\psi_1$ is the
trigamma function. A relative form of the correction holds along
deterministic sequences $k=o(\log N)$. For fixed rank we first locate a minimizing state near a coordinate
subspace and then compute the gain from a small rotation of that
subspace.

We also determine the first two terms of the optimal coefficient in
a relative-entropy uncertainty inequality uniform over all density
matrices. Mixed states improve the second term over the pure-state
value precisely when $L=2$. Applications include Schmidt-number
witnesses and a finite-sample test for calibrated measurements.
\end{abstract}

\vspace{4mm}
{\color{linecol}\hrule height .55pt}
\vspace{3mm}
\guide{The geometric question.}
Choose a vector of the first basis and measure it in the second.
The first entropy vanishes and the second has mean $\mathsf H_N-1$.
If we can inspect both bases before choosing the vector, how much
more can we save? A small rotation already saves
$(\pi^2/6-1)/\log N$ to first order. The main difficulty is to show
that a search over the entire unit sphere cannot improve this
coefficient. Section~\ref{main:constants} gives the rotation and
Section~\ref{main:proof-route} explains the uniform argument.

\vfill
{\small\textit{Keywords.} Entropic uncertainty, Haar measure,
concentration of measure, quantum coherence, Schmidt number.\par}
\smallskip
{\small All logarithms are natural. We use complex unitary Haar
measure. The number of bases is fixed in the asymptotic statements,
as is the rank unless its growth is specified.\par}
\clearpage
\thispagestyle{plain}
\pdfbookmark[1]{Contents}{contents}
\begingroup
\setlength{\parskip}{0pt}
\makeatletter
\renewcommand*\l@section{\@dottedtocline{1}{0pt}{2em}}
\makeatother
\tableofcontents
\endgroup

\vfill
\navtitle{Three ways into the proofs}
\route{Probability}{Start with the rotation in Section~\ref{main:constants}.
Follow the argument in Section~\ref{main:proof-route} through
Appendices~\ref{cg:section}--\ref{so:section}. The diagrams are in
Section~\ref{read:figures} and the passage to expectation in
Appendix~\ref{lp:section}.}
\route{Quantum information}{Read Section~\ref{main:results} for the three
optimizations, then Sections~\ref{sec:schmidt}--\ref{sec:pure-memory} for
their operational meaning. The numerical example in Section~\ref{sec:finite-statistics}
uses only the measured bases.}
\route{Uniform bounds}{Read the dual formulation in Appendix~\ref{dual:section}
and the two-basis example in Appendix~\ref{ma:section} first.
Appendix~\ref{audit:ledger} lists the simultaneous events and their
failure probabilities.}
\clearpage
\tocgroup{Results and applications}

\section{Choosing a vector after seeing the bases}\label{read:history}

An orthonormal basis $U=(u_1,\ldots,u_N)$ turns a unit vector
$\psi\in\C^N$ into a probability distribution,
\[
 p_i^\psi=|\langle u_i,\psi\rangle|^2,\qquad
 H(p^\psi)=-\sum_i p_i^\psi\log p_i^\psi,\qquad 0\log0=0.
\]
Once the basis has been fixed, the entropy is the ordinary Shannon
entropy of a measurement outcome. The geometric constraint appears
when we measure in several bases. We must use the \emph{same} vector
for every distribution.

Consider two independent Haar bases. A vector chosen independently
of both typically has high entropy in both. Choosing a column of
the first basis saves an entire entropy of order $\log N$.
Choosing the best vector on the sphere after inspecting both bases
saves a little more. To understand the size of that last gain, we
first recall what can be learned from pairwise overlaps.

\subsection{From Fourier uncertainty to random bases}

Entropy entered uncertainty theory through Fourier analysis. Hirschman's
1957 paper considered an entropic form of Fourier uncertainty
\cite{Hirschman1957}. Bia\l ynicki-Birula and Mycielski proved a sharp
position--momentum entropy inequality in 1975 \cite{BBM1975}. In finite
dimension, Deutsch established a state-independent entropic uncertainty
relation in 1983 \cite{Deutsch1983}, and Maassen and Uffink proved the
familiar overlap bound in 1988 \cite{MU1988},
\[
 H(p)+H(q)\ge-2\log\max_{i,j}|\langle u_i,v_j\rangle|.
\]
It captures an important geometric obstruction, but a single largest
overlap cannot describe all the information in a family of bases.

For many measurements the natural question is how close their
\emph{average} entropy must be to $\log N$, uniformly over the measured
state. Wehner and Winter formulated the asymptotic question in their 2010
survey \cite{WW2010}. Fawzi, Hayden and Sen developed random and explicit
constructions through metric uncertainty relations and their connection
with norm embeddings, with applications to information locking
\cite{FHS2013}.

\subsection{The Adamczak--Lata\l a--Pucha\l a--\.{Z}yczkowski problem}

For two bases related by a Haar unitary, write
\[
 D_N=\min_{\|\psi\|=1}\{H(p^\psi)+H(q^\psi)\}.
\]
Adamczak, Lata\l a, Pucha\l a and \.{Z}yczkowski (ALPZ) proved
\cite[Theorems 13 and 15]{ALPZ} that, for every $C_0<1-\gamma$,
\[
 \mathbb P\{\log N-3.49\le D_N\le\log N-C_0\}\longrightarrow1.
\]
Their Theorem 16 gives, for independent Haar bases,
\[
 \min_{\|\psi\|=1}\sum_{\ell=1}^{L}H(p_\ell^\psi)
 \ge(L-1)\log N-C_3L
\]
with probability tending to one, with a universal $C_3$ and convergence
uniform in $L\ge2$. This settled the Wehner--Winter leading-coefficient
question. The optimal normalized average tends to $1-1/L$ for
fixed $L$. For two bases the additive constant in the expectation
remained undetermined. In \cite[Eq.~(84)]{ALPZ} the authors
conjectured the existence of the limit
\[
 \lim_{N\to\infty}\bigl(\log N-\mathbb E D_N\bigr).
\]

We show that this limit is $1-\gamma$, where $\gamma$ is Euler's
constant. We also compute the next term. Our results on the additive
terms keep $L$ fixed as $N$ tends to infinity.

\subsection{The elementary source of the constant}

Let $\psi$ be one of the vectors of the first measurement basis. Its
entropy in that basis is zero. In each independent Haar basis, its outcome
probabilities have the Dirichlet law with all parameters equal to one.
A direct beta-integral calculation gives
\[
 \mathbb E H(p)=\mathsf H_N-1
 =\log N-(1-\gamma)+O(N^{-1}).
\]
Thus a coordinate vector gives the upper comparison
\[
 \mathbb E\min_{\psi}\sum_{\ell=1}^{L}H(p_\ell^\psi)
 \le(L-1)(\mathsf H_N-1).
\]

The comparison on the right chooses the column before observing
the other bases. In the minimum on the left we can adapt to all of
them. The difference between these operations is the quantity we
estimate. Section~\ref{main:constants} derives the beta integral and
exhibits a direction in which a small rotation lowers the sum.

\subsection{Where mixed states and entanglement enter}

What changes if the state is mixed or another system holds information
about the outcome? Berta, Christandl,
Colbeck, Renes and Renner proved the quantum-memory relation
\cite{BCCRR}
\[
 H(X|B)+H(Z|B)\ge-\log c+S(A|B),\qquad
 c=\max_{i,j}|\langle u_i,v_j\rangle|^2.
\]
Here $S(A|B)$ is the joint entropy minus the entropy of the memory $B$.
Taking the memory to be trivial yields the additional term $S(\rho)$ in the two-measurement bound. Pucha\l a, Rudnicki, Krawiec and
\.{Z}yczkowski derived spectrum-sensitive majorization bounds for mixed
states \cite{PRKZ2018}. Rotundo and Schwonnek subsequently developed a
family of weighted bounds through operator norms of the doubly stochastic
overlap matrix \cite{RS2024}. Here we seek a sharp asymptotic formula for Haar bases under a rank constraint.

\subsection*{From a rank constraint to a measurement test}
Entropic methods also quantify entanglement and can certify
its dimension. Schneeloch and collaborators used
$E_F(\rho)\le\log\operatorname{SN}(\rho)$ to turn an entropic lower bound
on entanglement of formation into a dimensionality certificate
\cite{Schneeloch2019}. Here we minimize a sum of coherences over
all states of rank at most $k$. The resulting number $\beta_k$
bounds conditional entropies for
bipartite states of Schmidt number at most $k$. The proof uses the
Holevo bound on pure components and concavity of classical conditional
entropy.

There is a complementary route using collision probabilities.
Li, Huber and Friis proved arbitrary-basis matching-probability
witnesses using the spectrum of the operator
$\sum_{\ell,i}P_{\ell i}\otimes\overline{P_{\ell i}}$
\cite{LiHuberFriis}. The Gram coefficient used here describes the same spectral
geometry. Our conditional-collision statistic allows arbitrary positive operator-valued
measurements (POVMs) on Bob's system, whereas their statistic measures coordinated matches.
Sections~\ref{sec:finite-geometry} and \ref{sec:finite-statistics}
describe the geometry and the calibration needed to use it.

\section{Three optimizations for the same measurements}\label{main:results}

For a vector we can minimize the sum of outcome entropies directly.
For a mixture, some of the uncertainty already belongs to the input.
We will subtract it, once for each measurement, and ask how much
uncertainty the measurements themselves add.

Let $U_1,\ldots,U_L$ be independent Haar unitaries on $\mathbb C^N$,
with columns $u_{\ell i}$. A density matrix is a positive semidefinite
matrix of trace one. Write $\mathcal D_N$ for their set on $\mathbb C^N$.
For $\rho\in\mathcal D_N$ the measurement probabilities and entropy are
\[
 p_{\ell i}^{\rho}=\langle u_{\ell i},\rho u_{\ell i}\rangle,
 \qquad H(p_\ell^\rho)=-\sum_i p_{\ell i}^{\rho}\log p_{\ell i}^{\rho}.
\]
The associated dephasing channel is
\[
 \Delta_\ell\rho=\sum_i p_{\ell i}^{\rho}u_{\ell i}u_{\ell i}^*.
\]

Thus $\Delta_\ell$ keeps the diagonal in basis $\ell$ and erases
the off-diagonal entries. The von Neumann entropy $S(\rho)=-\tr\rho\log\rho$
is the Shannon entropy of the eigenvalues of $\rho$. Write
$D(\rho\Vert\sigma)=\tr\rho(\log\rho-\log\sigma)$ when
$\supp\rho\subseteq\supp\sigma$ and $+\infty$ otherwise. Since
$\log\Delta_\ell\rho$ is diagonal on its support in basis $\ell$,
its expectation in $\rho$ is $\sum_i p_{\ell i}^\rho\log p_{\ell i}^\rho$.
Hence
\begin{equation}\label{eq:coherence}
 D(\rho\Vert\Delta_\ell\rho)=H(p_\ell^\rho)-S(\rho).
\end{equation}
This is the relative entropy of coherence in the specified basis
\cite{BCP}. Its value is finite because a zero diagonal entry of a positive
matrix forces the corresponding row and column to vanish.

Define the sum and its rank profile by
\begin{equation}\label{main:beta}
 F_{\mathcal U}(\rho)=\sum_{\ell=1}^L
        D(\rho\Vert\Delta_\ell\rho),\qquad
 \beta_k(\mathcal U)=\inf_{\rank\rho\le k}F_{\mathcal U}(\rho).
\end{equation}
The state in this infimum may depend on all the observed bases.
The compactness of the rank-constrained state space and continuity of
the entropy formula ensure that the infimum is attained.

\guide{Notation for the asymptotics.}
Throughout, $N$ is the dimension, $L$ the number of bases and $k$
the rank bound. We denote the coordinate mean by $\mu_{N,L,k}$ and the
coefficient of the improvement by $a_{L,k}$. Section~\ref{read:notation}
collects the other notation used in the proofs.
\begin{align*}
 \lambda&=\log N,& c&=1-\gamma,& \chi_L&=(L-1)c,\\
 \mu_{N,L,k}&=(L-1)(\mathsf H_N-\mathsf H_k),&
 q_k&=(L-1)\psi(k+1),& a_{L,k}&=(L-1)\psi_1(k+1).
\end{align*}
Here $\mathsf H_n=\sum_{j=1}^n j^{-1}$,
$\psi(k+1)=\mathsf H_k-\gamma$, and
$\psi_1(k+1)=\sum_{j=k+1}^{\infty}j^{-2}$.

In these constants $\psi$ denotes the digamma function and $\psi_1$
its derivative. In $p_\ell^\psi$ the superscript labels a unit vector.

\subsection{The minimum of the outcome entropies}

\begin{theorem}[Sharp classical minimum]\label{main:classical}
For fixed $L\ge2$, let
\[
 M_{N,L}=\min_{\|\psi\|=1}\sum_{\ell=1}^L H(p_\ell^\psi).
\]
For every fixed $1\le p<\infty$,
\begin{equation}\label{main:classical-expansion}
 M_{N,L}=(L-1)(\mathsf H_N-1)
 -\frac{(L-1)(\pi^2/6-1)}{\log N}
 +o_{L^p}(1/\log N).
\end{equation}
The same minimum is obtained over all density matrices. In particular,
for the two-basis minimum $D_N=M_{N,2}$ of \cite{ALPZ},
\begin{equation}\label{main:ALPZ-answer}
 \boxed{\quad
 \log N-\mathbb E D_N
 =1-\gamma+\frac{\pi^2/6-1}{\log N}
 +o(1/\log N).
 \quad}
\end{equation}
\end{theorem}

The theorem gives the limit asked for in ALPZ's Eq.~(84), namely
$1-\gamma$, and also identifies its first correction. The notation
$o_{L^p}(1/\log N)$ means that multiplying the remainder by $\log N$
makes its $L^p$ norm tend to zero. In particular the remainder in expectation is bounded by the
$L^1$ norm of the random remainder. The required tail estimates are
proved in Appendix~\ref{lp:section}.

\subsection{The sharp rank-constrained extension}\label{sec:rank}

\begin{theorem}[Fixed-rank profile]\label{main:rank}
For every fixed $L\ge2$, $k\ge1$, and $1\le p<\infty$,
\begin{equation}\label{main:rank-expansion}
 \boxed{\quad
 \beta_k(\mathcal U)
 =(L-1)(\mathsf H_N-\mathsf H_k)
 -\frac{(L-1)\psi_1(k+1)}{\log N}
 +o_{L^p}(1/\log N).
 \quad}
\end{equation}
\end{theorem}

Theorem~\ref{main:classical} is the case $k=1$ because
$S(\rho)=0$ for pure states. For an ordinary sum of measurement
entropies, concavity shows that a mixture cannot lower the pure-state
minimum. This observation does not remove mixed states from
\eqref{main:beta}, where $LS(\rho)$ is subtracted.

The leading term resembles $(L-1)\log(N/k)$, but its harmonic-number
form records the fixed-rank correction exactly. For example,
$a_{L,1}=(L-1)(\pi^2/6-1)$ and
$a_{L,2}=(L-1)(\pi^2/6-5/4)$. A growing-rank conclusion requires a separate uniform argument. It
does not follow by substituting $k=k_N$ into this theorem.

The probability proof is in Appendices~\ref{srs:section}--\ref{so:section}.
Appendices~\ref{et:section} and \ref{eru:section} supply the effective
upper comparison, and Appendix~\ref{lp:section} proves the moment
upgrade. In particular the finite lower threshold is
\begin{equation}\label{main:effective-threshold}
 \beta_k\ge\mu_{N,L,k}
       -\frac{a_{L,k}+\widetilde R_+(N,L,k,\eta)}{\log N},
\end{equation}
provided the explicit conditions in Appendix~\ref{eru:section} hold.
The displayed radius there includes both geometry and tangent
concentration. The explicit estimate is intended for use only after
its dimension and probability conditions have been checked.

\subsection{When the rank increases with the dimension}

\begin{theorem}[Relative profile along growing ranks]\label{main:growing-rank}
Fix $L\ge2$. For every deterministic integer sequence
$1\le k_N<N$ with $k_N=o(\log N)$ and every fixed finite $p\ge1$,
\begin{equation}\label{main:growing-profile}
 \frac{(\log N)[\mu_{N,L,k_N}-\beta_{k_N}(\mathcal U)]}
      {a_{L,k_N}}\longrightarrow1\quad\text{in }L^p.
\end{equation}
Consequently,
$\mathbb E\beta_{k_N}=\mu_{N,L,k_N}-
a_{L,k_N}[1+o(1)]/\log N$.
\end{theorem}

Since $a_{L,k}\asymp_L1/k$, this controls a decreasing correction
in relative size. It is a statement along every deterministic rank
sequence. No maximum over a growing interval of ranks is taken.
The proof in Appendix~\ref{gr:section} uses the stability range
$D\le1/(16k)$ from Theorem~\ref{srs:stability} and retains the
entropy of the mass outside the selected span in the scalar comparison
of Appendix~\ref{eru:section}.

\subsection{A uniform inequality for all states}

Put
\[
 J(\rho)=\sum_\ell D(\Delta_\ell\rho\Vert I/N),\qquad
 \varepsilon_N^*=
 \sup_{\rho\ne I/N}\left\{\frac{J(\rho)}{D(\rho\Vert I/N)}-1\right\}.
\]

To see the connection with the earlier minimum, call
$d(\rho)=D(\rho\Vert I/N)=\lambda-S(\rho)$ the input entropy deficit.
Each term of $J$ is the corresponding output deficit $\lambda-H(p_\ell^\rho)$.
Subtracting gives
\[
 F_{\mathcal U}=Ld-J,\qquad
 F_{\mathcal U}-(L-1)d=d-J.
\]
Thus $\varepsilon_N^*$ is the smallest loss in the coefficient $L-1$
that makes $F_{\mathcal U}\ge(L-1-\varepsilon_N^*)d$ hold everywhere.
At $I/N$ both sides vanish. Arbitrarily close to it the denominator
in the ratio can be very small, even for a fixed dimension.

\begin{theorem}[Uniform mixed-state coefficient]\label{main:all-state}
For fixed $L\ge2$ and all sufficiently large $N$, outside probability
$O_L((\log N)^4/N)$,
\begin{equation}\label{ov:all-state}
 \varepsilon_N^*\le\frac{\chi_L}{\log N}
                   +\frac{1024L^2}{(\log N)^2}.
\end{equation}
Equivalently, on this same event, every density matrix satisfies
\begin{equation}\label{ov:relative-entropy}
 \sum_\ell D(\rho\Vert\Delta_\ell\rho)
 \ge\left(L-1-\frac{\chi_L}{\log N}
                  -\frac{1024L^2}{(\log N)^2}\right)
                  D(\rho\Vert I/N).
\end{equation}
\end{theorem}

The constant $1024L^2$ suffices for the tail estimate used below.
The compactness argument in Appendices~\ref{jo:section}--\ref{gu:section}
proves the existence of a sufficient dimension $N_0(L)$ without
giving its value. The explicit estimate in Appendix~\ref{eru:section}
concerns the separate problem of a finite-rank threshold.

Writing $\varepsilon=\chi_L/\lambda+1024L^2/\lambda^2$ gives the
equivalent measurement statement
\[
 \sum_\ell H(p_\ell^\rho)
 \ge(L-1-\varepsilon)\log N+(1+\varepsilon)S(\rho).
\]
It also gives $\beta_k\ge(L-1-\varepsilon)\log(N/k)$ whenever
the coefficient is positive. The sharp fixed-$k$ theorem contains
finer information than this uniform consequence.

\subsection{The sharp unrestricted constant}

For pure states, $D(\rho\Vert I/N)=\lambda$. Thus the rank-one
profile identifies the pure-state second-order coefficient as
$a_{L,1}=(L-1)(\pi^2/6-1)$. The unrestricted coefficient has the
following complete fixed-$L$ classification.

\begin{theorem}[Sharp unrestricted coefficient]\label{main:sharp-unrestricted}
Let $L\ge2$ be fixed and let the bases be independent complex Haar
bases. For every fixed finite $p\ge1$,
\begin{equation}\label{main:sharp-upper}
 \boxed{\quad
 \varepsilon_N^*
 =\frac{\chi_L}{\log N}+\frac{K_L}{(\log N)^2}
       +o_{L^p}((\log N)^{-2}),\quad}
\end{equation}
where
\begin{equation}\label{main:sharp-constants}
 K_L=\begin{cases}
 \displaystyle \psi_1(2)-(1-\gamma)
       \log\bigl(1-e^{-(1-\gamma)}\bigr),& L=2,\\[3pt]
 \displaystyle (L-1)\psi_1(2),& L\ge3.
 \end{cases}
\end{equation}
In particular,
$\mathbb E\varepsilon_N^*=\chi_L/\log N+
K_L/(\log N)^2+o((\log N)^{-2})$.
\end{theorem}

\begin{center}
\begin{tabular}{rrr}
\toprule
$L$ & Pure coefficient $a_{L,1}$ & Unrestricted coefficient $K_L$\\
\midrule
2 & 0.644934 & 1.095135\\
3 & 1.289868 & 1.289868\\
4 & 1.934802 & 1.934802\\
5 & 2.579736 & 2.579736\\
\bottomrule
\end{tabular}
\end{center}

For two bases the extra term comes from mixing an adapted pure
state with its dephased state in the other basis. The construction
is in Appendix~\ref{ma:section}. Appendix~\ref{opt:section} proves
the matching upper bound and moment convergence.

For $L\ge3$, localization selects one active coordinate, leaving
at least two diffuse measurements. Their square-root density
variances give a strict loss in the bulk trace exponential. This
excludes a diffuse component of nonvanishing mass at the optimizing
scale. The Haar pair-deficit lemma is proved in
Appendix~\ref{gu:section}, at the point where it enters the bulk
estimate. Appendix~\ref{mbc:section} completes the endpoint argument.
The conclusion identifies an asymptotic coefficient. It does not
assert that every finite-dimensional optimizer is pure.

\clearpage
\proofgroup{The coordinate calculation}

\section{The coordinate mean and a small rotation}\label{main:constants}

We first compute what a coordinate projection achieves on average.
We then improve on it by moving in a direction that depends on the
other basis. Both calculations involve a single random vector. They
will also tell us which two quantities have to concentrate
\emph{simultaneously} in the proof of the lower bound.

\subsection{The harmonic term is an exact mean}

Fix $k<N$, choose $k$ columns of the first basis in advance, and let
$P$ project onto their span. The state $P/k$ has entropy $\log k$.
Its first measurement is uniform on the chosen coordinates, so the
first contribution to $F_{\mathcal U}$ vanishes.

In any other basis let $u$ be one of the columns. Represent $u$ by
a complex standard Gaussian vector divided by its length. In coordinates
adapted to $P$, the squared moduli before normalization are independent
mean-one exponentials $E_j$. Thus
\[
 X=\langle u,Pu\rangle\ \stackrel{\rm law}{=}\
 \frac{E_1+\cdots+E_k}{E_1+\cdots+E_N}
 \sim{\rm Beta}(k,N-k).
\]
Each of the $N$ probabilities has law $X/k$. Linearity of expectation
is enough here, even though these probabilities sum to one.
Differentiating the beta integral gives
\[
 \E X^s=\frac{\Gamma(k+s)\Gamma(N)}{\Gamma(k)\Gamma(N+s)},
 \qquad
 \E X\log X=\frac{k}{N}\big(\psi(k+1)-\psi(N+1)\big).
\]
Consequently $\E H(p^{P/k})=\log k-(N/k)\E X\log X
=\log k+\mathsf H_N-\mathsf H_k$. Subtracting $\log k$ for each of the
other measurements yields
\begin{equation}\label{main:coordinate-mean}
 \E F_{\mathcal U}(P/k)=(L-1)(\mathsf H_N-\mathsf H_k)=\mu_{N,L,k}.
\end{equation}

\guide{A useful change of variables.}
For a positive matrix $B$ put
$c(B)=\E[(g^*Bg)\log(g^*Bg)]$, where $g$ is complex standard Gaussian
in the dimension of $B$. The notation with an argument distinguishes
this functional from the number $c=1-\gamma$. For a state $\rho$,
write $g=\|g\|u$ and use the independence of length and direction.
Since $\E\|g\|^2\log\|g\|^2=N\psi(N+1)$ and
$\E u^*\rho u=1/N$, we get
\[
 \E_U H(p_U^\rho)=\mathsf H_N-\gamma-c(\rho),\qquad
 Q_{\rm sub}(\rho)=1-\gamma-c(\rho).
\]
The second formula is the subentropy identity of \cite{DDJB}.
The Gaussian form lets us work later with matrices of trace less
than one, when some coordinates have been removed.

\subsection{Two bases and a direction of improvement}\label{read:rotation}

Take $L=2$ and $k=1$. Fix a column $e$ of the first basis and write
the second basis as $V=(v_i)$. Put
\[
 p_i=|\langle v_i,e\rangle|^2,\qquad z_i=\log(Np_i),\qquad
 \bar z=\sum_i p_i z_i .
\]
Almost surely all $p_i$ are positive. To lower the second entropy we
want to increase $\sum_i p_i\log(Np_i)$. Multiplying the $i$th
amplitude by $z_i$ gives its gradient direction up to a radial term
and a constant factor. Subtract the radial component and set
\[
 w=(I-ee^*)V\diag(z_i)V^*e,\qquad
 b=\|w\|^2=\sum_i p_i(z_i-\bar z)^2.
\]
In particular $w\perp e$. Rotating in this direction changes the
second probabilities by an explicit amount,
\[
 e_t=\frac{e+tw}{\sqrt{1+t^2b}},\qquad
 p_i(t)=p_i\frac{(1+t(z_i-\bar z))^2}{1+t^2b}.
\]

\guide{The gain is linear.}
The tangent line to the convex function $x\log(Nx)$ gives
\[
 H(p)-H(p(t))
 \ \ge\ \sum_i z_i(p_i(t)-p_i)
 =\frac{2tb+t^2\sum_i p_i(z_i-\bar z)^3}{1+t^2b}.
\]
This one-sided estimate avoids any Taylor expansion at a small
probability. To evaluate its coefficients, write $p_i=E_i/\sum_j E_j$.
Centering removes the common term in $\log(Np_i)$. For $m=1,2,3$,
\[
 \sum_i p_i(\log E_i)^m
 =\frac{N^{-1}\sum_i E_i(\log E_i)^m}{N^{-1}\sum_i E_i}
 \longrightarrow \int_0^\infty x e^{-x}(\log x)^m\,dx
\]
in probability by the law of large numbers. The extra factor $x$ is
the weight of the measured coordinate. It changes the exponential
law to $\operatorname{Gamma}(2,1)$. Differentiating the logarithm of
its Mellin transform twice at zero shows that
\[
 b\longrightarrow\psi_1(2)=\pi^2/6-1,\qquad
 \sum_i p_i(z_i-\bar z)^3=O_{\mathbb P}(1).
\]

\guide{The cost is quadratic up to a logarithm.}
In the first basis the probability of leaving $e$ is
$\delta=t^2b/(1+t^2b)$. Group the outcomes according to whether we
leave. With $h(x)=-x\log x-(1-x)\log(1-x)$, the entropy chain rule gives
\[
 H(p_1^{e_t})\le h(\delta)+\delta\log(N-1).
\]
At $t=1/\lambda$, $\lambda=\log N$, we have
$\delta=O_{\mathbb P}(\lambda^{-2})$ and $h(\delta)=
o_{\mathbb P}(\lambda^{-1})$. Combining the bounds gives
\[
 H(p_1^{e_t})+H(p_2^{e_t})
 \le H(p)-\frac{\psi_1(2)}{\lambda}
           +o_{\mathbb P}(\lambda^{-1}).
\]
One power of $\lambda^{-1}$ has disappeared because even a small mass
can occupy $N-1$ coordinates. This is the scale of the improvement in
Theorem~\ref{main:classical}.

\subsection{From one vector to a subspace}

A rank-at-most-$k$ state has a factorization $\rho=XX^*$ with
$X\in\C^{N\times k}$ and $\|X\|_{\HS}=1$. We call $X$ a purification.
The translations between the two descriptions are
\[
 S(\rho)=S(X^*X),\qquad p_{\ell i}^\rho=\|u_{\ell i}^*X\|_2^2,\qquad
 \tr((I-P)\rho)=\|(I-P)X\|_{\HS}^2 .
\]
The first identity follows from equality of the nonzero spectra.
The last one says that a probability of escape is a \emph{squared}
distance. This accounts for the square roots in the variational proof.

For $P/k$ the limiting density of $Np_i$ is the law of
$Y\sim\operatorname{Gamma}(k,1)/k$. Weighting by $Y$ raises the shape
parameter to $k+1$, just as in the two-basis computation. The variance
of $\log Y$ under this new law is $\psi_1(k+1)$. The tangent calculation
in Appendices~\ref{rt:section}--\ref{et:section} also controls the
projection onto the starting subspace and the cross terms between
different bases. The squared length of the resulting tangent tends to
$a_{L,k}=(L-1)\psi_1(k+1)$.

Writing $x=\sqrt\delta$ displays the complete leading optimization,
\begin{equation}\label{read:square}
 2\sqrt{a_{L,k}}\,x-\lambda x^2
 =\frac{a_{L,k}}{\lambda}
  -\lambda\left(x-\frac{\sqrt{a_{L,k}}}{\lambda}\right)^2 .
\end{equation}
Section~\ref{read:figures} illustrates the geometry of this
optimization. The rotation gives a competitor. For optimality we must justify
this same quadratic upper bound for a maximizer whose location,
spectrum and direction are all chosen after seeing the bases.

\clearpage
\proofgroup{Proof strategy}

\section{How the local calculation becomes a uniform result}\label{main:proof-route}

There are two reasons a fixed-vector calculation can mislead us.
An optimizer can choose its coordinates from all the bases. In the
unrestricted problem it can also change the denominator of the ratio.
The first issue leads to a geometric argument about random subspaces.
The second leads to an inequality for a trace exponential.

\subsection{Which estimates need to be simultaneous?}

For a fixed list of $m$ labeled columns, form the matrix $V_I$ with
these columns. Think of $V_I$ as sending a vector of coefficients to
the vector it represents in the physical space. When $m\ll N$, one
expects $V_I^*V_I$ to be close to the identity. But there are
$\binom{LN}{m}$ possible lists. If we also need to control all
purifications of rank at most $k$ on a given list, a Euclidean net of
mesh $r$ in the unit sphere of $\C^{m\times k}$ costs at most
$(1+2/r)^{2mk}$ points. The resulting logarithmic cost is at most
\[
 m\log(eLN/m)+2mk\log(1+2/r).
\]
This explains two design choices in the proof. We pay for the support
and the purification together. And we take the support slightly
smaller than $N$, by a power of $\lambda$, to make this cost smaller
than the concentration exponent. For instance, for the rank estimate
the two orders are $Nk\log\lambda/\lambda^{24}$ and $N/\lambda^{20}$.
At the same time the logarithm of the support size is still
$\lambda-O(\log\lambda)$. We will need that leading coefficient one.

For a fixed choice of labels, condition on the chosen columns.
In each basis the remaining columns are a Haar completion in their
orthogonal complement. This is the source of the Gaussian average
$c(B)$ in the proof. Only \emph{after} taking the union bound over
the fixed choices may we select the large coordinates of a maximizer.
Appendices~\ref{cg:section} and \ref{app:inputs} implement these two
steps. Appendix~\ref{audit:ledger} compares the sizes of all the nets.

\subsection{The rank constraint gives a problem in a smaller space}

Minimizing $F_{\mathcal U}$ amounts to maximizing
\[
 \mathcal Q(\rho)=J(\rho)-\lambda+LS(\rho),\qquad
 Q_k^*=\max_{\rank\rho\le k}\mathcal Q(\rho),\qquad
 \beta_k=(L-1)\lambda-Q_k^*.
\]
Write $d_N=\mathsf H_N-\lambda-\gamma$, so that $0<d_N<1/(2N)$.
Then $\mu_{N,L,k}-\beta_k=Q_k^*-q_k+(L-1)d_N$.
In particular, an \emph{upper} bound on the score gives a
\emph{lower} threshold for the witness.

\guide{Where can the maximizer live?}
Select all outcomes of probability greater than $1/K$ in their
respective bases. There are at most $LK$ of them. Off their span,
the large diagonal terms disappear and the operator in the stationarity
equation has a gap of order $\log K$. The coupling to the span is
bounded. Solving for the perpendicular component therefore bounds its
length by $O_{L,k}(1/\lambda)$, and its mass by $O_{L,k}(1/\lambda^2)$.
The argument needs a lower bound for the smallest occupied eigenvalue.
Appendix~\ref{rt:section} obtains it by comparing consecutive ranks,
using $q_j-q_{j-1}=(L-1)/j$.

\guide{What does the maximizer look like inside that span?}
Represent its normalized projection by a coefficient state $A$.
The coordinates are grouped by their basis of origin. If $P_\ell$
selects group $\ell$, put $B_\ell=(I-P_\ell)A(I-P_\ell)$. In
measurement $\ell$ the selected coordinates contribute directly,
whereas the other groups are seen through a random completion.
The resulting score is approximated by
\[
 T(A)=LS(A)-H(\diag A)+\sum_\ell c(B_\ell).
\]
Appendix~\ref{srs:section} writes $q_k-T(A)$ as the sum of three
nonnegative quantities in \eqref{srs:exact-deficit}. They measure
how far the spectrum is from being flat on $k$ dimensions, how much
coherence is left in the coefficient coordinates, and how much the
state spreads over different basis groups. A nearly optimal score
thus selects a nearly uniform coordinate projection in a single basis.
The estimate is independent of the number of selected columns.

\guide{How accurately must we make this replacement?}
Closeness of probability vectors alone gives little control of their
logarithms. In particular, a very small probability can change by a
large factor at little cost in total variation. In the comparison with
the projected state the exact error contains a second, reverse relative
entropy. We retain it with its sign to absorb the change of logarithms.
A fourth logarithmic moment controls the remaining tail. We can now
replace the coupling by the coordinate tangent from
Section~\ref{read:rotation}, uniformly over all $L\binom Nk$ choices.
The upper comparison reduces to \eqref{read:square}. The rotated
projection in Appendix~\ref{so:section} attains that value to first order.

\guide{Why does this give an expectation?}
On the exceptional event the scaled error is at worst of order
$\lambda^2$ for fixed $k$. The finite estimate in
Appendix~\ref{eru:section} bounds the exceptional probability for one
tail by $O_{L,k}(N^{-3})$. Its contribution to any fixed $p$th moment
is then $O_{L,k,p}(\lambda^{2p}N^{-3})$. A prescribed projection and
Haar concentration control the opposite tail. Appendix~\ref{lp:section}
makes this argument precise. Appendix~\ref{gr:section} keeps the
smaller error terms needed when the target itself decreases with $k$.

\subsection{Why two bases behave differently in the ratio}

Put $d(\rho)=D(\rho\Vert I/N)$ and $t=(1+\varepsilon)^{-1}$.
The task is to prove $tJ(\rho)\le d(\rho)$ for every $\rho$. Write
$\tau=N^{-1}\tr$. By classical entropy duality and the Gibbs formula
(Appendix~\ref{dual:section}), we have
\[
 \sup_\rho\{tJ(\rho)-d(\rho)\}
 =\sup_{\tau e^{h_\ell}=1}
     \log\tau\exp\left(t\sum_\ell U_\ell h_\ell U_\ell^*\right).
\]
Here each $h_\ell$ is real diagonal. Its exponential has mean one,
so a large entry leaves less mass for the rest. We split the trace into
the contribution of high eigenvalues (the \emph{head}) and the
remaining contribution (the \emph{bulk}). A small set of extreme entries controls the
rank of the head. A larger set lets us approximate its eigenvectors.
Section~\ref{read:figures} shows the two sets and the coordinates
between their cutoffs.

\guide{A scalar calculation to keep in mind.}
The following model anticipates the last optimization. Suppose only
one basis has selected mass $\alpha$, with the rest of that basis
uniform on the diffuse scale. Each of the other $L-1$ diffuse
profiles equals its ideal mean-one exponential variable. Write
$\chi=\chi_L$, $a=a_{L,1}$ and
$\varepsilon=\chi/\lambda+C/\lambda^2$. The scalar model
\eqref{mb:model} then takes the form
\[
 \alpha^t e^{t(a-C)/\lambda}
       +(1-\alpha)^t\Gamma(1+t)^{L-1}.
\]
The gamma factor is $\E E_1^t$ for a mean-one exponential $E_1$.
Since $\log\Gamma(1+t)=(t-1)c+O((1-t)^2)$, the coefficient of
$1/\lambda$ for fixed $0<\alpha<1$ is
\[
 \alpha(a-C)+\chi\{h(\alpha)-\chi(1-\alpha)\}.
\]
To make this nonpositive for all $\alpha$, we need
$C\ge a+\chi\sup_\alpha [h(\alpha)-\chi(1-\alpha)]/\alpha$.
The derivative of the quotient is
$(\log(1-\alpha)+\chi)/\alpha^2$, so its maximum is attained at
$\alpha=1-e^{-\chi}$. This gives the model threshold
$a-\chi\log(1-e^{-\chi})$.

\guide{When can the model be attained?}
For two bases the mixture in Appendix~\ref{ma:section} realizes the
extra term. For three or more, at least two diffuse measurements
remain. The product estimate used in the model then loses a positive
amount proportional to the product of two variances. As a result any
putative violation must have vanishing bulk mass, and the extra
term disappears. Appendix~\ref{opt:section} locates the relevant state
before the scalar maximization. Appendix~\ref{mbc:section} uses the
variance loss at precisely that stage.

\guide{Why an additive error cannot be left over.}
The denominator $d(\rho)$ can be arbitrarily small. Suppose we have
$sJ\le d+D_0$ with $s>t$ and a small error $D_0$. A violation
$tJ>d$ forces $(s-t)J<D_0$. This tells us that the measured outputs
are nearly uniform. To deduce that the \emph{input} is close enough
to $I/N$, we need the stationarity of a positive maximum and the
integrated estimate in Appendix~\ref{tn:section}. Once there, the
quadratic comparison of the dephasing maps rules out the maximum.
Proposition~\ref{audit:defect-transfer} performs this last step for
both upper bounds.

\subsection{Notation and scales for the proofs}\label{read:notation}

Two normalizations recur throughout the paper. For a state $\rho$
and a probability vector $p$ write $X=N\rho$ and $q_i=Np_i$.
The normalized trace $\tau=N^{-1}\tr$ acts on vectors by averaging,
so $\tau X=\tau q=1$. The same deficit can be written in either
normalization,
\[
 \begin{aligned}
 D(\rho\Vert I/N)&=\lambda-S(\rho)=\tau(X\log X),\\
 D(p\Vert\mathbf 1/N)&=\lambda-H(p)=\tau(q\log q).
 \end{aligned}
\]
For probability vectors, $D(p\Vert r)=\sum_i p_i\log(p_i/r_i)$
is the Kullback--Leibler divergence (KL). Its order matters.
Approximating the logarithm of $r$ under the weights $p_i$ calls
for $D(p\Vert r)$, even when both vectors are close in total variation.

\begin{center}
\begin{tabular}{@{}Y{.205\linewidth}Y{.485\linewidth}Y{.223\linewidth}@{}}
\toprule
\textbf{Symbol} & \textbf{Meaning in the argument} & \textbf{Where to look}\\
\midrule
$\lambda,\chi_L$ & $\log N$ and $(L-1)(1-\gamma)$ & Section~\ref{main:results}\\[5pt]
$\mu_{N,L,k},a_{L,k}$ & Mean for a prescribed coordinate projection and
limiting squared tangent length & Section~\ref{main:constants}\\[5pt]
$V_I,\ V_I^*V_I$ & Selected columns and their Gram matrix.
The latter acts on coefficients. & Appendix~\ref{cg:section}\\[5pt]
$M,R,u$ & Maximum support size, rank bound and tolerance used to
construct a simultaneous event & Appendix~\ref{audit:ledger}\\[5pt]
$T(A), q_k-T(A)$ & Score in the Gaussian model and its distance
below the maximum & Appendix~\ref{srs:section}\\[5pt]
$\delta,\sqrt\delta$ & Mass outside a selected span and length of
the corresponding part of a purification & Appendix~\ref{rt:section}\\[5pt]
$J_\ell\subset I_\ell$ & Entries removed to estimate the trace and
the larger set used to capture the state & Appendix~\ref{jo:section}\\[5pt]
$\Pi,\rho_H$ & Projection onto the high eigenvalues under study and
the Gibbs state on that subspace & Appendix~\ref{opt:section}\\[5pt]
$B,Sw_*$ & Upper mass factors for the bulk and the best head
branch, with $B+Sw_*\le1$ & Equation~\eqref{opt:mass-identity}\\
\bottomrule
\end{tabular}
\end{center}

\guide{A check on the orders of magnitude.}
For a fixed rank the optimal displacement is of order $\lambda^{-1}$.
Its squared length is of order $\lambda^{-2}$, so multiplying by the
gap $\lambda$ gives an entropy change of order $\lambda^{-1}$.
For a pure state the denominator of the unrestricted ratio is
$\lambda$. The same entropy change therefore appears one order later,
at $\lambda^{-2}$, in the ratio. This is why the two expansions
in Section~\ref{main:results} use different powers of $\log N$.

\clearpage
\proofgroup{Applications}

\section{Conditional-entropy witnesses for Schmidt number}\label{sec:schmidt}
Suppose Alice and Bob share a state. Alice measures a fresh copy
in each trial and Bob tries to predict her outcome. If he predicts
well in several incompatible bases, how many Schmidt coefficients
must be available to explain their correlations?

Let $\rho_{AB}$ be a density matrix on $\C^N\otimes\C^M$, with $M$
arbitrary and finite. For a pure state $\psi$ the Schmidt rank
$\SR(\psi)$ is the rank of either marginal. For a mixed state the
Schmidt number introduced in \cite{TH} is
\begin{equation}\label{eq:Schmidt-definition}
 \SN(\rho_{AB})
 =\min_{\rho_{AB}=\sum_a q_a|\psi_a\rangle\langle\psi_a|}
       \max_a\SR(\psi_a).
\end{equation}
Thus $\SN(\rho_{AB})\le k$ means that \emph{some} preparation
of the state uses only pure components of Schmidt rank at most $k$.
It imposes no such rank bound on the marginal of the mixture.
For instance, take $M=N$. The uniform mixture of the $N$ product vectors
$|i\rangle_A|i\rangle_B$ has Schmidt number one and marginal
$I_A/N$. Conversely, the pure vector
$N^{-1/2}\sum_i|i\rangle_A|i\rangle_B$ has the same marginal
and Schmidt rank $N$. The density matrix of this vector has
ordinary matrix rank one.

\guide{What is observed.}
In setting $\ell$, Alice measures in basis $U_\ell$. Bob may
choose any finite-outcome positive operator-valued measure
(POVM) $(M_{\ell j})_j$ for that setting. The joint law is
\begin{equation}\label{eq:joint-law}
 p_\ell(i,j)=\tr\!\left[\rho_{AB}
       (u_{\ell i}u_{\ell i}^*\otimes M_{\ell j})\right],
 \qquad \sum_jM_{\ell j}=I_B,
\end{equation}
and we write $X_\ell,Y_\ell$ for their outcomes. Different
settings use separate copies. Small $H(X_\ell\mid Y_\ell)$ means
that Bob's information leaves little uncertainty about Alice's
outcome.

\begin{proposition}[Deterministic transfer]\label{prop:transfer}
For any fixed Alice bases and any Bob measurements,
\begin{equation}\label{eq:transfer}
 \SN(\rho_{AB})\le k
 \quad\Longrightarrow\quad
 \sum_{\ell=1}^{L}H(X_\ell\mid Y_\ell)\ge\beta_k(\cU).
\end{equation}
\end{proposition}
\begin{proof}
\textbf{Pure inputs.}
Take $\rho_{AB}=|\psi\rangle\langle\psi|$ and put $\sigma=\rho_A$.
Conditioned on Alice's outcome $i$ of positive probability, Bob
has a pure state proportional to
$(\langle u_{\ell i}|\otimes I)|\psi\rangle$. These states average
to $\rho_B$ when weighted by Alice's probabilities. Their Holevo
information is the entropy of the average minus the average
entropy. The latter vanishes, and the two marginals of a pure
state have the same nonzero spectrum. Data processing under
Bob's measurement therefore gives
\[
 I(X_\ell:Y_\ell)\le S(\rho_B)=S(\sigma).
\]
Subtracting from $H(X_\ell)$ yields
\begin{equation}\label{eq:pure-transfer}
 H(X_\ell\mid Y_\ell)
 \ge H\bigl(\diag(U_\ell^*\sigma U_\ell)\bigr)-S(\sigma).
\end{equation}
The right-hand side is the coherence of $\sigma$ in basis
$U_\ell$. The \emph{same} $\sigma$ occurs in every setting.
If $\SR(\psi)\le k$, then $\rank\sigma\le k$, so their sum is
at least $\beta_k$.

\guide{Mixed inputs.}
Under the hypothesis $\SN(\rho_{AB})\le k$, fix a decomposition
as in \eqref{eq:Schmidt-definition} with $\SR(\psi_a)\le k$
for every component of positive weight. Imagine telling Bob the
preparation label $A_0$ as well. This can only reduce the
conditional entropy. Equivalently, concavity in the joint law gives
\[
 H(X_\ell\mid Y_\ell)\ge H(X_\ell\mid Y_\ell,A_0)
 =\sum_aq_aH(X_\ell\mid Y_\ell)_{\psi_a}.
\]
Sum over $\ell$ and apply the pure-state bound for each $a$.
\end{proof}

Entropic entanglement witnesses using quantum side information
were developed in \cite{BCCRR}. Here the passage through a pure
ensemble is what connects such a witness to the rank constraint
in $\beta_k$.

\guide{Direction of the test.}
For a finite-data entropy certificate, insert any validated lower
bound for $\beta_k$, such as \eqref{main:effective-threshold}, into
Proposition~\ref{prop:transfer}. A simultaneous upper confidence bound
for $\sum_\ell H(X_\ell\mid Y_\ell)$ below that threshold certifies
$\SN(\rho_{AB})\ge k+1$. The strict inequality is essential.

For the maximally entangled vector above, the amplitude of
outcomes $i,j$ in the bases $U_\ell,\overline{U_\ell}$ is
$\delta_{ij}/\sqrt N$. Thus $H(X_\ell)=\log N$ while
$H(X_\ell\mid Y_\ell)=0$ for every $\ell$. Each individual outcome
has maximum uncertainty, but Bob predicts it with certainty.

\section{Deterministic Gram and collision bounds}\label{sec:finite-geometry}
The transfer principle works at any dimension where we can
supply a certified lower bound on $\beta_k$. Here we obtain one
directly from the squared overlaps of the measured bases. The
same geometry also bounds a second statistic, the probability of
agreement between two draws from Alice's conditional distribution.
Section~\ref{sec:finite-statistics} will show how to estimate it.

Throughout this section $N\ge2$ and the $L\ge2$ bases are
arbitrary and fixed. We retain Alice's rank-one projective
measurements and Bob's arbitrary finite-outcome POVMs on separate
copies. The estimates are deterministic and independent of
Theorem~\ref{main:all-state}.

\subsection{The joint Gram coefficient}
Every dephasing fixes the identity, so that direction contributes
exactly $L$ to the sum regardless of the bases. To detect their
relative geometry, remove it. Equip the real space
\[
 \mathcal H_0=\{A=A^*:\tr A=0\}
\]
with the \emph{unnormalized} Hilbert--Schmidt inner product
$\tr(AB)$ and write $\|A\|_2^2=\tr(A^*A)$. The largest total
squared projection of a unit vector onto the traceless diagonal
subspaces is
\begin{equation}\label{eq:fd-Gamma}
 \Gamma=\Gamma(\cU)
 =\left\|\sum_{\ell=1}^{L}\Delta_\ell\big|_{\mathcal H_0}\right\|_{\op}
 =\sup_{0\ne A\in\mathcal H_0}
   \frac{\sum_\ell\|\Delta_\ell A\|_2^2}{\|A\|_2^2}.
\end{equation}
Each restricted dephasing is an orthogonal projection. The upper
bound $\Gamma\le L$ follows by contraction, and taking $A$ diagonal
in one basis gives $\Gamma\ge1$.

\guide{Computing the coefficient.}
Put $P_{\ell i}=u_{\ell i}u_{\ell i}^*$ and
$R_{\ell i}=P_{\ell i}-I/N$. These centered projectors have
real symmetric Gram matrix
\begin{equation}\label{eq:fd-Gram}
 G_{(\ell,i),(m,j)}
 =\tr(R_{\ell i}R_{mj})
 =|\langle u_{\ell i},u_{mj}\rangle|^2-\frac1N.
\end{equation}
Its size is $LN\times LN$, and
\begin{equation}\label{eq:fd-Gram-eigenvalue}
 \boxed{\qquad\Gamma=\lambda_{\max}(G).\qquad}
\end{equation}
Indeed, define $TA=(\tr(R_{\ell i}A))_{\ell,i}$. For traceless
$A$ the coordinates in each basis sum to zero. Consequently
\[
 T^*TA=\sum_{\ell,i}\tr(R_{\ell i}A)R_{\ell i}
       =\sum_\ell\Delta_\ell A,\qquad TT^*=G.
\]
The two products have the same nonzero eigenvalues. In particular,
squared overlap moduli suffice to compute $\Gamma$.

\guide{Two extreme arrangements.}
For pairwise mutually unbiased bases, squared overlaps from
different bases are $1/N$. The off-diagonal blocks of $G$ vanish
and each diagonal block is the projection onto the zero-sum
vectors in $\mathbb R^N$. Hence $\Gamma=1$. If all the bases
coincide, all $L$ dephasings are equal, so $\Gamma=L$.
Repeating a basis gives no extra geometric constraint.

\guide{Where rank enters.}
Apply this projection estimate to $\sqrt\sigma$, whose squared
Hilbert--Schmidt norm is always one. Its component along the
identity depends on the spectrum and can be controlled by rank.

\begin{lemma}[Square-root synthesis bound]\label{lem:fd-sqrt}
For $\sigma\in\cD_N$, let
\begin{equation}\label{eq:fd-a-r}
 a_\ell(\sigma)=\|\Delta_\ell\sqrt\sigma\|_2^2,
 \qquad r_{1/2}(\sigma)=(\tr\sqrt\sigma)^2.
\end{equation}
Then
\begin{equation}\label{eq:fd-sqrt-sum}
 \sum_{\ell=1}^{L}a_\ell(\sigma)
 \le\Gamma+(L-\Gamma)\frac{r_{1/2}(\sigma)}N
 \le\Gamma+(L-\Gamma)\frac{\rank\sigma}N.
\end{equation}
\end{lemma}
\begin{proof}
Write $\sqrt\sigma=(\tr\sqrt\sigma)I/N+A$ with $A\in\mathcal H_0$. Orthogonality to the identity gives
\[
 \|A\|_2^2=1-r_{1/2}(\sigma)/N,
 \qquad
 a_\ell(\sigma)=r_{1/2}(\sigma)/N+\|\Delta_\ell A\|_2^2.
\]
Summing and applying \eqref{eq:fd-Gamma} gives at most
$Lr_{1/2}/N+\Gamma(1-r_{1/2}/N)$. If $\sigma$ has $r$ positive
eigenvalues $\lambda_i$, then Cauchy--Schwarz gives
$(\sum_{i=1}^r\sqrt{\lambda_i})^2\le r\sum_i\lambda_i=r$.
Since $L-\Gamma\ge0$, this proves the second inequality as well.
\end{proof}

\subsection{A finite-dimensional bound for rank-constrained coherence}
\begin{proposition}\label{prop:fd-beta}
For every $1\le k\le N$,
\begin{equation}\label{eq:fd-beta}
 \boxed{\quad
 \beta_k(\cU)\ge
 -L\log\left(\frac{\Gamma+(L-\Gamma)k/N}{L}\right).
 \quad}
\end{equation}
\end{proposition}
\begin{proof}
We first compare relative entropy with an inner product of square
roots. For density matrices $\sigma,\tau$ we claim that
\[
 D(\sigma\Vert\tau)\ge-2\log\tr(\sqrt\sigma\sqrt\tau).
\]
Let $(\lambda_a,v_a)$ and $(\mu_b,w_b)$ be their respective
eigenpairs. Introduce two classical laws on pairs of indices,
\[
 p_{ab}=\lambda_a|\langle v_a,w_b\rangle|^2,\qquad
 q_{ab}=\mu_b|\langle v_a,w_b\rangle|^2 .
\]
In $p_{ab}/q_{ab}$ the common overlap cancels, so expansion in
the two eigenbases gives $D(p\Vert q)=D(\sigma\Vert\tau)$.
If $q$ vanishes on the support of $p$ at any point, the bound is
immediate. Otherwise Jensen's inequality for $-\log$ gives
\[
 D(p\Vert q)
 =-2\,\mathbb E_p\log\sqrt{q/p}
 \ge-2\log\sum_{a,b}\sqrt{p_{ab}q_{ab}}
 =-2\log\tr(\sqrt\sigma\sqrt\tau).
\]

For $\tau=\Delta_\ell\sigma$, put
$p_i=\langle u_{\ell i},\sigma u_{\ell i}\rangle$ and
$b_i=\langle u_{\ell i},\sqrt\sigma u_{\ell i}\rangle$. Then
\[
 \tr(\sqrt\sigma\sqrt{\Delta_\ell\sigma})
 =\sum_i b_i\sqrt{p_i}
 \le\left(\sum_i b_i^2\right)^{1/2}
 =\sqrt{a_\ell(\sigma)}.
\]
Consequently,
\begin{equation}\label{eq:fd-affinity-coherence}
 D(\sigma\Vert\Delta_\ell\sigma)\ge-\log a_\ell(\sigma).
\end{equation}
The support inclusion for dephasing was checked after
\eqref{eq:coherence}. For $\rank\sigma\le k$, sum
\eqref{eq:fd-affinity-coherence} and use Jensen's inequality,
\[
 F_{\cU}(\sigma)\ge-\sum_\ell\log a_\ell(\sigma)
 \ge -L\log\left(\frac1L\sum_\ell a_\ell(\sigma)\right).
\]
Lemma~\ref{lem:fd-sqrt} bounds the average inside the logarithm.
Taking the infimum over $\sigma$ gives \eqref{eq:fd-beta}.
\end{proof}

With $x=k/N$ the bound is $-L\log(x+(1-x)\Gamma/L)$.
It vanishes for repeated identical bases, as it should.
For mutually unbiased bases it is
$L\log[L/(1+(L-1)x)]$. More generally, if $\Gamma\to1$ and
$x\to1$, the leading term is $(L-1)(1-x)$. For fixed $x<1$
the bound can fall short of $(L-1)\log(1/x)$.
It thus complements the asymptotic profile of Section~\ref{sec:rank}.

\subsection{Conditional collision probabilities and Schmidt number}
Draw $Y_\ell$ from Bob's marginal. Given $Y_\ell=y$, imagine two
independent draws from Alice's conditional law $p_\ell(\cdot\mid y)$.
Their probability of agreement, averaged over $y$, is the
conditional collision probability. In terms of \eqref{eq:joint-law}
it is
\begin{equation}\label{eq:fd-collision-definition}
 C_\ell=C(X_\ell\mid Y_\ell)
 =\sum_{y:p_\ell(y)>0}\frac{\sum_xp_\ell(x,y)^2}{p_\ell(y)}
 =\sum_y p_\ell(y)\sum_xp_\ell(x\mid y)^2.
\end{equation}
Columns of probability zero contribute zero. A uniform conditional
law gives $1/N$, while a deterministic one gives $1$. Thus
$1/N\le C_\ell\le1$. The two draws explain the statistic.
Estimating it requires only ordinary pairs $(X_\ell,Y_\ell)$, as
we shall see in Section~\ref{sec:finite-statistics}. In particular
Bob's outcome labels may differ from Alice's.

\begin{proposition}[Deterministic collision witness]\label{prop:fd-collision}
For every density matrix $\rho_{AB}$ on $\C^N\otimes\C^M$, every fixed family of Alice bases, and every family of Bob POVMs,
\begin{equation}\label{eq:fd-collision-witness}
 \boxed{\quad
 \SN(\rho_{AB})\le k
 \ \Longrightarrow\ 
 \sum_{\ell=1}^{L}C_\ell
 \le B_k(\Gamma):=\Gamma+(L-\Gamma)\frac{k}{N}.
 \quad}
\end{equation}
\end{proposition}
\begin{proof}
\textbf{Before Bob measures.}
For a pure input $\psi$ write $\sigma=\rho_A$. We first bound
the classical statistic by a quantity on Bob's quantum system,
then express the latter using only $\sigma$. In one setting
Alice's measurement produces the classical--quantum state
\[
 \omega_{XB}=\sum_x|x\rangle\langle x|\otimes\tau_x,
 \qquad
 \tau_x=|\phi_x\rangle\langle\phi_x|,
 \qquad
 |\phi_x\rangle=(\langle u_{\ell x}|\otimes I)|\psi\rangle.
\]
Here $\tau_x$ is subnormalized, with trace $p_X(x)$, and
$\sum_x\tau_x=\rho_B$. Take all inverses on $\supp\rho_B$.
Define
\begin{equation}\label{eq:fd-quantum-collision}
 Q_2(X\mid B)
 =\sum_x\tr\left[(\rho_B^{-1/4}\tau_x\rho_B^{-1/4})^2\right].
\end{equation}
This is the conditional collision quantity associated with
pretty-good guessing \cite[Appendix A]{BCW}.

\guide{After Bob measures.}
Apply the sandwiched R\'enyi divergence of order two to
$\omega_{XB}$ and $(I_X/N)\otimes\rho_B$. Its value is
$\log[NQ_2(X\mid B)]$ by the block formula
\eqref{eq:fd-quantum-collision}. Bob's measurement sends these
states to $p_{XY}$ and $(I_X/N)\otimes p_Y$. Their divergence is
\[
 \log\sum_{x,y:p_Y(y)>0}\frac{p_{XY}(x,y)^2}{p_Y(y)/N}
 =\log[NC(X\mid Y)] .
\]
Data processing \cite[Theorem 6]{Beigi} therefore gives
\begin{equation}\label{eq:fd-collision-dpi}
 C(X\mid Y)\le Q_2(X\mid B).
\end{equation}
The same factor $N$ cancels on both sides.

\guide{Returning to Alice's marginal.}
Since each nonzero $\tau_x$ has rank one, with zero terms
contributing nothing,
\[
 \tr\left[(\rho_B^{-1/4}\tau_x\rho_B^{-1/4})^2\right]
 =\langle\phi_x,\rho_B^{-1/2}\phi_x\rangle^2.
\]
Using a Schmidt decomposition
$|\psi\rangle=\sum_j\sqrt{\lambda_j}|e_j\rangle|f_j\rangle$ gives
\[
 \langle\phi_x,\rho_B^{-1/2}\phi_x\rangle
 =\sum_j\sqrt{\lambda_j}|\langle u_{\ell x},e_j\rangle|^2
 =\langle u_{\ell x},\sqrt\sigma\,u_{\ell x}\rangle.
\]
Hence
\begin{equation}\label{eq:fd-pure-collision}
 C_\ell\le Q_2(X_\ell\mid B)=a_\ell(\sigma).
\end{equation}
Now $\SR(\psi)\le k$ implies $\rank\sigma\le k$.
Summing \eqref{eq:fd-pure-collision} and using
Lemma~\ref{lem:fd-sqrt} proves \eqref{eq:fd-collision-witness}
for a pure input.

\guide{Mixing the preparations.}
In Proposition~\ref{prop:transfer} we used concavity because
we needed a lower bound. Here we need an upper bound, and the map
\[
 (p_{xy})\longmapsto\sum_{x,y}\frac{p_{xy}^2}{\sum_a p_{ay}}
\]
is convex, with zero columns defined as above. Indeed, for a
mixture with weights $q_a$, weighted Cauchy--Schwarz gives
term by term
\[
 \frac{(\sum_aq_ap^{(a)}_{xy})^2}{\sum_aq_ap^{(a)}_y}
 \le\sum_aq_a\frac{(p^{(a)}_{xy})^2}{p^{(a)}_y}.
\]
Terms with $p_y^{(a)}=0$ can be omitted. For a decomposition
as in \eqref{eq:Schmidt-definition}, all components use the same
measurements, so their laws mix with these weights. Sum over
$x,y,\ell$ and apply the pure-state estimate to every component.
This bounds the result by $\sum_a q_a B_k(\Gamma)=B_k(\Gamma)$,
irrespective of the matrix rank of the mixture or its marginal.
\end{proof}

\guide{Reading the threshold.}
Mutually unbiased bases give $B_k(1)=1+(L-1)k/N$. With identical
bases $B_k(L)=L$, which cannot be exceeded since each $C_\ell\le1$.
For comparison with the Shannon statistic, Jensen's inequality gives
\begin{equation}\label{eq:fd-Shannon-comparison}
 e^{-H(X_\ell\mid Y_\ell)}
 =\exp\left(\sum_{x,y}p_\ell(x,y)\log p_\ell(x\mid y)\right)
 \le C_\ell.
\end{equation}
Thus \eqref{eq:fd-collision-witness} also bounds the sum of
these entropy exponentials. With the same joint laws, every
violation by the sum of exponentials is also a violation by the
collision statistic at this threshold.

\begin{remark}[Relation to coordinated matching witnesses]
When Bob measures in Alice's conjugate bases, the sum of the
matching probabilities $\Pr\{X_\ell=Y_\ell\}$ has operator
$\sum_{\ell,i}P_{\ell i}\otimes\overline{P_{\ell i}}$.
Under vectorization it acts as $\sum_\ell\Delta_\ell$, with
eigenvalue $L$ in the identity direction and largest eigenvalue
$\Gamma$ on its orthogonal complement. This spectral construction
also underlies the arbitrary-basis witnesses of Li, Huber and Friis
\cite{LiHuberFriis}. Their matching statistic can be stronger
in that coordinated arrangement. The conditional collision
statistic in Proposition~\ref{prop:fd-collision} allows arbitrary
Bob POVMs and classical predictors.
\end{remark}

\begin{remark}[A local obstruction to a global entropy coefficient]
Write $q_*=\inf_{\sigma\ne I/N}F_{\cU}(\sigma)/D(\sigma\Vert I/N)$.
For $0\ne A\in\mathcal H_0$ put $\sigma_t=(I+tA)/N$ for small $t$.
Expanding $(1+x)\log(1+x)$ and using $\tr A=0$ gives
$D(\sigma_t\Vert I/N)=t^2\|A\|_2^2/(2N)+O_A(t^3)$.
The same expansion with $\Delta_\ell A$ gives the output deficit.
Subtracting the output deficits from $L$ times the input deficit
yields
\[
 \frac{F_{\cU}((I+tA)/N)}{D((I+tA)/N\Vert I/N)}
 \longrightarrow
 L-\frac{\sum_\ell\|\Delta_\ell A\|_2^2}{\|A\|_2^2}.
\]
Maximizing the last fraction over $A$ gives $q_*\le L-\Gamma$.
Thus a global coefficient $L-1-\varepsilon$ requires
$\varepsilon\ge\Gamma-1$. The expansion detects a necessary
condition near the identity. Sufficiency requires control of states
far from the identity as well.
\end{remark}

\section{Calibration, finite data, and a valid decision rule}
\label{sec:finite-statistics}

The witness has two sources of uncertainty. Calibration estimates
how much the actual measurement bases overlap. Validation estimates
how well Bob can predict Alice's outcome. In \eqref{eq:fd-collision-witness}
a larger $\Gamma$ makes a low Schmidt number easier to explain,
whereas larger $C_\ell$ make it harder. We therefore need an
\emph{upper} confidence bound on $\Gamma$ and simultaneous
\emph{lower} bounds on the $C_\ell$.

We give one calibration procedure and two validation procedures.
Choose the validation rule for each setting before examining its
validation sample. The final decision uses only the resulting
confidence bounds, so sharper procedures with the same coverage
may be substituted.

\subsection{A certified Gram coefficient}\label{sec:finite-calibration}

Suppose a symmetric estimate $\widehat G$ of the centered Gram matrix
is accompanied by symmetric nonnegative entrywise radii $E_{ab}$
such that, with probability at least $1-\alpha_{\rm cal}$,
\[
 |G_{ab}-\widehat G_{ab}|\le E_{ab}\quad\hbox{for all }a,b.
\]
The same-basis blocks are known exactly. We can set their
radii to zero. Define
\begin{equation}\label{stat:Gamma}
 r_{\rm cal}=\max_a\sum_b E_{ab},\qquad
 \bar\Gamma=\min\{L,\max\{1,\lambda_{\max}(\widehat G)+r_{\rm cal}\}\}.
\end{equation}
To verify this bound, put $D=G-\widehat G$. Symmetry gives
$\|D\|_{\op}\le\sqrt{\|D\|_1\|D\|_\infty}\le r_{\rm cal}$,
where the two norms are maximum absolute column and row sums.
Thus Weyl's inequality bounds $\lambda_{\max}(G)$ by
$\lambda_{\max}(\widehat G)+r_{\rm cal}$. Clipping to $[1,L]$
preserves the upper bound. Each row has $(L-1)N$ entries outside
its own block, so a common off-block radius $\delta$ gives
$r_{\rm cal}=(L-1)N\delta$.

\guide{One way to obtain the radii.}
Prepare each basis column and measure it in each other basis.
An outcome frequency estimates a directed squared overlap.
With at least $n_{\rm cal}$ independent trials per prepared
column and measurement setting, Hoeffding's inequality bounds the
two-sided error probability for one entry by
$2\exp(-2n_{\rm cal}\delta^2)$. A union bound over
$K=L(L-1)N^2$ directed entries gives the simultaneous radius
\[
 \delta=\sqrt{\frac{\log(2K/\alpha_{\rm cal})}{2n_{\rm cal}}}.
\]
Averaging the two directed estimates preserves the common
radius, and subtracting $1/N$ gives the centered entry.
Outcomes in a given column need not be independent of each other
for the union bound. The calibration applies to the bases used in
validation. If the apparatus drifts, the radii must also account
for that drift.

\subsection{A bounded score for conditional collision}

Directly forming empirical conditional frequencies can be
unreliable when some outcomes $y$ are rare. Instead, choose a
probability vector $q_\ell(\cdot\mid y)$ for each $y$. One may
fit these predictions on an independent training sample. Keep
the predictor fixed during validation and assign each observed
pair the score
\[
 Z_\ell=2q_\ell(X_\ell\mid Y_\ell)
                 -\sum_xq_\ell(x\mid Y_\ell)^2\in[-1,1].
\]
The range follows from $\sum_x q_x^2\le1$ and
$2q_x-q_x^2\le1$. For a fixed $y$ write $p=p_\ell(\cdot\mid y)$
and $q=q_\ell(\cdot\mid y)$. The conditional expected score is
$2\langle p,q\rangle-\|q\|_2^2=\|p\|_2^2-\|p-q\|_2^2$.
Averaging over $y$ while conditioning on the fitted predictor
gives
\begin{equation}\label{stat:score}
 \mathbb E Z_\ell
 =C_\ell-\mathbb E_{Y_\ell}
       \|p_\ell(\cdot\mid Y_\ell)-q_\ell(\cdot\mid Y_\ell)\|_2^2
 \le C_\ell.
\end{equation}
This is the standard quadratic-score identity \cite{GR}.
The loss from using an imperfect predictor is exactly its mean
squared error. In particular it can only lower the expected
score. For $n_\ell$ independent validation observations from
the same law let $\bar Z_\ell$ be the average score.
With probability at least $1-\alpha_\ell$,
\begin{equation}\label{stat:collision-lower}
 C_\ell\ge C_{\ell,-}:=
 \max\left\{\frac1N,\bar Z_\ell-
       \sqrt{\frac{2\log(1/\alpha_\ell)}{n_\ell}}\right\}.
\end{equation}
Indeed, Hoeffding's inequality for range two \cite{Hoeffding}
gives $\Pr\{\bar Z_\ell-\mathbb E Z_\ell>t\}\le e^{-n_\ell t^2/2}$.
Use \eqref{stat:score} and the deterministic lower bound $1/N$.
This argument is conditional on the predictor, so it remains
valid after averaging over training samples. It requires that
training observations be excluded from the validation average.

\subsection{An exact error-count alternative}

If only correct and incorrect predictions are recorded, let
$\widehat x_\ell(y)$ be a fixed prediction rule chosen before
validation. Its error probability is
$e_\ell=\Pr\{\widehat x_\ell(Y_\ell)\ne X_\ell\}$.
For $n_\ell$ independent trials from the same law, the number
of errors is binomial. Suppose its observed value is $s_\ell$.

If $s_\ell=n_\ell$, set $e_{\ell,+}=1$. Otherwise take
$e_{\ell,+}$ to be the unique $u\in[0,1]$ satisfying
\[
 \sum_{j=0}^{s_\ell}\binom{n_\ell}{j}u^j(1-u)^{n_\ell-j}
       =\alpha_\ell .
\]
This left-tail probability decreases continuously from one to
zero. Whenever the reported endpoint falls below the true
$e_\ell$, the observed count lies in a lower tail of probability
at most $\alpha_\ell$ under the true binomial law.
Then $\Pr\{e_\ell\le e_{\ell,+}\}\ge1-\alpha_\ell$.
To convert this endpoint to a collision bound, fix $Y_\ell=y$
and write $e(y)$ for the conditional probability of error.
The guessed outcome carries mass $1-e(y)$. The other $N-1$
outcomes carry total mass $e(y)$ and hence contribute at least
$e(y)^2/(N-1)$ to the sum of squares. Average over $y$ and use
convexity of the resulting quadratic to obtain
\[
 C_\ell\ge(1-e_\ell)^2+\frac{e_\ell^2}{N-1}.
\]
The quadratic decreases up to $1-1/N$, where it reaches its
minimum $1/N$. Minimizing over the whole confidence interval
$[0,e_{\ell,+}]$ therefore gives
\begin{equation}\label{stat:count-lower}
 C_{\ell,-}=(1-\widetilde e_{\ell,+})^2+
       \frac{\widetilde e_{\ell,+}^2}{N-1},\qquad
 \widetilde e_{\ell,+}=\min\{e_{\ell,+},1-1/N\}.
\end{equation}
The same data can be used for the entropy witness. Reveal first
whether the prediction was correct, then, in case of error,
which of the remaining $N-1$ outcomes occurred. Fano's inequality
and maximization over $[0,e_{\ell,+}]$ give
\[
 H(X_\ell\mid Y_\ell)
 \le h(\widetilde e_{\ell,+})+\widetilde e_{\ell,+}\log(N-1).
\]
The right-hand side equals $\log N$ when the original endpoint
exceeds $1-1/N$.

\subsection{Total false-certification probability}

\begin{proposition}[A calibrated finite-data certificate]\label{stat:certificate}
Let $\Pr\{\Gamma\le\bar\Gamma\}\ge1-\alpha_{\rm cal}$ and
suppose the bounds $C_\ell\ge C_{\ell,-}$ hold jointly with
probability at least $1-\alpha_{\rm stat}$.
For every state of Schmidt number at most $k$, the probability that
the rule
\begin{equation}\label{stat:decision}
 \boxed{\quad
 \sum_{\ell=1}^L C_{\ell,-}
 >\bar\Gamma+(L-\bar\Gamma)\frac{k}{N}
 \quad}
\end{equation}
falsely certifies Schmidt number at least $k+1$ is at most
$\alpha_{\rm cal}+\alpha_{\rm stat}$.
\end{proposition}
\begin{proof}
The threshold $B_k(\Gamma)=Lk/N+(1-k/N)\Gamma$ is increasing
in $\Gamma$ for $k<N$ and constant for $k=N$. On the intersection
of the calibration and statistical events, the hypothesis
$\SN(\rho_{AB})\le k$ and Proposition~\ref{prop:fd-collision} give
\[
 \sum_\ell C_{\ell,-}\le\sum_\ell C_\ell
 \le\Gamma+(L-\Gamma)k/N
 \le\bar\Gamma+(L-\bar\Gamma)k/N.
\]
This precludes the strict inequality in \eqref{stat:decision}.
A false certification requires failure of at least one of the
two confidence events. The union bound applies regardless of
their dependence.
\end{proof}

For either validation procedure take
$\alpha_{\rm stat}=\sum_\ell\alpha_\ell$ by a union bound.
The coverage events concern $\Gamma$ and the $C_\ell$ alone.
On their intersection the argument holds for every $k$, so
one may report the largest certified lower bound on Schmidt
number without a further correction for testing different ranks.

\guide{A numerical example.}
Take $N=8$ and $L=3$. Suppose calibration gives
$\bar\Gamma=1.10$ at failure level $\alpha_{\rm cal}=0.01$,
and validation gives the jointly valid lower bounds
$(0.84,0.85,0.86)$ at failure level $\alpha_{\rm stat}=0.04$.
These are hypothetical confidence endpoints. Their sum is
$2.55$. The two relevant thresholds are
\[
 \begin{aligned}
 B_6(1.10)&=1.10+1.90\cdot 6/8=2.525,\\
 B_7(1.10)&=1.10+1.90\cdot 7/8=2.7625.
 \end{aligned}
\]
The sum exceeds the first threshold by $0.025$ and falls below
the second. The rule certifies Schmidt number at least seven,
with probability of false certification at most $0.05$. It
leaves open whether the Schmidt number is eight.

\guide{What limits the test.}
For each $k$ the measured margin
\[
 \mathcal M_k=\sum_\ell C_{\ell,-}
              -\bar\Gamma-(L-\bar\Gamma)k/N
\]
must be strictly positive. Reducing the calibration endpoint
by $\delta$ increases this margin by $(1-k/N)\delta$. Increasing
any one lower collision bound by $\delta$ increases it by
$\delta$. These factors help assess the value of more calibration
trials, improved predictions or a larger validation sample.

The collision rule applies directly at the observed dimension.
If one uses an entropy threshold derived instead from a
random-basis theorem, include its geometric failure probability
$\alpha_{\rm geom}$ in the total error budget. An asymptotic
$o_{\mathbb P}(1/\log N)$ alone supplies no numerical confidence
radius at a specified $N$.

\section{A pure-input consequence for quantum memory}\label{sec:pure-memory}

In the witnesses above, Bob measures his system and retains
a classical outcome $Y_\ell$. What changes if we keep the
whole quantum system $B$ and apply the dephasing only to $A$?
We now ask for a multiplicative relative-entropy inequality on
this larger space. A classical register preserves the one-system
coefficient. For a pure bipartite input, the entropy of its
marginal controls the loss. For a general mixed input with
quantum memory we obtain an obstruction, while the matching
lower bound remains open.

\subsection{Definitions and the immediate obstruction}

Let $A=\C^N$, $N\ge2$, and let $\cU=(U_1,\ldots,U_L)$ be $L\ge2$
orthonormal bases. Write $\lambda=\log N$ and
\[
 E_\ell=\Delta_{U_\ell}\otimes\id_B,
 \qquad E_0(\rho_{AB})=\frac{I_A}{N}\otimes\rho_B.
\]
Here $E_0$ replaces Alice's system by the maximally mixed state
and preserves Bob's marginal. Write
$S(A|B)_\rho=S(\rho_{AB})-S(\rho_B)$. With natural logarithms,
define
\begin{align}
 F_{\cU|B}(\rho)
 &=\sum_{\ell=1}^L D(\rho\Vert E_\ell\rho),
 &d_B(\rho)&=D(\rho\Vert E_0\rho)=\lambda-S(A|B)_\rho,\label{mem:def}\\
 q_0(\cU)
 &=\inf_{\sigma\ne I/N}
 \frac{\sum_\ell D(\sigma\Vert\Delta_{U_\ell}\sigma)}
 {D(\sigma\Vert I/N)},
 &q_{\rm c}(\cU)&=
 \inf_{B,\,\rho:\,d_B(\rho)>0}\frac{F_{\cU|B}(\rho)}{d_B(\rho)}.
\end{align}
The coefficient $q_0$ is the one-system infimum $q_*$ of the
preceding geometric discussion. For $q_{\rm c}$ the infimum
ranges over all finite-dimensional memories $B$ and all joint
states with positive denominator. The subscript $\rm c$ indicates
that the inequality must hold after tensoring each dephasing
with every identity channel. We can always restrict to
$A\otimes\operatorname{supp}\rho_B$.

The denominator on one system is at most $\lambda$. With quantum memory $S(A|B)$ can be
negative, making $d_B$ larger than $\lambda$.

\begin{proposition}[Universal upper bound]\label{mem:obstruction}
For every collection of bases,
\begin{equation}\label{mem:upper}
 q_{\rm c}(\cU)\le\min\{q_0(\cU),L/2\}.
\end{equation}
Consequently, a coefficient $L-1-o(1)$ is impossible with unrestricted
quantum memory for fixed $L\ge3$.
\end{proposition}
\begin{proof}
For a product input $\sigma\otimes\tau_B$ the common factor
$\tau_B$ cancels in each relative entropy. This gives
$q_{\rm c}\le q_0$. For the other bound take
\[
 |\Phi_N\rangle=\frac1{\sqrt N}\sum_i|i\rangle_A|i\rangle_B
   =\frac1{\sqrt N}\sum_i|u_{\ell i}\rangle_A
                         |\overline{u_{\ell i}}\rangle_B .
\]
The second expression holds for every basis by unitarity.
Its marginal on $B$ is $I/N$, so $d_B(\Phi_N)=2\lambda$.
For every basis, $E_\ell(\Phi_N)$ is the uniform mixture of the $N$
orthogonal vectors $|u_{\ell i}\rangle|\overline{u_{\ell i}}\rangle$.
Thus $S(E_\ell\Phi_N)=\lambda$, and
$D(\Phi_N\Vert E_\ell\Phi_N)=\lambda$. The ratio in
\eqref{mem:def} is exactly $L/2$.
\end{proof}

For $L\ge3$ the gap between $L-1$ and $L/2$ is already
positive at leading order. Thus the obstruction persists even
if the one-system error tends to zero. The role of maximally
entangled inputs in uncertainty with quantum memory goes back
to Berta--Christandl--Colbeck--Renes--Renner \cite{BCCRR}.

\subsection{Classical side information and pure quantum memory}

\begin{proposition}[Classical side information]\label{mem:classical}
The best coefficient with arbitrary classical side information is
exactly $q_0(\cU)$.
\end{proposition}
\begin{proof}
For $\rho_{AB}=\sum_b p_b\rho_A^b\otimes|b\rangle\langle b|$,
relative entropy on orthogonal blocks gives
\[
 F_{\cU|B}(\rho)=\sum_b p_bF_{\cU}(\rho_A^b),\qquad
 d_B(\rho)=\sum_b p_bD(\rho_A^b\Vert I/N).
\]
In each block the first quantity is at least $q_0$ times the
second. A block with $\rho_A^b=I/N$ contributes zero to both.
A constant classical register gives the reverse inequality for
the optimal coefficient.
\end{proof}

\guide{Pure inputs with quantum memory.}
Here purity refers to the joint state on $AB$. Its marginal
on $A$ may be mixed, even maximally mixed. Define the coefficient
for pure inputs of Schmidt rank at most $r$ by
\[
 q_{\rm p,r}(\cU)=
 \inf_{\substack{|\Psi\rangle_{AB}\ \text{pure}\\
                  \rank\rho_A\le r}}
 \frac{F_{\cU|B}(\Psi)}{d_B(\Psi)},
 \qquad 1\le r\le N.
\]
The memory dimension need not be specified, because a pure state of
Schmidt rank at most $r$ can be represented using a memory of dimension
$r$.

\begin{theorem}[Sharp pure-input transfer]\label{mem:pure}
Every pure bipartite input satisfies
\begin{equation}\label{mem:pure-min}
 F_{\cU|B}(\Psi)\ge
 \min\{q_0(\cU),L/2\}\,d_B(\Psi).
\end{equation}
If $q_0(\cU)\ge L/2$, then
\begin{equation}\label{mem:rank-squeeze}
 \frac{q_0\lambda+(L-q_0)\log r}{\lambda+\log r}
 \ \le\ q_{\rm p,r}(\cU)\ \le\
 \frac{(L-1)\lambda+\log r}{\lambda+\log r}.
\end{equation}
In particular,
\begin{equation}\label{mem:pure-exact}
 q_{\rm p,N}(\cU)=L/2\qquad\text{if }q_0(\cU)\ge L/2.
\end{equation}
\end{theorem}
\begin{proof}
Set $\sigma=\rho_A$ and $s=S(\sigma)$. Each rank-one
measurement leaves a pure conditional state on $B$, and the
outcome blocks on $A$ are orthogonal. Thus
$S(E_\ell\Psi)=H(p_\ell^\sigma)$.
Dephasing satisfies $D(\Psi\Vert E_\ell\Psi)=S(E_\ell\Psi)-S(\Psi)$.
Since $S(\Psi)=0$ and $S(A|B)_\Psi=-s$, we obtain
\[
 F_{\cU|B}(\Psi)=\sum_{\ell=1}^LH(p_\ell^\sigma)
 =F_{\cU}(\sigma)+Ls,
 \qquad d_B(\Psi)=\lambda+s.
\]
The one-system definition gives
$F_{\cU}(\sigma)\ge q_0(\lambda-s)$, also valid at $s=\lambda$
because both sides then vanish. Dividing by $\lambda+s$ gives
\begin{equation}\label{mem:pure-ratio}
 \frac{F_{\cU|B}(\Psi)}{d_B(\Psi)}
 \ge f(s):=\frac{q_0\lambda+(L-q_0)s}{\lambda+s}.
\end{equation}
The derivative $f'(s)=\lambda(L-2q_0)/(\lambda+s)^2$ has
constant sign on $[0,\lambda]$. The minimum of $f$ is therefore
the smaller of $f(0)=q_0$ and $f(\lambda)=L/2$.
This proves \eqref{mem:pure-min}. When $q_0\ge L/2$, the function
is nonincreasing. Restricting to Schmidt rank at most $r$ gives
$s\le\log r$, so $f(s)\ge f(\log r)$, the first inequality in
\eqref{mem:rank-squeeze}.

For the upper bound, choose
\[
 |\Psi_r\rangle=\frac1{\sqrt r}\sum_{i=1}^r
 |u_{1i}\rangle_A|i\rangle_B.
\]
The first measurement has entropy $\log r$ and each of the other
$L-1$ measurements has entropy at most $\lambda$.
The denominator is $\lambda+\log r$, proving the second inequality.
At $r=N$, the two bounds agree and the state is maximally entangled.
\end{proof}

\begin{corollary}[A uniform memory-rank profile for Haar bases]
Suppose $q_0=L-1-\varepsilon$ and $q_0\ge L/2$. Then, simultaneously for
every integer $1\le r\le N$,
\begin{equation}\label{mem:uniform-rank}
 0\le
 \frac{(L-1)\lambda+\log r}{\lambda+\log r}
 -q_{\rm p,r}(\cU)
 \le \varepsilon\frac{\lambda-\log r}{\lambda+\log r}.
\end{equation}
Consequently, on any event where the one-system Haar theorem yields
$q_0=L-1-o(1)$ for fixed $L\ge3$, the same event yields this entire
profile uniformly over $r$. If $\log r/\log N\to\alpha\in[0,1]$, then
\[
 q_{\rm p,r}(\cU)\longrightarrow
 \frac{L-1+\alpha}{1+\alpha}.
\]
When $\varepsilon=O_L(1/\log N)$ the error in
\eqref{mem:uniform-rank} is at most of this order for every $r$.
\end{corollary}
\begin{proof}
Substituting $q_0=L-1-\varepsilon$ in the numerator of the
lower bound in \eqref{mem:rank-squeeze} gives
\[
 (L-1)\lambda+\log r-\varepsilon(\lambda-\log r).
\]
Subtract this bound from the upper one to obtain
\eqref{mem:uniform-rank}. For $L\ge3$ the inequality $L-1>L/2$
ensures the hypothesis $q_0\ge L/2$ eventually holds on the
stated event. This event controls $q_0$ alone, so there is no
additional covering argument or union bound over $r$.
Dividing by $\lambda$ in both numerator and denominator gives
the stated limit.
\end{proof}

\begin{remark}[Why pure inputs do not settle the complete problem]
In Proposition~\ref{prop:transfer} forgetting the preparation
label can only increase the conditional entropy, so a lower bound
passes from the pure ensemble to its mixture. Here joint convexity
of relative entropy bounds \emph{both} $F_{\cU|B}$ and $d_B$
from above by their ensemble averages. It gives no comparison of
the two decreases. Thus \eqref{mem:pure-exact} leaves open whether
$q_{\rm c}(\cU)=L/2-o(1)$ for independent Haar bases at fixed
$L\ge3$ and unrestricted mixed inputs.
\end{remark}

\section{Scope and geometric guide to the proofs}\label{main:outlook}

The ordinary minimum and the rank-constrained minimum agree at rank
one. The unrestricted ratio has the same second-order coefficient
as its pure-state restriction for $L\ge3$. At $L=2$ the mixture in
Appendix~\ref{ma:section} separates these two optimizations.
The distinction comes from the denominator, which changes when a
pure state is mixed with its dephased version.

\guide{Which parameters may grow?}
The rank may grow along a deterministic sequence $k=o(\log N)$.
At larger ranks one would have to compare the error with both the
adjacent-rank gap $(L-1)/k$ and the decreasing correction
$a_{L,k}/\log N$. For growing $L$ the number of supports and the
constants in the simultaneous estimates also change. The present
expansions make no assertion in either regime.

\guide{Which hypotheses enter an experiment?}
A Haar probability statement concerns the draw of the bases. A
calibration statement concerns the actual bases, and a statistical
statement concerns the measured data. For a finite experiment one
must use a valid numerical lower threshold. Appendix~\ref{eru:section}
provides one under explicit conditions. The collision test in
Section~\ref{sec:finite-statistics} works at the observed dimension
without a Haar hypothesis. The sharp asymptotic coefficient alone
gives no finite error bar.

\guide{What remains open with quantum memory?}
Section~\ref{sec:pure-memory} uses the equality of the nonzero
marginal spectra of a pure bipartite state. For arbitrary mixed
memories we would need to control the coefficient when the channels
are tensored with an identity map. The one-system estimate gives
no such stability assertion.

\subsection{Two geometric ideas used in the proofs}\label{read:figures}

\guide{A displacement and its entropy cost.}
In Appendix~\ref{rt:section}, $P$ projects onto the span of selected
columns, $Q=I-P$, and $X$ is a unit purification in Hilbert--Schmidt
norm. Write $x=\|QX\|_{\HS}$ and $a=a_{L,k}$. The left diagram is
in the real plane of the orthogonal components of $X$. The right
diagram plots the leading gain in \eqref{read:square} in units of
$a/\lambda$, with $u=\lambda x/\sqrt a$.

\begin{center}
\begin{tikzpicture}[x=1cm,y=1cm,>=stealth,font=\small]
 \draw[linecol,line width=.7pt] (-.25,0)--(5.3,0);
 \draw[ink,->,line width=1.05pt] (0,0)--(3.95,2.1)
     node[pos=.49,above left] {$X$};
 \draw[sea,->,line width=1.15pt] (0,0)--(3.95,0)
     node[midway,below=3pt] {$PX$};
 \draw[sea,->,line width=1.15pt] (3.95,0)--(3.95,2.1)
     node[midway,right=3pt] {$QX$};
 \draw[ink,thin] (3.71,0)--(3.71,.24)--(3.95,.24);
 \node[anchor=east,ink] at (5.4,-.33) {$\operatorname{ran}P$};
 \fill[ink] (0,0) circle (1.3pt);
 \begin{scope}[shift={(8,0)},x=2.55cm,y=1.68cm]
   \draw[ink,->] (-.1,0)--(2.42,0) node[below] {$u$};
   \draw[ink,->] (0,-.17)--(0,1.42);
   \draw[sea!55,dashed] (0,1)--(1,1)--(1,0);
   \draw[sea,line width=1.2pt,domain=0:2.06,samples=45] plot (\x,{2*\x-\x*\x});
   \fill[ink] (1,1) circle (1.8pt);
   \node[above=2pt,ink] at (1,1) {$2u-u^2$};
   \node[left=2pt] at (0,1) {$1$};
   \foreach \a in {0,1,2}{\node[below=2pt] at (\a,0) {$\a$};}
 \end{scope}
\end{tikzpicture}
\end{center}
The two axes of the left triangle measure lengths. The mass outside
the span is $x^2$. The peak at $u=1$ therefore corresponds to mass
$a/\lambda^2$ and gain $a/\lambda$.

\guide{Two cutoffs on the same list of entries.}
For each basis in Appendix~\ref{opt:section}, sort the entries
$h_{\ell i}$ from small to large. The intervals below indicate
membership only. Their widths do not represent cardinalities.

\begin{center}
\begin{tikzpicture}[x=1cm,y=1cm,>=stealth,font=\small]
 \fill[ink!7] (0,0) rectangle (5.5,.74);
 \fill[sea!18] (5.5,0) rectangle (10.45,.74);
 \fill[ink!92] (10.45,0) rectangle (14,.74);
 \node at (2.75,.37) {Outside $I_\ell$};
 \node at (7.975,.37) {Intermediate $I_\ell\setminus J_\ell$};
 \node[white] at (12.225,.37) {Removed $J_\ell$};
 \foreach \x in {5.5,10.45}{\draw[ink] (\x,.74)--(\x,1.02);}
 \node[above] at (5.5,1.02) {$120\log\lambda$};
 \node[above] at (10.45,1.02) {$\lambda-40\log\lambda$};
 \draw[ink,thin] (0,-.04)--(0,-.2)--(10.45,-.2)--(10.45,-.04);
 \node[below=1pt,ink] at (3.45,-.2) {Reference law on $J_\ell^c$};
 \draw[sea,line width=.8pt] (5.5,-.62)--(5.5,-.79)--(14,-.79)--(14,-.62);
 \node[below=1pt,sea] at (9.75,-.79) {Columns spanning the capture space, $I_\ell$};
\end{tikzpicture}
\end{center}
The middle group helps locate the state and still contributes to
the diffuse reference law. Removing that group from the reference
law would change the mass used in the trace comparison.

\clearpage
\appendix

\proofgroup{Rank profile}
\tocgroup{Proofs of the rank estimates}

\section{Joint control of selected columns and logarithmic potentials}
\label{cg:section}

Suppose a vector has several large coordinates in each of the $L$
bases. How much mass can these coordinates carry in total? Label a
column by its basis and its index. For a set $I$ of $K$ labels, let
$I_\ell$ be its indices in basis $\ell$ and define
\[
 V_Ix=\sum_{\ell=1}^L U_\ell x_\ell,\qquad
 x_\ell\in\mathbb C^{I_\ell},
\]
extending $x_\ell$ by zero in $\mathbb C^N$. The largest possible
total mass of a unit vector on $I$ is $\|V_I^*\|^2=\|V_I\|^2$.
The triangle inequality gives only $L$. For a sparse selection we
will replace this by a bound close to one.

The order of the quantifiers matters. Later the state and the large
coordinates will both depend on the sampled bases. We first estimate
a single deterministic linear combination, then cover all supports
and coefficients, and finally integrate the resulting bound over the
level sets of a logarithmic potential.

\begin{lemma}[Gaussian comparison for a synthesis vector]\label{cg:gaussian}
Let $x=(x_1,\ldots,x_L)$ be a deterministic unit coefficient vector,
embedded in the selected coordinates of the $L$ bases, and set
$Y=\sum_\ell U_\ell x_\ell$. If $N\ge2$ and $s\ge1$, then
\begin{equation}\label{cg:fixed-tail}
 \mathbb P\left\{\|Y\|>1+\sqrt{2s/N}\right\}\le e^{-s}.
\end{equation}
\end{lemma}
\begin{proof}
Write $a_\ell=\|x_\ell\|$, so $\sum a_\ell^2=1$. The nonzero
summands are independent uniform sphere vectors of lengths $a_\ell$.
Let $g$ be a standard complex Gaussian vector and
$\mu_N=\mathbb E\|g\|$. Its radius and direction are independent.
For every convex function $F$, Jensen's inequality, conditional on the
direction, gives
\[
 F(\omega+z)\le\mathbb E_R F(R\omega+z),
 \qquad R=\|g\|/\mu_N,\quad\mathbb ER=1.
\]
Thus a random radius of mean one can only increase the convex
average. Introduce independent radii in all summands, retaining the
factors $a_\ell$. Since $\sum a_\ell g_\ell/\mu_N$ has the law of
$g/\mu_N$,
\[
 \mathbb EF(Y)\le\mathbb EF(g/\mu_N).
\]
Take $F(y)=\exp(t\|y\|^2)$ with $0<t<\mu_N^2$. The squared Gaussian
radius has the $\operatorname{Gamma}(N,1)$ law, so
\[
 \mathbb E e^{t\|Y\|^2}
 \le(1-t/\mu_N^2)^{-N}.
\]
The exponential Markov inequality therefore gives
\[
 \mathbb P\left\{\|Y\|>
 \frac{\sqrt N+\sqrt s}{\mu_N}\right\}\le e^{-s}.
\]
Indeed, for $z=\sqrt{s/N}$ the optimized exponent is
$N[(1+z)^2-1-2\log(1+z)]\ge Nz^2=s$.

The Gaussian Poincar\'e inequality, with constant $1/2$ for the real
coordinates of a standard complex Gaussian, gives
$\operatorname{Var}\|g\|\le1/2$. Consequently
$\mu_N^2\ge N-1/2$. Finally, the elementary inequality
\[
 \frac{\sqrt N+\sqrt s}{\sqrt{N-1/2}}
 \le1+\sqrt{2s/N}\qquad(N\ge2,\ s\ge1)
\]
proves the result. Both sides are affine in $\sqrt s$, with the
larger slope on the right, so it suffices to check $s=1$.
After squaring and putting
$z=N^{-1/2}\in[0,1/\sqrt2]$, the remaining factor is
$2(\sqrt2-1)+z/2-\sqrt2z^2-z^3$, which is concave and positive at
both endpoints.
\end{proof}

\begin{proposition}[Simultaneous control of all column selections]\label{cg:synthesis}
Except on an event of probability at most $e^{-5}(LN)^{-4}$,
simultaneously for all selections $I$ of $K$ distinct basis columns,
\begin{equation}\label{cg:synthesis-bound}
 \boxed{\quad
 \|V_I\|_{\mathrm{op}}
 \le1+2\sqrt{14}\sqrt{\frac KN\log\frac{eLN}{K}}.
 \quad}
\end{equation}
\end{proposition}
\begin{proof}
Fix $K$. Write $h=\log(eLN/K)$, so that the number of supports is
$\binom{LN}{K}\le e^{Kh}$. We choose $u=\sqrt{14Kh/N}$ because
the tail exponent $Nu^2/2$ must pay for both the support count and
the net of coefficients. In real dimension $2K$ a volumetric bound
gives a unit-sphere net of mesh $d=\min\{u,1\}/4$ with at most
$(1+2/d)^{2K}$ points. Taking $d$ proportional to $u$ when $u$ is
small preserves the leading constant one.

We need a net only when the desired bound is not already implied by
$\|V_I\|\le\sqrt L$. If $h<2\log9$, then
\[
 u^2=14eLh e^{-h}
 \ge14eL\frac{2\log9}{81}>L,
\]
so the bound is automatic. In all remaining cases $h\ge2\log9$.
When $u\ge1$, the logarithm of the support-and-net count is at most
$K(h+2\log9)\le2Kh$. When $u<1$, it is at most
\[
 K\left(h+2\log\frac9u\right)
 =K\left(2h+\log\frac{81}{14eLh}\right)\le2Kh.
\]
Lemma~\ref{cg:gaussian}, with $s=Nu^2/2=7Kh\ge1$, bounds each
net failure by $e^{-7Kh}$. Thus the union failure at size $K$ is at
most $e^{-5Kh}$. Approximating a maximizing vector by a net point
costs at most $d\|V_I\|$. Moving this error to the left gives
\[
 \|V_I\|\le\frac{1+u}{1-d}\le1+2u.
\]
Finally, monotonicity of $K\log(eLN/K)$ on $[1,LN]$ gives
\[
 \sum_{K=1}^{LN}e^{-5K\log(eLN/K)}
 \le e^{-5}(LN)^{-4}.
\]
The construction and all nets are deterministic before sampling the bases.
\end{proof}

The leading one has a second use. Each superlevel set of the
potentials below contributes at most one plus an integrable error.
The integral of the leading term is therefore the height $m$, even
though we sum over all $L$ bases. Write $\tau=N^{-1}\operatorname{tr}$.

\begin{corollary}[A cap for logarithmic potentials]\label{cg:height}
On the event of Proposition~\ref{cg:synthesis}, for every $m\ge0$
and every collection of real diagonal potentials with
$\tau e^{h_\ell}\le1$ and $h_\ell\le mI$,
\begin{equation}\label{cg:height-bound}
 \boxed{\quad
 \lambda_{\max}\left(\sum_\ell U_\ell h_\ell U_\ell^*\right)
 \le m+8L.
 \quad}
\end{equation}
No lower bound on the potentials is needed.
\end{corollary}
\begin{proof}
Replacing each potential by its positive part increases the sum in
the operator order. Let $I(r)$ collect the entries exceeding $r$.
The layer-cake representation gives
\[
 \sum_\ell U_\ell (h_\ell)_+ U_\ell^*
   =\int_0^m V_{I(r)} V_{I(r)}^*\,dr.
\]
At height $r$ the exponential moment bound gives $|I(r)|\le LN e^{-r}$.
By monotonicity of $K\log(eLN/K)$ the integrand has norm bounded
both by $L$ and by the square of the bound in
\eqref{cg:synthesis-bound} evaluated at $LN e^{-r}$, namely
\[
 1+4\sqrt{14}\sqrt{L(1+r)e^{-r}}+56L(1+r)e^{-r}.
\]
Subtract one from the smaller of these bounds and extend the
integral of the excess to infinity. This gives $m+B_L^{\mathrm{int}}$
with
\begin{equation}\label{cg:integrated-constant}
 B_L^{\mathrm{int}}=
 \int_0^\infty\min\left\{L-1,
 4\sqrt{14}\sqrt{L(1+r)e^{-r}}+56L(1+r)e^{-r}\right\}\,dr.
\end{equation}
For any $R>0$, concavity of the square root gives
\[
 \int_R^\infty\sqrt{1+r}\,e^{-r/2}\,dr
 \le\frac{2(R+2)}{\sqrt{R+1}}e^{-R/2}.
\]
Split \eqref{cg:integrated-constant} at $R=6$. Since
$\int_R^\infty(1+r)e^{-r}dr=(R+2)e^{-R}$,
\[
 B_L^{\mathrm{int}}
 \le6(L-1)+64\sqrt2e^{-3}\sqrt L+448e^{-6}L.
\]
Completing the square in $\sqrt L$ gives
\[
 64\sqrt2e^{-3}\sqrt L-6
 \le\frac{1024}{3}e^{-6}L.
\]
Since $e^3>20$,
\[
 B_L^{\mathrm{int}}
 \le\left(6+\frac{2368}{3}e^{-6}\right)L
 <8L.
\]
This proves the claim without any additional probability event.
\end{proof}

\paragraph{A slightly smaller constant.}
Splitting at $R=13/2$ instead gives $B_L^{\mathrm{int}}<(31/4)L$.
Indeed, the completion-of-squares bound is
\[
 B_L^{\mathrm{int}}
 \le\left(\frac{13}{2}+\frac{157556}{195}e^{-13/2}\right)L
 <\frac{31}{4}L,
\]
using $e^{13/2}>650$, which follows from $e^3>20$ and
$e^{1/2}>13/8$. The round value $8L$ is convenient for subsequent
estimates. Numerical evaluation of the explicit integral gives, for
example, $B_2^{\mathrm{int}}\approx10.7615$,
$B_3^{\mathrm{int}}\approx19.6995$, and
$B_4^{\mathrm{int}}\approx28.2180$. The proof above uses only the
analytic bound.

\clearpage
\section{Haar concentration and the mixed-frame reduction}\label{app:inputs}

The preceding appendix controls the total mass on a sparse set of
labels. Here we ask for the entropy of a state in their span. Its
measurement in basis $\ell$ has two parts. On $I_\ell$ we see the
coefficients of the state up to a small Gram matrix error. On the
remaining rows we see only contributions from the other bases.
Their conditional Haar distribution is what produces the Gaussian
functional $c$. We first illustrate the calculation for a single
prescribed subspace.

\subsection{Concentration, a coarse cap, and a prescribed projection}

For a Lipschitz function of independent Haar unitaries, with their
product Hilbert--Schmidt metric, we use
\begin{equation}\label{app:haar}
 \mathbb P\{|f-\mathbb Ef|>x\}
 \le2\exp[-Nx^2/(12\operatorname{Lip}(f)^2)].
\end{equation}
The one-sided version has no factor two. The normalization follows
from the log-Sobolev constant $6/N$ in \cite[Theorem 19 and Appendix C]{ALPZ}.

The all-scale synthesis event of Proposition~\ref{cg:synthesis}, with failure
$p_{\mathrm{syn}}=e^{-5}(LN)^{-4}$, implies
\begin{equation}\label{app:coarse-cap}
 \lambda_{\max}\left(\sum_\ell U_\ell h_\ell U_\ell^*\right)
 \le m+B,\qquad B=8L,
\end{equation}
for every real diagonal potential tuple with
$\tau e^{h_\ell}\le1$ and $h_\ell\le mI$, $m\ge0$.
There is no lower restriction on the potentials. The bases are also
in general position with probability one.

For a density matrix $\rho$,
\[
 \mathbb E_U H(\operatorname{diag}(U^*\rho U))
 =\mathsf H_N-\gamma-c(\rho),\qquad
 c(\rho)=\mathbb E[(g^*\rho g)\log(g^*\rho g)].
\]
This is the Gaussian form of the standard subentropy identity
\cite{DDJB}. Let $P=EE^*$ project onto $j$ prescribed columns of
the first basis, so $E^*E=I_j$. In that basis the entropy is $\log j$.
In the others the quadratic form has the law of a sum of $j$
independent exponentials divided by $j$, whence
$c(P/j)=\psi(j+1)-\log j$. Thus
$\mathbb EF_{\mathcal U}(P/j)=\mu_{N,L,j}$.

Condition on $E$. In another basis the probabilities are the squared
row norms $p_i$ of $U^*E/\sqrt j$. The entropy as a function of this
matrix has gradient of norm $2(\sum_i p_i(1+\log p_i)^2)^{1/2}$.
On the Hilbert--Schmidt unit ball this is at most $2(\lambda+3)$,
where $\lambda=\log N$. Indeed, the part of $\log p_i$ below
$-\lambda$ is controlled by
$\sum_{p_i<1/N}p_i\log^2(Np_i)\le4/e^2$.
The matrix map costs $1/\sqrt j$ in Lipschitz norm. Combining the
$L-1$ factors in the product metric gives the constant
$2(\lambda+3)\sqrt{(L-1)/j}$, hence
\begin{equation}\label{in:projection-tail}
 \mathbb P\{|F_{\mathcal U}(P/j)-\mu_{N,L,j}|>z\}
 \le2\exp\left[-\frac{Njz^2}{48(L-1)(\lambda+3)^2}\right].
\end{equation}

\subsection{The absolute mixed-frame expansion}

For the general case recall that $\mathcal Q=J-\lambda+LS$ and
$J=\sum_{\ell,i}p_{\ell i}\log(Np_{\ell i})$. We represent a state
by a matrix $\Phi$ with $\|\Phi\|_{\mathrm{HS}}=1$, so that
$\rho=\Phi\Phi^*$ and $p^\Phi_{\ell i}$ is the squared norm of row
$i$ of $U_\ell^*\Phi$. This representation lets us vary a low-rank
state by moving a matrix with only $k$ columns.

Choose a maximum support size $M\le N$, a rank bound $k\le M$ and
a tolerance $u>0$. We use the same parameters for the first two
moments here and the fourth in Appendix~\ref{rt:section}. Set
\[
 P_4=32L(\log(NL)+8)^4,\quad \nu=u/(4P_4),\quad
 a=u+(2N)^{-1}+\sqrt L\,\nu,\quad g=2a+a^2
\]
and require $0<\nu<1$ and $g\le1/2$. Here $\nu$ controls the mesh,
$a$ the singular values and $g$ the Gram matrix.

For each selection $I$ of at most $M$ columns, write
$V_I=W_I(V_I^*V_I)^{1/2}$ for its polar decomposition. On the
common event below all singular values lie in $[1-a,1+a]$, so
$W_I$ is an isometry onto the selected span. Take
$\Phi=W_IT$ with $T\in\mathbb C^{|I|\times k}$ of Hilbert--Schmidt
norm one. Put $C=TT^*$ and split $T$ into row blocks $T_\ell$
by originating basis. The selected rows in all bases together
contribute approximately $\lambda-H(\operatorname{diag}C)$ to $J$.
The complementary rows give the other terms in the following
estimate.
\begin{equation}\label{app:absolute-frame}
 \left|\mathcal Q(W_ICW_I^*)-
 \left[LS(C)-H(\operatorname{diag}C)+\sum_\ell c(B_\ell)\right]
 \right|\le\mathfrak e,
\end{equation}
Here $B_\ell=\sum_{j\ne\ell}T_j^*T_j$ has the same nonzero
eigenvalues as the compression of $C$ to the complement of block
$\ell$. We use $c$ also for positive matrices of trace below one,
without rescaling them. The error and a companion moment bound are
\begin{align}
 K_1&=2\sqrt L(\log(NL)+2),&
 K_2&=4\sqrt L(\log(NL)+2)^2,\notag\\
 \mathfrak e&=g\lambda+g\log\frac{eM}{g}
 +L\left(5g+\frac{2M}{N}+2d_N+\frac32u+K_1a\right),
 \label{app:frame-error}\\
 m_2&=\frac4{e^2}+6(1+g)^3+\frac3N+\frac32u+K_2a.
 \label{app:second-moment}
\end{align}
Every normalized purification $\Phi$ of rank at most $k$ in the
selected span satisfies
\begin{equation}\label{app:second-moment-event}
 \sum_{i\notin I_\ell}p_{\ell i}^{\Phi}
       \log^2(Np_{\ell i}^{\Phi})\le m_2.
\end{equation}
The event in \eqref{rt:frame-failure} includes these statements and
their fourth-moment counterpart. They hold simultaneously over
selections and states. Smaller ranks are covered by zero-padding.
For the parameters \eqref{rt:frame-parameters},
$\mathfrak e=O_L(\lambda^{-5})$ and $m_2=O_L(1)$.

Both directions in \eqref{app:absolute-frame} will matter.
A coordinate state attaining the maximum $q_j$ in the deterministic
problem of the next appendix gives $Q_j^*\ge q_j-\mathfrak e$ on
this same event. The opposite direction will constrain the shape
of every maximizer.

The proof uses $V_I$ for concentration and $W_I$ for entropy.
The former is a sum of independent blocks. The latter preserves
the spectrum of $C$. We compare them only after the concentration
estimates are in place.

\begin{proof}[Proof of the absolute mixed-frame expansion]
\emph{Step 1. Control the norm of the synthesis map.}
Fix a label set $I$ of size $m\le M$ and a coefficient matrix
$T\in\mathbb C^{m\times k}$ with $\|T\|_{\mathrm{HS}}=1$.
All label sets and coefficient nets used below are deterministic.
Partition $T$ into blocks $T_j$ according to the originating bases,
and write $V=V_I$ for the synthesis matrix. Independence and Haar
second moments give
\[
 \mathbb E\|VT\|_{\mathrm{HS}}^2=1,\qquad
 \operatorname{Var}(\|VT\|_{\mathrm{HS}}^2)
 =\frac1N\sum_{i\ne j}
       \operatorname{tr}(T_i^*T_iT_j^*T_j)\le\frac1N.
\]
For $f=\|VT\|_{\mathrm{HS}}$ we have $\mathbb Ef^2=1$ and
$|f-1|\le |f^2-1|$. Consequently
$0\le1-\mathbb Ef=\tfrac12\mathbb E(f-1)^2\le(2N)^{-1}$.
The function $f$ is $1$-Lipschitz in the product Hilbert--Schmidt
metric on the Haar unitaries and $\sqrt L$-Lipschitz in $T$, since
$\|V\|\le\sqrt L$ deterministically. Haar concentration followed
by extension from a $\nu$-net gives
$|\|VT\|_{\mathrm{HS}}-1|\le a$
for every normalized $T$, on the norm event under consideration.
Testing rank-one coefficient matrices gives all singular values of
$V$ in $[1-a,1+a]$, hence $\|V^*V-I\|\le g$.

\smallskip\noindent
\emph{Step 2. Condition on all but one basis.}
For a fixed $\ell$, rows outside $I_\ell$ of $U_\ell^*VT$ receive
no contribution from $T_\ell$. Before restricting to those rows
the sum of the other contributions is
\[
 Z=U_\ell^*\sum_{j\ne\ell}U_jT_j,\qquad
 R=Z^*Z,\qquad B_\ell=\sum_{j\ne\ell}T_j^*T_j,
\]
with zero padding understood. Conditional on the other bases,
$Z$ is a Haar rotation of a fixed matrix and $R$ is fixed.
For $r=1,2$ put
\[
 F_r(Z)=\sum_{i\notin I_\ell}\|Z_{i,\cdot}\|_2^2
             \log^r\!\bigl(N\|Z_{i,\cdot}\|_2^2\bigr).
\]
On the Hilbert--Schmidt ball of radius $\sqrt L$, direct
differentiation, with the continuous extension at zero rows, bounds
their Lipschitz constants by the displayed $K_1$ and $K_2$.
Their conditional-Haar and coefficient Lipschitz constants, and
those of their conditional means as coefficient functions, are at
most $P_4$. Consequently the deviation $u$ on a coefficient net
extends to a deviation $u+2P_4\nu=3u/2$ everywhere.

\smallskip\noindent
\emph{Step 3. Make the deviations simultaneous.}
There are at most
$(M+1)(eLN/M)^M$ label sets and
$(1+2/\nu)^{2Mk}$ coefficient net points for each one.
Applying the Haar tail at each point, first conditionally and then
integrating over the other bases, gives a common unconditional
event. Including the norm test and the three logarithmic tests
$r=1,2,4$ gives precisely
\[
 (6L+2)\exp\!\left\{
 \log(M+1)+M\log(eLN/M)
 +2Mk\log(1+8P_4/u)-\frac{Nu^2}{12P_4^2}\right\},
\]
capped at one, as its failure bound. Conditioning also on the
near-isometry of $V$ could bias the Haar rotation in Step 2.
This is why we combine the events only after removing the
conditioning.

\smallskip\noindent
\emph{Step 4. Evaluate the conditional means.}
Define
\[
 c(R)=\mathbb E(z^*Rz)\log(z^*Rz),\qquad
 c_2(R)=\mathbb E(z^*Rz)\log^2(z^*Rz),
\]
for a standard complex Gaussian vector $z$, and put
$d_N=\mathsf H_N-\log N-\gamma$.
Let $p$ be the squared norm of one row of $Z$. A Gaussian vector
in $\mathbb C^N$ is a uniform direction multiplied by an independent
radius whose square has law $\operatorname{Gamma}(N,1)$. Applying
the fixed matrix of Step 2 to this vector gives, for $s$ near one,
\[
 \mathbb E\big[(Np)^s\mid (U_j)_{j\ne\ell}\big]
  =\frac{N^s\Gamma(N)}{\Gamma(N+s)}\,\mathbb E(z^*Rz)^s.
\]
The logarithm of the prefactor has derivatives $-d_N$ and
$-\psi_1(N+1)$ at one. Differentiate once and twice, respectively,
and sum over the $N-|I_\ell|$ exchangeable rows to obtain
\begin{align*}
 \mathbb E(F_1\mid(U_j)_{j\ne\ell})
 &=\left(1-\frac{|I_\ell|}{N}\right)
       [c(R)-d_N\operatorname{tr}R],\\
 \mathbb E(F_2\mid(U_j)_{j\ne\ell})
 &=\left(1-\frac{|I_\ell|}{N}\right)
   [c_2(R)-2d_Nc(R)
       +(d_N^2-\psi_1(N+1))\operatorname{tr}R].
\end{align*}
We can now use the norm event. Applying the Gram bounds to the
columns outside block $\ell$ gives
$(1-g)B_\ell\le R\le(1+g)B_\ell$ and
$\operatorname{tr}B_\ell\le1$.
Coupling the Gaussian quadratic forms by the same $z$ shows
$|c(R)-c(B_\ell)|\le5g$ for $g\le1/2$. Indeed, write
$Y=z^*B_\ell z$ and $z^*Rz=tY$, with $|t-1|\le g$.
The difference is controlled by $gY|\log Y|+Y|t\log t|$.
Use $\mathbb E[Y|\log Y|]\le2+1/e$ and $|t\log t|\le2g$.
Also $|c(R)|\le2$ by convexity at fixed trace (the maximum occurs
at rank one), $\operatorname{tr}R\le1+g$ and
\[
 c_2(R)\le4/e^2+6(\operatorname{tr}R)^3.
\]
It follows that the first conditional mean differs from
$c(B_\ell)$ by at most $5g+2M/N+2d_N$, while the second is at most
$4/e^2+6(1+g)^3+3/N$.

\smallskip\noindent
\emph{Step 5. Return to an isometry.}
Put $G=V^*V$ and $W=VG^{-1/2}$. Since $V=WG^{1/2}$, the
singular-value bound gives $\|V-W\|=\|G^{1/2}-I\|\le a$.
The normalized state represented by $T$ is $\rho=WTT^*W^*$,
and $S(\rho)=S(TT^*)$ exactly. Outside $I_\ell$, the raw
purification $VT$ agrees with the diffuse matrix above. Replacing
$VT$ by $WT$ changes $F_r$ by at most $K_ra$, for $r=1,2$.
Across all selected coordinates the measured row matrix is
$V^*WT=G^{1/2}T$. Its squared row norms differ in $\ell^1$ from
$\operatorname{diag}(TT^*)$ by at most $2a+a^2=g$.
Indeed, the two row matrices differ by at most $a$ in
Hilbert--Schmidt norm and the sum of their norms is at most $2+a$.
Their total squared masses therefore differ by at most $g$.
For the entropy part we use
$|x\log x-y\log y|\le t\log(e/t)$ for $x,y\in[0,1]$ and $t=|x-y|$.
Concavity allows the total error $g$ to be spread over $M$ entries.
Thus the error in the selected $p\log(Np)$ sum is at most
\[
 g\log N+g\log(eM/g).
\]
Summing the absolute first-moment errors therefore proves
\begin{align*}
 &\left|\mathcal Q(WTT^*W^*)-
 \left[LS(TT^*)-H(\operatorname{diag}TT^*)
                 +\sum_\ell c(B_\ell)\right]\right|\\
 &\qquad\le g\log N+g\log(eM/g)
 +L\left(5g+\frac{2M}{N}+2d_N+\frac32u+K_1a\right).
\end{align*}
The second-moment estimates give the displayed $m_2$ bound in the
same way. Since this construction is simultaneous over all supports
and all coefficient matrices, subsequent data-dependent choices
of supports or states require no further conditioning or union
bound. Smaller ranks are covered by zero-padding $T$.
\end{proof}

\section{Dimension-free stability of the finite-block extremizers}
\label{srs:section}

We now work entirely in the coefficient space of
\eqref{app:absolute-frame}. The dimension of this space can increase
with $N$. The goal is to show that a small loss in the deterministic
functional forces a state close to a flat projection on $k$
coordinates of \emph{one} block, with estimates independent of that
dimension.

Let $A\ge0$, $\operatorname{tr}A=1$, and $\operatorname{rank}A\le k$.
Partition its coordinate space into $L\ge2$ blocks, with coordinate
projections $P_1,\ldots,P_L$. Empty blocks are allowed. Set
\[
 B_\ell=(I-P_\ell)A(I-P_\ell),\qquad
 T(A)=LS(A)-H(\operatorname{diag}A)+\sum_\ell c(B_\ell),
\]
where $c(C)=\mathbb E[(g^*Cg)\log(g^*Cg)]$ for a standard complex
Gaussian vector, and put
\[
 q_k=(L-1)\psi(k+1),\qquad D=q_k-T(A),\qquad
 D_{\mathrm{coh}}=H(\operatorname{diag}A)-S(A).
\]
Zero coordinates may be adjoined when convenient. We will separate
three possible causes of a deficit $D$. The eigenvalues may be
unequal, the eigenvectors may be misaligned with the coordinates,
or the mass may be split between blocks. Even a diagonal matrix with
$k$ equal nonzero entries can incur the third loss.

\subsection{An exact deficit decomposition}

To compare all the complementary compressions using a single
Gaussian vector, choose a purification $A=TT^*$ with $k$ columns
and write
\[
 R=T^*T,\qquad R_\ell=T^*P_\ell T,
 \qquad \sum_\ell R_\ell=R.
\]
For a standard complex Gaussian $g\in\mathbb C^k$ put
$X=g^*Rg$, $x_\ell=g^*R_\ell g$, and $p_\ell(g)=x_\ell/X$.
The ratio is defined almost surely, since $\operatorname{tr}R=1$.
Define
\[
 h_{\mathrm{comp}}(p)
 =-\sum_{\ell=1}^L(1-p_\ell)\log(1-p_\ell),\qquad
 \mathcal B(A)=\mathbb E[Xh_{\mathrm{comp}}(p(g))].
\]
The nonzero spectra of $B_\ell$ and $R-R_\ell$ agree. Pointwise,
\[
 \sum_\ell (X-x_\ell)\log(X-x_\ell)
 =(L-1)X\log X-Xh_{\mathrm{comp}}(p).
\]
Consequently one has the exact identity
\begin{equation}\label{srs:exact-deficit}
 \boxed{\quad
 D=(L-1)[\psi(k+1)-S(A)-c(A)]
       +D_{\mathrm{coh}}+\mathcal B(A).
 \quad}
\end{equation}
The coherence term is a relative entropy and $\mathcal B(A)$ is
nonnegative by definition. The next lemma proves nonnegativity of
the spectral term. Dropping only $\mathcal B(A)$ already gives
\begin{equation}\label{srs:spectral-envelope}
 T(A)\le(L-1)[S(A)+c(A)]-D_{\mathrm{coh}}.
\end{equation}
For example, if $k=1$ and $A=vv^*$, the spectral term vanishes.
The remaining losses are $H((|v_i|^2)_i)$ and
$h_{\mathrm{comp}}((\|P_\ell v\|^2)_\ell)$, since the common
Gaussian factor cancels in $p(g)$. The exact identity extends this
separation to mixed states.

\subsection{Strong concavity of the spectral functional}

\begin{lemma}[A uniform spectral gap]\label{srs:spectral-gap}
For every trace-one matrix of rank at most $k$,
\begin{equation}\label{srs:strong-spectral}
 \psi(k+1)-S(A)-c(A)
 \ge\frac23[\log k-S(A)].
\end{equation}
Hence
\begin{equation}\label{srs:spectrum-entropy}
 \log k-S(A)\le\frac{3D}{2(L-1)}.
\end{equation}
\end{lemma}
\begin{proof}
Although $c$ is convex, it cancels only part of the curvature
of $S$. To measure the remainder, work first with positive
eigenvalues $a_i$ summing to one. Let $E_i$ be independent mean-one
exponentials, $X=\sum_i a_iE_i$, and let $v$ be tangent to the
simplex. Differentiating twice gives
\[
 -D^2(S+c)(a)[v,v]=\sum_i\frac{v_i^2}{a_i}
                 -\mathbb E\frac{(\sum_i v_i E_i)^2}{X}.
\]
Put $u_i=v_i/a_i$. Using $\mathbb EE_i=1$ in the first term
identifies the difference as the expectation of $X$ times the
variance of the $u_i$ with weights $a_iE_i/X$. Expanding this
variance in pairs gives
\begin{align*}
 -D^2(S+c)(a)[v,v]
 &=\sum_{i<j}a_i a_j(u_i-u_j)^2
           \mathbb E\frac{E_iE_j}{X}.
 \end{align*}
For each $i\ne j$,
\begin{equation}\label{srs:pair-lower}
 \mathbb E\frac{E_iE_j}{X}\ge\frac23.
\end{equation}
Indeed, condition on $E_i,E_j$ and use Jensen to replace the remaining
part of the denominator by its mean. Average the two expressions
obtained by interchanging $E_i$ and $E_j$. Convexity of the
reciprocal gives a further lower bound with denominator
$1-s+s(E_i+E_j)/2$, where $s=a_i+a_j$.
The variables $Z=E_i+E_j$ and $W=E_i/Z$ are independent, with
$Z$ of mean two and $W$ uniform on $[0,1]$. Thus
$\mathbb E[W(1-W)]=1/6$ and Cauchy--Schwarz yields
\[
 \mathbb E\frac{E_iE_j}{X}
 \ge\frac16\mathbb E\frac{Z^2}{1-s+sZ/2}
 \ge\frac16\frac{(\mathbb EZ)^2}{\mathbb E(1-s+sZ/2)}
 =\frac23.
\]
Since $\sum_i v_i=0$, the preceding Hessian formula therefore gives
\[
 D^2(S+c)(a)[v,v]
 \le-\frac23\sum_i\frac{v_i^2}{a_i}
 =\frac23D^2S(a)[v,v].
\]
The symmetric function $S+c-\tfrac23S$ is concave. Averaging over
permutations shows that its maximum is attained at $I_k/k$.
There $X$ has the law of a $\operatorname{Gamma}(k,1)$ variable
divided by $k$, so $S+c=\log k+\psi(k+1)-\log k=\psi(k+1)$.
This proves \eqref{srs:strong-spectral} by continuity up to the
boundary. Equation~\eqref{srs:spectrum-entropy} follows from
\eqref{srs:exact-deficit}.
\end{proof}

\subsection{Block concentration and coordinate capture}

The next two estimates answer different questions. First we locate
a block carrying almost all the mass. Then we locate $k$ coordinates
carrying almost all the mass. The spectral estimate will allow us
to put all $k$ coordinates inside that block.

\begin{lemma}[A universal block penalty]\label{srs:block-penalty}
Write $w_\ell=\operatorname{tr}(P_\ell A)$. Then
\begin{equation}\label{srs:block-stability}
 \mathcal B(A)\ge\frac{\pi^2}{16}
       \left(1-\sum_\ell w_\ell^2\right)
 \ge\frac{\pi^2}{16}(1-\max_\ell w_\ell).
\end{equation}
Thus a single block contains mass at least $1-16D/\pi^2$.
\end{lemma}
\begin{proof}
The inequality $-(1-p)\log(1-p)\ge p(1-p)$ gives
$h_{\mathrm{comp}}(p)\ge2\sum_{\ell<m}p_\ell p_m$.
Also, by Cauchy--Schwarz and $\mathbb EX=1$,
\[
 \mathbb E\frac{x_\ell x_m}{X}
 \ge(\mathbb E\sqrt{x_\ell x_m})^2
 \ge\frac{\pi^2}{16}w_\ell w_m.
\]
For the last step, decompose the normalized positive matrices
$R_\ell/w_\ell$ and $R_m/w_m$ spectrally and apply concavity of the
square root separately. Each resulting term involves two scalar
projections of the same standard complex Gaussian vector. It
suffices to check $\mathbb E|Z_1||Z_2|\ge\pi/4$ for this pair of
unit-variance projections. Rotate its correlation to $r\in[0,1]$
and realize
$Z_i=\sqrt r\,G_0+\sqrt{1-r}\,G_i$, with independent standard complex
Gaussians $G_0,G_1,G_2$. Given $G_0$, the two variables are
independent and identically distributed. Hence
\[
 \mathbb E|Z_1||Z_2|
 =\mathbb E\big(\mathbb E[|Z_1|\mid G_0]\big)^2
 \ge(\mathbb E|Z_1|)^2=\pi/4.
\]
Zero-trace blocks contribute zero. Summing the pair bounds proves
the first inequality, and $\sum w_\ell^2\le\max w_\ell$ proves the second.
\end{proof}

\begin{lemma}[Top-$k$ coordinates capture the coherence gap]
\label{srs:coordinate-capture}
Let $S$ index the $k$ largest diagonal entries of $A$ and set
$\delta=\operatorname{tr}(P_S^\perp A)$. Then
\begin{equation}\label{srs:coordinate-tail}
 \delta\le1-e^{-D_{\mathrm{coh}}}\le D_{\mathrm{coh}}\le D.
\end{equation}
\end{lemma}
\begin{proof}
Let $P_A$ be the support projection of $A$ and $D_A=\operatorname{diag}A$.
Measure $\{P_A,I-P_A\}$ on both $A$ and $D_A$. The first outcome
has probability one for $A$ and $\operatorname{tr}(P_AD_A)$ for
$D_A$. Relative-entropy monotonicity gives
\[
 D_{\mathrm{coh}}=D(A\Vert D_A)
 \ge-\log\operatorname{tr}(P_AD_A)
 \ge-\log\sum_{i\in S}A_{ii},
\]
where the last step is the rank-$k$ Ky Fan inequality. Rearrangement
proves the result.
\end{proof}

For the next result $h(t)=-t\log t-(1-t)\log(1-t)$ denotes binary
entropy. The logarithm in the tail bound comes from the cost of
recording just one bit of information, namely whether a coordinate
lies in the selected set.

\begin{theorem}[Uniform stability near a coordinate projection]
\label{srs:stability}
Suppose
\begin{equation}\label{srs:small-deficit}
 0\le D\le\frac1{16k}.
\end{equation}
Then $A$ has rank exactly $k$, and the $k$ largest diagonal coordinates
$S$ all belong to one basis block. Their complement mass satisfies
\begin{equation}\label{srs:log-improved-tail}
 D\ge h(\delta)-\delta\log(4k)
 \ge\delta\log\frac1{4k\delta}.
\end{equation}
In particular, for $D>0$,
\begin{equation}\label{srs:explicit-tail}
 \boxed{\quad \delta\le
 \frac{D}{\log(1/(4kD))}.\quad}
\end{equation}
Moreover,
\begin{equation}\label{srs:state-distance}
 \left\|A-\frac{P_S}{k}\right\|_{\mathrm{HS}}^2
 \le\frac{3D}{L-1}+\frac{2\delta}{k}.
\end{equation}
For any $k$-column purification $A=TT^*$, there is a purification
$\Phi\Phi^*=P_S/k$ on the same ancillary space such that
\begin{equation}\label{srs:purification-distance}
 \boxed{\quad
 \|T-\Phi\|_{\mathrm{HS}}^2
 \le3\delta+\frac{3D}{L-1}\le6D.
 \quad}
\end{equation}
In particular $T(A)=q_k$ holds exactly for the uniform coordinate
rank-$k$ projections contained in one block.
\end{theorem}
\begin{proof}
\emph{Step 1. Exclude a small eigenvalue.}
Detecting one eigenvalue of size less than $1/(2k)$ requires an
entropy estimate on the scale $1/k$. We keep that coordinate in a
binary test to retain this scale. For $k=1$ the nonzero eigenvalue
is one. Suppose $k\ge2$,
pad the spectrum to length $k$, and assume that an eigenvalue
$p\le1/(2k)$ exists. Keeping that coordinate and merging all others,
classical data processing and monotonicity of binary relative entropy
on $[0,1/k]$ give
\[
 \log k-S(A)\ge d(p\Vert1/k)\ge d(1/(2k)\Vert1/k).
\]
Writing $q=1/k$, the inequality $\log(1+x)\ge x/(1+x)$ yields
\[
 d(q/2\Vert q)
 =-\frac q2\log2+(1-q/2)\log\frac{1-q/2}{1-q}
 \ge\frac q2(1-\log2).
\]
On the other hand, \eqref{srs:spectrum-entropy} and the hypothesis give
\[
 \log k-S(A)\le\frac{3D}{2(L-1)}
 \le\frac{3}{32k}<\frac{1-\log2}{2k},
\]
a contradiction. Thus every eigenvalue is greater than
$r=1/(2k)$, and $A$ has rank $k$.

\smallskip\noindent
\emph{Step 2. Locate the selected coordinates.}
Let $E_S$ be the coordinate inclusion from $\mathbb C^k$ onto the
span of $S$. Write $T_S=E_S^*T$ and $R_S=T_S^*T_S$. The positive
matrix $T^*P_S^\perp T$ has norm at most its trace $\delta\le D$ by
\eqref{srs:coordinate-tail}. Since $R_S=R-T^*P_S^\perp T$,
\[
 R_S\succeq(r-\delta)I\succeq\frac1{4k}I.
\]
The square matrix $E_S^*AE_S=T_ST_S^*$ has the same eigenvalues as $R_S$,
so each selected diagonal entry is at least $1/(4k)$.
By Lemma~\ref{srs:block-penalty}, a largest block has complement mass
at most $16D/\pi^2\le1/(\pi^2k)<1/(4k)$.
It therefore contains all $k$ selected coordinates.

\smallskip\noindent
\emph{Step 3. Recover the logarithmic gain.}
Assume $\delta>0$. Put $\sigma_0=R_S/(1-\delta)$ and
$\sigma_1=(R-R_S)/\delta$. Pinching $A$ into $S$ and its complement
produces two blocks with the nonzero spectra of $(1-\delta)\sigma_0$
and $\delta\sigma_1$. Since $S(A)=S(R)$, the entropy gain is
\[
 h(\delta)-\chi,\qquad
 \chi=S(R)-(1-\delta)S(\sigma_0)-\delta S(\sigma_1).
\]
Full coordinate dephasing gains at least this much entropy.
To bound the loss $\chi$, expand the relative entropies using
$R=(1-\delta)\sigma_0+\delta\sigma_1$. This gives Donald's identity
\[
 \chi=\delta D(\sigma_1\Vert\sigma_0)-D(R\Vert\sigma_0)
 \le\delta\log(4k),
\]
because $\sigma_0\succeq I/(4k)$. This proves
\eqref{srs:log-improved-tail}, including the trivial case $\delta=0$.
Equation~\eqref{srs:explicit-tail} follows from $\delta\le D$ and
$\log(1/(4kD))>0$ under \eqref{srs:small-deficit}.

\smallskip\noindent
\emph{Step 4. Compare both states and purifications.}
For the state distance use
\[
 \left\|A-\frac{P_S}{k}\right\|_{\mathrm{HS}}^2
 =\left(\operatorname{tr}A^2-\frac1k\right)+\frac{2\delta}{k},
\]
and bound the spectral squared Euclidean distance by its squared
$\ell_1$ distance, hence by $2[\log k-S(A)]$ by Pinsker's inequality.

Finally write the square selected purification as
$T_S=U\sqrt{R_S}$, with $U$ unitary, and set
$\Phi=E_SU/\sqrt k$. Then
\[
 \|T-\Phi\|_{\mathrm{HS}}^2
 =\delta+\|\sqrt{R_S}-I/\sqrt k\|_{\mathrm{HS}}^2.
\]
Since $R_S\preceq R$, operator monotonicity of the square root gives
$\operatorname{tr}(\sqrt R\sqrt{R_S})\ge\operatorname{tr}R_S$,
so $\|\sqrt R-\sqrt{R_S}\|_{\mathrm{HS}}^2\le\delta$.
For the remaining distance, Jensen's inequality for the logarithm
applied with the eigenvalue weights of $R$ gives
\[
 \log k-S(A)\ge -2\log(\operatorname{tr}\sqrt R/\sqrt k)
   \ge 2-2\operatorname{tr}\sqrt R/\sqrt k
   =\|\sqrt R-I/\sqrt k\|_{\mathrm{HS}}^2.
\]
The triangle inequality and $(a+b)^2\le2a^2+2b^2$ prove
\eqref{srs:purification-distance}. At $D=0$ these conclusions give
$A=P_S/k$ in one block. Conversely such matrices directly attain $q_k$.
\end{proof}

\paragraph{What stability gives at scale $1/\log N$.}
If the selected-span reduction gives $q_k-T(A)=O_{L,k}(1/\log N)$,
then the near-optimizer is uniformly close to a uniform rank-$k$
coordinate projection from a single basis, independently of the size
of the selected frame. More precisely, its selected-coordinate tail
is $O_{L,k}(1/(\log N\log\log N))$, its spectral relative entropy
from the uniform spectrum is $O_{L,k}(1/\log N)$, and an aligned
purification has squared distance $O_{L,k}(1/\log N)$. This last
estimate lets us replace the unknown state by an explicit reference
projection when evaluating a first derivative. That derivative
determines the second-order coefficient in the next appendix.

\subsection{An additional rank-free purity estimate}

For the unrestricted problem we will need to detect closeness to
a pure state without a bound on the number of eigenvalues. The
Gaussian functional has the following gap at $c_1=1-\gamma$.
\begin{equation}\label{srs:pure-gap}
 c_1-c(A)\ge\frac{1-\operatorname{tr}A^2}{18}.
\end{equation}
To see this, for a simplex tangent $v$ let $Y=\sum_i v_iE_i$.
Then $\mathbb EY=0$, $\mathbb EY^2=\sum v_i^2$, and
$\mathbb EY^4=3(\sum v_i^2)^2+6\sum v_i^4\le9(\sum v_i^2)^2$.
Interpolating $\|Y\|_2\le\|Y\|_1^{1/3}\|Y\|_4^{2/3}$ gives
$\mathbb E|Y|\ge\|v\|_2/3$. By Cauchy--Schwarz and $\sum a_i=1$,
\[
 D^2c(a)[v,v]=\mathbb E\frac{Y^2}{\sum a_iE_i}
 \ge(\mathbb E|Y|)^2\ge\frac19\|v\|_2^2.
\]
Thus $c(a)-\|a\|_2^2/18$ is convex. Jensen's inequality at the simplex
vertices proves \eqref{srs:pure-gap}. No rank is fixed in this estimate.

\section{The sharp second-order rank profile}
\label{rt:section}

Fix $L\ge2$ and $k\ge1$, and put $\lambda=\log N$,
$q_k=(L-1)(\mathsf H_k-\gamma)$ and
$a_{L,k}=(L-1)\psi_1(k+1)$. Two different distances enter the
proof. A maximizing purification lies within $O(1/\lambda)$ of the
span of its large coordinates. Its normalized projection into that
span lies within $O(1/\sqrt\lambda)$ of a flat coordinate
purification. These estimates serve different purposes.

The first distance controls the cost of leaving the span. For a
displacement of length $t$ this cost is about $\lambda t^2$.
The second distance lets us compute the linear gain by evaluating
a derivative at a coordinate projection. We will show that the
gain is at most $2t(\sqrt{a_{L,k}}+o(1))$. Optimizing in $t$
then explains both the scale and the constant of the correction.
Appendix~\ref{so:section} constructs a rotation attaining it.

\subsection{The stationary mass-capture input}

At this stage we need only a gap proportional to $\log N$.
We keep the threshold $1/K$ variable to make the source of the
gap visible. Each basis has at most $K$ entries above threshold,
so the mixed-frame estimates apply as long as $LK\le M$.

\begin{proposition}[Stationary capture]
\label{app:stationary}
Fix $L,k$. Work on the coarse-cap and mixed-frame events with
$M\ge LK$, $\log K\asymp\lambda$, $m_2=O_L(1)$ and
$\mathfrak e=o(1/\lambda)$. For all sufficiently large $N$, every
maximizer $\rho=AA^*$ of $\mathcal Q$ over rank-$\le j$ states,
$1\le j\le k$, has rank exactly $j$, has smallest nonzero eigenvalue
bounded below by a positive constant depending on $L,j$, and satisfies
\[
 Q_j^*=q_j+O_{L,j}(1/\lambda),\qquad
 \|(I-P_I)A\|_{\mathrm{HS}}^2=O_{L,j}(\lambda^{-2}),
\]
where $I_\ell=\{i:p_{\ell i}^{\rho}>1/K\}$ and $P_I$ projects onto
the span of these columns. The assertions are uniform over all
maximizers on the event.
\end{proposition}

\begin{proof}
We argue by induction in the allowed rank $j$. At each rank
we will construct an error $E_j$ such that $Q_j^*\le q_j+E_j$.
This score estimate at rank $j-1$ is what prevents a maximizer
at rank $j$ from having an arbitrarily small eigenvalue.
Put \(m=L-1\).

\smallskip\noindent
\emph{Step 1. Separate consecutive ranks.}
At rank one full rank on the ancillary space is automatic.
For $j\ge2$ suppose \(Q_{j-1}^*\le q_{j-1}+E_{j-1}\).
Since $q_j-q_{j-1}=m/j$, the gap left after both approximation
errors is \(\Delta_j=m/j-\mathfrak e-E_{j-1}\).
Assume for now that $\Delta_j>0$. The coordinate-projection test
then gives
\[
 Q_j^*\ge q_j-\mathfrak e>
 q_{j-1}+E_{j-1}\ge Q_{j-1}^*.
\]
Thus every rank-\(\le j\) maximizer has rank exactly \(j\). Remove
its smallest eigenvalue \(r\), writing
\(\rho=(1-r)\sigma+rvv^*\) with orthogonal supports. Convexity of
\(J\) and the entropy-of-mixture formula imply
\[
 Q_j^*\le(1-r)Q_{j-1}^*+rQ_1^*+Lh(r)
       \le Q_{j-1}^*+Lh(r).
\]
Since \(h(r)\le2\sqrt r\), its nonzero eigenvalues are at least
\[
 r_j=\bigl(\Delta_j/(2L)\bigr)^2.
\]
For rank one put \(r_1=1\).

\smallskip\noindent
\emph{Step 2. Derive the stationary equation.}
Write \(\rho=AA^*\), with \(A\) having \(j\) columns and
\(\|A\|_{\rm HS}=1\). From here on $A$ denotes a purification
in the physical space. Abbreviate $p_{\ell i}=p_{\ell i}^{\rho}$
and write
\[
 H(A)A=\sum_\ell U_\ell\operatorname{diag}_i
               (\log(Np_{\ell i}))\,U_\ell^*A .
\]
This product is well defined. The row function
\(z\mapsto\|z\|^2\log(N\|z\|^2)\) is continuously differentiable
even at zero. In the derivative of $J+LS$, the identity terms
from the $L$ measurements cancel the corresponding term from
$LS(A^*A)$. The remaining gradient, divided by two, is
$H(A)A-LA\log(A^*A)$. At a maximum on the unit sphere this is a
scalar multiple of $A$. Taking its Hilbert--Schmidt inner product
with $A$ gives the scalar $J(\rho)+LS(\rho)=\lambda+Q_j^*$.
Thus
\[
 H(A)A=AT,\qquad
 T=(\lambda+Q_j^*)I+L\log(A^*A).
\]
Zero rows multiplied by their logarithms are interpreted as zero.
This does not require the unfloored operator itself to be bounded.
A basis-vector test gives \(Q_j^*\ge0\), hence
\[
 T\succeq[\lambda-L\log(1/r_j)]I.
\]

\smallskip\noindent
\emph{Step 3. Bound the operator on the complementary span.}
We need to apply the logarithms to vectors other than $A$.
A lower cutoff makes this possible at a small cost on $A$ itself.
For \(b\ge0\), set
\[
 h_{\ell i}=\max\{\log(Np_{\ell i}),-b\}-c_b,\quad
 c_b=\log(1+e^{-b}),\quad
 H_b=\sum_\ell U_\ell h_\ell U_\ell^*.
\]
Then \(\tau e^{h_\ell}\le1\), \(h_\ell\ge-b-1\), and
\[
 H_bA=AT+\mathcal R,\qquad
 \|\mathcal R\|_{\rm HS}\le\epsilon_b:=2Le^{-b/2}.
\]
Indeed, on a row affected by the cutoff, write
$t=e^bNp_{\ell i}\le1$ and use $t\log^2t\le4/e^2$. This gives
\[
 \sum_i p_{\ell i}[-b-\log(Np_{\ell i})]_+^2\le4e^{-b}/e^2,
\]
and the normalization shift is included because
\((2/e)e^{-b/2}+c_b\le2e^{-b/2}\).

Select \(I_\ell=\{i:p_{\ell i}>1/K\}\), let \(P=P_I\), and put
\[
 Q=I-P,\quad X=PA,\quad Y=QA,\quad\delta=\|Y\|_{\rm HS}^2.
\]
There are at most \(LK\le M\) selected columns. Clipping the floored
potentials above \(\lambda-\log K\ge0\) changes the sum by an
operator supported on the selected span, since an unselected
probability is at most $1/K$. Compression by $Q$ removes this
change. The coarse cap \eqref{app:coarse-cap} therefore gives
\[
 QH_bQ\preceq(\lambda-\log K+B)Q.
\]
The projected stationarity equation is
\[
 YT-QH_bQY=QH_bX-Q\mathcal R.
\]
The smallest eigenvalue of $T$ exceeds the largest eigenvalue of
$QH_bQ$ on $\operatorname{ran}Q$ by at least
\(G_j=\log K-B-L\log(1/r_j)\). Use the two eigenbases for the
columns and rows of $Y$, respectively. Each entry is multiplied on
the left-hand side by an eigenvalue difference of at least $G_j$.
Summing squares when $G_j>0$ gives
\[
 G_j\sqrt\delta\le\|QH_bX\|_{\rm HS}+\epsilon_b.
\]
If \(G_j\ge4L\), the possibility \(X=0\) would give
\(G_j\le\epsilon_b\le2L\), a contradiction. Hence
\(\Phi=X/\sqrt{1-\delta}\) is well defined.

\smallskip\noindent
\emph{Step 4. Control the coupling across the two spans.}
A bound by $\|H_b\|$ would lose the entire spectral gap. Instead
we estimate its action on $X$. For the positive logarithms the
available second moment is weighted by the projected probabilities.
For the negative logarithms it is easier to start with the actual
probabilities and then use $X=A-Y$.

For probability vectors \(p,q\), the elementary comparison
\[
 [\log(Np_i)]_+
 \le|\log(Nq_i)|+[\log(p_i/q_i)]_+ \quad(q_i>0)
\]
and the bound
\[
 \sum_iq_i[\log(p_i/q_i)]_+^2\le4/e^2
\]
follow by writing \(q_i=p_it_i\) on \(q_i<p_i\) and using
\(\sup_{0<t\le1}t\log^2t=4/e^2\). Apply these to the actual
outcomes \(p\) and projected outcomes \(q=p^\Phi\). They give
\[
 \sum_{i\notin I_\ell}q_i(h_{\ell i})_+^2\le2m_2+8/e^2.
\]
For the negative term, the actual outcome vector satisfies
\[
 \sum_i p_i[\log(Np_i)]_-^2\le4/e^2.
\]
Consequently \(\sum_i p_i(h_{\ell i})_-^2\le8/e^2+2\).
Using \(X=A-Y\) and \(|(h_{\ell i})_-|\le b+1\), the corresponding
quantity weighted by rows of \(X\) is at most
\[
 16/e^2+4+2(b+1)^2\delta.
\]
After multiplication by $Q$, terms from selected rows vanish.
Add the positive and negative squared bounds in each basis, using
$X=\sqrt{1-\delta}\,\Phi$, then sum the norms over the bases. This gives
\begin{equation}\label{app:coarse-coupling}
 \|QH_bX\|_{\rm HS}\le L\sqrt{C_m+2(b+1)^2\delta},
 \qquad C_m=2m_2+24/e^2+4.
\end{equation}
Choose \(b+1=G_j/(4L)\). Splitting the square root in
\eqref{app:coarse-coupling} produces a term
$(\sqrt2/4)G_j\sqrt\delta$ that we can move to the left.
Since \(1-\sqrt2/4>1/2\), we obtain
\begin{equation}\label{app:delta-bound}
 \delta\le d_j:=\left[\frac{2(L\sqrt{C_m}+\epsilon_b)}{G_j}\right]^2.
\end{equation}
The coupling estimate \eqref{app:coarse-coupling} holds for any
$b\ge0$. This particular floor is used only to absorb the term in
$\sqrt\delta$.

\smallskip\noindent
\emph{Step 5. Convert distance into a score bound.}
It remains to close the induction. We compare $A$ with $\Phi$
along a great circle so that the coarse cap controls the second
derivative. If $\delta=0$, the local frame bound already suffices.
Otherwise put $\Xi=Y/\sqrt\delta$ and
$\theta=\arcsin\sqrt\delta$, so that
$A=\cos\theta\,\Phi+\sin\theta\,\Xi$. On the great circle
\[
 A(t)=\cos t\,\Phi+\sin t\,\Xi,\quad
 \Phi^*\Xi=0,\quad\|\Phi\|_{\rm HS}=\|\Xi\|_{\rm HS}=1,
\]
put \(f(t)=J(A(t)A(t)^*)-\lambda\). Write $p_{\ell i}(t)$ for
the squared row norms in basis $\ell$. Differentiating twice
and using $A''=-A$ yields
\[
 f''+2f
 =2\operatorname{tr}\big(A'^*H(A(t))A'\big)-2\lambda
   +\sum_{\ell,i}\frac{(p_{\ell i}')^2}{p_{\ell i}}.
\]
Indeed, $p_{\ell i}''=2\|(U_\ell^*A')_{i,\cdot}\|^2-2p_{\ell i}$.
The quotient in the sum is at most $4\|(U_\ell^*A')_{i,\cdot}\|^2$.
Since $\|A'\|_{\rm HS}=1$, apply the coarse cap with height
$\lambda$ to conclude
\[
 f''+2f\le2(B+2L).
\]
Rows vanishing identically contribute zero. At an isolated zero the
second derivative has only a locally integrable logarithmic
singularity, as for $t^2\log t^2$. Thus the inequality holds almost
everywhere and can be integrated. Since $\Xi$ has zero selected
rows, Cauchy--Schwarz and \eqref{app:second-moment-event} give
\(|f'(0)|\le2L\sqrt{m_2}\). The integration kernel
$\sin(\sqrt2(t-s))/\sqrt2$ is nonnegative for $0\le s\le t\le
\arcsin(1/2)$. Variation of constants therefore gives
\[
 f(t)\le(B+2L)(1-\cos(\sqrt2t))
       +f(0)\cos(\sqrt2t)
       +\sqrt2L\sqrt{m_2}\sin(\sqrt2t).
\]
Orthogonality $\Phi^*\Xi=0$ gives the exact ancillary mixture
$A^*A=(1-\delta)\Phi^*\Phi+\delta\Xi^*\Xi$. Hence
\[
 S(\rho)\le S(\Phi\Phi^*)+h(\delta)+\delta\log j.
\]
At $t=\theta$, combine the preceding estimates. The coefficient
of $f(0)$ is nonnegative, so we may use
$f(0)\le q_j+\mathfrak e-LS(\Phi\Phi^*)$ from the frame bound.
The entropy left over has coefficient $L(1-\cos(\sqrt2\theta))$
and is at most $\log j$ before multiplication. This gives
$Q_j^*\le q_j+E_j$ with
\[
 \begin{split}
 E_j={}&\mathfrak e+
 (B+2L+L\log j-q_j)(1-\cos(\sqrt2\theta_j))\\
 &+\sqrt2L\sqrt{m_2}\sin(\sqrt2\theta_j)
       +L[h(d_j)+d_j\log j],\qquad
 \theta_j=\arcsin\sqrt{d_j}.
 \end{split}
\]
The condition \(d_j\le1/4\) ensures monotonicity of the trigonometric
and entropy terms when we replace $\delta$ by $d_j$.

For fixed $L,k$, the estimates at $j=1$ start with $r_1=1$. At
each subsequent $j\le k$, the preceding bound $E_{j-1}=o(1)$ gives
$\Delta_j\to(L-1)/j>0$, so $r_j$ stays bounded away from zero.
At every step $G_j\asymp\lambda$, hence
$d_j=O_{L,j}(\lambda^{-2})$ and $E_j=O_{L,j}(\lambda^{-1})$.
In particular $G_j\ge4L$ and $d_j\le1/4$ eventually, as required.
Together with $Q_j^*\ge q_j-\mathfrak e$, this proves the proposition.
The choice \eqref{rt:frame-parameters} gives the sharper gap
$G_j=\lambda-O_{L,j}(\log\lambda)$. All comparisons hold uniformly
over the maximizers on the same event.

\end{proof}

\subsection{A larger selected span with a fourth logarithmic moment}

To recover the coefficient of $\lambda t^2$ we now need
$G_j/\lambda\to1$. This requires $\log K\sim\log N$.
At the same time the support count must fit within the Haar
concentration exponent. A power of $\log N$ in the denominator
of $M$ meets both requirements. We also need a fourth moment to
control the squared norm lost when logarithms are truncated in
the derivative. Take, for all sufficiently large $N$,
\begin{equation}\label{rt:frame-parameters}
 M=\left\lfloor\frac{N}{\lambda^{24}}\right\rfloor,
 \qquad K=\lfloor M/L\rfloor,\qquad u=\lambda^{-6}.
\end{equation}
The rank-$k$ mixed-frame event continues to hold with this support
budget. It may also be strengthened to include, simultaneously over
all selections $|I|\le M$ and all normalized purifications $\Phi$ of
rank at most $k$ in their spans,
\begin{equation}\label{rt:fourth-moment}
 \sum_{i\notin I_\ell}p_{\ell i}^{\Phi}
       \log^4(Np_{\ell i}^{\Phi})\le m_4,
 \qquad 1\le\ell\le L,
\end{equation}
where $m_4=O_L(1)$. On this event the absolute frame expansion has
error $\mathfrak e=O_L(\lambda^{-5})$ and its second-moment bound
$m_2$ remains bounded. Its failure tends to zero faster than any power
of $N$.

We verify the fourth-moment estimate and the size of the
simultaneous event. Recall the parameters from
Appendix~\ref{app:inputs},
\[
 P_4=32L(\log(NL)+8)^4,\qquad \nu=u/(4P_4),
 \qquad a=u+(2N)^{-1}+\sqrt L\,\nu,\qquad g=2a+a^2.
\]
For the raw diffuse matrix $Z$, add the function
\[
 F_4(Z)=\sum_{i\notin I_\ell}\|Z_{i,\cdot}\|^2
                 \log^4(N\|Z_{i,\cdot}\|^2)
\]
to the concentration tests. On $\|Z\|_{\mathrm{HS}}\le\sqrt L$,
its Lipschitz constant is at most
$K_4=4\sqrt L(\log(NL)+8)^4$. Indeed, its squared gradient is
$4\sum_i p_i[\log^4(Np_i)+4\log^3(Np_i)]^2$. Positive
logarithms are bounded by $\log(NL)$, while the negative part is
bounded using $\sup_{t\ge0}e^{-t}(t+4)^8=8^8e^{-4}$.
More explicitly, with $A_N=\log(NL)$, the sum before the leading
factor four is at most
$L(A_N+4)^8+8^8e^{-4}\le2L(A_N+8)^8$.
The raw-to-coefficient map and the conditional Haar map each have
Lipschitz constant at most $\sqrt L$. Thus $P_4$ bounds their
compositions, the corresponding conditional-mean coefficient maps,
and the norm, first-moment and second-moment tests.

Conditional on the other bases, write $R=Z^*Z$ before Haar rotation.
For $Y=N\langle\omega,C\omega\rangle$ with $\omega$ a Haar unit
vector and $C$ positive with $\operatorname{tr}C=\operatorname{tr}R=r$,
we have $\mathbb EY^3\le6r^3$. Indeed, by convexity the maximum
occurs at rank one, where $\mathbb E|\omega_1|^6=6/[N(N+1)(N+2)]$.
The scalar inequality
\[
 x\log^4x\le\frac{256}{e^4}+\frac{16}{e^4}x^3
 \qquad(x\ge0)
\]
therefore gives $\mathbb EF_4\le[256+96r^3]/e^4$.
For each fixed support and coefficient net point, the conditional
Haar deviation bound is uniform in the other bases. Integrate it
before taking the union bound over the deterministic net.
Extension to the whole sphere costs $2P_4\nu=u/2$ because the
conditional means obey the same Lipschitz bound. We can now
intersect with the Gram event to use $r\le1+g$.
Replacing $V_I$ by $W_I$ costs $K_4a$, giving the admissible value
\begin{equation}\label{rt:m4-value}
 m_4=\frac{256+96(1+g)^3}{e^4}+\frac32u+K_4a.
\end{equation}

The support-and-net logarithm is at most
\[
 \mathcal H_4=\log(M+1)+M\log(eLN/M)
               +2Mk\log(1+8P_4/u).
\]
and the joint failure for the norm and the three logarithmic tests is
at most
\begin{equation}\label{rt:frame-failure}
 \min\left\{1,(6L+2)
 \exp\left(\mathcal H_4-\frac{Nu^2}{12P_4^2}\right)\right\}.
\end{equation}
For fixed $L,k$, $\mathcal H_4=O_{L,k}(N\log\lambda/\lambda^{24})$,
whereas $Nu^2/P_4^2\asymp_L N/\lambda^{20}$. Thus this event has
the asserted probability. The absolute first-moment expansion and
second-moment estimate use this same net mesh. Their
displayed errors give $\mathfrak e=O_L(\lambda^{-5})$ and
$m_2=O_L(1)$. In particular
\begin{equation}\label{rt:logK}
 \log K=\lambda-24\log\lambda-\log L+o(1).
\end{equation}
The exponent $24$ is a convenient choice with room to spare above
$20$. The cost in the gap is only $24\log\lambda+O_L(1)$, which
multiplies a squared displacement of order $\lambda^{-2}$.

\subsection{Uniform logarithmic tangent norms at coordinate projections}

The coordinate projection used to approximate a maximizer will
depend on every basis. The following argument turns the tangent
calculation for one projection into a simultaneous estimate.

For a coordinate rank-$k$ projection $P_S$ in basis $\ell_0$,
choose a purification $A_S$ with $A_S^*A_S=I_k/k$, and put
$Q_S=I-P_S$. Define the logarithmic operator from the other bases by
\[
 H_{\mathrm{out}}(P_S/k)=\sum_{\ell\ne\ell_0}
 U_\ell\operatorname{diag}_i(\log(Np_{\ell i}^{A_S}))U_\ell^*.
\]
Only its action perpendicular to the chosen subspace contributes
to the first variation under a rotation. Accordingly put
\[
 Z_S=Q_SH_{\mathrm{out}}(P_S/k)A_S.
\]
We will use the uniform limit
\begin{equation}\label{rt:uniform-tangent}
 \max_S\left|\|Z_S\|_{\mathrm{HS}}-\sqrt{a_{L,k}}\right|
 \longrightarrow0\qquad\text{in probability}.
\end{equation}
The maximum ranges over all $L\binom Nk$ coordinate projections.

To prove it, floor the output logarithms at $-\lambda$. For a row
vector $z$, the map
\[
 z\longmapsto z\max\{\log(N\|z\|^2),-\lambda\}
\]
is $(\lambda+2)$-Lipschitz on the unit ball. Inside each smooth
region its tangential derivative has norm at most $\lambda$, and
its radial derivative has norm at most $\lambda+2$.
Consequently, conditional on the basis containing $S$, the norm
of the floored tangent is at most
$2(\lambda+1)\sqrt{L-1}$-Lipschitz in the other Haar unitaries.
The omitted negative tail has norm at most
$2(L-1)/(e\sqrt N)$, deterministically, since
\[
 \sum_i p_i[-\lambda-\log(Np_i)]_+^2
 \le4e^{-\lambda}/e^2.
\]
For one fixed $S$, the moment calculation in
\eqref{so:tangent-limits} gives
$\|Z_S\|_{\mathrm{HS}}^2\to a_{L,k}$ in probability.
To see the origin of the constant, write $E=\sqrt k A_S$.
For one term $H$ of $H_{\mathrm{out}}$, the compression of
$HQ_SH$ is $E^*H^2E-(E^*HE)^2$. By
\eqref{so:compressed-moments} its limiting scalar is
\[
 \mathbb E[Y\log^2Y]-(\mathbb E[Y\log Y])^2,
 \qquad Y\sim\operatorname{Gamma}(k,1)/k .
\]
This is the variance of $\log Y$ under the law weighted by $Y$.
The weighting raises the gamma shape parameter from $k$ to $k+1$,
giving $\psi_1(k+1)$. The cross terms vanish in the limit by the
independent rotational symmetry on the orthogonal complement.

To pass to the mean of the norm, the cross terms have mean zero by
the same symmetry. Dropping $Q_S$ from each individual squared norm
and using the Haar third-moment bound gives
\[
 \mathbb E\|Z_S\|_{\mathrm{HS}}^2
 \le(L-1)(4/e^2+6),
\]
using $x\log^2x\le4/e^2+x^3$ for $x\ge0$.
The norms are therefore uniformly integrable. The deterministic
tail bound shows that the mean of the floored norm also tends to
$\sqrt{a_{L,k}}$.

Haar concentration, with deviation $1/\lambda$, and a union bound
over $L\binom Nk$ supports now give failure at most
\begin{equation}\label{rt:tangent-failure}
 2L\binom Nk\exp\left[
 -\frac{N}{48(L-1)\lambda^2(\lambda+1)^2}\right].
\end{equation}
This tends to zero for fixed $L,k$, and proves
\eqref{rt:uniform-tangent}.

\subsection{Two deterministic continuity estimates}

There are two changes to make in the derivative. First, the
projected purification will be compared with the coordinate
purification just studied. Second, the logarithms come from the
original maximizer, while the vector they multiply is its projection.
These two comparisons need different estimates.

Let $P_I$ project onto the selected span and $Q_I=I-P_I$. For a
normalized purification $\Phi$ define its outside logarithmic gradient
by
\[
 \mathcal G_I(\Phi)=Q_I\sum_\ell U_\ell
 \operatorname{diag}_{i\notin I_\ell}
       (\log Np_{\ell i}^{\Phi})U_\ell^*\Phi.
\]
At a zero row the product is defined as zero. The selected rows can
equivalently be left in the sum because $Q_I$ kills their basis vectors.

\begin{lemma}[Continuity under a fourth logarithmic moment]
\label{rt:gradient-continuity}
Suppose $\Phi,\Psi$ have outside logarithmic fourth moments at most
$m_4$ in each basis. For every $R>0$,
\[
 \|\mathcal G_I(\Phi)-\mathcal G_I(\Psi)\|_{\mathrm{HS}}
 \le L(R+2)\|\Phi-\Psi\|_{\mathrm{HS}}
       +\frac{2L\sqrt{m_4}}R.
\]
Thus the outside gradient is uniformly continuous on this class,
independently of the ambient dimension.
\end{lemma}
\begin{proof}
Clip the logarithms to $[-R,R]$. The row map with clipped logarithm
is $(R+2)$-Lipschitz. In each basis the squared norm of the discarded
part is at most
\[
 \sum_{i\notin I_\ell}p_i\log^2(Np_i)
                  \mathbf1_{\{|\log(Np_i)|>R\}}\le m_4/R^2.
\]
Sum the resulting norms over the bases.
\end{proof}

\begin{lemma}[Replacing logarithms using relative entropy]
\label{rt:KL-replacement}
Let $q_{\ell i}$ be probability vectors with the outside fourth-moment
bound $m_4$. Suppose $h_{\ell i}\ge-b-1$, $b\ge1$,
$\sum_i e^{h_{\ell i}}/N\le1$, and
$h_{\ell i}\le b$ for $i\notin I_\ell$. Set
\[
 r_{\ell i}=e^{h_{\ell i}}/N,
 \qquad D=\sum_{\ell,i}q_{\ell i}\log(q_{\ell i}/r_{\ell i})\ge0.
\]
For a purification $\Phi$ realizing $q$, with
$H_h=\sum_\ell U_\ell h_\ell U_\ell^*$, one has
\begin{equation}\label{rt:replacement-bound}
 \|Q_IH_h\Phi-\mathcal G_I(\Phi)\|_{\mathrm{HS}}
 \le2\sqrt{L(b+1)D}+\frac{\sqrt{10}L\sqrt{m_4}}b.
\end{equation}
\end{lemma}
\begin{proof}
Work in one basis and suppress $\ell$. For $q_i>0$ put
$w_i=\log(Nq_i)$ and $d_i=w_i-h_i$. The sum of $q_i d_i$ is
known, whereas the squared norm involves $q_i d_i^2$. To avoid
cancellation of signs, add a term whose weighted sum is nonpositive.
The nonnegative function $g(d)=d+e^{-d}-1$ satisfies
\[
 \sum_{q_i>0}q_i g(d_i)
 =D(q\Vert r)+\sum_{q_i>0}r_i-1\le D(q\Vert r).
\]
For $d\le0$, $d^2\le2g(d)$. For $d\ge0$,
$g(d)\ge d^2/[2(1+d)]$, since
$1-e^{-t}\ge t/(1+t)$. On $|w_i|\le b$ one has
$(d_i)_+\le2b+1$, hence
$d_i^2\le4(b+1)g(d_i)$.
On the remaining outside entries, $|h_i|\le b+1$, so
\[
 \sum_{\substack{i\notin I_\ell\\|w_i|>b}}q_i d_i^2
 \le2m_4/b^2+2(b+1)^2m_4/b^4\le10m_4/b^2.
\]
Thus the squared replacement norm in each basis is at most
$4(b+1)D(q_\ell\Vert r_\ell)+10m_4/b^2$.
The selected rows are killed by $Q_I$. Triangle and Cauchy--Schwarz
prove \eqref{rt:replacement-bound}.
\end{proof}

\subsection{Retaining the deficit at a rank-constrained maximizer}

Let $\rho=AA^*$ maximize $\mathcal Q$ over rank-$\le k$ states.
Apply Proposition~\ref{app:stationary} with the parameters
\eqref{rt:frame-parameters}. Select
$I_\ell=\{i:p_{\ell i}^{\rho}>1/K\}$ and let $P=P_I$, $Q=I-P$.
The same theorem gives
\begin{equation}\label{rt:capture}
 A=\sqrt{1-\delta}\,\Phi+\sqrt\delta\,\Xi,
 \quad P\Phi=\Phi,\quad P\Xi=0,\quad
 \delta=O_{L,k}(\lambda^{-2}).
\end{equation}
Both purifications have Hilbert--Schmidt norm one and
$\Phi^*\Xi=0$. If $\delta=0$, the local frame upper bound
already gives the desired estimate. Assume henceforth $\delta>0$.

\paragraph{The exact comparison.}
We are free to choose a new cutoff now that the bound on $\delta$
is established. We take $b=\lambda^{1/4}$, large enough to dominate
the outside height $O_L(\log\lambda)$ and small enough for the
error in \eqref{rt:replacement-bound} to vanish. Set
\[
 h_{\ell i}=\max\{\log(Np_{\ell i}^{\rho}),-b\}-c_b,
 \qquad c_b=\log(1+e^{-b}),\qquad
 H_b=\sum_\ell U_\ell h_\ell U_\ell^*.
\]
Then $\tau e^{h_\ell}\le1$, $h_\ell\ge-b-1$, and
\begin{equation}\label{rt:complement-cap}
 QH_bQ\preceq(\lambda-\log K+B)Q,
 \qquad B=8L.
\end{equation}
Write $q_{\ell i}=p_{\ell i}^{\Phi}$,
$r_{\ell i}=e^{h_{\ell i}}/N$ and
$D=\sum_\ell D(q_\ell\Vert r_\ell)\ge0$.
Here $D$ measures the mismatch between two sets of logarithms.
It is distinct from the finite-block deficit $q_k-T(C)$ of
Appendix~\ref{srs:section}. Directly from the definitions,
\[
 \operatorname{tr}(H_b\Phi\Phi^*)=J(\Phi\Phi^*)-D,
 \qquad J(\rho)\le\operatorname{tr}(H_b\rho)+Lc_b.
\]
Entropy of the ancillary mixture gives
$S(\rho)\le S(\Phi\Phi^*)+h(\delta)+\delta\log k$.
Expand the quadratic form $\operatorname{tr}(A^*H_bA)$ using
\eqref{rt:capture}. The $\Phi$ term retains the full loss $D$,
the $\Xi$ term is bounded by \eqref{rt:complement-cap}, and the
cross term is controlled by Cauchy--Schwarz. This gives
\begin{align}
 \mathcal Q(\rho)\le{}&\mathcal Q(\Phi\Phi^*)-(1-\delta)D
 +2\sqrt{\delta(1-\delta)}\|QH_b\Phi\|_{\mathrm{HS}}\notag\\
 &-\delta\bigl[J(\Phi\Phi^*)-(\lambda-\log K+B)\bigr]
 +L[h(\delta)+\delta\log k+c_b].
 \label{rt:retained-deficit}
\end{align}

\paragraph{A first estimate of both deficits.}
Use \eqref{app:coarse-coupling} with $X=PA=\sqrt{1-\delta}\,\Phi$
and the new floor. It gives
\[
 \|QH_b\Phi\|_{\mathrm{HS}}
 \le\frac{L}{\sqrt{1-\delta}}
 \sqrt{2m_2+24/e^2+4+2(b+1)^2\delta}=O_{L,k}(1).
\]
Also $J(\Phi\Phi^*)\ge0$, $\lambda-\log K+B=O_L(\log\lambda)$,
and the final line's entropy error is $o(1/\lambda)$.
Since $Q_k^*\ge q_k-\mathfrak e$ and the local frame upper bound is
$\mathcal Q(\Phi\Phi^*)\le q_k+\mathfrak e$, it follows that
\begin{equation}\label{rt:deficit-small}
 D=O_{L,k}(1/\lambda),\qquad
 \mathcal Q(\Phi\Phi^*)=q_k+O_{L,k}(1/\lambda).
\end{equation}
Indeed, the cross term is $O(1/\lambda)$, so neither the loss
$(1-\delta)D$ nor the shortfall of $\mathcal Q(\Phi\Phi^*)$ below
$q_k$ can exceed this order. Since $S(\Phi\Phi^*)\le\log k$,
we also have $J(\Phi\Phi^*)\ge\lambda-O_{L,k}(1)$.

Write $\Phi=W_I C_0$ and $C=C_0C_0^*$, so $\operatorname{tr}C=1$ and
$\operatorname{rank}C\le k$. The absolute frame expansion states
\[
 \left|\mathcal Q(\Phi\Phi^*)-T(C)\right|\le\mathfrak e,
 \qquad
 T(C)=LS(C)-H(\operatorname{diag}C)+\sum_\ell c(B_\ell).
\]
It follows from \eqref{rt:deficit-small} that
$0\le q_k-T(C)=O_{L,k}(1/\lambda)$.
Apply Theorem~\ref{srs:stability}. There are $k$
selected columns $S$, all in one basis, such that after a right-unitary
change of purification,
\begin{equation}\label{rt:near-coordinate}
 \|\Phi-A_S\|_{\mathrm{HS}}=O_{L,k}(\lambda^{-1/2})+O_L(a).
\end{equation}
More explicitly, stability gives an aligned purification $T_S$
on the selected $k$ coefficient rows. Applying the isometry $W_I$
preserves the error. The actual coordinate purification is $A_S=V_IT_S$
because these $k$ columns belong to the same basis. The final change
costs at most $\|V_I-W_I\|\le a=O_L(\lambda^{-6})$.

\paragraph{Compute the linear gain.}

Lemma~\ref{rt:gradient-continuity}, with $R=\lambda^{1/4}$, now gives
$\|\mathcal G_I(\Phi)-\mathcal G_I(A_S)\|_{\mathrm{HS}}
=O_{L,k}(\lambda^{-1/4})$.
Since $S\subset I$, $Q_I=Q_IQ_S$ and selected terms are killed, so
\[
 \|\mathcal G_I(A_S)\|_{\mathrm{HS}}
 =\|Q_IH_{\mathrm{out}}(P_S/k)A_S\|_{\mathrm{HS}}
 \le\|Z_S\|_{\mathrm{HS}}\le\sqrt{a_{L,k}}+o(1)
\]
on the uniform tangent event.
For every unselected entry, $h_{\ell i}\le\lambda-\log K=O_L(\log\lambda)
\le b$ eventually. Lemma~\ref{rt:KL-replacement} and
\eqref{rt:deficit-small} give a replacement error of order
$O_{L,k}(\sqrt{b/\lambda}+1/b)=o(1)$. Combining the estimates yields
\begin{equation}\label{rt:sharp-coupling}
 \|QH_b\Phi\|_{\mathrm{HS}}
 \le\sqrt{a_{L,k}}+o(1).
\end{equation}
All the error bounds are uniform over the chosen maximizer.

\begin{theorem}[Sharp second-order fixed-rank profile]\label{rt:main}
For every fixed $L\ge2$ and $k\ge1$,
\begin{equation}\label{rt:limit}
 \boxed{\quad
 (\log N)\left[(L-1)(\mathsf H_N-\mathsf H_k)
                    -\beta_k(\mathcal U)\right]
 \longrightarrow (L-1)\psi_1(k+1)
 \quad\text{in probability}.\quad}
\end{equation}
\end{theorem}
\begin{proof}
Insert \eqref{rt:sharp-coupling} in \eqref{rt:retained-deficit},
drop the nonnegative deficit, and use
$J(\Phi\Phi^*)\ge\lambda-O(1)$,
$\mathfrak e=o(1/\lambda)$ and \eqref{rt:capture}. This gives
\[
 Q_k^*\le q_k+
 2\sqrt\delta\,[\sqrt{a_{L,k}}+o(1)]-\lambda\delta
       +o(1/\lambda).
\]
Complete the square in the length $\sqrt\delta$ of the
displacement,
\[
 2c\sqrt\delta-\lambda\delta
   =c^2/\lambda-\lambda(\sqrt\delta-c/\lambda)^2.
\]
With $c=\sqrt{a_{L,k}}+o(1)$ this proves
$Q_k^*\le q_k+a_{L,k}/\lambda+o(1/\lambda)$.
Since
$(L-1)\lambda-q_k=
(L-1)(\mathsf H_N-\mathsf H_k)-(L-1)d_N$
and $\lambda d_N\to0$, this is the missing sharp lower bound for
$\beta_k=(L-1)\lambda-Q_k^*$. The rotation of
Theorem~\ref{so:theorem} supplies the matching upper bound,
proving \eqref{rt:limit}.
\end{proof}

The proof uses fixed $L,k$ both in the induction over ranks and
in the counts of supports. For finite dimensions the fourth-moment
and tangent events have explicit failure bounds
\eqref{rt:frame-failure} and \eqref{rt:tangent-failure}.
Appendix~\ref{et:section} also bounds the bias of the tangent mean.

\section{A rotation that attains the rank correction}
\label{so:section}

Start at the state $P/k$, where $P$ projects onto $k$ vectors of
the first basis. Its mean coherence sum is exactly $\mu_{N,L,k}$.
Can the other bases tell us how to lower this sum? A small rotation
changes their probabilities to first order, whereas the first
basis sees only a quadratic leakage of mass. The entropy of that
mass brings in a factor $\lambda=\log N$. Balancing the linear
gain against this quadratic cost suggests a step of size
$1/\lambda$. We shall compute both terms and see why the resulting
constant is a variance.

We keep $L\ge2$ and $k\ge1$ fixed in the limits below.
The finite estimates \eqref{audit:energy-envelope} and
\eqref{audit:finite-competitor} hold for every $1\le k<N$.
Appendix~\ref{gr:section} will use them when $k$ grows.

Put
\[
 v_k=\psi_1(k+1)=\sum_{j=k+1}^{\infty}\frac1{j^2},\qquad
 a_{L,k}=(L-1)v_k>0.
\]
Here $\psi_1$ is the trigamma function, so $v_1=\pi^2/6-1$.
Our upper bound for $\beta_k$ complements the lower bound in
Theorem~\ref{rt:main}.

\begin{theorem}[A concrete second-order competitor]\label{so:theorem}
For every fixed $L,k$ and every $\epsilon>0$,
\begin{equation}\label{so:rank-obstruction}
 \mathbb P\left\{
 (\log N)\left[
 \beta_k(\mathcal U)-(L-1)(\mathsf H_N-\mathsf H_k)
 \right]\le-a_{L,k}+\epsilon
 \right\}\longrightarrow1.
\end{equation}
For the unrestricted coefficient,
\begin{equation}\label{so:coefficient-obstruction}
 \mathbb P\left\{
 (\log N)\left[(\log N)\varepsilon_N^*(\mathcal U)-\chi_L\right]
 \ge (L-1)(\pi^2/6-1)-\epsilon
 \right\}\longrightarrow1.
\end{equation}
A pure state suffices for \eqref{so:coefficient-obstruction}.
\end{theorem}

\subsection{The competitor and its tangent}

Condition on the first basis and rotate it to the standard basis.
Let $E:\mathbb C^k\to\mathbb C^N$ be the coordinate inclusion,
$P=EE^*$, $Q=I-P$, and
\[
 A_0=E/\sqrt{k},\qquad \rho_0=A_0A_0^*=P/k.
\]
For $\ell\ge2$, define
\[
 p_{\ell i}=\langle u_{\ell i},\rho_0u_{\ell i}\rangle,
 \qquad H_\ell=U_\ell\operatorname{diag}(\log(Np_{\ell i}))U_\ell^*.
\]
All these probabilities are positive almost surely. Put
\[
 H_{\mathrm{out}}=\sum_{\ell=2}^L H_\ell,\qquad
 B=QH_{\mathrm{out}}A_0,\qquad s=\|B\|_{\mathrm{HS}}^2.
\]
To see why $B$ is the relevant direction, let
$J_{\mathrm{out}}(\rho)=\sum_{\ell=2}^L D(\Delta_\ell\rho\Vert I/N)$.
Vary $A_0$ in a direction $W$ with $PW=0$ and normalize to
$A(u)=(A_0+uW)/\|A_0+uW\|_{\rm HS}$. The normalization has zero
derivative at $u=0$. Differentiating $p\log(Np)$ and using the
fact that the derivatives of the probabilities sum to zero gives
\[
 \left.\frac{d}{du}J_{\mathrm{out}}(A(u)A(u)^*)\right|_{u=0}
 =2\operatorname{Re}\operatorname{tr}(W^*H_{\mathrm{out}}A_0)
 =2\operatorname{Re}\operatorname{tr}(W^*B).
\]
Thus $B$ points along the steepest increase among these directions.
In this appendix $B$ denotes this tangent matrix. We take
\begin{equation}\label{so:competitor}
 A_t=\frac{A_0+tB}{\sqrt{1+t^2s}},\qquad
 \rho_t=A_tA_t^*,\qquad t=\frac1{\log N}
\end{equation}
The matrix $(A_0+tB)^*(A_0+tB)=I_k/k+t^2B^*B$ is positive
definite, so $\rho_t$ has rank exactly $k$. The minimization
allows this state to depend on all the sampled bases.

At the level of leading terms the improvement is $2ts-\lambda t^2s$,
maximized at $t=1/\lambda$. To justify the calculation we need the
length of $B$ and control of the two quadratic terms in the
outside measurements. We prove
\begin{equation}\label{so:tangent-limits}
 s\longrightarrow (L-1)v_k\quad\text{in probability},\qquad
 \operatorname{tr}(B^*H_{\mathrm{out}}B)=O_{\mathbb P}(1),
 \qquad J_{\mathrm{out}}(\rho_0)=O_{\mathbb P}(1).
\end{equation}

\subsection{Haar moments and the tangent norm}

First consider one outside basis and put $H=H_\ell$.
Expanding $Q=I-EE^*$ in $\|QHA_0\|_{\rm HS}^2$ leaves two
compressions, $E^*H^2E$ and $E^*HE$. Both follow from the
same limit. For each fixed integer $r\ge0$, in probability,
\begin{equation}\label{so:compressed-moments}
 E^*H^rE\longrightarrow m_{r,k}I_k,
 \qquad m_{r,k}=\mathbb E[Y\log^rY],
 \qquad Y\sim\operatorname{Gamma}(k,1)/k.
\end{equation}
For $r=0$ the expression is exactly $I_k$. Also
\begin{equation}\label{so:unweighted-moment}
 \frac1N\operatorname{tr}|H|^2=O_{\mathbb P}(1),
 \qquad \frac1N\operatorname{tr}|H|=O_{\mathbb P}(1).
\end{equation}

The first $k$ rows of a Haar unitary
have the same distribution as $(GG^*)^{-1/2}G$, where $G$ is a
$k\times N$ standard complex Gaussian matrix. If $g_i$ are its columns
and $T_N=(GG^*/N)^{-1/2}$, then $T_N\to I_k$ in probability and
\[
 E^*H^rE
 =\frac1N\sum_{i=1}^N
 T_Ng_ig_i^*T_N\,
 \log^r\left(\frac{\|T_Ng_i\|^2}{k}\right).
\]
The vectors $g_i$ are independent, but the normalizing matrix
$T_N$ uses all of them. We justify replacing it by $I_k$
\emph{before} applying the law of large numbers to the resulting
sum. On the event that the eigenvalues of $T_N$ lie in $[1/2,2]$, the
change from $T_N$ to $I_k$ is dominated by a constant times
$\|g_i\|^2(1+|\log(\|g_i\|^2/k)|^r)$, which is integrable.
For each fixed $\epsilon>0$, take the supremum of this local
difference over $\|T-I_k\|\le\epsilon$ with spectrum in $[1/2,2]$.
The envelope tends pointwise to zero as $\epsilon\downarrow0$ and
is dominated by the displayed integrable function. Apply the ordinary
law of large numbers for each fixed $\epsilon$, then let
$\epsilon\downarrow0$. This handles the dependence of $T_N$ on the
same sample. For an independent standard complex Gaussian column
$g$, rotational symmetry gives
$\mathbb E[gg^*\mid\|g\|^2]=(\|g\|^2/k)I_k$. This explains the
weight $Y$ in \eqref{so:compressed-moments}. The same argument without the outer
$g_ig_i^*$ factor gives \eqref{so:unweighted-moment}, since gamma
variables have finite logarithmic moments of every fixed order.

\paragraph{The variance from one basis.}
Weighting by $Y$ changes the gamma shape parameter from $k$ to
$k+1$. Indeed,
$\mathbb E Y^{1+z}=k^{-z}\Gamma(k+1+z)/\Gamma(k+1)$ near $z=0$.
Taking the first two derivatives at zero yields
\[
 m_{1,k}=c_k=\psi(k+1)-\log k,\qquad
 m_{2,k}=c_k^2+\psi_1(k+1).
\]
The squared length removes the square of the first moment.
For $B_\ell=QH_\ell A_0$ this gives
\[
 \|B_\ell\|_{\mathrm{HS}}^2
 =\frac1k\operatorname{tr}
 \left(E^*H_\ell^2E-(E^*H_\ell E)^2\right)
 \longrightarrow v_k.
\]

\paragraph{Why the variances add.}
The $B_\ell$ are independent. Rotating the complement of $P$
preserves the probabilities $p_{\ell i}$ and rotates $B_\ell$ by
the same unitary. We can therefore insert an independent Haar
unitary $V$ on $\operatorname{ran}Q$ in the cross term, even
conditionally on the two Gram matrices. For a fixed matrix $D$
on this space, $\mathbb E_V|\operatorname{tr}(VD)|^2
=\|D\|_{\rm HS}^2/(N-k)$. Applying this with $D=B_jB_\ell^*$
gives
\[
 \mathbb E\left[
 |\operatorname{tr}(B_\ell^*B_j)|^2
 \;\middle|\;B_\ell^*B_\ell,B_j^*B_j\right]
 \le\frac{\|B_\ell\|_{\mathrm{HS}}^2
              \|B_j\|_{\mathrm{HS}}^2}{N-k}
 \qquad(\ell\ne j).
\]
Restrict first to the event where both norms are at most $R$.
The conditional bound is then at most $R^4/(N-k)$. Taking
$N\to\infty$ and then $R\to\infty$ proves that the cross terms
vanish in probability. Summing over the fixed number of bases
proves the first assertion of \eqref{so:tangent-limits}.

\subsection{A finite quadratic-energy bound}\label{so:finite-energy}

The largest absolute logarithm in a basis can grow with $N$.
Using it to estimate the quadratic term would lose the precision
of the construction. Instead, we estimate the logarithms weighted
by the tangent itself. For the $m=L-1$ outside bases put
\[
 B_j=QH_jA_0,\qquad B=\sum_jB_j,\qquad
 \mathcal M=\sum_j\operatorname{tr}(B^*|H_j|B).
\]
In this finite calculation $Y$ has the exact law of $Np_{ji}$,
namely $Y=(N/k)T$ with $T\sim\operatorname{Beta}(k,N-k)$. Choose
\[
 C_2\ge\mathbb E[Y\log^2Y],\quad
 C_3\ge\mathbb E[Y|\log Y|^3],\quad
 U\ge\mathbb E|\log Y|.
\]
Then, for every \(1\le k<N\),
\begin{equation}\label{audit:energy-envelope}
 \mathbb E\mathcal M
 \le8mC_3+2m(m-1)\frac{N}{N-k}C_2U.
\end{equation}

To prove this, fix $j$ and split $B=B_j+W_j$.
Only $B_j$ depends on $H_j$.

\paragraph{The dependent term.}
Write $H=H_j$ and set
\(C=E^*HE\), \(D=E^*|H|E\). Expanding \(Q=I-P\) inside a positive
quadratic form gives
\[
 \operatorname{tr}[(QHA_0)^*|H|(QHA_0)]
 \le2\operatorname{tr}(A_0^*|H|^3A_0)
       +\frac2k\operatorname{tr}(CDC).
\]
Apply trace H\"older to $D$ and $C^2$. To bound the resulting
third moments, apply scalar Jensen to the spectral measure of $H$
at $Ev$, first for each eigenvector $v$ of $C$ and then for each
eigenvector of $D$. Summing within each eigenbasis gives
\[
 \begin{split}
 \frac1k\operatorname{tr}(CDC)
 &\le
 \left(\frac1k\operatorname{tr}D^3\right)^{1/3}
 \left(\frac1k\operatorname{tr}|C|^3\right)^{2/3}\\
 &\le \frac1k\operatorname{tr}(E^*|H|^3E).
 \end{split}
\]
The expectation of $\operatorname{tr}(A_0^*|H|^r A_0)$ is
$\mathbb E[Y|\log Y|^r]$, since the trace weights the $i$th
logarithm by $p_{ji}$. Hence the expected dependent term is at
most $4C_3$.

\paragraph{The independent term.}
The summands of $W_j$ are independent and centered by rotational
symmetry. Dropping $Q$ in their squared norms gives
$\mathbb E\|W_j\|_{\rm HS}^2\le(m-1)C_2$. By the same symmetry,
\[
 \mathbb E[W_jW_j^*\mid H_j]
   =\frac{\mathbb E\|W_j\|_{\rm HS}^2}{N-k}Q .
\]
Now $\operatorname{tr}(Q|H_j|)\le\operatorname{tr}|H_j|$,
whose expectation is at most $NU$. It follows that
\[
 \mathbb E\operatorname{tr}(W_j^*|H_j|W_j)
 \le(m-1)C_2\frac{N}{N-k}U.
\]
Finally use the quadratic triangle inequality with factor two and
sum over \(j\). This proves \eqref{audit:energy-envelope}.

\paragraph{Constants independent of the rank.}
Writing $y_3=\mathbb E Y^3$, we can take
\[
 y_3=\frac{N^2(k+1)(k+2)}{k^2(N+1)(N+2)},\qquad
 C_2=\frac{4+y_3}{e^2},\qquad
 C_3=\frac{27}{e^3}\left(1+\frac{y_3}{8}\right)
\]
by the Beta moment formula and the scalar inequalities
\[
 x\log^2x\le(4+x^3)/e^2,\qquad
 x|\log x|^3\le27/e^3+27x^3/(8e^3).
\]
Cauchy--Schwarz gives $U=(\mathbb E\log^2Y)^{1/2}$ as an admissible
choice. Differentiating the Beta moment formula gives
\[
 U=\left[
 \bigl(\log(N/k)+\psi(k)-\psi(N)\bigr)^2
       +\psi_1(k)-\psi_1(N)
 \right]^{1/2}.
\]
The elementary harmonic-sum comparisons give
\[
 \left|\log(N/k)+\psi(k)-\psi(N)\right|\le1/k,
 \qquad \psi_1(k)-\psi_1(N)\le2/k,
\]
so $U\le\sqrt{3/k}<2$. Also $y_3\le6$.
For \(k\le N/2\), \(C_2<2\), \(C_3<3\), \(U<2\), and
\(N/(N-k)\le2\). Hence
\[
 \mathbb E\mathcal M\le24m+16m(m-1)\le24m^2.
\]
All constants here are independent of \(k\) in the indicated range.

Markov's inequality and
$|\operatorname{tr}(B^*H_{\rm out}B)|\le\mathcal M$ now give
the second assertion of \eqref{so:tangent-limits}. For the last
one use $J_{\rm out}(\rho_0)=\operatorname{tr}(E^*H_{\rm out}E)/k$
and \eqref{so:compressed-moments} with $r=1$.

\subsection{The score improvement}

\paragraph{Gain in the outside bases.}
Convexity turns the derivative calculation into a lower bound for
a finite step. The difference between the increment and its linear
approximation is exactly the sum of the relative entropies of the
new outcome laws with respect to the old ones. Thus
\begin{align}
 J_{\mathrm{out}}(\rho_t)-J_{\mathrm{out}}(\rho_0)
 &\ge\operatorname{tr}H_{\mathrm{out}}(\rho_t-\rho_0)\notag\\
 &=\frac{2ts+t^2\operatorname{tr}(B^*H_{\mathrm{out}}B)
          -t^2sJ_{\mathrm{out}}(\rho_0)}{1+t^2s}\notag\\
 &=2ts+O_{\mathbb P}(t^2).
 \label{so:outside-gain}
\end{align}
\paragraph{Cost in the first basis.}
Here the old law has zeros. Instead of differentiating, condition
on whether the outcome belongs to the original $k$ coordinates.
The probability of leaving them is $\delta=t^2s/(1+t^2s)$.
The conditional law inside is still uniform, so the new entropy
is at most $h(\delta)+(1-\delta)\log k+\delta\log(N-k)$.
Using $\log(N-k)\le\log N$ and
$J_1(\rho)=D(\Delta_1\rho\Vert I/N)$ yields
\begin{equation}\label{so:first-cost}
 J_1(\rho_t)-J_1(\rho_0)
 \ge-h(\delta)-\delta\log(N/k).
\end{equation}
\paragraph{Cost in the state entropy.}
The nonzero eigenvalues of $\rho_t$ are those of the smaller matrix
\[
 A_t^*A_t=\frac{I_k/k+t^2B^*B}{1+t^2s}.
\]
Write this ancillary state as
$R_t=(1-\delta)I_k/k+\delta B^*B/s$, with the continuous
interpretation when $s=0$. The scalar inequality $\log x\le x-1$
and the purity bound $\operatorname{tr}(B^*B/s)^2\le1$ give
\begin{equation}\label{so:entropy-cost}
 0\le\log k-S(\rho_t)
 \le k\operatorname{tr}(R_t-I_k/k)^2
 \le(k-1)\delta^2.
\end{equation}
This finite bound is valid for every $k<N$. For fixed $k$ it is
$O_{\mathbb P}(t^4)$.

\paragraph{Combining the three contributions.}
At $t=1/\lambda$, write $W_k=F_{\mathcal U}(P/k)$ and
$J_0=J_{\rm out}(P/k)$. In $F_{\mathcal U}=L\lambda-J-LS$,
the outside gain and the part $\delta\lambda$ of the first-basis
cost combine as
\[
 \lambda\left(\frac{2ts}{1+t^2s}-\lambda\delta\right)
 =\frac{\lambda^2 s}{\lambda^2+s}.
\]
Use the exact fraction in \eqref{so:outside-gain} and bound the
quadratic energy from below by $-\mathcal M$. Since
$\beta_k\le F_{\mathcal U}(\rho_t)$ we obtain
\begin{equation}\label{audit:finite-competitor}
\begin{split}
 \lambda(\mu_{N,L,k}-\beta_k)\ge{}&
 \lambda(\mu_{N,L,k}-W_k)
 +\frac{\lambda^2s}{\lambda^2+s}
 -\frac{\lambda(\mathcal M+sJ_0)}{\lambda^2+s}\\
 &-\lambda h(\delta)-L(k-1)\lambda\delta^2,
 \qquad\delta=\frac{s}{\lambda^2+s}.
\end{split}
\end{equation}
We discarded the nonnegative term $\lambda s\log k/(\lambda^2+s)$.
The bound retains the actual leakage $\delta$ and involves no
Taylor remainder.

For fixed $k$, \eqref{so:tangent-limits} gives
$\delta=O_{\mathbb P}(\lambda^{-2})$, so
$h(\delta)=O_{\mathbb P}(\log\lambda/\lambda^2)=o_{\mathbb P}(1/\lambda)$.
Combining \eqref{so:outside-gain}--\eqref{so:entropy-cost} with
$F_{\mathcal U}=L\lambda-J-LS$ gives
\begin{equation}\label{so:score-improvement}
 F_{\mathcal U}(\rho_t)
 \le F_{\mathcal U}(\rho_0)-\frac{s}{\lambda}
       +o_{\mathbb P}(1/\lambda).
\end{equation}
The exact Haar mean of $F_{\mathcal U}(\rho_0)$ is
$(L-1)(\mathsf H_N-\mathsf H_k)$. The concentration estimate
\eqref{in:projection-tail} implies
\[
 F_{\mathcal U}(\rho_0)
 =(L-1)(\mathsf H_N-\mathsf H_k)+o_{\mathbb P}(1/\lambda).
\]
Since $\beta_k\le F_{\mathcal U}(\rho_t)$, this proves
\eqref{so:rank-obstruction}. For $k=1$, the perturbed state remains
pure and $D(\rho_t\Vert I/N)=\lambda$. Substituting it in the
definition of $\varepsilon_N^*$ gives
$\lambda\varepsilon_N^*\ge (L-1)\lambda-F_{\mathcal U}(\rho_t)$.
Using $\lambda d_N\to0$ proves \eqref{so:coefficient-obstruction}.

\paragraph{How the bounds combine.}
The construction supplies one side of the fixed-rank comparison.
Theorem~\ref{rt:main} proves the matching bound and identifies
$a_{L,k}$ as the sharp fixed-rank second-order constant. For the
unrestricted coefficient, Theorem~\ref{ma:theorem} gives a stronger
two-basis obstruction. Appendix~\ref{opt:section} proves its matching unrestricted upper bound.

\clearpage
\section{How close is the mean tangent length to its limit?}
\label{et:section}

The construction in Appendix~\ref{so:section} started from one
prescribed coordinate projection. In the converse argument, the
maximizer itself determines which projection to use. We therefore
need a bound valid simultaneously at all $L\binom Nk$ choices.
We begin by locating the mean at one projection. The sign of its
bias will be useful when we take the union bound.

Let $1\le k<N$, let $P=EE^*$ be a prescribed coordinate rank-$k$
projection, where $E^*E=I_k$, and put $Q=I-P$ and $A_0=E/\sqrt k$.
For $m=L-1$ independent outside Haar bases define
\[
 p_{ji}=\frac{\|E^*u_{ji}\|^2}{k},\qquad
 H_j=U_j\operatorname{diag}(\log(Np_{ji}))U_j^*,\qquad
 Z=\sum_{j=1}^{m}QH_jA_0.
\]
In this appendix $F=\|Z\|_{\mathrm{HS}}$ denotes the tangent
length. Write $v_k=\psi_1(k+1)$ and
$a_{L,k}=m v_k$. All probability and expectation assertions in this
section may be conditioned on the basis containing $P$.

\subsection{An exact second-moment identity}

For one outside basis set $C=E^*HE$ and
\[
 c_{N,k}=\log(N/k)+\psi(k+1)-\psi(N+1),\qquad
 V_{N,k}=\frac1k\mathbb E\|C-c_{N,k}I_k\|_{\mathrm{HS}}^2.
\]
Then
\begin{equation}\label{et:exact-second-moment}
 \boxed{\quad
 \mathbb EF^2
 =m\bigl[v_k-\psi_1(N+1)-V_{N,k}\bigr].
 \quad}
\end{equation}
In particular, for every finite $N>k$,
\begin{equation}\label{et:mean-one-sided}
 \mathbb EF\le\sqrt{a_{L,k}}.
\end{equation}
Thus a uniform upper tangent bound requires no mean-bias allowance.

For a single Haar column, $X=\|E^*u_i\|^2$ has the
$\operatorname{Beta}(k,N-k)$ law. The trace weights this law
by $NX/k$, giving a $\operatorname{Beta}(k+1,N-k)$ variable.
In particular, the first two derivatives at $z=0$ of
\[
 \mathbb E[(NX/k)^{1+z}]
 = (N/k)^z\frac{\Gamma(k+1+z)\Gamma(N+1)}
                   {\Gamma(k+1)\Gamma(N+1+z)}
\]
give the first two normalized trace moments of the logarithm.
The first is $c_{N,k}$ and the second is
\[
 \frac1k\mathbb E\operatorname{tr}(E^*H^2E)
 =c_{N,k}^2+\psi_1(k+1)-\psi_1(N+1).
\]
Invariance under unitaries on $\operatorname{ran}P$ gives
$\mathbb EC=c_{N,k}I_k$. Since
\[
 \|QHA_0\|_{\mathrm{HS}}^2
 =\frac1k\operatorname{tr}(E^*H^2E-C^2),
\]
subtracting $\mathbb E\operatorname{tr}(C^2)/k=c_{N,k}^2+V_{N,k}$
proves the identity for one basis. The matrices $QH_jA_0$ are
independent and centered by invariance under all left unitaries
on $\operatorname{ran}Q$. Thus the cross inner products have mean
zero, which proves \eqref{et:exact-second-moment}.

At rank one we can calculate the entire variance explicitly,
\begin{equation}\label{et:rank-one-variance}
 V_{N,1}=\frac{2\psi_1(2)}{N+1}-\psi_1(N+1),
 \qquad
 \boxed{\quad
 \mathbb EF^2=m\psi_1(2)\frac{N-1}{N+1}.
 \quad}
\end{equation}
Indeed, $C=\log N+\sum_i p_i\log p_i$ for a
Dirichlet$(1,\ldots,1)$ row. To compute its variance, start from
\[
 \mathbb E p_1^s=\frac{\Gamma(N)\Gamma(1+s)}{\Gamma(N+s)},
 \qquad
 \mathbb E p_1^s p_2^t
 =\frac{\Gamma(N)\Gamma(1+s)\Gamma(1+t)}{\Gamma(N+s+t)}
\]
The second derivative of the first formula at $s=2$ accounts
for each of the $N$ diagonal terms in the second moment of
$\sum_i p_i\log p_i$. The mixed derivative of the second at
$(s,t)=(1,1)$ accounts for each of the $N(N-1)$ off-diagonal
terms. Subtracting $(\psi(2)-\psi(N+1))^2$ and using
$\psi_1(x+1)=\psi_1(x)-x^{-2}$ gives
$\operatorname{Var}(\sum_i p_i\log p_i)
=2\psi_1(2)/(N+1)-\psi_1(N+1)$.

\subsection{Explicit two-sided control of the mean}

The second-moment identity separates the two errors we have to
bound,
\[
 a_{L,k}-(\mathbb EF)^2
 =m\psi_1(N+1)+m V_{N,k}+\operatorname{Var}F.
\]
We will control $V_{N,k}$ by $U_{N,k,b}$ and
$\operatorname{Var}F$ by $W_{N,L,k,b}$. Both estimates use a
lower cutoff $-b$ on the logarithm. Choose $b\ge\lambda=\log N$
and put
\begin{align}
 K_b&=2(b+1),&
 d_b&=\frac{2m}{e}e^{-b/2},\label{et:floor-constants}\\
 U_{N,k,b}
 &=k\left(\frac{\sqrt{24}K_b}{\sqrt N}
                   +\frac{e^{-b}}e\right)^2,&
 W_{N,L,k,b}
 &=\left(\sqrt{\frac{24m}{kN}}K_b+d_b\right)^2.
 \label{et:variance-constants}
\end{align}
Define
\begin{equation}\label{et:R-constant}
 R_{N,L,k,b}
 =m[\psi_1(N+1)+U_{N,k,b}]+W_{N,L,k,b}.
\end{equation}
For $k=1$, the sharper choice
\begin{equation}\label{et:R-rank-one}
 R_{N,L,1,b}
 =\frac{2a_{L,1}}{N+1}+W_{N,L,1,b}
\end{equation}
is valid. With either corresponding choice of $R$, put
\[
 B_{N,L,k,b}
 =\min\{\sqrt{a_{L,k}},\ R_{N,L,k,b}/\sqrt{a_{L,k}}\}.
\]
Then
\begin{equation}\label{et:explicit-mean-bias}
 \boxed{\quad
 0\le\sqrt{a_{L,k}}-\mathbb EF
 \le B_{N,L,k,b}.
 \quad}
\end{equation}
A slightly sharper displayed bound is
$\sqrt{a_{L,k}}-\mathbb EF
\le\sqrt{a_{L,k}}-\sqrt{(a_{L,k}-R_{N,L,k,b})_+}$.

\paragraph{Variance of the compression.}
Truncate the logarithms from below at $-b$ and set
\[
 H_b=U\operatorname{diag}(\max\{\log(Np_i),-b\})U^*,
 \qquad C_b=E^*H_bE.
\]
For row vectors $x$ of norm at most one, the map
\[
 G_b(x)=x\max\{\log(N\|x\|^2/k),-b\}
\]
is $(b+2)$-Lipschitz. Its multiplier has absolute value at most
$b$ because $b\ge\log N$. In the region above the cutoff the
radial derivative is that multiplier plus two, and below the
cutoff the map is linear. Applying the map row by row gives
\[
 C_b=E^*U G_b(U^*E)
 \quad\text{is }K_b\text{-Lipschitz as a Hermitian-matrix-valued map}.
\]
Indeed, when changing $U$ to $V$, first change the outer
unitary. This costs at most $b\|U-V\|_{\rm HS}$ since
$\|G_b(U^*E)\|_{\rm op}\le b$ by diagonal multiplication.
Changing the rows costs at most $(b+2)\|U-V\|_{\rm HS}$.
The two constants add to $K_b$.

The Haar tail bound \cite[Theorem 19 and Appendix C]{ALPZ}
\[
 \mathbb P\{|f-\mathbb Ef|>x\}
 \le2\exp[-Nx^2/(12\operatorname{Lip}(f)^2)]
\]
implies $\operatorname{Var}f\le24\operatorname{Lip}(f)^2/N$
by integrating the tail against $2x\,dx$.
Apply this to each of the $k^2$ real coordinates of $C_b$ in an
orthonormal basis of Hermitian matrices. This gives
\[
 \mathbb E\|C_b-\mathbb EC_b\|_{\mathrm{HS}}^2
 \le\frac{24k^2K_b^2}{N}.
\]
The flooring error $C_b-C$ is positive semidefinite and obeys
\[
 \|C_b-C\|_{\mathrm{HS}}
 \le\operatorname{tr}(C_b-C)
 =k\sum_i p_i[-b-\log(Np_i)]_+
 \le\frac{k e^{-b}}e.
\]
The last inequality uses $\sup_{y\ge0}ye^{-y}=1/e$.
Centering is an $L^2$ contraction, so the triangle inequality in
centered $L^2$ gives
\begin{equation}\label{et:compressed-variance}
 V_{N,k}\le U_{N,k,b}.
\end{equation}

\paragraph{Variance of the tangent length.}
Let $F_b=\|\sum_j QH_{j,b}A_0\|_{\mathrm{HS}}$.
The factor $1/\sqrt k$ in $A_0$ reduces the preceding Lipschitz
constant, while Cauchy--Schwarz over the $m$ bases contributes
$\sqrt m$. Thus
\begin{equation}\label{et:tangent-Lipschitz}
 \operatorname{Lip}(F_b)
 \le K_b\sqrt{m/k}
\end{equation}
in the product Hilbert--Schmidt metric. For the error below
the cutoff, put $y=-b-\log(Np_i)$ when this is positive. Then
$p_i=e^{-b-y}/N$. Using $\sup_{y\ge0}y^2 e^{-y}=4/e^2$ gives
\[
 \sum_i p_i[-b-\log(Np_i)]_+^2\le\frac{4e^{-b}}{e^2},
 \qquad |F-F_b|\le d_b.
\]
Hence another centered-$L^2$ triangle inequality yields
\begin{equation}\label{et:norm-variance}
 \operatorname{Var}F\le W_{N,L,k,b}.
\end{equation}
\paragraph{From variances to the mean.}
Combining \eqref{et:exact-second-moment},
\eqref{et:compressed-variance} and \eqref{et:norm-variance},
\[
 0\le a_{L,k}-(\mathbb EF)^2\le R_{N,L,k,b}.
\]
Division by $\sqrt{a_{L,k}}+\mathbb EF$ proves
\eqref{et:explicit-mean-bias}, including the trivial cap
$\sqrt{a_{L,k}}$. At rank one use \eqref{et:rank-one-variance}
instead of \eqref{et:compressed-variance}.

In particular, taking $b=2\lambda$ makes every term explicit with
\[
 K_b=4\lambda+2,\qquad d_b=\frac{2m}{eN}.
\]
For fixed $L,k$,
\begin{equation}\label{et:mean-rate}
 \sqrt{a_{L,k}}-\mathbb EF
 =O_{L,k}((\log N)^2/N).
\end{equation}
For a bound involving only elementary functions of $N$, one may
use $\psi_1(N+1)\le1/N$ in \eqref{et:R-constant}.

\subsection{A uniform event over the actual coordinate projections}

We can now allow the choice of support to depend on the sampled
bases. For a total failure probability $0<\eta<1$, allocate
$\eta/(L\binom Nk)$ to each support and set
\begin{equation}\label{et:uniform-radius}
 t_{N,L,k,b}(\eta)
 =K_b\sqrt{\frac{12m}{kN}
       \log\frac{2L\binom Nk}{\eta}}+2d_b.
\end{equation}
For the $L\binom Nk$ coordinate rank-$k$ projections in the sampled
bases, simultaneously, with probability at least $1-\eta$,
\begin{equation}\label{et:uniform-event}
 \boxed{\quad
 \sqrt{a_{L,k}}-B_{N,L,k,b}-t_{N,L,k,b}(\eta)
 \le\|Z_S\|_{\mathrm{HS}}
 \le\sqrt{a_{L,k}}+t_{N,L,k,b}(\eta).
 \quad}
\end{equation}
The lower endpoint may of course be replaced by its positive part.

For a fixed support, $|F-F_b|\le d_b$ also implies
$|\mathbb EF-\mathbb EF_b|\le d_b$. This accounts for both
copies of $d_b$ in the radius. Concentration of $F_b$ gives
\[
 \mathbb P\{|F-\mathbb EF|>x+2d_b\}
 \le2\exp\left[-\frac{Nkx^2}{12mK_b^2}\right].
\]
The mean is the same for every coordinate projection by Haar
invariance. Condition on its containing basis and union-bound the
displayed estimate over all supports and all containing bases.
Equation~\eqref{et:mean-one-sided} gives the stated upper endpoint,
while \eqref{et:explicit-mean-bias} gives the lower endpoint.
Independence between different coordinate supports is unnecessary.

\clearpage
\section{An explicit error bound for the rank profile}
\label{eru:section}

The goal is a lower bound for $\beta_k$ at a specified dimension.
Since $\mu_{N,L,k}-\beta_k=Q_k^*-q_k+(L-1)d_N$, we need an
\emph{upper} bound on the maximizing score. The main step will
be to bound the gain from moving a distance $\sqrt\delta$ out
of a selected span by
\[
 2C\sqrt\delta-g_*\delta\le C^2/g_*.
\]
Think of $C$ as the length of the tangent and of $g_*$ as the
entropy cost per unit of escaped mass. The expected scales
$C\approx\sqrt{a_{L,k}}$ and $g_*\approx\log N$ explain the
correction we seek.

We first specify how to compute these two quantities from the
geometric estimates and the uniform tangent bound. We then
sharpen the comparison by keeping two negative terms until the
last optimization. All logarithms are natural. Put
\[
 \lambda=\log N,\quad q_j=(L-1)\psi(j+1),\quad
 a_{L,k}=(L-1)\psi_1(k+1),\quad
 d_N=\mathsf H_N-\lambda-\gamma.
\]

\subsection{The geometric event and the preliminary recursion}

\paragraph{Inputs.}
Fix integers $L\ge2$, $1\le k<N$, $K\ge2$ and $k\le M\le N$
with $LK\le M$. We select outcomes with probability above $1/K$
in each basis, so $M$ bounds the total number of selected vectors.
Assume the following estimates hold simultaneously.

The coarse logarithmic bound has constant $B=8L$.
Every selection $I$ of at most $M$ basis columns has polar factors
$V_I,W_I$ satisfying $\|V_I-W_I\|_{\mathrm{op}}\le\alpha$.
The absolute mixed-frame expansion has error $\mathfrak e$ for
purifications with at most $k$ columns. Outside the selected rows,
their logarithmic second and fourth moments are at most $m_2,m_4$,
respectively, in each basis. The basis columns are in general position.
Finally, suppose that
\begin{equation}\label{eru:tangent-input}
 \max_S\|(I-P_S)H_{\mathrm{out}}(P_S/k)A_S\|_{\mathrm{HS}}
 \le\sqrt{a_{L,k}}+t,
 \qquad t\ge0,
\end{equation}
where $S$ ranges over all $L\binom Nk$ coordinate rank-$k$
projections, and $A_SA_S^*=P_S/k$. For a failure budget $\eta$
one may take $t$ from \eqref{et:uniform-radius} with tangent
cutoff $2\lambda$. The cutoffs used below for the maximizer are
chosen independently of this one.

\paragraph{Recursion through ranks $1,\ldots,k$.}
At each rank $j$ the recursion returns a lower bound $r_j$ on the
smallest nonzero eigenvalue, an upper bound $d_j$ on escaped mass,
and a score error $E_j$. Only $E_j$ enters the next rank. Write
\[
 C_m=2m_2+24/e^2+4.
\]
Start at $r_1=1$. At every later rank the increment
$q_j-q_{j-1}=(L-1)/j$ must dominate the two errors in the score
comparison. Require
\begin{equation}\label{eru:rank-gap}
 \Delta_j=\frac{L-1}{j}-\mathfrak e-E_{j-1}>0,
 \qquad r_j=(\Delta_j/(2L))^2.
\end{equation}
At rank $j$ define
\begin{align}
 G_j&=\log K-B-L\log(1/r_j),&
 b_j&=G_j/(4L)-1,\notag\\
 \epsilon_j&=2Le^{-b_j/2},&
 d_j&=\left[\frac{2(L\sqrt{C_m}+\epsilon_j)}{G_j}\right]^2,
 \label{eru:capture-recursion}
\end{align}
and require $G_j\ge4L$ and $d_j\le1/4$. Set
$\theta_j=\arcsin\sqrt{d_j}$ and
\begin{align}
 E_j={}&\mathfrak e+
 (B+2L+L\log j-q_j)(1-\cos(\sqrt2\theta_j))\notag\\
 &+\sqrt2L\sqrt{m_2}\sin(\sqrt2\theta_j)
 +L[h(d_j)+d_j\log j].
 \label{eru:preliminary-error}
\end{align}
Proposition~\ref{app:stationary}, with its displayed estimates, gives
$Q_j^*\le q_j+E_j$, full rank with smallest nonzero eigenvalue at
least $r_j$, and selected-complement mass at most $d_j$ for every
rank-$j$ maximizer. The same geometric event is used throughout the
recursion. In what follows write $d=d_k$.

\subsection{Explicit sharp-comparison constants}

\paragraph{First comparison.}
We can now work entirely at rank $k$. The choice of $b_j$ above
was used to prove capture. To compare the captured state with a
coordinate projection we may choose a new cutoff $b$. Require
\begin{equation}\label{eru:floor-choice}
 b\ge\max\{1,\lambda-\log K\},
 \qquad c_b=\log(1+e^{-b}),
 \qquad T=\lambda-\log K+B.
\end{equation}
The error $H$ covers the entropy of splitting off the escaped
mass and the normalization of the truncated logarithms.
The larger error $V$ also includes the cross term and the
contribution from the complement. Set
\begin{align}
 H&=L[h(d)+d\log k+c_b],\label{eru:H}\\
 V&=2L\sqrt d\sqrt{C_m+2(b+1)^2d}+dT+H.
 \label{eru:V}
\end{align}
The frame estimate enters twice, once on either side of the
comparison. The resulting bounds on the local score deficit and
the relative-entropy deficit are, respectively,
\begin{equation}\label{eru:deficit-bounds}
 A=2\mathfrak e+V,\qquad
 D_*=\frac{A}{1-d}.
\end{equation}
To apply Theorem~\ref{srs:stability} require
\begin{equation}\label{eru:stability-gate}
 A\le\frac1{16k}.
\end{equation}
The purification-distance allowance is
\[
 \xi=\sqrt{6A}+\alpha.
\]
\paragraph{Second comparison.}
We need to transfer the tangent estimate from a coordinate
projection to the projected state, then replace its logarithms
by those of the original state with cutoff $-b$. The errors in
these two steps are
\begin{align}
 \kappa_{\rm cont}
 &=2L\xi+2L\sqrt{2\sqrt{m_4}\,\xi},
 \label{eru:continuity-error}\\
 \kappa_{\rm rep}
 &=2\sqrt{L(b+1)D_*}+\frac{\sqrt{10}L\sqrt{m_4}}b.
 \label{eru:replacement-error}
\end{align}
Here and below the zero-distance value in
\eqref{eru:continuity-error} is interpreted continuously. Set
\begin{align}
 \kappa&=\kappa_{\rm cont}+\kappa_{\rm rep},\qquad
 C=\sqrt{a_{L,k}}+t+\kappa,\notag\\
 g_*&=\log K-B+q_k-L\log k-\mathfrak e-V.
 \label{eru:sharp-constants}
\end{align}
We require $g_*>0$ so that the quadratic term bounds the gain.

\begin{theorem}[Effective second-order upper radius]
\label{eru:theorem}
Suppose the common event and all the inequalities in the
recursion and the two comparisons hold. Then
\begin{equation}\label{eru:sharp-q-upper}
 Q_k^*\le q_k+\mathfrak e+H+\frac{C^2}{g_*}.
\end{equation}
Consequently, for
\begin{align}
 R_+={}&
 \left(\frac\lambda{g_*}-1\right)a_{L,k}
 +\frac\lambda{g_*}
       \left[2\sqrt{a_{L,k}}(t+\kappa)+(t+\kappa)^2\right]
 \notag\\
 &+\lambda[\mathfrak e+H+(L-1)d_N],
 \label{eru:radius}
\end{align}
one has
\begin{equation}\label{eru:scaled-bound}
 \boxed{\quad
 \lambda[\mu_{N,L,k}-\beta_k(\mathcal U)]
 \le a_{L,k}+R_+.
 \quad}
\end{equation}
All terms in \eqref{eru:radius} are nonnegative. A finite-dimensional
lower threshold is therefore
\begin{equation}\label{eru:threshold}
 \boxed{\quad
 \beta_k(\mathcal U)
 \ge\mu_{N,L,k}-\frac{a_{L,k}+R_+}{\log N}.
 \quad}
\end{equation}
One may take the larger of this bound and the recursive threshold
$(L-1)\lambda-q_k-E_k$ from \eqref{eru:preliminary-error}.
\end{theorem}

\begin{proof}
\textbf{Step 1. Separate the selected span.}
Write $\rho=YY^*$ for a maximizer of $\mathcal Q$ at rank $k$,
reserving $A$ for the scalar in \eqref{eru:deficit-bounds}.
Select $I_\ell=\{i:p_{\ell i}^\rho>1/K\}$ and write $P_I$ for
the projection onto the span of the selected vectors. The
recursion gives
\[
 Y=\sqrt{1-\delta}\,\Phi+\sqrt\delta\,\Xi,
 \qquad 0\le\delta\le d,\qquad
 P_I\Phi=\Phi,\quad P_I\Xi=0,
\]
with normalized purifications and $\Phi^*\Xi=0$. If $\delta=0$
we simply omit the term involving $\Xi$. Write $Q_I=I-P_I$ and
\[
 h_{\ell i}=\max\{\log(Np_{\ell i}^\rho),-b\}-c_b,\quad
 H_b=\sum_\ell U_\ell h_\ell U_\ell^*,\quad
 D=\sum_\ell D(p_\ell^\Phi\Vert e^{h_\ell}/N).
\]
The order of the arguments matters. Evaluating $H_b$ on the
projected state gives exactly $J(\Phi\Phi^*)-D$.
Equation~\eqref{rt:retained-deficit} therefore reads
\begin{align}
 Q_k^*\le{}&\mathcal Q(\Phi\Phi^*)-(1-\delta)D
 +2\sqrt{\delta(1-\delta)}\|Q_IH_b\Phi\|_{\rm HS}
 \notag\\
 &-\delta[J(\Phi\Phi^*)-T]
 +L[h(\delta)+\delta\log k+c_b].
 \label{eru:retained}
\end{align}
\paragraph{Step 2. Locate the projected state.}
For now a coarse bound on the cross term suffices. Apply
\eqref{app:coarse-coupling} to $P_IY=\sqrt{1-\delta}\,\Phi$ to get
\[
 \|Q_IH_b\Phi\|_{\rm HS}
 \le\frac L{\sqrt{1-\delta}}
       \sqrt{C_m+2(b+1)^2\delta}.
\]
Its denominator cancels with the corresponding factor in the cross
term of \eqref{eru:retained}. Since $J(\Phi\Phi^*)\ge0$ and
$h(\delta)+\delta\log k$ increases for $\delta\le1/4$, this proves
\[
 Q_k^*\le\mathcal Q(\Phi\Phi^*)-(1-\delta)D+V.
\]
Using $Q_k^*\ge q_k-\mathfrak e$ and the local frame upper bound
$\mathcal Q(\Phi\Phi^*)\le q_k+\mathfrak e$, we obtain
\begin{equation}\label{eru:both-deficits}
 D\le D_*,\qquad
 \mathcal Q(\Phi\Phi^*)\ge q_k-\mathfrak e-V.
\end{equation}
The first estimate will control the logarithms. The second
locates the projected state. Indeed, let $C_0$ be its coefficient
density matrix in the orthonormalized selected frame. The frame
estimate $|\mathcal Q(\Phi\Phi^*)-T(C_0)|\le\mathfrak e$ implies
\[
 0\le q_k-T(C_0)\le2\mathfrak e+V=A.
\]
By Theorem~\ref{srs:stability} and \eqref{eru:stability-gate},
there is a set $S$ of $k$ selected coordinates in one block.
The normalized projection onto them has an aligned purification
in the orthonormalized frame within $\sqrt{6A}$ of $\Phi$.
Replacing the orthonormalized columns by the actual columns costs at
most $\alpha$, so an actual coordinate purification $A_S$ satisfies
$\|\Phi-A_S\|_{\rm HS}\le\xi$.

\paragraph{Step 3. Transfer the tangent estimate.}
In Lemma~\ref{rt:gradient-continuity} we minimize
$LR\xi+2L\sqrt{m_4}/R$ by taking
$R=\sqrt{2\sqrt{m_4}/\xi}$ when $\xi>0$. This gives
\[
 \|\mathcal G_I(\Phi)-\mathcal G_I(A_S)\|_{\rm HS}
 \le\kappa_{\rm cont}.
\]
Since $S\subset I$, $Q_I=Q_I(I-P_S)$. Projecting away all
selected columns can only shorten the tangent at $A_S$. Hence
\eqref{eru:tangent-input} bounds
$\|\mathcal G_I(A_S)\|_{\rm HS}$ by $\sqrt{a_{L,k}}+t$.
On unselected coordinates $p_{\ell i}^\rho\le1/K$, so
\eqref{eru:floor-choice} gives $-b-1\le h_{\ell i}\le b$.
Lemma~\ref{rt:KL-replacement} with $D\le D_*$ supplies the
remaining error $\kappa_{\rm rep}$. Adding the bounds yields
\[
 \|Q_IH_b\Phi\|_{\rm HS}\le C.
\]
Also, by \eqref{eru:both-deficits} and $S(\Phi\Phi^*)\le\log k$,
\[
 J(\Phi\Phi^*)-T
 \ge\lambda+q_k-\mathfrak e-V-L\log k-T=g_*.
\]
\paragraph{Step 4. Optimize in the leaked mass.}
Insert these inequalities in \eqref{eru:retained}. We have now
used $D$ and can discard $-(1-\delta)D$. Apply the local frame
upper bound and complete the square in $\sqrt\delta$ to obtain
\[
 Q_k^*\le q_k+\mathfrak e+H+2C\sqrt\delta-g_*\delta
 \le q_k+\mathfrak e+H+C^2/g_*.
\]
The identity
$\mu_{N,L,k}-\beta_k=Q_k^*-q_k+(L-1)d_N$ proves
\eqref{eru:scaled-bound}.
Finally, $q_k-L\log k\le(L-1)(1-\gamma)<B$ and $K\le N$ imply
$g_*<\lambda$. Thus every term of \eqref{eru:radius} is nonnegative.
\end{proof}

\paragraph{An optional sharper finite maximization.}
The term $C^2/g_*$ in \eqref{eru:sharp-q-upper} may be replaced by
\[
 2Cx_*-g_*x_*^2,\qquad
 x_* =\min\{\sqrt d,C/g_*\}.
\]
This retains the already established upper bound on the captured
complement mass and can improve the numerical threshold.

\subsection{A stronger radius by retaining both deficits}

The estimate $C^2/g_*$ charges the largest possible error in each
tangent comparison. But each error grows with a deficit that also
lowers the score. Keeping both signs allows us to optimize in the
deficits first, on exactly the same event. Define
\begin{align}
 c_0&=2L\alpha+2L\sqrt2\,m_4^{1/4}\sqrt\alpha,&
 c_2&=2L\sqrt6,&
 c_4&=2L\sqrt2\,m_4^{1/4}6^{1/4},\notag\\
 K_0&=\tfrac32c_4^{4/3},&
 \kappa_0&=c_0+\frac{\sqrt{10}L\sqrt{m_4}}b,
 \label{eru:retained-constants}
\end{align}
and put
\begin{equation}\label{eru:retained-gap}
 \widetilde g=g_*-4L(b+1)-2c_2^2,
 \qquad \widetilde C=\sqrt{a_{L,k}}+t+\kappa_0.
\end{equation}
The stronger estimate requires $\widetilde g>0$.

\begin{proposition}[Both-deficit radius]\label{eru:both-deficit-theorem}
Under the hypotheses of Theorem~\ref{eru:theorem}, if
$\widetilde g>0$, then
\begin{equation}\label{eru:both-deficit-q}
 Q_k^*\le q_k+\mathfrak e+H+
        \frac{\widetilde C^2}{\widetilde g}+K_0d^{2/3}.
\end{equation}
Thus $\lambda[\mu_{N,L,k}-\beta_k]\le a_{L,k}+\widetilde R_+$,
where
\begin{align}
 \widetilde R_+={}&
 \left(\frac\lambda{\widetilde g}-1\right)a_{L,k}
 +\frac\lambda{\widetilde g}
       \left[2\sqrt{a_{L,k}}(t+\kappa_0)+(t+\kappa_0)^2\right]
 \notag\\
 &+\lambda[\mathfrak e+H+K_0d^{2/3}+(L-1)d_N].
 \label{eru:both-deficit-radius}
\end{align}
This supplies the finite lower threshold
$\beta_k\ge\mu_{N,L,k}-(a_{L,k}+\widetilde R_+)/\lambda$.
\end{proposition}
\begin{proof}
Write $x=q_k-T(C_\Phi)$ for the local finite-block deficit of the
coefficient density matrix of $\Phi$. The frame proof above gives
$0\le x\le A$, but we now retain
\[
 \mathcal Q(\Phi\Phi^*)\le q_k-x+\mathfrak e.
\]
Stability gives a purification distance at most $\sqrt{6x}+\alpha$.
The optimized fourth-moment continuity bound is therefore at most
\[
 c_0+c_2\sqrt x+c_4x^{1/4},
\]
by $\sqrt{u+v}\le\sqrt u+\sqrt v$.

First optimize in the relative-entropy deficit. In
\eqref{rt:replacement-bound} leave $D$ as a variable. Its
contribution to \eqref{eru:retained} is bounded by completing
the square in $\sqrt{(1-\delta)D}$,
\[
 -(1-\delta)D+
 4\sqrt{L(b+1)\delta(1-\delta)D}
 \le4L(b+1)\delta.
\]
Keeping the factor $\sqrt{1-\delta}$ here avoids a loss of
$1/(1-d)$. In the remaining terms use $\sqrt{1-\delta}\le1$.

Next optimize in $x$. Assign half of $-x$ to each of the two
continuity errors. Maximizing separately in $\sqrt x$ and in
$x^{1/4}$ gives
\begin{align*}
 2c_2\sqrt{\delta x}-x/2&\le2c_2^2\delta,\\
 2c_4\sqrt\delta\,x^{1/4}-x/2
 &\le\tfrac32c_4^{4/3}\delta^{2/3}.
\end{align*}
The first maximum occurs at $\sqrt{x}=2c_2\sqrt{\delta}$,
the second at $x^{1/4}=(c_4\sqrt\delta)^{1/3}$.
This accounts for both the reduction of $g_*$ and the power
$\delta^{2/3}$. Consequently,
\[
 Q_k^*\le q_k+\mathfrak e+H+
 2\widetilde C\sqrt\delta-\widetilde g\delta+K_0\delta^{2/3}.
\]
Bound the last term by $K_0d^{2/3}$ and maximize the preceding two
terms. This proves \eqref{eru:both-deficit-q}. Expanding
$\lambda\widetilde C^2/\widetilde g-a_{L,k}$ gives the stated radius.
\end{proof}

For a sharper numerical evaluation, the expression
$\widetilde C^2/\widetilde g+K_0d^{2/3}$ may instead be replaced by
\[
 \max_{0\le\delta\le d}
 \{2\widetilde C\sqrt\delta-\widetilde g\delta
                          +K_0\delta^{2/3}\}.
\]
It is a scalar maximization. With $z=\delta^{1/6}$, its positive
critical point is the unique positive root of
$\widetilde g z^3-(2K_0/3)z-\widetilde C=0$, capped at $d^{1/6}$.

\subsection{A finite scalar comparison that respects the rank scale}\label{gr:finite-scalar}

The preceding bound replaces $h(\delta)+\delta\log k$ by its
value at $d$. When $k$ grows, that value can be comparable to the
entire correction we want to measure. We can retain the dependence
on $\delta$ in the last optimization.

Assume the hypotheses of Theorem~\ref{eru:theorem}, including
$A\le1/(16k)$ from Theorem~\ref{srs:stability}. Keep its
parameters $\mathfrak e,d,A,g_*,b,c_b,\alpha,m_4,t$ and the
constants $c_0,c_2,c_4,K_0,\kappa_0,\widetilde C,\widetilde g$
of \eqref{eru:retained-constants}--\eqref{eru:retained-gap}.
The same two deficit estimates, now keeping the actual entropy
of mixing in \eqref{eru:retained}, give
\begin{equation}\label{gr:exact-scalar}
 \begin{aligned}
 Q_k^*\le{}&q_k+\mathfrak e+Lc_b\\
 &+\max_{0\le\delta\le d}\big\{
  2\widetilde C\sqrt\delta-\widetilde g\delta
   +K_0\delta^{2/3}
   +Lh(\delta)+L\delta\log k\big\}.
 \end{aligned}
\end{equation}
This maximum uses a single value of $\delta$ in every term.

\guide{How to evaluate the finite bound.}
For a numerical lower bound on $\beta_k$, one can use
\eqref{gr:exact-scalar} directly whenever its finite hypotheses
hold. The objective is strictly concave for $0<\delta<1$.
Its derivative is
\[
 \frac{\widetilde C}{\sqrt\delta}-\widetilde g
 +\frac{2K_0}{3\delta^{1/3}}
 +L\log\frac{1-\delta}{\delta}+L\log k.
\]
This derivative decreases from $+\infty$. If $d=0$ the only
choice is zero. For $d>0$ take $d$ if the derivative there is
nonnegative. Otherwise bisect $(0,d)$ to bracket its unique zero.
For a rigorous upper bound on the maximum one can use the tangent
line at any interior point of the bracket, taking the larger of
its two endpoint values. Substitution in \eqref{gr:exact-scalar}
then gives a lower bound on $\beta_k$ that keeps both the entropy
and fourth-moment terms at the same leakage.

For asymptotic estimates it is convenient to have a closed
formula. For $s>0$ the maximum of $h(\delta)-s\delta$ occurs at
$\delta=(1+e^s)^{-1}$, so
\[
 h(\delta)\le s\delta+\log(1+e^{-s}).
\]
Define
\[
 g^\sharp=\widetilde g-L(s+\log k).
\]
If \(g^\sharp>0\), then for every \(0<\vartheta<1\),
\begin{equation}\label{gr:scalar-young}
 \begin{split}
 Q_k^*\le q_k+\mathfrak e+Lc_b
 &+L\log(1+e^{-s})\\
 &+\frac{\widetilde C^2}{(1-\vartheta)g^\sharp}
  +\frac{4K_0^3}{27\vartheta^2(g^\sharp)^2}.
 \end{split}
\end{equation}
Indeed, assign fractions $1-\vartheta$ and $\vartheta$ of
$-g^\sharp\delta$ to the square-root and two-thirds-power terms,
respectively. Maximizing each separately gives
\[
 \sup_{\delta\ge0}
 \{2\widetilde C\sqrt\delta-(1-\vartheta)g^\sharp\delta\}
 =\frac{\widetilde C^2}{(1-\vartheta)g^\sharp},
\]
\[
 \sup_{\delta\ge0}
 \{K_0\delta^{2/3}-\vartheta g^\sharp\delta\}
 =\frac{4K_0^3}{27\vartheta^2(g^\sharp)^2}.
\]
All hypotheses and constants in \eqref{gr:exact-scalar} and
\eqref{gr:scalar-young} are finite dimensional. In particular these
inequalities can improve an actual finite-dimensional threshold
before taking any limit.

\subsection{Rate and failure probability}

We now give one choice of parameters and the probability that
the required estimates hold. Use the fourth-moment frame
parameters from Appendix~\ref{rt:section},
\[
 M=\lfloor N/\lambda^{24}\rfloor,\quad
 K=\lfloor M/L\rfloor,\quad u=\lambda^{-6},\quad
 b=\max\{1,\lambda-\log K,\lambda^{1/3}\}.
\]
The choices are made only when $K\ge2$ and $M\ge k$.
For completeness, write
\begin{align*}
 P_4&=32L(\log(NL)+8)^4,& \nu&=u/(4P_4),\\
 \alpha&=u+(2N)^{-1}+\sqrt L\nu,&g&=2\alpha+\alpha^2,\\
 K_1&=2\sqrt L(\log(NL)+2),&
 K_2&=4\sqrt L(\log(NL)+2)^2,\\
 K_4&=4\sqrt L(\log(NL)+8)^4.
\end{align*}
Require $0<\nu<1$ and $g\le1/2$. The frame constants are
\begin{align*}
 \mathfrak e&=g\lambda+g\log(eM/g)
 +L\left(5g+2M/N+2d_N+\tfrac32u+K_1\alpha\right),\\
 m_2&=4/e^2+6(1+g)^3+3/N+\tfrac32u+K_2\alpha,\\
 m_4&=[256+96(1+g)^3]/e^4+\tfrac32u+K_4\alpha.
\end{align*}
The logarithm of the number of net points is bounded by
\[
 \mathcal H_4=\log(M+1)+M\log(eLN/M)
                      +2Mk\log(1+8P_4/u).
\]
Combining this count with concentration and the synthesis
estimate gives the two failure bounds
\[
 p_4=\min\{1,(6L+2)\exp(\mathcal H_4-Nu^2/(12P_4^2))\},
 \qquad p_{\rm syn}=e^{-5}(LN)^{-4}.
\]
If \eqref{eru:tangent-input} has failure at most $p_{\rm tan}$,
the total failure for \eqref{eru:threshold} is at most
$p_{\rm syn}+p_4+p_{\rm tan}$, capped at one. No independence
between these events is needed.

For fixed $L,k$, all finite conditions hold for sufficiently large $N$.
The displayed recursion gives $d=O_{L,k}(\lambda^{-2})$,
$V=O_{L,k}(\lambda^{-1})$, $A=O_{L,k}(\lambda^{-1})$ and
$\xi=O_{L,k}(\lambda^{-1/2})$. Consequently
\[
 \kappa_{\rm cont}=O_{L,k}(\lambda^{-1/4}),\qquad
 \kappa_{\rm rep}=O_{L,k}(\lambda^{-1/3}),\qquad
 g_* =\lambda-O_{L,k}(\log\lambda).
\]
In particular, when $t=o(1)$,
\begin{equation}\label{eru:rate}
 R_+=O_{L,k}\bigl(\lambda^{-1/4}+t\bigr).
\end{equation}
For a specified dimension, \eqref{eru:radius} gives the actual
bound whenever its hypotheses hold. The asymptotic estimate
\eqref{eru:rate} explains why it tends to zero.

With the two deficits retained, the floor costs $O_L(b)$ in
the gap and $O_L(1/b)$ in the tangent. Balancing $b/\lambda$
against $1/b$ suggests a different cutoff. For
Proposition~\ref{eru:both-deficit-theorem} recompute $H,V,A,g_*$
with
\[
 b=\max\{1,\lambda-\log K,\sqrt\lambda\}.
\]
The preliminary capture recursion is unchanged. For fixed $L,k$,
$\widetilde g=\lambda-O_{L,k}(\sqrt\lambda+\log\lambda)$,
$\kappa_0=O_L(\lambda^{-1/2})$, and
$\lambda K_0d^{2/3}=O_{L,k}(\lambda^{-1/3})$. Therefore, if $t=o(1)$,
\begin{equation}\label{eru:stronger-rate}
 \boxed{\quad
 \widetilde R_+=O_{L,k}(\lambda^{-1/3}+t).
 \quad}
\end{equation}
The explicit radius is \eqref{eru:both-deficit-radius}. The
probability bound is unchanged. Neither rate is claimed optimal.

\section{Moment convergence and the classical expectation problem}
\label{lp:section}

How close is the expected minimum to the typical minimum?
On the scale of the second correction, even exceptional
configurations of the bases must be controlled. We can do this
with two different comparisons. An unusually small minimum
requires the uniform bound of Appendix~\ref{eru:section}. An
unusually large minimum forces even one prescribed coordinate
projection to have a large score.

Throughout this section, $L\ge2$ and $k\ge1$ are fixed,
$\lambda=\log N$,
\[
 \mu_{N,L,k}=(L-1)(\mathsf H_N-\mathsf H_k),\qquad
 a_{L,k}=(L-1)\psi_1(k+1),\qquad
 Z_N=\lambda(\mu_{N,L,k}-\beta_k).
\]
Theorem~\ref{rt:main} gives $Z_N\to a_{L,k}$ in probability.
We first quantify the upper tail of $Z_N$, which corresponds to
the lower tail of $\beta_k$.

\begin{lemma}[A summably small exceptional event]\label{lp:upper-event}
For fixed $L,k$, there are deterministic numbers
$R_N=O_{L,k}(\lambda^{-1/3})$ and events $\mathcal E_N$ such that,
for sufficiently large $N$,
\[
 \mathbb P(\mathcal E_N^c)=O_{L,k}(N^{-3}),\qquad
 Z_N\le a_{L,k}+R_N\quad\hbox{on }\mathcal E_N.
\]
\end{lemma}
\begin{proof}
In the explicit rank comparison take
\[
 M=\lfloor N/\lambda^{24}\rfloor,\quad
 K=\lfloor M/L\rfloor,\quad u=\lambda^{-6},
\]
and use the retained-deficit radius with comparison floor
$b_{\rm comp}=\max\{1,\lambda-\log K,\sqrt\lambda\}$.
The preceding effective theorem gives
$R_N=O_{L,k}(\lambda^{-1/3}+t_N)$ whenever the uniform
coordinate-tangent error is at most $t_N$.

The cutoff just chosen concerns the maximizing state. For the
coordinate tangents, use \eqref{et:uniform-radius} with
$\eta_N=N^{-3}$ and the larger cutoff $b_{\rm tan}=2\lambda$.
This gives
\[
 t_N=(4\lambda+2)
 \sqrt{\frac{12(L-1)}{kN}
     \log\!\left(2L\binom Nk N^3\right)}
       +\frac{4(L-1)}{eN}
 =O_{L,k}(\lambda^{3/2}/\sqrt N).
\]
Thus the stricter confidence budget does not affect the leading
rank radius. All finite conditions hold for sufficiently
large $N$.

The other failure terms are the synthesis failure $O_L(N^{-4})$
and the mixed-frame failure
$\exp[-c_LN/\lambda^{20}+O_{L,k}(N\log\lambda/\lambda^{24})]$.
Both are eventually smaller than $N^{-3}$, since
$\log\lambda/\lambda^4\to0$ and $N/\lambda^{20}\gg\log N$.
A union bound proves the assertion.
\end{proof}

\begin{theorem}[Fixed-rank expansion in every finite moment]
\label{lp:rank}
For each fixed $L\ge2$, $k\ge1$, and $1\le p<\infty$,
\begin{equation}\label{lp:convergence}
 \boxed{\quad
 \left\|
 (\log N)\bigl[(L-1)(\mathsf H_N-\mathsf H_k)-\beta_k\bigr]
       -(L-1)\psi_1(k+1)
 \right\|_{L^p}\longrightarrow0.
 \quad}
\end{equation}
In particular,
\begin{equation}\label{lp:mean-expansion}
 \mathbb E\beta_k
 =(L-1)(\mathsf H_N-\mathsf H_k)
 -\frac{(L-1)\psi_1(k+1)}{\log N}
 +o_{L,k}(1/\log N).
\end{equation}
\end{theorem}
\begin{proof}
\textbf{Upper tail.}
A coordinate projection divided by $k$ has zero coherence in
one basis and at most $\log(N/k)$ in each other basis. This
bounds $\beta_k$, and averaging gives the same bound on
$\mu_{N,L,k}$. Nonnegativity then gives
\[
 |Z_N|\le(L-1)\lambda^2.
\]
Lemma~\ref{lp:upper-event} therefore gives
\[
 \mathbb E[(Z_N-a_{L,k})_+^p]
 \le R_N^p+
 \bigl((L-1)\lambda^2+a_{L,k}\bigr)^p
       \mathbb P(\mathcal E_N^c)\longrightarrow0.
\]

\paragraph{Lower tail.}
Fix one coordinate rank-$k$ projection $P$ in the first basis
and let
$W_N=F_{\mathcal U}(P/k)$. Then
$\beta_k\le W_N$ and $\mathbb EW_N=\mu_{N,L,k}$.
Equation~\eqref{in:projection-tail} gives
\[
 \mathbb P\{|W_N-\mu_{N,L,k}|>z\}
 \le2\exp\left[
 -\frac{Nkz^2}{48(L-1)(\lambda+3)^2}\right].
\]
Use $\mathbb E|X|^p=p\int_0^\infty z^{p-1}
\mathbb P\{|X|>z\}\,dz$ with $X=W_N-\mu_{N,L,k}$.
A change of variable proportional to $z^2$ yields
\[
 \|W_N-\mu_{N,L,k}\|_{L^p}
 \le
 [2\Gamma(1+p/2)]^{1/p}
 \sqrt{\frac{48(L-1)}k}\,
 \frac{\lambda+3}{\sqrt N}.
\]
Consequently
\[
 Z_N^-\le\lambda(W_N-\mu_{N,L,k})_+,\qquad
 \|Z_N^-\|_{L^p}=O_{L,k,p}(\lambda^2/\sqrt N)\longrightarrow0.
\]
There remains the interval $0\le Z_N\le a_{L,k}$.
More precisely, with $Z_N^+=\max(Z_N,0)$,
\[
 (a_{L,k}-Z_N)_+=(a_{L,k}-Z_N^+)_++Z_N^-.
\]
The first term is bounded by $a_{L,k}$ and tends to zero in
probability, hence also in $L^p$. We have just controlled the
second term. Together with the upper tail this proves
\eqref{lp:convergence}. Taking $p=1$ gives
\eqref{lp:mean-expansion}.
\end{proof}

\begin{corollary}[The classical minimum, including its expectation]
\label{lp:classical}
Let
\[
 M_{N,L}=
 \min_{\|\psi\|=1}
 \sum_{\ell=1}^{L}
 H\!\left((|\langle u_{\ell i},\psi\rangle|^2)_{i=1}^{N}\right).
\]
Then $M_{N,L}=\beta_1$. For every fixed $L\ge2$ and
$1\le p<\infty$,
\begin{equation}\label{lp:classical-expansion}
 \boxed{\quad
 M_{N,L}
 =(L-1)(\mathsf H_N-1)
 -\frac{(L-1)(\pi^2/6-1)}{\log N}
 +o_{L^p}(1/\log N).
 \quad}
\end{equation}
In particular,
\[
 \mathbb EM_{N,L}
 =(L-1)\log N-(L-1)(1-\gamma)
 -\frac{(L-1)(\pi^2/6-1)}{\log N}
 +o_L(1/\log N).
 \]
The same minimum is obtained if the minimization in the definition
of $M_{N,L}$ is over all density matrices, because the sum of
measurement entropies is concave.
\end{corollary}
\begin{proof}
For a pure state, $S(\rho)=0$, so
$F_{\mathcal U}(\rho)=\sum_\ell H(\Delta_\ell\rho)$.
The equality $M_{N,L}=\beta_1$ follows.
Apply Theorem~\ref{lp:rank} with $k=1$ and use
$\psi_1(2)=\pi^2/6-1$ and
$\mathsf H_N=\log N+\gamma+O(1/N)$.
For a decomposition $\rho=\sum_j w_j|\psi_j\rangle\langle\psi_j|$,
concavity of Shannon entropy gives
\[
 \sum_\ell H(\Delta_\ell\rho)
 \ge \sum_j w_j \sum_\ell H(\Delta_\ell
           |\psi_j\rangle\langle\psi_j|)\ge M_{N,L}.
\]
This last argument applies to the sum of measurement entropies.
The coherence objective also subtracts $LS(\rho)$, which is why
the higher-rank problem requires a separate analysis.
\end{proof}

The two comparisons above supply uniform integrability even though
$|Z_N|$ can be bounded a priori only on the scale $\log^2 N$.
There is also a one-sided almost-sure consequence. If the Haar families for all
$N$ are realized on any common probability space, the first
Borel--Cantelli lemma and Lemma~\ref{lp:upper-event} imply
$\limsup_N Z_N\le a_{L,k}$ almost surely. No almost-sure matching
lower bound is asserted here.

\section{A growing-rank extension at fixed number of bases}
\label{gr:section}

When $k$ grows, two quantities shrink together. The improvement
in the score is of order $1/(k\log N)$, and the gap between
consecutive ranks is of order $1/k$. An additive error negligible
for fixed rank could hide either one. We will check the gap at
each intermediate rank and measure the final error relative to
the improvement.

Two earlier estimates make this possible. The binary
relative-entropy argument in Theorem~\ref{srs:stability} gives
a stability range of order $1/k$. The scalar comparison
\eqref{gr:exact-scalar} keeps the actual escaped mass in the
entropy term. The same covering argument as for fixed rank
will suffice.

All logarithms are natural. Write
\[
 m=L-1,\qquad \lambda=\log N,\qquad
 \mu_{N,L,k}=m(\mathsf H_N-\mathsf H_k),\qquad
 a_{L,k}=m\psi_1(k+1).
\]
The elementary integral bounds
\begin{equation}\label{gr:trigamma-bounds}
 \frac{m}{k+1}\le a_{L,k}\le\frac{m}{k}
\end{equation}
will keep every dependence on rank visible.

\begin{theorem}[Sharp correction for a growing rank]\label{gr:theorem}
Fix \(L\ge2\). Let \(k_N\) be any deterministic integer sequence
with \(1\le k_N<N\) and \(k_N=o(\log N)\), and let
\(\mathcal U_N\) consist of \(L\) independent Haar bases of
\(\mathbb C^N\). Then, for every \(0<p<\infty\),
\begin{equation}\label{gr:lp}
 \frac{(\log N)
       [\mu_{N,L,k_N}-\beta_{k_N}(\mathcal U_N)]}
      {a_{L,k_N}}
 \longrightarrow 1
 \quad\text{in }L^p.
\end{equation}
In particular,
\begin{equation}\label{gr:expectation}
 \mathbb E\beta_{k_N}(\mathcal U_N)
 =\mu_{N,L,k_N}
   -\frac{a_{L,k_N}}{\log N}\,[1+o(1)].
\end{equation}
This is a statement along each deterministic rank sequence. It does
not assert simultaneous convergence of the maximum over every rank
in a growing interval.
\end{theorem}

\subsection{The upper bound through the lower-rank induction}

We prove Theorem~\ref{gr:theorem} in three stages. First we bound
the normalized improvement from above using
\eqref{gr:scalar-young} of Section~\ref{gr:finite-scalar}. Then we
construct a competitor for the reverse bound. Finally we control
both tails as in Appendix~\ref{lp:section}.

\paragraph{The cost of covering the purifications.}
Let $k=k_N=o(\lambda)$. Use
\[
 M=\lfloor N/\lambda^{24}\rfloor,\quad
 K=\lfloor M/L\rfloor,\quad
 u=\lambda^{-6}
\]
in the existing fourth-moment frame event, with rank budget \(k\).
For all sufficiently large \(N\), depending on fixed \(L\),
\[
 \mathfrak e=O_L(\lambda^{-5}),\quad
 \alpha=O_L(\lambda^{-6}),\quad
 m_2\le8,\quad m_4\le8,\quad C_m\le24.
\]
The constants here are independent of $k$. The rank enters
the probability estimate through the dimension $2Mk$ of the
real parameter space of the purifications. The net exponent is
\[
 \mathcal H_4=\log(M+1)+M\log(eLN/M)
                   +2Mk\log(1+8P_4/u).
 \qquad P_4=32L(\log(NL)+8)^4.
\]
Thus
\[
 \mathcal H_4=O_L(Nk\log\lambda/\lambda^{24})
       =o_L(N/\lambda^{20}),
\]
whereas the negative concentration exponent
\(Nu^2/(12P_4^2)\) is bounded below by
\(c_LN/\lambda^{20}\). The frame event consequently fails with
probability smaller than any fixed inverse power of \(N\).
The synthesis event has the previously stated failure
\(e^{-5}(LN)^{-4}\).

\paragraph{Keeping the rank gap open.}
Controlling the terminal rank requires the score bound at rank
$k-1$, which in turn requires the preceding bound. We therefore
prove the following estimates simultaneously for $1\le j\le k$
in the notation of \eqref{eru:rank-gap}--\eqref{eru:preliminary-error},
\begin{equation}\label{gr:uniform-recursion}
 E_j\le\frac{512L^2}{\lambda},\qquad
 d_j\le\frac{784L^2}{\lambda^2},\qquad
 G_j=\lambda-O_L(\log\lambda).
\end{equation}
Here is an induction with constants independent of \(j\). Since
\(k/\lambda\to0\), for large \(N\),
\[
 \mathfrak e+\frac{512L^2}{\lambda}\le\frac{m}{2k}.
\]
If $j\ge2$ and the assertion holds at $j-1$, this consumes at
most half of $m/j$, leaving
\[
 \Delta_j\ge\frac{m}{2j},\qquad
 r_j\ge\left(\frac{m}{4Lj}\right)^2\ge\frac1{64j^2}.
\]
The rank-one initialization has \(r_1=1\). As
\(\log K=\lambda-24\log\lambda-\log L+o(1)\) and
\(\log j\le\log\lambda\) eventually,
\[
 G_j\ge\lambda-24\log\lambda-\log L-o(1)
              -8L-2L\log(8j)\ge\lambda/2.
\]
Also \(\epsilon_j\le2L\), so
\[
 d_j\le
 \left[\frac{4L(\sqrt{24}+2)}{\lambda}\right]^2
 \le\frac{784L^2}{\lambda^2}.
\]
The harmonic-number inequality \(\psi(j+1)\ge\log j\) gives
\[
 B+2L+L\log j-q_j\le10L+\log j.
\]
For \(\theta_j=\arcsin\sqrt{d_j}\), use
\(\theta_j\le2\sqrt{d_j}\),
\(1-\cos(\sqrt2\theta_j)\le4d_j\),
\(\sin(\sqrt2\theta_j)\le2\sqrt{2d_j}\), and
\(h(d_j)\le d_j\log(e/d_j)\).
Only the sine term in \eqref{eru:preliminary-error} is linear
in $\sqrt{d_j}$. It is at most
\[
 4L\sqrt8\sqrt{d_j}
 \le112\sqrt8\,L^2/\lambda
 <317L^2/\lambda.
\]
All its other terms are \(O_L(\log\lambda/\lambda^2)\) or
\(O_L(\lambda^{-5})\), uniformly in \(j\le k\). They are eventually
less than the remaining \(195L^2/\lambda\). This closes the
induction, including the first rank, and proves
\eqref{gr:uniform-recursion}.

\paragraph{Estimates at the terminal rank.}
For the sharp comparison take
\[
 b=\max\{1,\lambda-\log K,\sqrt\lambda\}=\sqrt\lambda
\]
eventually. The finite formulas for \(H,V,A\) then imply,
uniformly for the terminal ranks under consideration,
\[
 d=O_L(\lambda^{-2}),\quad V=O_L(\lambda^{-1}),\quad
 A=O_L(\lambda^{-1}),\quad
 g_*=\lambda-O_L(\log\lambda).
\]
This is where the $1/k$ stability range is decisive. We have
$kA=O_L(k/\lambda)=o(1)$ and hence $A\le1/(16k)$.
Moreover
\[
 \kappa_0=O_L(\lambda^{-1/2}),\qquad K_0=O_L(1),\qquad
 \widetilde g=\lambda-O_L(\sqrt\lambda+\log\lambda).
\]
\paragraph{Optimizing on the scale $a_{L,k}/\lambda$.}
In \eqref{gr:scalar-young} the factor $1/(1-\vartheta)$ causes
a relative error of order $\vartheta$. The term containing
$K_0^3$ causes a relative error of order
$1/(\vartheta^2 a_{L,k}\lambda)$ when $g^\sharp\asymp\lambda$.
Balancing these two errors determines $\vartheta$. Choose $s$
to make the entropy remainder negligible. Specifically, take
\[
 s=4\log\lambda+\log k,\qquad
 \vartheta=(a_{L,k}\lambda)^{-1/3}.
\]
For large \(N\), \(0<\vartheta\le1/2\) by
\eqref{gr:trigamma-bounds}, and
\[
 g^\sharp=\lambda-O_L(\sqrt\lambda+\log\lambda)>0,\qquad
 L\log(1+e^{-s})\le\frac{L}{k\lambda^4}.
\]

Use the tangent event with logarithmic floor \(2\lambda\) and
failure allowance \(N^{-3}\). Its explicit radius satisfies
\begin{equation}\label{gr:tangent-radius}
 t\le C_L\frac{\lambda^{3/2}}{\sqrt N}.
\end{equation}
Indeed, $\log[2L\binom Nk N^3]\le C_L k\lambda$ cancels the
factor $1/k$ under the square root in \eqref{et:uniform-radius},
and $K_{2\lambda}=4\lambda+2$. On the intersection of the frame,
synthesis and tangent events, subtract $q_k$ in
\eqref{gr:scalar-young} and divide by $a_{L,k}/\lambda$, using
\[
 \mu_{N,L,k}-\beta_k
 =Q_k^*-q_k+md_N,\qquad 0<d_N<1/(2N).
\]
To see how the relative errors arise, write the principal term
after division as
\[
 \frac{\lambda}{g^\sharp}\,\frac{1}{1-\vartheta}
 \left(1+\frac{t+\kappa_0}{\sqrt{a_{L,k}}}\right)^2 .
\]
The gap contributes $O_L(\lambda^{-1/2})$, and the tangent error
inside the parentheses is $O_L(\sqrt k\,t+\sqrt{k/\lambda})$.
The additive errors $\mathfrak e$, $Lc_b$, $L\log(1+e^{-s})$
and $md_N$ are multiplied by $\lambda/a_{L,k}$. Altogether the
normalized improvement in \eqref{gr:lp} is at most one plus
\begin{equation}\label{gr:upper-rate}
 \begin{split}
 C_L\bigg[
 &\left(\frac{k}{\lambda}\right)^{1/3}
  +\sqrt{\frac{k}{\lambda}}+\frac{k}{\lambda}
  +\lambda^{-1/2}
  +\sqrt{k}\,t+kt^2\\
 &+k\lambda^{-4}
  +k\lambda e^{-\sqrt\lambda}
  +\lambda^{-3}+\frac{k\lambda}{N}
 \bigg]=o(1).
 \end{split}
\end{equation}
The two scalar optimization errors have order
\((a_{L,k}\lambda)^{-1/3}=O_L((k/\lambda)^{1/3})\).
In particular, after increasing the fixed-\(L\) constant, the right
side of \eqref{gr:upper-rate} is
\(O_L((k/\lambda)^{1/3})\) for large \(N\).
The common event has failure \(O_L(N^{-3})\).
This proves the upper half of \eqref{gr:lp} in probability.

\subsection{The matching competitor with visible rank dependence}

We now need one good competitor, so we can work at a prescribed
support. We use the finite bounds of Appendices~\ref{so:section}
and~\ref{et:section} to check each term on the shrinking scale.

\paragraph{Tangent length.}
Fix one coordinate rank-$k$ projection $P=EE^*$ in the first
basis, put \(A_0=E/\sqrt k\), and define the outside logarithmic
operators and tangent
\[
 H_j=U_j\operatorname{diag}
       \bigl(\log(N\langle u_{ji},(P/k)u_{ji}\rangle)\bigr)U_j^*,
 \quad
 B=\sum_{j=2}^L(I-P)H_jA_0,\quad s_0=\|B\|_{\rm HS}^2.
\]
Write
\[
 J_0=\sum_{j=2}^L D(\Delta_j(P/k)\Vert I/N),\qquad
 \mathcal M=\sum_{j=2}^L\operatorname{tr}(B^*|H_j|B).
\]
The exact tangent mean and variance bounds, with floor \(2\lambda\),
give
\[
 0\le\sqrt{a_{L,k}}-\mathbb E\|B\|_{\rm HS}
       \le C_L k^{3/2}\lambda^2/N.
\]
Indeed, \eqref{et:R-constant} gives
$R_{N,L,k,2\lambda}=O_L(k\lambda^2/N)$, and division by
$\sqrt{a_{L,k}}$ in \eqref{et:explicit-mean-bias} costs
$O_L(\sqrt k)$.
Together with \eqref{gr:tangent-radius} and
\eqref{gr:trigamma-bounds}, this proves
\begin{equation}\label{gr:lower-tangent}
 \frac{s_0}{a_{L,k}}\longrightarrow1
 \quad\text{in probability}.
\end{equation}
Both its relative mean bias
\(O_L(k^2\lambda^2/N)\) and its relative fluctuation
\(O_L(\sqrt{k}\lambda^{3/2}/\sqrt N)\) vanish in the stated regime.

\paragraph{Energy of the rotation.}
The finite energy envelope \eqref{audit:energy-envelope}, proved
in Section~\ref{so:finite-energy}, gives
\begin{equation}\label{gr:energy}
 \mathbb E\mathcal M\le24m^2\qquad(1\le k\le N/2).
\end{equation}
Its proof and constants are uniform in this range of $k$.
It follows from Markov and \eqref{gr:trigamma-bounds} that
\begin{equation}\label{gr:energy-small}
 \frac{\mathcal M}{a_{L,k}\lambda}
       \longrightarrow0
 \quad\text{in probability},
\end{equation}
since its expectation is \(O_L(k/\lambda)\).
No rank-dependent high moment of \(\mathcal M\) is needed here.

\paragraph{Score before rotation.}
Let $W_k=F_{\mathcal U}(P/k)$ be the total coherence at this
prescribed projection. Its expectation is exactly
\(\mu_{N,L,k}\), and the finite concentration bound gives
\begin{equation}\label{gr:baseline-tail}
 \mathbb P\{|W_k-\mu_{N,L,k}|>z\}
 \le2\exp\left[-\frac{Nkz^2}
                      {48m(\lambda+3)^2}\right].
\end{equation}
Integrating as in the proof of Theorem~\ref{lp:rank} and using
$1/a_{L,k}\le(k+1)/m$ gives an $L^p$ bound of order
$\sqrt k\,\lambda(\lambda+3)/\sqrt N$ for the scaled fluctuation.
Consequently
\[
 \frac{\lambda(W_k-\mu_{N,L,k})}{a_{L,k}}
       \longrightarrow0
 \quad\text{in every finite }L^p.
\]
Also
\[
 \mathbb E J_0=m[\lambda-\log k-\mathsf H_N+\mathsf H_k]
 \le m(1-\gamma)<m,
\]
so \(J_0/\lambda\to0\) in probability.

\paragraph{Net improvement.}
The rotated competitor
\[
 A_t=\frac{A_0+\lambda^{-1}B}{\sqrt{1+s_0/\lambda^2}},
 \qquad \rho_t=A_tA_t^*,
 \qquad \delta_0=\frac{s_0}{\lambda^2+s_0}
\]
has rank \(k\). The finite comparison \eqref{audit:finite-competitor}
reads
\begin{equation}\label{gr:competitor}
 \begin{split}
 \lambda[\mu_{N,L,k}-\beta_k]\ge{}&
 \lambda[\mu_{N,L,k}-W_k]
 +\frac{\lambda^2s_0}{\lambda^2+s_0}
 -\frac{\lambda(\mathcal M+s_0J_0)}{\lambda^2+s_0}\\
 &-\lambda h(\delta_0)-L(k-1)\lambda\delta_0^2.
 \end{split}
\end{equation}
Divide by \(a_{L,k}\). The first term tends to zero, the second
tends to one by \eqref{gr:lower-tangent}, and the energy term tends
to zero by \eqref{gr:energy-small}. On the event
$s_0/a_{L,k}\in[1/2,2]$, we have
$\delta_0\asymp_L 1/(k\lambda^2)$. Inserting this into
$h(\delta_0)\le\delta_0\log(e/\delta_0)$ gives
\[
 \frac{\lambda h(\delta_0)}{a_{L,k}}
   =O_L\left(\frac{\log(k\lambda)}{\lambda}\right)=o(1),
 \qquad
 \frac{k\lambda\delta_0^2}{a_{L,k}}=O_L(\lambda^{-3}).
\]
The term containing \(J_0\) is \(O(J_0/\lambda)=o_{\mathbb P}(1)\).
This proves the matching lower half in probability and establishes
\eqref{gr:lp} for convergence in probability.

\subsection{From convergence in probability to convergence in moments}

Put \(X_N=\lambda(\mu_{N,L,k}-\beta_k)/a_{L,k}\).
The deterministic bounds
\[
 0\le\beta_k,\mu_{N,L,k}\le m\lambda
\]
and \eqref{gr:trigamma-bounds} imply
\[
 |X_N|\le(k+1)\lambda^2.
\]
On the good event of the upper comparison,
\(X_N\le1+o(1)\), and the complementary event has probability
\(O_L(N^{-3})\). For any fixed \(q<\infty\), its contribution to
the \(q\)-th moment of the positive part is at most
\[
 C_L(k+1)^q\lambda^{2q}N^{-3}=o(1).
\]
For the negative part, \(\beta_k\le W_k\) gives
\[
 (X_N)^-\le
       \frac{\lambda(W_k-\mu_{N,L,k})_+}{a_{L,k}}.
\]
Integrating \eqref{gr:baseline-tail}, for every fixed \(q>0\),
\[
 \|(X_N)^-\|_{L^q}
 \le C_{L,q}\frac{\sqrt k\,\lambda(\lambda+3)}{\sqrt N}
 =o(1).
\]
Together these estimates give $\sup_N\mathbb E|X_N|^q<\infty$
for every fixed $q>0$. For any $p>0$, choose $q>p$.
The bound $\mathbb E[|X_N|^p\mathbf1_{\{|X_N|>R\}}]\le
R^{p-q}\mathbb E|X_N|^q$ proves uniform integrability of
$|X_N|^p$. Convergence in probability to one now implies
\eqref{gr:lp}, including the range $0<p<1$. The case $p=1$
gives \eqref{gr:expectation}.

\subsection{Where the restriction on the rank enters}

The proof keeps $L$ fixed. At $j$ comparable to $\log N$,
the error bound $512L^2/\lambda$ and the gap $m/j$ have the
same order. The induction then gives no general guarantee that
the gap survives. Also $\vartheta$ need no longer tend to zero.
Both issues arise even though the covering estimate still has
room to spare. The unrestricted coefficient is treated separately
in Appendices~\ref{gu:section}--\ref{mbc:section}.

\clearpage
\proofgroup{Uniform coefficient}
\tocgroup{Proofs of the uniform coefficient}

\section{Integrated logarithmic localization near the identity}
\label{tn:section}

A small relative entropy controls an average, yet the last step of
the unrestricted argument needs control in operator norm. A single
very small diagonal entry can have a large negative logarithm.
Stationarity relates the input logarithm to the sum of the output
logarithms. We will use the geometry of the bases to keep the
coefficient of the largest logarithm in this sum close to one.
This is crucial because the multiplier $t$ in the stationary equation
itself tends to one.

Write $\lambda=\log N$, $\chi_L=(L-1)(1-\gamma)$,
$\tau=N^{-1}\operatorname{tr}$, and
$\mathcal E(X)=\tau(X\log X)$ for $X\ge0$, $\tau X=1$.
For each $\ell$, let $Q_\ell$ project onto a set of columns of
$U_\ell$, and let $K=\sum_\ell\rank Q_\ell$. Concatenating the
selected columns into a matrix $V$ gives $\sum_\ell Q_\ell=VV^*$.
Thus the all-scale synthesis estimate yields
\begin{equation}\label{tn:projection-profile}
 \left\|\sum_\ell Q_\ell\right\|
 \le1+F_L(K/N),
\end{equation}
where, for $0<z\le L$,
\[
 F_L(z)=\min\left\{L-1,
 4\sqrt{14}\sqrt{z\log(\mathrm e L/z)}
 +56z\log(\mathrm e L/z)\right\},\qquad F_L(0)=0.
\]
The function $F_L$ is increasing. The first entry in the minimum uses
the deterministic bound $\|\sum Q_\ell\|\le L$.

\subsection{An integrated logarithmic estimate}

We apply \eqref{tn:projection-profile} at each height $r$ of the
logarithms. Low levels may contain many coordinates, but they enter
the integral over a short interval. High levels contain few coordinates
and give a small error even as a coefficient of $\|\log X\|$.
For $r>0$ put
\[
 q_-(r)=1-(1+r)e^{-r}=\int_0^r s e^{-s}\,ds.
\]
For a scalar entropy budget $\xi>0$, define
\begin{equation}\label{tn:ab-functions}
 z_\xi(r)=\min\{L,\xi/q_-(r)\},\qquad
 a_L(\xi)=\int_0^1 F_L(z_\xi(r))\,dr,\qquad
 b_L(\xi)=F_L(z_\xi(1)).
\end{equation}
At $\xi=0$ set $a_L(0)=b_L(0)=0$. The integral $a_L$ measures the
error up to height one, and $b_L$ bounds the error per unit height
thereafter.

\begin{lemma}[Integrated logarithmic tightening]\label{tn:layer-tightening}
Assume \eqref{tn:projection-profile}. For $X>0$, $\tau X=1$, let
\[
 h_\ell=\operatorname{diag}_i\bigl(\log (U_\ell^*XU_\ell)_{ii}\bigr),
 \qquad \xi=\sum_\ell\mathcal E(\Delta_\ell X).
\]
Then
\begin{equation}\label{tn:log-norm-bound}
 \left\|\sum_\ell U_\ell h_\ell U_\ell^*\right\|
 \le(1+b_L(\xi))\|\log X\|+a_L(\xi).
\end{equation}
Consequently, suppose
\[
 \log X=t\sum_\ell U_\ell h_\ell U_\ell^*-cI,
 \qquad 0<c\le\delta,\quad 0<t\le1-2\eta,\quad0<\eta\le1/16.
\]
If $b_L(\xi)\le\eta$ and
$a_L(\xi)+\delta\le\eta^2/50$, then
$\|\log X\|\le\eta/50$.
\end{lemma}
\begin{proof}
Put $M=\|\log X\|$. Positivity of dephasing gives
$|h_{\ell i}|\le M$. The nonnegative scalar function
$q(x)=x\log x-x+1$ satisfies
\[
 |\log x|>r\quad\Longrightarrow\quad q(x)\ge q_-(r).
\]
Indeed $q(e^{-r})=q_-(r)$ and $q(e^r)\ge q(e^{-r})$.
Since $\tau q(\Delta_\ell X)=\mathcal E(\Delta_\ell X)$, the total
number of entries of all output logarithms with magnitude greater than
$r$ is at most $N\xi/q_-(r)$. To see how this count controls the
operator, set
\[
 P_{\ell,\pm}(r)=U_\ell\mathbf1_{\{\pm h_\ell>r\}}U_\ell^*,
 \qquad
 A_\pm=\int_0^M\sum_\ell P_{\ell,\pm}(r)\,dr .
\]
Integrating each diagonal entry gives
$\sum_\ell U_\ell h_\ell U_\ell^*=A_+-A_-$. For either sign, the sum
of the ranks at height $r$ is at most $Nz_\xi(r)$. Hence
\eqref{tn:projection-profile} bounds each $\|A_\pm\|$ by
\[
 M+\int_0^M F_L(z_\xi(r))\,dr
 \le M+a_L(\xi)+b_L(\xi)M,
\]
because $q_-$ is increasing and hence the integrand is at most
$b_L(\xi)$ for $r\ge1$. The bound also holds when $M<1$.
It is important here to use the order inequalities
$-A_-\preceq A_+-A_-\preceq A_+$. They give the maximum of the two
norms and preserve the coefficient one of $M$ in
\eqref{tn:log-norm-bound}. Stationarity now implies
\[
 M\le t(1+b_L(\xi))M+t a_L(\xi)+c.
\]
Since $1-t(1+b_L(\xi))\ge 1-(1-2\eta)(1+\eta)\ge\eta$ and
$t a_L(\xi)+c\le\eta^2/50$, this gives $M\le\eta/50$.
\end{proof}

\begin{lemma}[Elementary bounds for the scalar functions]
\label{tn:ab-elementary}
For $0<\xi\le L/6$,
\begin{align}
 a_L(\xi)&\le\sqrt{6\xi}\left[
 169\sqrt L+\frac{4\sqrt{14}}3
 \left(1+\log\frac{L}{6\xi}\right)^{3/2}\right],
 \label{tn:a-bound}\\
 b_L(\xi)&\le8\sqrt{14}\sqrt{\xi\log\frac{\mathrm e L}{4\xi}}
 +224\xi\log\frac{\mathrm e L}{4\xi}.
 \label{tn:b-bound}
\end{align}
\end{lemma}
\begin{proof}
For $0\le r\le1$, $q_-(r)\ge r^2/6$, and $q_-(1)>1/4$.
Set $r_*=\sqrt{6\xi/L}\le1$. On $[0,r_*]$, use $F_L\le L-1$,
giving at most $\sqrt{6L\xi}$. On $[r_*,1]$, use
$z=6\xi/r^2$ and
$\log(\mathrm e L/z)=1+2\log(r/r_*)$.
The square-root term integrates to
\[
 \frac{4\sqrt{14}}3\sqrt{6\xi}
 \left[\left(1+\log\frac{L}{6\xi}\right)^{3/2}-1\right].
\]
For the linear term,
\[
 \int_{r_*}^1\frac{1+2\log(r/r_*)}{r^2}\,dr\le\frac3{r_*},
\]
so its contribution is at most $168\sqrt{6L\xi}$.
This proves \eqref{tn:a-bound}. The bound at $r=1$ follows from
$z_\xi(1)\le4\xi$ and monotonicity of $F_L$.
\end{proof}

There are two distinct scales in
Proposition~\ref{audit:defect-transfer}. A trace estimate at a slightly
larger exponent $s$ bounds the output entropy $\xi$ at a putative
positive stationary maximum for $t$. This uses the difference
$s-t$, of order $\lambda^{-2}$. The argument above then controls the
logarithm by dividing by a quantity of order $\eta$, hence of order
$\lambda^{-1}$. Keeping these scales separate leaves room for the
normalization-preserving smoothing of the potentials.

\section{Trace-exponential duality}\label{dual:section}
We now pass from an optimization over states to one over diagonal
potentials. This is useful because a potential with a large entry must
have few such entries. In the new variables the synthesis estimates
can be applied directly to these exceptional coordinates.

Write $\tau=N^{-1}\tr$, $t=(1+\varepsilon)^{-1}$ and
$H=\sum_\ell U_\ell h_\ell U_\ell^*$. Recall that $J(\rho)$ is the
sum of the output relative entropies with respect to the uniform law.
The assertion $tJ(\rho)\le D(\rho\Vert I/N)$ for all states is
equivalent to
\begin{equation}\label{dual:trace}
 \tau\exp\left(t\sum_\ell U_\ell h_\ell U_\ell^*\right)\le1
 \quad\text{whenever }\tau e^{h_\ell}\le1
\end{equation}
for real diagonal potentials $h_\ell$.
To verify the equivalence, first fix a state. In one basis let $p$
be the outcome law and $r_i=e^{h_i}/N$. Then $\sum_i r_i\le1$ and
\[
 D(p\Vert\mathbf1/N)-\sum_i p_i h_i
    =\sum_i p_i\log(p_i/r_i)\ge0 .
\]
The right side tends to zero when $r$ approaches $p$ through positive
probability vectors, for example along
$r=(1-u)p+u\mathbf1/N$ with $u\downarrow0$. Optimizing in each basis
therefore gives $J(\rho)=\sup_h\tr(\rho H)$. We may take
$\tau e^{h_\ell}=1$ throughout by shifting each potential upwards.

Conversely, fix the potentials and set
$\rho_H=e^{tH}/\tr e^{tH}$. Expanding $D(\rho\Vert\rho_H)$ gives
\[
 t\tr(\rho H)-D(\rho\Vert I/N)
   =\log\tau e^{tH}-D(\rho\Vert\rho_H).
\]
The optimum is attained at $\rho_H$. Taking the supremum over
$(\rho,h)$ in the two possible orders now gives
\[
 \sup_\rho\{tJ(\rho)-D(\rho\Vert I/N)\}
   =\sup_h\log\tau e^{tH},
\]
as claimed. See \cite{BSW} for general quantum entropy and trace
dualities.

This identity also explains the difficulty with an additive defect.
A bound $\log\tau e^{tH}\le\delta_N$ still allows a positive excess
of size $\delta_N$ when $D(\rho\Vert I/N)$ is arbitrarily close to
zero. We first estimate the trace uniformly. At the end of
Appendix~\ref{gu:section}, stationarity and the logarithmic estimate
of Appendix~\ref{tn:section} will rule out any positive excess.

\clearpage
\section{Two cutoffs for the high part of the trace}
\label{jo:section}

The trace in \eqref{dual:trace} can be large because of a few high
eigenvalues, even when their eigenspaces have very small dimension.
We want to replace the corresponding eigenvectors by vectors in a
span of selected basis columns. There are two requirements on the
selection. We need to count the mass removed from the remaining
trace, called the bulk, accurately. We also need a spectral gap large
enough to control the components of the eigenvectors outside the
selected span. We use a different cutoff for each purpose.

Write $\lambda=\log N$ and $\chi=(L-1)(1-\gamma)$.
Let $h_\ell$ be real diagonal potentials satisfying
\[
 \tau e^{h_\ell}=1,\qquad h_\ell\ge-b-1,\qquad b\ge1,
 \qquad H=\sum_{\ell=1}^L U_\ell h_\ell U_\ell^*.
\]
The upper cutoff defines sets $J_\ell$ of exceptionally high
coordinates. Removing them from the potentials changes $H$ by a
matrix of rank at most $\sum_\ell|J_\ell|$. Interlacing therefore
leaves at most this many eigenvalues to treat separately, which we
call the head. A lower cutoff gives larger sets
$I_\ell\supset J_\ell$. Let $P$ project onto the span of their
columns, indexed by the labelled union $I=\bigcup_\ell I_\ell$, and
put $Q=I_N-P$.

Although we project onto the larger span, we normalize the diffuse
part of each potential by removing only $J_\ell$. Thus
\[
 a_\ell=\frac1N\sum_{i\in J_\ell}e^{h_{\ell i}},\qquad
 \beta_\ell=1-a_\ell,
 \qquad
 v_{\ell i}=\frac{e^{h_{\ell i}}}{N\beta_\ell}
                      \mathbf1_{\{i\notin J_\ell\}}.
\]
Assume $I_\ell$ is a proper subset, so $\beta_\ell>0$.
Each $v_\ell$ is a probability vector.

The intermediate coordinates $I_\ell\setminus J_\ell$ belong to the
capture span and still contribute to the bulk. Keeping them in
$v_\ell$ ensures that the very same probability vector occurs in
both parts of the trace.
\subsection{Conditional moments and a normalized logarithmic comparison}

Suppose the selected synthesis matrix $V_I$ obeys
$\|V_I^*V_I-I\|\le g<1/2$. Suppose also that every normalized
purification of rank at most $r$ in the selected span has outside
logarithmic moments bounded by $m_2,m_4$, uniformly in the basis.
These are precisely the mixed-frame moment inputs, with rank parameter
$r$.

For a normalized purification $\Phi$ of rank at most $r$ in $P$ put
$q_{\ell i}=\|(U_\ell^*\Phi)_{i,\cdot}\|^2$ and
\[
 u_\ell=\sum_{i\notin I_\ell}q_{\ell i},\qquad
 y_{\ell i}=\frac{q_{\ell i}}{u_\ell}
                      \mathbf1_{\{i\notin I_\ell\}}.
\]
When $u_\ell=0$ all terms multiplied by $u_\ell$ are defined as zero.
Otherwise $y_\ell$ is a probability vector. Set
\[
 D_{\rm diff}(\Phi)=\sum_\ell u_\ell D(y_\ell\Vert v_\ell),
 \qquad
 D_{\rm all}(\Phi)=\sum_\ell
 D(q_\ell\Vert e^{h_\ell}/N).
\]

The quantity $D_{\rm all}$ measures the cost of using $h_\ell$
in place of the optimal potentials for $\Phi\Phi^*$. The smaller
collection of terms in $D_{\rm diff}$ will control the coupling
between $P$ and $Q$. Notice that $y_\ell$ is conditioned outside
$I_\ell$ while $v_\ell$ lives outside $J_\ell$.

At first sight conditioning on a set of mass $u_\ell$ might cost a
factor $1/u_\ell$, which can be arbitrarily large. To see why the
conditional moments stay bounded, put
\[
 \epsilon_g=\frac{g^2}{1-g},\qquad
 \widehat m_p=
 \left[\left(\frac{m_p}{1-\epsilon_g}\right)^{1/p}
                 +|\log(1-\epsilon_g)|\right]^p,
 \qquad p=2,4.
\]
Then
\begin{equation}\label{jo:conditional-moments}
 \sum_i y_{\ell i}|\log(Ny_{\ell i})|^p\le\widehat m_p.
\end{equation}
Write $\Phi=V_I T$. Outside $I_\ell$ only the sum over the other
blocks, $Y_\ell=V_{I\setminus I_\ell}T_{I\setminus I_\ell}$,
contributes. If $Y_\ell=0$ then $u_\ell=0$. Otherwise normalize
$Y_\ell$ to Hilbert--Schmidt norm one before conditioning. This leaves
$y_\ell$ unchanged. Indeed, writing $T'=T_{I\setminus I_\ell}$, the
mass of the normalized vector on the discarded coordinates is
\[
 \frac{\|V_{I_\ell}^*Y_\ell\|_{\rm HS}^2}{\|Y_\ell\|_{\rm HS}^2}
 \le \frac{g^2\|T'\|_{\rm HS}^2}{(1-g)\|T'\|_{\rm HS}^2}
 =\epsilon_g .
\]
Here we used the cross block of the Gram error in the numerator and
the least Gram eigenvalue in the denominator. The remaining mass
$s$ is at least $1-\epsilon_g$. Conditioning divides the moment sum
by $s$ and shifts the logarithm by $-\log s$. Minkowski's inequality
gives exactly \eqref{jo:conditional-moments}.

\begin{lemma}[Conditional-KL coupling bound]\label{jo:coupling}
Under these hypotheses, set
\[
 C_0=L\sqrt{\widehat m_2}
             +\frac{3L\sqrt{\widehat m_4}}b,
 \qquad A_b=L(b+1).
\]
Then
\begin{equation}\label{jo:coupling-bound}
 \boxed{\quad
 \|QH\Phi\|_{\rm HS}
 \le C_0+2\sqrt{A_bD_{\rm diff}(\Phi)}.
 \quad}
\end{equation}
Moreover,
\begin{equation}\label{jo:mass-overlap}
 D_{\rm diff}(\Phi)\le D_{\rm all}(\Phi)+L\log2.
\end{equation}
If the trace and capture sets coincide, the $L\log2$ allowance can
be omitted.
\end{lemma}
\begin{proof}
We will replace each outside potential by $\log(Ny_{\ell i})$.
The key is a scalar estimate that requires only a lower bound on
the potential. Let $z$ be a probability vector, $w_i=\log(Nz_i)$ on
its support, $h_i'\ge-b-1$, and suppose
$r_i=e^{h_i'}/N$ has total mass at most one. Put
$d_i=w_i-h_i'$ where $z_i>0$ and $G(d)=d+e^{-d}-1$. Then
\[
 \sum_{z_i>0}z_iG(d_i)
  =D(z\Vert r)+\sum_{z_i>0}r_i-1\le D(z\Vert r).
\]
For $d<0$, the exponential series gives $d^2\le2G(d)$. For $d\ge0$,
integrate $1-e^{-s}\ge s/(1+s)$ from $0$ to $d$ to obtain
$G(d)\ge d^2/[2(1+d)]$. In particular,
$d_i^2\le4(b+1)G(d_i)$ up to $d_i=2b+1$.
If $d_i>2b+1$, the lower bound on $h_i'$ gives $w_i>b$ and
$d_i\le w_i+b+1\le3w_i$. Therefore
\[
 \sum_i z_i d_i^2
 \le4(b+1)D(z\Vert r)
       +\frac9{b^2}\sum_i z_i w_i^4.
\]

Apply this with $z=y_\ell$ and
$h_i'=h_{\ell i}-\log\beta_\ell$ on $i\notin I_\ell$.
The reference there is the restriction of $v_\ell$, hence has mass
at most one. Since $\beta_\ell\le1$, its lower potential bound is
still $-b-1$. Let $P_\ell$ be the projection onto the selected
columns of basis $\ell$. We have $QP_\ell=0$ and
$Q(I-P_\ell)\Phi=0$. The first identity discards the inside entries
from $QH\Phi$, and the second permits the scalar shift
$-\log\beta_\ell$ on all remaining entries. The operator with
multipliers $\log(Ny_{\ell i})$ acting on $\Phi$ and projected by $Q$
has Hilbert--Schmidt norm at most
$\sum_\ell\sqrt{u_\ell\widehat m_2}\le L\sqrt{\widehat m_2}$.
The replacement norm in basis $\ell$ is at most
\[
 2\sqrt{(b+1)u_\ell D(y_\ell\Vert v_\ell)}
       +\frac{3\sqrt{u_\ell\widehat m_4}}b.
\]
Sum and use Cauchy--Schwarz to obtain \eqref{jo:coupling-bound}.

For \eqref{jo:mass-overlap}, the chain rule gives, in each basis,
\[
 D(q_\ell\Vert e^{h_\ell}/N)
 -u_\ell D(y_\ell\Vert v_\ell)
 =\sum_{i\in I_\ell}q_{\ell i}
         \log\frac{q_{\ell i}}{e^{h_{\ell i}}/N}
   +u_\ell\log\frac{u_\ell}{\beta_\ell}.
\]
The intermediate coordinates are counted twice on the reference
side, once individually and once in $\beta_\ell$. Thus its masses
sum to
$1+\sum_{i\in I_\ell\setminus J_\ell}e^{h_{\ell i}}/N\le2$.
The log-sum inequality bounds this expression below by $-\log2$.
If $I_\ell=J_\ell$, the reference mass is exactly one and the
expression is nonnegative.
\end{proof}

\subsection{Compression of the high Gibbs state}

We apply the coupling estimate twice. First a coarse estimate shows
that high eigenvectors have very little mass outside $P$. Then we
repeat the energy comparison with this information, keeping the
actual deficits. A coarse bound used throughout would lose the
second-order term.

Assume the coarse cap gives
\[
 H\succeq-L(b+1)I,\qquad QHQ\preceq c_QQ,
\]
and the local frame comparison gives
\[
 J(\Phi\Phi^*)\le J_*:=\lambda+\chi+\mathfrak e
\]
for every normalized purification in $P$ with at most $r$ columns.
Assume also $c_Q\le J_*$, as holds for the cutoffs below.
The bound on $J$ uses the rank-free finite-block inequality
$\sum_\ell c(B_\ell)\le(L-1)c(A)\le\chi$.

Choose a spectral threshold $\nu>c_Q$ and let $\Pi$ project onto any
set of at most $r$ eigenvectors of $H$ whose eigenvalues are at least
$\nu$. The constants below follow the order of the argument.
The gap $G$ gives an initial lower bound $s_0$ on the mass captured
by $P$. A bound $D_*$ on the full deficit then gives a coupling
bound $\Gamma_*$, an improved upper bound $d$ on the escaped mass,
and finally an effective gap $G_0$. Put
\begin{align*}
 G&=\nu-c_Q,&
 s_0&=\frac{\nu-c_Q}{\nu+L(b+1)},&c_M&=L\log2,\\
 C_{\rm pre}&=C_0+2\sqrt{A_bc_M},&
 D_*&=\frac{2[J_*-\nu+C_{\rm pre}+8A_b]_+}{s_0},\\
 \Gamma_*&=C_0+2\sqrt{A_b(D_*+c_M)},&
 d&=\min\{1-s_0,\Gamma_*^2/G^2\},\\
 G_0&=G-\frac{2\sqrt d\,\Gamma_*}{s_0}.&&
\end{align*}
Require $d\le1/2$ and $G_0>0$. Put
\begin{equation}\label{jo:compression-parameters}
 \zeta=\frac{8A_b}{G_0},\qquad
 e_{\rm comp}=
 t\left(\frac{2C_0^2}{G_0}+dD_*\right)+h(d)+d\log r.
\end{equation}

\begin{theorem}[High trace with the same diffuse deficits]
\label{jo:compression}
For every $t>0$, under the preceding hypotheses,
\begin{align}
 \frac1N\operatorname{tr}(\Pi e^{tH})
 \le{}&e^{e_{\rm comp}-\lambda}
 \sup_{\substack{\Phi=P\Phi,\ \|\Phi\|_{\rm HS}=1\\
                  \operatorname{rank}\Phi\le r}}
 \exp\bigl\{
 t[J(\Phi\Phi^*)-D_{\rm all}(\Phi)
                   +\zeta D_{\rm diff}(\Phi)]
 +S(\Phi\Phi^*)\bigr\}.
 \label{jo:high-trace}
\end{align}
The distinction between the two deficits in \eqref{jo:high-trace}
will matter. The selected-coordinate terms and the normalizing
masses in $D_{\rm all}$ keep their original coefficients. Only
the conditional part incurs the correction $\zeta D_{\rm diff}$.
\end{theorem}
\begin{proof}
\emph{Initial capture.}
If $\Pi=0$ the assertion is immediate. Otherwise form the restricted
Gibbs state $\rho=\Pi e^{tH}/\tr(\Pi e^{tH})$. For each eigenvector
in $\Pi$ take a column equal to that vector times the square root
of its Gibbs weight. The resulting matrix $A$ satisfies
$AA^*=\rho$ and $HA=A\Lambda$ with $\Lambda$ diagonal and
$\Lambda\succeq\nu I$. Put $\delta=\|QA\|_{\rm HS}^2$ and write
\[
 A=\sqrt{1-\delta}\,\Phi+\sqrt\delta\,\Xi,
 \qquad P\Phi=\Phi,\quad P\Xi=0,
\]
where the nonzero parts are normalized in Hilbert--Schmidt norm.
The positive operator $K=H+L(b+1)I$ gives
\[
 \|Q\Pi\|^2
 \le\frac{c_Q+L(b+1)}{\nu+L(b+1)}=1-s_0.
\]
Indeed, factor $Q\Pi=QK^{1/2}K^{-1/2}\Pi$, using the inverse only
on the high spectral subspace. The squared norms of $QK^{1/2}$ and
$K^{-1/2}\Pi$ are bounded by $c_Q+L(b+1)$ and
$1/(\nu+L(b+1))$, respectively. Since $A=\Pi A$, we obtain
$1-\delta\ge s_0$.

\smallskip\noindent
\emph{Bounding the coupling.}
Write $D=D_{\rm all}(\Phi)$ and $D'=D_{\rm diff}(\Phi)$.
Expanding the two classical entropies in each basis gives
$\sum_i q_{\ell i}h_{\ell i}
 =D(q_\ell\Vert\mathbf1/N)-D(q_\ell\Vert e^{h_\ell}/N)$.
Consequently,
$\tr(H\Phi\Phi^*)=J(\Phi\Phi^*)-D$.
The cross term in the energy is bounded by
$2\sqrt{\delta(1-\delta)}\|QH\Phi\|_{\rm HS}$. In this first
estimate we may use $D'\le D+c_M$. Lemma~\ref{jo:coupling} gives
\begin{align*}
 \operatorname{tr}(H\rho)
 \le{}&(1-\delta)(J_*-D)
 +2\sqrt{\delta(1-\delta)}
     [C_{\rm pre}+2\sqrt{A_bD}]
 +\delta c_Q\\
 \le{}&J_*+C_{\rm pre}+8A_b
                   -\tfrac12(1-\delta)D.
\end{align*}
Indeed $c_Q\le J_*$, $2\sqrt{\delta(1-\delta)}\le1$, and
\[
 4\sqrt{\delta(1-\delta)A_bD}
 \le\tfrac12(1-\delta)D+8\delta A_b .
\]
The high spectral support gives $\tr(H\rho)\ge\nu$. Together
with $1-\delta\ge s_0$, this yields $D\le D_*$ and hence
$\|QH\Phi\|_{\rm HS}\le\Gamma_*$.

\smallskip\noindent
\emph{Improved capture.}
Project the eigenvector equation onto the complement of $P$ to get
\[
 (QA)\Lambda-(QHQ)(QA)=\sqrt{1-\delta}\,QH\Phi .
\]
For a column with eigenvalue $\lambda_i\ge\nu$, the operator on that
column is $\lambda_i I-QHQ$ on $\operatorname{ran}Q$. Its inverse
has norm at most $1/G$. Squaring and adding the column estimates gives
\[
 \delta\le\frac{(1-\delta)\|QH\Phi\|_{\rm HS}^2}{G^2}
 \le\Gamma_*^2/G^2,
\]
so $\delta\le d$. Returning to the energy expansion and dropping
the nonpositive term $-(1-\delta)D$ gives
\[
 \nu\le (1-\delta)J(\Phi\Phi^*)+\delta c_Q+2\sqrt d\,\Gamma_* .
\]
Since $c_Q<\nu$ and $1-\delta\ge s_0$, it follows that
\[
 J(\Phi\Phi^*)
 \ge\nu-2\sqrt d\,\Gamma_*/s_0.
\]
In particular $J(\Phi\Phi^*)-c_Q\ge G_0$.

\smallskip\noindent
\emph{Final energy comparison.}
We now use $D'$ itself. The energy lost to $Q$ is at least
$G_0\delta$ when compared with $J(\Phi\Phi^*)$, and replacing
$-(1-\delta)D$ by $-D$ costs at most $dD_*$. Thus
\begin{align*}
 \operatorname{tr}(H\rho)
 \le{}&J(\Phi\Phi^*)-D+dD_*
       +2\sqrt\delta[C_0+2\sqrt{A_bD'}]-G_0\delta\\
 \le{}&J(\Phi\Phi^*)-D+dD_*
       +\frac{2C_0^2+8A_bD'}{G_0}.
\end{align*}
Here we completed the square in $\sqrt\delta$ using
$2xy-G_0x^2\le y^2/G_0$, followed by $(u+v)^2\le2u^2+2v^2$.

\smallskip\noindent
\emph{Entropy cost.}
Although $AA^*$ may have cross terms, the orthogonality of the two
ranges implies
$A^*A=(1-\delta)\Phi^*\Phi+\delta\Xi^*\Xi$.
The nonzero spectra of $A^*A$ and $\rho$ agree. The entropy bound
for a binary mixture, $\rank\Xi\le r$, and $\delta\le d\le1/2$ give
\[
 S(\rho)\le S(\Phi\Phi^*)+h(d)+d\log r.
\]
Combining the two comparisons with the exact identity
\[
 \log\operatorname{tr}(\Pi e^{tH})
 =t\operatorname{tr}(H\rho)+S(\rho)
\]
gives \eqref{jo:high-trace} after dividing the trace by $N$ and
taking the supremum over admissible $\Phi$.
\end{proof}

\subsection{Two cutoffs and the size of the error}

For fixed constants $D,p>0$ and $0<\theta<1$, take
\[
 J_\ell=\{i:h_{\ell i}>\lambda-D\log\lambda\},\qquad
 I_\ell=\{i:h_{\ell i}>(1-\theta)\lambda\},
\]
and $\nu=\lambda-(D+p)\log\lambda$.
The cutoffs are nested for large $N$. Since $\sum_i e^{h_{\ell i}}=N$,
each member of $J_\ell$ uses at least $\lambda^{-D}$ of the
normalized mass and each member of $I_\ell$ at least $N^{-\theta}$.
Hence $r:=\sum_\ell|J_\ell|\le L\lambda^D$ and $|I|\le LN^\theta$.
When $r=0$ the head is empty and no compression is needed.
Otherwise, of the first $r$ eigenvalues in the interlacing bound, keep only
those at least $\nu$. For $t=1-O_L(1/\lambda)$ the discarded part of
the normalized trace is at most
\[
 r e^{t\nu}/N
 \le L\lambda^D e^{(t-1)\lambda}\lambda^{-t(D+p)}
 =O_L(\lambda^{-p}).
\]

Choose $b=C_b\log\lambda$ with fixed $C_b>0$. On a mixed-frame
event with bounded $m_2,m_4$, vanishing $g,\mathfrak e$, and coarse
cap $B=8L$, use $c_Q=(1-\theta)\lambda+B$. The wider capture set
now gives a gap of order $\lambda$ even though the head has only
polylogarithmic rank. More precisely,
$G=\theta\lambda-(D+p)\log\lambda-B$, $s_0\to\theta$, and $C_0$
is bounded. Substitution in the definitions gives
\[
 D_*=O_{L,\theta,D,p,C_b}(\log\lambda),\qquad
 d=O_{L,\theta,D,p,C_b}(\log^2\lambda/\lambda^2),
\]
\[
 \zeta=O_{L,\theta,C_b}(\log\lambda/\lambda),\qquad
 e_{\rm comp}=O_{L,\theta}(1/\lambda).
\]
Indeed, $D_*=O(\log\lambda)$ implies
$\Gamma_*=O(\log\lambda)$ and $G_0/G\to1$.
The entropy cost $h(d)+d\log r$ and $dD_*$ are both
$O(\log^3\lambda/\lambda^2)$. The leading allowance comes from
$2tC_0^2/G_0$.

These geometric events are compatible with the earlier explicit
mixed-frame net. Take maximum support $M=\lceil LN^\theta\rceil$,
rank parameter $r=\lceil L\lambda^D\rceil$, and
$u=N^{-(1-\theta)/4}$. Its net logarithm is
$O_{L,D}(N^\theta\lambda^{D+1})$, whereas the fourth-moment
concentration exponent is of order
$N^{(1+\theta)/2}/\lambda^8$. Since $(1+\theta)/2>\theta$, the
concentration exponent dominates the logarithm of the net even
after all powers of $\lambda$ are included. The failure probability
therefore decays faster than any power of $N^{-1}$. The finite support
and rank conditions hold for all sufficiently large $N$.

On this single event \eqref{jo:high-trace} holds even for potentials
chosen after seeing the bases. To finish the comparison we have to
bound its supremum together with the bulk. We next study the scalar
inequalities this will require. Appendix~\ref{gu:section} derives
their inputs from the random matrices, using a rank-constrained Gibbs
inequality to retain precisely the trace-cutoff mass.

\clearpage
\section{The scalar inequality for several active bases}
\label{mb:section}

At exponent one the bulk and the head compete for a fixed mass.
At $t=1-\eta$ each mass $x$ gains about $\eta x\log(1/x)$ when
raised to the power $t$. What prevents the trace from exceeding one?
For a head to keep this gain, its diffuse profiles must be close to
the distributions seen from the selected directions. These same
profiles then force the bulk to lose a definite amount on the scale
$\eta$. The optimal balance is already visible with a single active
basis block.

We first compute that balance and prove that several heads cannot
improve it. We then treat the version used in Appendix~\ref{gu:section},
where the total selected mass multiplies the largest of several
possible contributions. We call each such choice a branch.

Fix $L\ge2$, put
\[
 c=1-\gamma,\qquad \chi=(L-1)c,\qquad A_0=\sqrt\pi/2,
\]
and choose
\begin{equation}\label{mb:theta}
 0<\theta<\frac{(1-A_0)^2}{8\chi}.
\end{equation}
Here $\theta$ sets a lower bound on nonzero masses. It need not
coincide with the exponent used for the size of the capture span.

For each $\ell$ let $(\Omega_\ell,\mu_\ell)$ be a probability space.
On this space, for every $j\ne\ell$, let $Y_{j\ell}$ have the
mean-one exponential distribution. Their dependence is arbitrary.
Now $q_\ell$ denotes a diffuse density on $\Omega_\ell$, so
$q_\ell\ge0$ and $\mathbb E_\ell q_\ell=1$. The density $Y_{j\ell}$
models the intensity in basis $\ell$ seen from a direction in block
$j$. Define
\begin{align}
 Q_\ell(t)&=\mathbb E_\ell q_\ell^t,\notag\\
 d_{j\ell}&=D(Y_{j\ell}\,d\mu_\ell\Vert q_\ell\,d\mu_\ell)
 =c-\mathbb E_\ell[Y_{j\ell}\log q_\ell]\ge0,\notag\\
 D_j&=\sum_{\ell\ne j}d_{j\ell}.
 \label{mb:profile-deficits}
\end{align}
The factor $Q_\ell(t)$ occurs in the bulk. The penalty $D_j$ for
head $j$ compares the outside intensities with precisely these same
densities $q_\ell$. This order of the arguments of the relative
entropy will be used throughout. An infinite deficit gives a zero
head contribution.

Let $\kappa_j\le\kappa$ be real head allowances, and put
\[
 \lambda=\log N,\qquad
 t=\left(1+\frac\chi\lambda+\frac C{\lambda^2}\right)^{-1},
 \qquad \eta=1-t.
\]
For sufficiently large $N$, $0<t<1$ and $\eta\lambda\to\chi$.
Choose masses
\[
 a_\ell\in\{0\}\cup[N^{-\theta},1],\qquad b_\ell=1-a_\ell,
 \qquad S=\sum_\ell a_\ell.
\]
Thus $a_\ell$ is the exceptional mass in basis $\ell$ and $b_\ell$
is the mass left for its diffuse part. The first line below describes
the bulk. Each summand on the second line chooses the exceptional
part in exactly one basis and the diffuse part in every other basis.
The resulting model trace is
\begin{align}
 Z_N={}&\prod_{\ell=1}^L b_\ell^tQ_\ell(t)
 \notag\\
 &+\sum_{j=1}^L
 \left(a_j\prod_{\ell\ne j}b_\ell\right)^t
 \exp\left[-tD_j+\frac{t(\kappa_j-C)}\lambda\right].
 \label{mb:model}
\end{align}
Equivalently, before cancellation of the leading constant, the $j$th
head summand is
\[
 N^{t-1}\left(a_j\prod_{\ell\ne j}b_\ell\right)^t
 \exp\left[t\left(
 \sum_{\ell\ne j}\mathbb E_\ell[Y_{j\ell}\log q_\ell]
 +\frac{\kappa_j}\lambda\right)\right].
\]
Indeed, $\mathbb E_\ell[Y_{j\ell}\log q_\ell]=c-d_{j\ell}$.
The $L-1$ copies of $c$ cancel the leading normalization cost since
$-(1-t)\lambda+t\chi=-tC/\lambda$. The remaining competition is
therefore on the scale $1/\lambda$.

\begin{theorem}[Several active blocks have the same scalar threshold]
\label{mb:theorem}
Define
\begin{equation}\label{mb:threshold}
 \boxed{\quad C_*=
 \kappa-\chi\log(1-e^{-\chi}).\quad}
\end{equation}
If $C>C_*$, then for all sufficiently large $N$,
\begin{equation}\label{mb:uniform-upper}
 Z_N\le1
\end{equation}
simultaneously over all masses, profiles, probability spaces and
exponential variables satisfying the conditions above.
More precisely, there are $\delta_*>0$ and $N_0$, depending only on
$L,\theta,\kappa,C$, such that for $N\ge N_0$ and $S>0$,
\begin{equation}\label{mb:margin}
 \boxed{\quad
 1-Z_N\ge\delta_*\min\{S,1-t\}.
 \quad}
\end{equation}
If $S=0$, the non-strict bound follows from Jensen.

The threshold is sharp within this model. If $C<C_*$ and
$\kappa_j=\kappa$ for some $j$, the choice
\[
 a_j=1-e^{-\chi},\quad a_\ell=0\ (\ell\ne j),\quad
 q_j=1,\quad q_\ell=Y_{j\ell}\ (\ell\ne j)
\]
makes $Z_N>1$ for every sufficiently large $N$.
The existence constants $\delta_*,N_0$ are not made explicit here.
\end{theorem}

The probability spaces and profiles may all vary with $N$. The
estimates below require no independence between the variables
$Y_{j\ell}$.

\subsection{Two diffuse-profile facts}

We need two ways to turn proximity to an exponential intensity into
a loss in the bulk. A fixed small deficit yields a positive loss.
A vanishing deficit yields its sharp coefficient.

First let $Y\sim\operatorname{Exp}(1)$ and let $q$ be a density on
the same space. Write $d=D(Y\,d\mu\Vert q\,d\mu)$. The squared
Hellinger distance satisfies
$\mathbb E(\sqrt q-\sqrt Y)^2\le d$.
Since $\mathbb E\sqrt Y=A_0$, Cauchy--Schwarz gives
\begin{equation}\label{mb:hellinger}
 \mathbb E\sqrt q\le A_0+\sqrt d.
\end{equation}
Consequently, if $d\le2\chi\theta$, then, for $1/2\le t<1$,
\begin{equation}\label{mb:diffuse-gap}
 \mathbb E q^t\le e^{-\eta d_0},\qquad
 d_0=-2\log(A_0+\sqrt{2\chi\theta})>0.
\end{equation}
Indeed, write $t=2(1-t)\cdot\tfrac12+(2t-1)\cdot1$.
H\"older interpolates between $\mathbb E\sqrt q$ and $\mathbb E q=1$
to give $\mathbb E q^t\le(\mathbb E\sqrt q)^{2(1-t)}$.
The strict inequality in \eqref{mb:theta} makes $d_0$ positive.

The second fact retains the full limiting entropy. If $d_n\to0$
and $t_n\uparrow1$, then
\begin{equation}\label{mb:renyi-limit}
 \liminf_n\frac{1-\mathbb E q_n^{t_n}}{1-t_n}\ge c.
\end{equation}
This remains true on varying probability spaces and with varying
exponential variables $Y_n$. Pinsker gives
$\mathbb E|q_n-Y_n|\to0$, hence the law of $q_n$ converges weakly
to the mean-one exponential law. To pass to the first-order loss we
measure the gap between the power function and its tangent at one. By concavity of $x^t$, the functions
\[
 g_t(x)=\frac{1+t(x-1)-x^t}{1-t}
\]
are nonnegative and converge locally uniformly on $[0,\infty)$ to
$\phi(x)=x\log x-x+1$. Also
$\mathbb E g_t(q)=(1-\mathbb E q^t)/(1-t)$ since $\mathbb E q=1$.
For any continuous compactly supported $0\le f\le1$,
\[
 \liminf_n\mathbb E g_{t_n}(q_n)
 \ge \lim_n\mathbb E[f(q_n)g_{t_n}(q_n)]
 =\mathbb E[f(Y)\phi(Y)] .
\]
Letting such cutoffs increase to one proves \eqref{mb:renyi-limit}
because $\mathbb E\phi(Y)=c$. This one-sided argument avoids any
uniform integrability assumption on $q_n\log q_n$.

\subsection{A one-active-block comparison with several diffuse profiles}

For $m=L-1$ diffuse profiles, let $Q_1,\ldots,Q_m$ and
$d_1,\ldots,d_m$ be as above, and write $D=\sum d_\ell$.
Consider
\begin{equation}\label{mb:single-model}
 Z^{(1)}_N(a)
 =(1-a)^t\prod_{\ell=1}^m Q_\ell(t)
 +a^t\exp[-tD+t(\kappa-C)/\lambda].
\end{equation}
For $C>C_*$, this is at most one uniformly for
$N^{-\theta}\le a\le1$ and all profiles, once $N$ is large.
We prove the claim by considering a hypothetical sequence of
violations. After passing to a subsequence, $a$ tends to zero or
stays bounded below.

\smallskip\noindent
\emph{Vanishing head mass.}
Since $Q_\ell\le1$, a violation would imply
\[
 a^t e^{-tD+t(\kappa-C)/\lambda}>1-(1-a)^t\ge ta,
\]
where the second inequality uses the tangent at one. Thus
\[
 tD<-\log t+\eta\log(1/a)+t(\kappa-C)/\lambda
 \le\chi\theta+o(1).
\]
Here the cutoff $a\ge N^{-\theta}$ prevents the gain from the power
$a^t$ from concealing a large deficit. Eventually
$d_\ell\le D\le2\chi\theta$, so \eqref{mb:diffuse-gap} applies to at
least one diffuse factor. Since $\eta\log(1/a)$ stays bounded,
$a^t-a=a(e^{\eta\log(1/a)}-1)=O(\eta a\log(1/a))$. Also
$(1-a)^t-(1-a)\le2\eta a$ for $a\le1/2$ and $t\ge1/2$.
The total gain from the two powers is
$O(\eta a[1+\log(1/a)])=o(\eta)$, whereas the bulk loses a fixed
multiple of $\eta$. This is a contradiction.

\smallskip\noindent
\emph{Nonvanishing head mass.}
Now the estimate
\[
 1< Z^{(1)}_N(a)
 \le (1-a)^t+a^t-a^t(1-e^{-tD})
 \le 2^\eta-a^t(1-e^{-tD})
\]
forces $D=O(\eta)$ because $a^t$ stays bounded below.
Each diffuse deficit tends to zero, so \eqref{mb:renyi-limit} gives
\[
 \prod_{\ell=1}^m Q_\ell(t)
 \le1-\eta(\chi-o(1)).
\]
For $0\le x\le1$ the expansion
$x^{1-\eta}=x-\eta x\log x+O(\eta^2)$ is uniform, since
$x^{1/2}\log^2 x$ is bounded. The two powers together therefore
contribute $\eta h(a)$ beyond their masses, where $h$ is binary
entropy. The bulk loses at least $(1-a)\eta(\chi-o(1))$.
Using $\eta=\chi/\lambda+O(\lambda^{-2})$ and discarding the
nonpositive head penalty gives
\begin{align*}
 Z_N^{(1)}(a)-1
 &\le\frac1\lambda
   [a(\kappa-C)+\chi h(a)-(1-a)\chi^2]+o(1/\lambda)\\
 &\le\frac a\lambda
   [\kappa-C-\chi\log(1-e^{-\chi})]+o(1/\lambda)<0.
\end{align*}
The last step uses
\begin{equation}\label{mb:binary-max}
 \sup_{0<a<1}\frac{h(a)-(1-a)\chi}{a}
 =-\log(1-e^{-\chi}),
\end{equation}
with $h$ the binary entropy. The derivative of the quotient on the left is
$[\log(1-a)+\chi]/a^2$. It changes sign from positive to negative at
$a=1-e^{-\chi}$, and substitution gives the displayed value.
The uniform expansion also covers $a=1$. This proves the one-block
comparison.

We shall also need a strict margin when $a$ is bounded below.
For every fixed $a_0>0$, there exist $c_{a_0}>0$ and $N_{a_0}$ such
that
\begin{equation}\label{mb:compact-margin}
 Z_N^{(1)}(a)\le1-c_{a_0}/\lambda
 \quad (a\ge a_0,\ N\ge N_{a_0}),
\end{equation}
uniformly over the profiles. To obtain it without another limiting
argument, increase $\kappa$ to
$\kappa+\sigma$, where $\sigma=(C-C_*)/2>0$. The one-block theorem
still applies with the same $t$. If the original head term is at
least $a_0/4$, this increase adds at least
$a_0\sigma/(8\lambda)$ for large $N$, so the original expression
has that much margin. If the head is smaller, the bulk is at most
$(1-a_0)^t\le1-a_0/2$ eventually, giving a fixed margin instead.

\subsection{Proof of the several-block theorem}

Set
\[
 B=\prod_\ell b_\ell,\qquad
 w_j=a_j\prod_{\ell\ne j}b_\ell.
\]
Before taking powers, $B$ and $w_j$ are the probabilities of no
success and of a unique success at $j$, respectively. In particular,
\begin{equation}\label{mb:overlap-mass}
 B+\sum_jw_j
 =\mathbb P\{\text{at most one success}\}\le1,
\end{equation}
for independent Bernoulli variables with success probabilities
$a_1,\ldots,a_L$. If two masses $a_i,a_j$ are positive, the missing
mass is at least $a_i a_j$.

This missing mass resolves the case of two macroscopic heads.
For smaller heads it may be negligible, and we must distinguish
losses on the scales $S$ and $\eta$. We prove \eqref{mb:margin} by
contradiction. If no uniform positive margin existed, there would
be a sequence with $N\to\infty$, $S>0$, and
\begin{equation}\label{mb:near-counterexample}
 Z_N\ge1-o(\min\{S,\eta\}).
\end{equation}
Passing to a subsequence makes every $a_j$ converge.
Throughout the proof $Q_\ell\le1$, $D_j\ge0$, and
$\kappa_j-C\le\kappa-C<0$.

\paragraph{At least two positive limiting masses.}
The uniform scalar bound
$0\le x^t-x\le2\eta/e$ for $0\le x\le1$, $t\ge1/2$, implies
\[
 Z_N\le B^t+\sum_jw_j^t
 \le B+\sum_jw_j+O_L(\eta).
\]
If two masses have positive limits, \eqref{mb:overlap-mass} leaves
a fixed positive gap below one, contradicting
\eqref{mb:near-counterexample}.

\paragraph{All masses vanish.}
Now $S\to0$. Either each active head loses a fixed fraction of its
own mass, or one head forces the bulk to lose order $\eta$.
Indeed, if every active head satisfies $D_j>2\chi\theta$,
the cutoff $a_j\ge N^{-\theta}$ implies
\[
 a_j^t e^{-tD_j+t(\kappa_j-C)/\lambda}
 \le a_j\exp(\chi\theta+o(1)-2t\chi\theta)
 \le(1-\varepsilon_0)a_j
\]
for a fixed $\varepsilon_0>0$ and all large $N$.
Also $B^t=1-S+O_L(S^2+\eta S)$. Hence
$Z_N\le1-\varepsilon_0S/2$, contradicting
\eqref{mb:near-counterexample}.
We may therefore pass to a subsequence on which some active $j$
satisfies $D_j\le2\chi\theta$. Choose any $\ell\ne j$. Then
$d_{j\ell}\le2\chi\theta$ and \eqref{mb:diffuse-gap} gives
$Q_\ell\le e^{-\eta d_0}$. Consequently
\[
 Z_N\le B^t e^{-\eta d_0}+\sum_jw_j^t.
\]
When $S\to0$, the total increase from taking powers is
\[
 B^t-B+\sum_j(w_j^t-w_j)
 =O_L\left(\eta\sum_{j:a_j>0}
                 a_j[1+\log(1/a_j)]\right)=o(\eta).
\]
Here $\eta\log(1/a_j)$ is bounded by the mass cutoff, and all
$b_j$ tend to one. Since $B^t\to1$, equations
\eqref{mb:overlap-mass} and the last two displays give
$Z_N\le1-\eta d_0/2$ eventually. This again contradicts
\eqref{mb:near-counterexample}.

\paragraph{Exactly one positive limiting mass.}
Relabel so that $a_1\to a\in(0,1]$, and put
\[
 S'=\sum_{j=2}^L a_j\longrightarrow0,
 \qquad B'=\prod_{j=2}^L(1-a_j).
\]
Drop $Q_1\le1$ from the bulk and use the largest head allowance
$\kappa$ in head one. The remaining heads are at most their powered
mass factors. Thus
\begin{equation}\label{mb:one-large-comparison}
 Z_N\le (B')^t Z_N^{(1)}(a_1)
        +(1-a_1)^t\sum_{j=2}^L a_j^t.
\end{equation}
The small heads enter twice. They reduce the first term through
$(B')^t$, but they also add the second term. Which effect matters
depends on the size of $S'$ compared with the one-block margin.
If $S'=o(\eta)$, the mass cutoff yields
$\sum_{j=2}^L a_j^t\le e^{\chi\theta+o(1)}S'=o(\eta)$.
Since $a_1$ stays bounded below, the strict margin
\eqref{mb:compact-margin} contradicts
\eqref{mb:near-counterexample}.

Otherwise pass to a subsequence with $S'\ge\varepsilon\eta$.
Concavity gives
\[
 \sum_{j=2}^L a_j^t\le(L-1)^\eta(S')^t=S'(1+o(1)),
\]
because $\eta\log(1/S')\to0$. Also
$(B')^t=1-S'+o(S')$.
The one-block comparison in \eqref{mb:one-large-comparison} gives
\[
 Z_N\le1-S'+(1-a)S'+o(S')=1-aS'+o(S').
\]
Since $S'\ge\varepsilon\eta$ and $S\to a>0$, this contradicts
\eqref{mb:near-counterexample} once more.
The exhaustion of cases proves the uniform margin and hence the
upper assertion of Theorem~\ref{mb:theorem}.

For sharpness, use the stated one-active-block choices. Then
$D_j=0$, $Q_j=1$, and every outside moment is
$\Gamma(t+1)=1-\eta c+O(\eta^2)$. The one-block expansion becomes
an equality to first order. At $a_j=1-e^{-\chi}$ its coefficient is
$a_j(C_*-C)>0$, proving the reverse assertion.

\subsection{An alternative total-mass, maximum-branch model}

Compression identifies a high spectral subspace. Its eigenvectors
can involve many basis blocks, so there is no natural assignment
of each eigenvalue to a particular block. Appendix~\ref{gu:section}
will instead keep the total exceptional mass $S$ and take a maximum
over possible blocks. This leads to
\begin{equation}\label{mb:max-model}
 \widehat Z_N
 =B^t\prod_\ell Q_\ell(t)
 +S^t\max_{1\le j\le L}
 \left\{
 \left(\prod_{\ell\ne j}b_\ell\right)^t
 e^{-tD_j+t(\kappa_j-C)/\lambda}
 \right\}.
\end{equation}
This expression needs its own proof. Concavity of $x^t$ prevents
a direct comparison of $S^t$ with the sum of the separately powered
masses in the required direction.

\begin{proposition}[Exact normalization of a maximum branch]
\label{mb:max-proposition}
Under the assumptions of Theorem~\ref{mb:theorem}, with $C>C_*$,
one has $\widehat Z_N\le1$ uniformly for all sufficiently large $N$.
For $S>0$, there is also a uniform positive margin
\[
 1-\widehat Z_N\ge\widehat\delta_*\min\{S,1-t\},
\]
with constants depending only on the parameters in that theorem.
The threshold $C_*$ is sharp within this model as well.
\end{proposition}
\begin{proof}
Fix a branch $j$. Its head mass before taking powers is
$S\prod_{\ell\ne j}b_\ell$, while the bulk mass is
$b_j\prod_{\ell\ne j}b_\ell$. Their common factor is crucial. Put
\[
 R_j=\sum_{\ell\ne j}a_\ell,\qquad
 w_j'=\prod_{\ell\ne j}b_\ell,\qquad
 a'=\frac{S}{1+R_j},\qquad
 b'=\frac{b_j}{1+R_j}.
\]
Because $S+b_j=1+R_j$, the normalized masses satisfy $a'+b'=1$.
Their original sum before normalization obeys
\begin{equation}\label{mb:normalization-factor}
 w_j'(1+R_j)\le1.
\end{equation}
Indeed, $w_j'\le e^{-R_j}$ and $(1+R_j)e^{-R_j}\le1$.
This also explains why $S$ itself can exceed one without causing
a problem. Dropping $Q_j\le1$, the sum of the bulk and the chosen
branch is bounded above by
\begin{align}
 &[w_j'(1+R_j)]^t
 \left[(b')^t\prod_{\ell\ne j}Q_\ell(t)
 +(a')^t e^{-tD_j+t(\kappa_j-C)/\lambda}\right].
 \label{mb:exact-normalization}
\end{align}
The bracket is precisely a one-active-block model with mass $a'$,
the original outside profiles, and the original reverse-KL deficit.
Its prefactor is at most one by \eqref{mb:normalization-factor}.

If $S>0$, then $a'\ge S/L\ge N^{-\theta}/L$. Choose any fixed
$\theta'$ strictly between $\theta$ and the upper bound in
\eqref{mb:theta}. For all sufficiently large $N$,
$a'\ge N^{-\theta'}$, so the one-block theorem applies uniformly.
When $a_j>0$, the stronger inequality $a'\ge a_j$ avoids this minor
cutoff enlargement. The one-block case of the margin theorem gives
a bracket at most $1-\delta_*\min\{a',\eta\}$.
Since
\[
 \min\{a',\eta\}\ge\frac1L\min\{S,\eta\},
\]
the positive margin transfers uniformly to every branch and therefore
to their maximum. If $S=0$, Jensen gives the non-strict bound directly.
Sharpness follows by the same one-active-block construction as before.
\end{proof}

\subsection{A fixed fraction of the reverse-KL deficit suffices}

In the operator comparison some of the relative entropy is needed
to control the error from compression and the entropy of mixing.
The preceding proof has enough room for both uses. In fact, both
scalar bounds remain valid if every exponential penalty
$e^{-tD_j}$ is replaced by $e^{-\omega tD_j}$, where
$\omega\in(0,1]$ is fixed, provided
\begin{equation}\label{mb:fractional-theta}
 0<\theta<\frac{\omega(1-A_0)^2}{8\chi}.
\end{equation}
The threshold $C_*$ is unchanged, as is the existence of a margin
proportional to $\min\{S,1-t\}$. To check this, the small-mass
argument now forces $D_j\le2\chi\theta/\omega$, which still yields
the required Hellinger gap. In the nonvanishing one-block regime,
$D=O(\eta/\omega)\to0$, so the limiting diffuse entropy is still
$\chi$. Sharpness still uses $D=0$.
In particular, half the reverse-KL deficit can be spent in an
operator comparison while retaining the same scalar threshold.

\subsection{Uniform robustness for empirical diffuse profiles}
\label{mb:empirical-subsection}

The Haar argument will produce a finite list of intensities on a
uniform probability space. Their empirical law need not be exactly
exponential. We show that after normalization only three estimates
on the profiles are needed.
Fix $\omega\in(0,1]$ and retain
\eqref{mb:fractional-theta}. For each $N$, each outside profile
$Y=Y_{j\ell,N}$ may live on an arbitrary probability space, and
assume, uniformly over all indices and profiles,
\begin{equation}\label{mb:empirical-assumptions}
 \mathbb EY=1,\qquad
 |\mathbb E(Y\log Y)-c|\le u_N,\qquad
 \mathbb E\sqrt Y\le A_0+v_N,\qquad
 \mathbb E[Y|\log Y|^4]\le M_4,
\end{equation}
where $u_N,v_N\to0$ and $M_4<\infty$ is fixed.
At $Y=0$ the usual continuous conventions are used.
The deficits are now the actual relative entropies
$d_{j\ell}=D(Y_{j\ell,N}\,d\mu_\ell\Vert q_\ell\,d\mu_\ell)$.
Their first term is the actual entropy $\mathbb E(Y_{j\ell,N}\log
Y_{j\ell,N})$, which can differ from $c$.

\begin{proposition}[Empirical scalar closure]\label{mb:empirical-closure}
Under \eqref{mb:empirical-assumptions}, Theorem~\ref{mb:theorem}
and the total-mass/max-branch closure remain true with penalties
$e^{-\omega tD_j}$, the same threshold
$C_*=\kappa-\chi\log(1-e^{-\chi})$, and a positive uniform margin
$\delta_*\min\{S,1-t\}$.
Their sufficiently large dimension may depend on $M_4$ and the
uniform convergence moduli $u_N,v_N$.

The head allowances may satisfy $\kappa_{j,N}\le\kappa+o(1)$
uniformly. In the max-branch model, the maximum may also run over
an arbitrary auxiliary family of profiles for each branch, provided
that \eqref{mb:empirical-assumptions} is uniform over this family.
\end{proposition}

\begin{proof}
The first diffuse-profile fact becomes
$\mathbb E\sqrt q\le A_0+v_N+\sqrt d$.
The strict cutoff \eqref{mb:fractional-theta} therefore still gives
a fixed positive Hellinger gap in the small-mass regime.
For the sharp coefficient we need to recover entropy without a
limiting distribution. We test the convex function $g_t$ against a
bounded approximation to $\log Y$. This allows us to estimate the
error from replacing $q$ by $Y$ even at very small intensities.
Specifically,
for any $R\ge1$ and
$0<\eta=1-t\le[4(1+R)^2]^{-1}$,
\begin{equation}\label{mb:empirical-renyi}
 \boxed{\quad
 \frac{1-\mathbb E q^t}{\eta}
 \ge \mathbb E(Y\log Y)
       -\frac{M_4}{R^3}-e^{-R}
       -R\sqrt{2d}
       -2e^{R+1}R^2\eta .
 \quad}
\end{equation}
To prove this, recall the convex function
$g_t(x)=[1+t(x-1)-x^t]/\eta$. In the supremum defining its
conjugate, the equation $g_t'(x)=f$ has solution
$x=(1-\eta f/t)^{-1/\eta}$ for $f<t/\eta$. Substitution gives
\[
 g_t^*(f)=\left(1-\frac{\eta f}{t}\right)^{-t/\eta}-1.
\]
For $|f|\le R$ and the displayed restriction on $\eta$,
\[
 0\le g_t^*(f)-(e^f-1)\le2e^{R+1}R^2\eta.
\]
Indeed, if $z=\eta f/t$, then $|z|\le1/2$ and
$0\le-\log(1-z)-z\le z^2$, so the exponent differs
from $f$ by at most $2\eta R^2$.
Take $f_R=\max\{-R,\min\{\log Y,R\}\}$ with $f_R=-R$ at $Y=0$.
Apply Fenchel's inequality $g_t(q)\ge qf_R-g_t^*(f_R)$.
Pinsker's inequality bounds the cost of replacing $q$ by $Y$
in the linear term by $R\mathbb E|q-Y|\le R\sqrt{2d}$. Thus
\[
 \mathbb E g_t(q)\ge
 \mathbb E[Yf_R-(e^{f_R}-1)]
       -R\sqrt{2d}-2e^{R+1}R^2\eta.
\]
The integrand $Yf_R-(e^{f_R}-1)$ equals $\phi(Y)$ on
$[e^{-R},e^R]$. Above $e^R$ the truncation loss is bounded by
$Y\log Y\le Y|\log Y|^4/R^3$. Below $e^{-R}$ it is
$Y\log(Ye^R)-Y+e^{-R}\le e^{-R}$. Taking expectations proves
\eqref{mb:empirical-renyi}.

In particular, whenever $d_N\to0$ and $t_N\uparrow1$,
first fixing $R$ in \eqref{mb:empirical-renyi} and then sending
$R\to\infty$ yields
\[
 \liminf_N
   \frac{1-\mathbb E q_N^{t_N}}{1-t_N}\ge c.
\]
This is the only full-entropy property needed in the positive-mass
regime. All one-block, overlap and normalization arguments above
therefore apply unchanged, including their strict margin.
No weak convergence of the empirical laws is required.
A uniform $o(1)$ increase of $\kappa$ is absorbed by the strict
gap $C-C_*$. The constants are uniform over every member of an
auxiliary family, so we may take the supremum over that family.

For the converse, choose the same active mass and matching densities
as in Theorem~\ref{mb:theorem}, with its allowance equal to $\kappa$.
Uniformly under \eqref{mb:empirical-assumptions},
\[
 \mathbb EY^t=1-\eta\mathbb E(Y\log Y)+O_{M_4}(\eta^2).
\]
Indeed, for $1/2\le s\le1$ the second derivative $Y^s\log^2Y$ is
bounded on $[0,1]$ and dominated by $Y(1+|\log Y|^4)$ above one.
The first-order expansion giving sharpness is therefore unchanged.
\end{proof}

If the unreduced head contains
$\sum_{\ell\ne j}\mathbb E(Y_{j\ell,N}\log q_\ell)$,
its cancellation against $\chi$ leaves the entropy discrepancy
$\sum_{\ell\ne j}[\mathbb E(Y_{j\ell,N}\log Y_{j\ell,N})-c]$.
For the unreduced expression it suffices to assume the sharper rate
$u_N=o(1/\log N)$. The discrepancy is
then $o(1/\lambda)$ and can be absorbed as an $o(1)$ change of
the head allowance $\kappa$.

\subsection{A Gaussian finite-block entropy payment}
\label{mb:gaussian-subsection}

We finish with a Gaussian model that explains two steps in the
operator proof of Appendix~\ref{gu:section}. A Gibbs state on the
selected coordinates may have large rank, so its entropy can dominate
the desired correction. We first show how half the average deficit
controls this entropy. Then a simple averaging identity converts
the other half into the penalty for a single branch. Both steps
keep the same diffuse profiles throughout.

Let $\mathbb C^R$ be partitioned into $L$ coordinate blocks with
projections $P_1,\ldots,P_L$. For every $\ell$, let $g_\ell$ be a
standard complex Gaussian vector on $\mathbb C^R$ and let
$q_\ell(g_\ell)>0$ satisfy $\mathbb E q_\ell=1$.
Assume for this lemma that $\log q_\ell$ is bounded, so all matrix
expectations below are finite. Define
\[
 K_\ell=\mathbb E\left[
 P_\ell^\perp g_\ell g_\ell^*P_\ell^\perp\log q_\ell(g_\ell)
 \right],\qquad K=\sum_\ell K_\ell.
\]
For a unit vector $v$, put $p_j(v)=\|P_jv\|^2$ and
$r_\ell(v)=1-p_\ell(v)$. When $r_\ell(v)>0$, define
\[
 Y_\ell(v)=\frac{|\langle g_\ell,P_\ell^\perp v\rangle|^2}
                 {r_\ell(v)},\qquad
 d_\ell(v)=D(Y_\ell(v)\,d\mu_\ell\Vert q_\ell\,d\mu_\ell).
\]
Each $Y_\ell(v)$ has the mean-one exponential law. A term with
$r_\ell(v)=0$ contributes zero and needs no normalized profile.

For a density matrix $A$, choose a spectral decomposition
$A=\sum_s w_sv_sv_s^*$ and set
\[
 D_{\rm av}(A)
 =\sum_s w_s\sum_{\ell:r_\ell(v_s)>0}
           r_\ell(v_s)d_\ell(v_s).
\]
The average is independent of the spectral decomposition. In fact,
\begin{equation}\label{mb:average-deficit}
 D_{\rm av}(A)=\chi-\operatorname{tr}(AK).
\end{equation}
Indeed, for each $\ell$ and $v$ we have
$\langle v,K_\ell v\rangle=r_\ell(v)[c-d_\ell(v)]$ whenever
$r_\ell(v)>0$, and the left side vanishes otherwise. This uses
$\mathbb E[Y_\ell(v)\log Y_\ell(v)]=c$. Sum over $\ell$ using
$\sum_\ell r_\ell(v)=L-1$ and average over the spectral weights.

Let $A_j=P_jAP_j$ and write
\[
 \delta(A)=\sum_j\bigl[\operatorname{tr}A_j-\lambda_{\max}(A_j)\bigr],
 \qquad \alpha=(L-1)/18.
\]
The number $\delta(A)$ measures the mass left over after keeping one
leading direction in each block. It links the deficit to entropy
through the two bounds
\begin{equation}\label{mb:block-purity-payment}
 \boxed{\quad
 D_{\rm av}(A)\ge\alpha\delta(A),\qquad
 S(A)\le\log L+h(\delta(A))+\delta(A)\log R.
 \quad}
\end{equation}
For the first inequality put
$B_\ell=P_\ell^\perp AP_\ell^\perp$ and
$r_\ell=\operatorname{tr}B_\ell$. When $r_\ell>0$ the random variable
$g_\ell^*B_\ell g_\ell/r_\ell$ is a probability density. Its relative
entropy with respect to $q_\ell$ is nonnegative, giving
\[
 \operatorname{tr}(AK_\ell)
 \le r_\ell\mathfrak c(B_\ell/r_\ell),
 \qquad
 \mathfrak c(C)=\mathbb E[(g^*Cg)\log(g^*Cg)].
\]
A zero block contributes zero. Use the rank-free bound
$c-\mathfrak c(C)\ge(1-\operatorname{tr}C^2)/18$, proved in
\eqref{gu:gaussian-gap}. To see how the impurity of $B_\ell$
controls the individual blocks, write a unit vector in its space as
$x=\sum_{j\ne\ell}x_j$, with $x_j=P_jx$. Positivity and
Cauchy--Schwarz give
\[
 \langle x,B_\ell x\rangle
 \le\left(\sum_{j\ne\ell}\sqrt{\lambda_{\max}(A_j)}\,\|x_j\|\right)^2
 \le\sum_{j\ne\ell}\lambda_{\max}(A_j).
\]
Consequently, for each nonzero block,
\[
 r_\ell-\frac{\operatorname{tr}B_\ell^2}{r_\ell}
 \ge r_\ell-\lambda_{\max}(B_\ell)
 \ge\sum_{j\ne\ell}
       [\operatorname{tr}A_j-\lambda_{\max}(A_j)].
\]
Each summand on the right occurs $L-1$ times, with zero terms
understood for vanishing compressions. Since $\sum_\ell r_\ell=L-1$,
summing proves the first inequality of \eqref{mb:block-purity-payment}.

For the second, select a leading eigenvector in each nonzero block.
Their span has dimension at most $L$ and captures mass $1-\delta(A)$.
Pinching onto that span and its complement increases entropy. For
$\delta=\delta(A)$ the resulting block diagonal state has entropy at
most $h(\delta)+(1-\delta)\log L+\delta\log R$.
In fact, if $\operatorname{rank}A\le r$, the sharper bound
\[
 S(A)\le\log L+h(\delta(A))+\delta(A)\log r
\]
holds because the complementary compression of $A$ has rank at most $r$.
Thus $R$ may be replaced by a rank bound $r$ in the entropy payment
below, even when the selected coefficient space has much larger
dimension.

Consequently, for $0<t<1$ and $\eta=1-t$,
\begin{equation}\label{mb:half-deficit-entropy}
 \eta S(A)-\frac t2D_{\rm av}(A)
 \le \mathfrak E_R(t)
 :=\eta\log L+
    \eta\log\left(1+R e^{-t\alpha/(2\eta)}\right).
\end{equation}
Indeed, maximizing
$\eta h(\delta)-[t\alpha/2-\eta\log R]\delta$ over $[0,1]$
gives the second term on the right. The maximum occurs at
$\delta/(1-\delta)=R e^{-t\alpha/(2\eta)}$. Thus the entropy from
directions beyond the leading $L$ is inexpensive once this ratio
is small.

\begin{proposition}[Gaussian head trace with a retained half-deficit]
\label{mb:gaussian-head}
Let $z_i>0$ be selected coordinate weights with total mass
$S=\sum_i z_i$, let $0<b_\ell\le1$, and define the Hermitian matrix
on $\mathbb C^R$
\[
 H_G=\lambda I_R+\operatorname{diag}(\log z_i)
               +K+\sum_\ell(\log b_\ell)P_\ell^\perp.
\]
Then
\begin{align}
 \frac1N\operatorname{tr}e^{tH_G}
 \le{}&N^{t-1}S^t e^{t\chi+\mathfrak E_R(t)}\notag\\
 &\times\sup_{\substack{\|v\|=1,\,j\\p_j(v)>0}}
 \left\{
 \left(\prod_{\ell\ne j}b_\ell\right)^t
 \exp\left[-\frac t2\sum_{\ell\ne j}d_\ell(v)\right]
 \right\}.
 \label{mb:gaussian-head-trace}
\end{align}
The restriction $p_j(v)>0$ ensures
$r_\ell(v)\ge p_j(v)>0$ for every $\ell\ne j$, so every normalized
outside profile in the displayed deficit is defined and exponential.
\end{proposition}
\begin{proof}
Apply Gibbs' formula to $\log\tr e^{tH_G}$, optimizing over density
matrices $A$ on the selected space. Group the diagonal term with
the entropy before estimating either one. This gives
\[
 t\operatorname{tr}(A\operatorname{diag}(\log z_i))+S(A)
 =t\log S-tD(A\Vert\operatorname{diag}(z_i/S))+\eta S(A).
\]
This identity exhibits the total mass $S$ and leaves only
$\eta S(A)$ to control. By \eqref{mb:average-deficit}, the term
$t\tr(AK)$ equals $t\chi-tD_{\rm av}(A)$. Apply
\eqref{mb:half-deficit-entropy} to half of this deficit, and drop the
nonpositive term involving the selected-coordinate relative entropy.
Writing $r_\ell(A)=\tr(P_\ell^\perp A)$, the remaining variable term is
\[
 t\sum_\ell r_\ell(A)\log b_\ell-\frac t2D_{\rm av}(A).
\]
Average over the eigenvectors $v_s$ of $A$ as in
\eqref{mb:average-deficit}. Since
$r_\ell(v_s)=\sum_{j\ne\ell}p_j(v_s)$, we may change the order of
summation within each pure component to obtain
\[
 \sum_\ell r_\ell(v_s)[\log b_\ell-d_\ell(v_s)/2]
 =\sum_{j:p_j(v_s)>0}p_j(v_s)
      \sum_{\ell\ne j}[\log b_\ell-d_\ell(v_s)/2].
\]
The right side is a convex combination over possible active blocks.
It is bounded by the largest branch, and so is the average over $s$.
Exponentiating and dividing by $N$ proves
\eqref{mb:gaussian-head-trace}.
\end{proof}

For $t=(1+\chi/\lambda+C/\lambda^2)^{-1}$ and
$R\le N^\vartheta$ with $\vartheta<1/(36c)$, we have
$t\alpha/(2\eta)=\lambda/(36c)+O(1)$. In particular,
\[
 \mathfrak E_R(t)=\eta\log L+o(1/\lambda),\qquad
 \frac{\lambda}{t}\mathfrak E_R(t)\longrightarrow\chi\log L.
\]
The Gaussian comparison thus costs a bounded amount at second order
and preserves half the deficit. Transferring this mechanism to Haar
bases still requires a separate argument. The larger capture span
contains coordinates which also enter the bulk. Counting all their
weights in $S$ would count some mass twice.

\subsection{Meaning for the operator reduction}

For $L=2$ and $\kappa=\psi_1(2)$, the model's sharp threshold is
$1.0951353451\ldots$. Adding
the second active block, with its shared diffuse profile and its
correct complementary mass factor, does not increase this threshold.
For general $L$, the model has the finite threshold
$\kappa-\chi_L\log(1-e^{-\chi_L})$.

The overlap loss in \eqref{mb:overlap-mass} is essential in the several-head proof.
Deleting the factors $\prod_{\ell\ne j}b_\ell$ would change the
leading mass balance and invalidate this conclusion. Likewise,
replacing every diffuse moment by one would remove the small-head
argument.

If at least one head is present, $S\ge N^{-\theta}$ and the margin
\eqref{mb:margin} is at least a constant times $N^{-\theta}$ for
large $N$. Thus a smaller polynomial error could be absorbed by the
margin. Appendix~\ref{gu:section} takes a different route that also
covers errors larger than a very small head mass. It derives the
maximum-branch comparison from the random matrices using the
trace-cutoff masses, shared profiles and a bounded allowance $\kappa$.
An additive error in the whole trace is carried to the final
stationarity argument. The sharpness statements in this appendix
concern the scalar models alone.

\clearpage
\section{A uniform bound on the second-order term}
\label{gu:section}

For the unrestricted problem there is no a priori bound on the
rank of the state. Where can a small rank come from? In the trace
of an exponential we may separate the few very large eigenvalues
from the bulk. It is the number of these exceptional terms that
limits the rank in the variational problem for the high part of
the trace. We will use the larger span of selected columns to locate
this part and a smaller set of columns to measure its contribution.

\begin{theorem}[A bounded second-order upper coefficient]
\label{gu:main}
Fix $L\ge2$ and let $U_1,\ldots,U_L$ be independent complex Haar
bases in dimension $N$. Put $\lambda=\log N$,
$\chi=(L-1)(1-\gamma)$ and
\[
 \varepsilon_N^*=
 \sup_{\rho\ne I/N}
 \left\{\frac{\sum_{\ell=1}^L
 D(\Delta_\ell\rho\Vert I/N)}{D(\rho\Vert I/N)}-1\right\}.
\]
There is a dimension $N_0(L)$ such that, for $N\ge N_0(L)$,
\begin{equation}\label{gu:upper}
 \boxed{\quad
 \varepsilon_N^*
 \le\frac{\chi}{\log N}+\frac{1024L^2}{(\log N)^2}
 \quad}
\end{equation}
outside an event of probability $O_L((\log N)^4/N)$.
The inequality is simultaneous over all density matrices.
The constant $1024L^2$ leaves room for the errors in compression.
Appendices~\ref{opt:section} and \ref{mbc:section} obtain the sharp
coefficients. The present argument gives existence of $N_0(L)$
without optimizing or explicitly evaluating it.
\end{theorem}

\paragraph{Plan of proof.}
Write $\tau=N^{-1}\tr$, $H=\sum_\ell U_\ell h_\ell U_\ell^*$ and
$\tau e^{h_\ell}=1$. We first work at
$t=(1+\chi/\lambda+C/\lambda^2)^{-1}$ for fixed $C$.
The aim is to bound $\tau e^{tH}$ by one up to a small additive
error. The high eigenvalues will be treated by compression, the
bulk by Haar concentration. The two estimates must use the same
reference probabilities for the scalar comparison to apply.
Finally we will use a small change of exponent to turn the
approximate trace estimate into an exact entropy inequality.

\paragraph{Which mass is being measured?}
The following distinctions will be used throughout the proof.
\begin{itemize}
\item $J_\ell\subset I_\ell$ are sets of column labels. We remove
$J_\ell$ in the bulk trace estimate and use \emph{all} of $I_\ell$
to form the selected span. The number $r=\sum_\ell|J_\ell|$ limits
the rank in the high trace estimate.
\item A state $A$ on the coefficient space of the selected columns
has block masses $p_\ell$ and complementary masses $r_\ell=1-p_\ell$.
Its physical image $\sigma_A$ has measured mass $u_\ell$ outside
$I_\ell$. We will show that $u_\ell$ is close to $r_\ell$ in
\emph{relative} error, even when $r_\ell$ is very small.
\item The measured conditional probability $y_\ell$ is supported
outside $I_\ell$. The reference probability $v_\ell$ is formed
outside $J_\ell$, so it can also charge $I_\ell\setminus J_\ell$.
On the uniform space of $N$ coordinates their densities are
$Y_\ell=Ny_\ell$ and $q_\ell=Nv_\ell$, respectively. In particular
$\tau q_\ell=1$ and $\sum_i v_{\ell i}=1$.
\end{itemize}
The uniform estimates below allow the sets and states to be chosen
after observing the bases.

\subsection{Uniform conditional frame inputs}

Write $c=1-\gamma$. For a density matrix $C$, let
\[
 \mathfrak c(C)=\mathbb E[(g^*Cg)\log(g^*Cg)],
\]
where $g$ is a standard complex Gaussian vector. The rank-free
bounds used below are
\begin{equation}\label{gu:gaussian-gap}
 \mathfrak c(C)\le c,\qquad
 c-\mathfrak c(C)\ge\frac{1-\tr C^2}{18}.
\end{equation}
This is \eqref{srs:pure-gap}. To recall why the constant is
independent of rank, on the eigenvalue simplex the second derivative
in a tangent direction $v$ is $\mathbb E(Y^2/Z)$, where
$Y=\sum_i v_iE_i$, $Z=\sum_i a_iE_i$, and the $E_i$ are independent
mean-one exponentials. Since $\mathbb EY^4\le9\|v\|_2^4$ and
$\mathbb EY^2=\|v\|_2^2$, interpolation gives
$\mathbb E|Y|\ge\|v\|_2/3$. Thus Cauchy--Schwarz gives
$\mathbb E(Y^2/Z)\ge(\mathbb E|Y|)^2\ge\|v\|_2^2/9$.
Convexity after subtracting $\|a\|_2^2/18$, followed by Jensen at
the vertices, proves \eqref{gu:gaussian-gap}.

The support and rank budgets correspond to different heights.
In one basis at most $Ne^{-h}$ entries can exceed height $h$,
because the exponential has normalized trace one. At height
$3\lambda/4$ this gives $N^{1/4}$, and at
$\lambda-40\log\lambda$ it gives $\lambda^{40}$. Accordingly set
\begin{equation}\label{gu:frame-parameters}
 M=\lceil LN^{1/4}\rceil,\qquad
 R=\lceil L\lambda^{40}\rceil,\qquad u=N^{-3/16}.
\end{equation}
For sufficiently large $N$, $R\le M<N$. The tolerance $u$ must
make the approximation error small while allowing a union bound.
The mixed-frame net of Appendix~\ref{app:inputs} has logarithmic
size $O_L(N^{1/4}\lambda^{41})$. A fourth logarithmic moment
costs $O_L(\lambda^4)$ in Lipschitz norm. Thus Haar concentration
\cite{ALPZ} has exponent at least
$c_LNu^2/\lambda^8=c_LN^{5/8}/\lambda^8$, which dominates the
logarithmic size of the net. The following frame estimates therefore
hold with failure smaller than every fixed power of $N^{-1}$.

For every selected union $I=\bigcup I_\ell$ of at most $M$ basis
columns, let $V=V_I$, $G=V^*V$, and let $E_\ell$ be its coordinate
block projection. Uniformly,
\begin{equation}\label{gu:gram}
 \|G-I\|\le g_N,\qquad g_N\le N^{-1/8}.
\end{equation}
For every density matrix $A$ of rank at most $R$ on coefficient
space, put
\[
 z=\tr(AG),\quad \sigma_A=VAV^*/z,\quad
 p_\ell=\tr(E_\ell A),\quad r_\ell=1-p_\ell,\quad
 B_\ell=E_\ell^\perp A E_\ell^\perp.
\]
Write $\pi_{\ell i}=(U_\ell^*\sigma_AU_\ell)_{ii}$. Let
$u_\ell=\sum_{i\notin I_\ell}\pi_{\ell i}$ and
$y_{\ell i}=\pi_{\ell i}{\bf1}_{i\notin I_\ell}/u_\ell$ whenever
$u_\ell>0$. The following estimates apply when $r_\ell>0$.
\begin{align}
 |u_\ell-r_\ell|&\le O(g_N)r_\ell,\label{gu:relative-mass}\\
 \left|\sum_i y_{\ell i}\log(Ny_{\ell i})
       -\mathfrak c(B_\ell/r_\ell)\right|&\le e_N,
 \qquad e_N\le N^{-1/16}.
 \label{gu:conditional-entropy}
\end{align}
If $r_\ell=0$, the outside mass is exactly zero. The same event
gives normalized outside logarithmic moments
\begin{equation}\label{gu:conditional-moments}
 \sum_i y_{\ell i}|\log(Ny_{\ell i})|^2\le8,\qquad
 \sum_i y_{\ell i}|\log(Ny_{\ell i})|^4\le8.
\end{equation}
For pure coefficient states, uniformly whenever $r_\ell>0$,
\begin{equation}\label{gu:pure-profile}
 \left|\sum_i y_{\ell i}\log(Ny_{\ell i})-c\right|\le e_N,
 \qquad
 \frac1N\sum_i\sqrt{Ny_{\ell i}}\le\frac{\sqrt\pi}2+e_N.
\end{equation}
Enlarging $e_N$ by a fixed $L$-dependent factor, if necessary, does
not change the stated polynomial decay.

\subsubsection*{A uniform event for normalized outside profiles}

A uniform absolute error for the outside mass would be insufficient
here. Dividing by a tiny $r_\ell$ could destroy the estimate. The
key is to normalize the complementary coefficients before applying
any concentration result.

\guide{The additional test.}
Fix support budget $M<N$, ancillary rank budget $R\le M$, and the raw
frame parameters
\[
 P_4=32L(\log(NL)+8)^4,\qquad
 \nu=\frac{u}{4P_4},\qquad
 a=u+\frac1{2N}+\sqrt L\,\nu,\qquad g=2a+a^2.
\]
Assume $g\le1/2$, so $g+g^2<1$. In addition to the norm test and the three raw
logarithmic tests of Appendix~\ref{app:inputs}, include, for pure
coefficient vectors, the test
\[
 F_{1/2,\ell}(Z)=\frac1{\sqrt N}
                   \sum_{i\notin I_\ell}|Z_i|.
\]
By Cauchy--Schwarz this statistic is $1$-Lipschitz in $Z$. Its conditional Haar and
coefficient Lipschitz constants are at most $\sqrt L$. The same is
true of its conditional mean as a function of its coefficient
vector. Thus the same mesh $\nu$ extends a deviation $u$ on its
rank-one coefficient net to $3u/2$ everywhere.

The rank-one nets have cardinality no greater than the rank-$R$
purification nets. The strengthened raw event therefore has failure
probability at most
\begin{equation}\label{ua:conditional-event-failure}
 \min\left\{1,(8L+2)
 \exp\left[
 \log(M+1)+M\log(eLN/M)
 +2MR\log(1+8P_4/u)-\frac{Nu^2}{12P_4^2}
 \right]\right\}.
\end{equation}
All supports and coefficient nets are fixed before sampling the
bases. For each raw test, condition only on the other bases, apply
Haar concentration in basis $\ell$, and integrate. Intersect with
the norm event only after constructing these deviation events.
The prefactor $8L+2$ is the old $6L+2$ plus $2L$ from the new
square-root tests. Fixed-rank bounds using only the original three
logarithmic tests retain their original $6L+2$ prefactor.

\guide{Normalize the complementary block first.}
Let $A=TT^*$ be any trace-one coefficient
state with $\operatorname{rank}A\le R$ and $\|T\|_{\rm HS}=1$.
Put $G=V^*V$, $z=\operatorname{tr}(AG)$ and
$r_\ell=\|E_\ell^\perp T\|_{\rm HS}^2$. If $r_\ell=0$ its
physical outside mass is zero. Otherwise set
\[
 T^{(\ell)}=\frac{E_\ell^\perp T}{\sqrt{r_\ell}},\qquad
 \mathcal Y_\ell=VT^{(\ell)},\qquad
 \widehat P_\ell=\sum_{i\in I_\ell}u_{\ell i}u_{\ell i}^*,
 \qquad
 s_\ell=\|(I-\widehat P_\ell)\mathcal Y_\ell\|_{\rm HS}^2.
\]
Here $u_{\ell i}$ in the projector denotes a basis column. The
matrix $\mathcal Y_\ell$ in this calculation is a purification before row
restriction. The probability density $Ny_\ell$ will enter only
after normalization. The coefficient matrix $T^{(\ell)}$ has norm
one and rank at most $R$, so the uniform raw event applies to it
regardless of the size of $r_\ell$.

Since columns from one basis are orthonormal,
$E_\ell GE_\ell=E_\ell$. Consequently
\[
 R_\ell^{\rm out}=G-GE_\ell G
 \quad\hbox{is supported on }E_\ell^\perp,
 \qquad
 \|R_\ell^{\rm out}-E_\ell^\perp\|\le g+g^2.
\]
Indeed, $R_\ell^{\rm out}=V^*(I-\widehat P_\ell)V$ vanishes on
$E_\ell$. On $E_\ell^\perp$ its first term differs from the identity
by at most $g$ and the subtracted term is a product of two
off-diagonal Gram blocks of norm at most $g$ each.
Writing $\epsilon_G=g+g^2$, we have
\begin{equation}\label{ua:outside-norms}
 1-\epsilon_G\le s_\ell\le1+\epsilon_G,
 \qquad 1-g\le z\le1+g.
\end{equation}
For $i\notin I_\ell$, let
$x_{\ell i}=\|(U_\ell^*\mathcal Y_\ell)_{i,\cdot}\|^2$.
Only the complementary coefficients contribute to these rows,
so $\pi_{\ell i}=r_\ell x_{\ell i}/z$ there. Summing and
normalizing yields
\begin{equation}\label{ua:exact-outside-normalization}
 y_{\ell i}=\frac{x_{\ell i}}{s_\ell},\qquad
 u_\ell=\frac{r_\ell s_\ell}{z}.
\end{equation}
This gives, in particular,
\[
 |u_\ell-r_\ell|
 \le\frac{2g+g^2}{1-g}r_\ell.
\]
No error estimate is divided by $r_\ell$.

\guide{Transfer the raw moments.}
To bound the normalized entropy, let
$C_\ell=(T^{(\ell)})^*T^{(\ell)}$. Its nonzero spectrum is that
of $B_\ell/r_\ell$. The raw first-moment proof gives
\[
 \left|\sum_{i\notin I_\ell}x_{\ell i}\log(Nx_{\ell i})
             -\mathfrak c(C_\ell)\right|
 \le E_{\rm raw},
 \qquad E_{\rm raw}=5g+2M/N+2d_N+3u/2.
\]
Indeed, its conditional covariance is
$(T^{(\ell)})^*G T^{(\ell)}$, which lies between
$(1-g)C_\ell$ and $(1+g)C_\ell$. This is precisely the covariance
comparison used in the raw frame proof. By
\eqref{ua:exact-outside-normalization},
\[
 \sum_i y_{\ell i}\log(Ny_{\ell i})
 =s_\ell^{-1}\sum_{i\notin I_\ell}x_{\ell i}\log(Nx_{\ell i})
       -\log s_\ell.
\]
Using $0\le\mathfrak c(C_\ell)\le c$ and \eqref{ua:outside-norms}
gives the explicit estimate
\begin{equation}\label{ua:normalized-entropy-error}
 \left|\sum_i y_{\ell i}\log(Ny_{\ell i})
       -\mathfrak c(B_\ell/r_\ell)\right|
 \le\frac{E_{\rm raw}+\epsilon_G(c+1)}{1-\epsilon_G}.
\end{equation}
Here $|\log s_\ell|\le\epsilon_G/(1-\epsilon_G)$ was used.

For the second and fourth moments the corresponding raw bounds,
before polar orthonormalization, are
\[
 M_{2,\rm raw}=4/e^2+6(1+g)^3+3/N+3u/2,
 \qquad
 M_{4,\rm raw}=[256+96(1+g)^3]/e^4+3u/2.
\]
Minkowski's inequality under the probability weights
$x_{\ell i}/s_\ell$ yields, for $p=2,4$,
\begin{equation}\label{ua:normalized-log-moments}
 \sum_i y_{\ell i}|\log(Ny_{\ell i})|^p
 \le\left[
 \left(\frac{M_{p,\rm raw}}{1-\epsilon_G}\right)^{1/p}
       -\log(1-\epsilon_G)
 \right]^p.
\end{equation}
These bounds tend to $6+4/e^2$ and $352/e^4$, respectively.
Both are strictly below $7$, so the stated bound $8$ holds for the
parameters of Appendices~\ref{gu:section} and \ref{opt:section}
once $N$ is sufficiently large.

\guide{The square-root moment of a pure state.}
For a pure coefficient state, $C_\ell$ is pure, so
$\mathfrak c(C_\ell)=c$. Its square-root statistic is also uniform.
For a deterministic unit coefficient vector in the other blocks,
conditional on those bases, the exact raw mean is
\[
 \mathbb E(F_{1/2,\ell}\mid\hbox{other bases})
 =\|\mathcal Y_\ell\|\,
   \frac{N-|I_\ell|}{\sqrt N}
   \frac{\Gamma(3/2)\Gamma(N)}{\Gamma(N+1/2)}.
\]
The scalar factor is $\sqrt\pi/2+O(M/N+1/N)$ uniformly in the
support. This also follows from
$\sqrt{N-1/2}\le\Gamma(N+1/2)/\Gamma(N)\le\sqrt N$,
already justified by the Gaussian-radius calculation.
The raw mean comparison, the $3u/2$ deviation, and
\eqref{ua:outside-norms} imply
\begin{equation}\label{ua:pure-half-moment}
 \frac1N\sum_i\sqrt{Ny_{\ell i}}
 =\frac{F_{1/2,\ell}}{\sqrt{s_\ell}}
 =\frac{\sqrt\pi}{2}+O_L(g+u+M/N+1/N),
\end{equation}
uniformly over pure coefficient states with $r_\ell>0$.

\guide{Two choices of support budget.}
The same construction will also be needed with a larger support
budget in Appendix~\ref{opt:section}.
For $M=\lceil LN^{1/4}\rceil$, $R=\lceil L\lambda^{40}\rceil$,
$u=N^{-3/16}$, the entropy of these nets is
$O_L(N^{1/4}\lambda^{41})$, whereas the negative concentration
exponent has order $N^{5/8}/\lambda^8$. For
$M=\lceil LN/\lambda^{120}\rceil$ and $u=\lambda^{-30}$ with the
same $R$, these orders become
$O_L(N\lambda^{-80}\log\lambda)$ and $N\lambda^{-68}$.
The extra square-root test changes neither comparison. In both
cases the failure is smaller than every fixed inverse power of $N$.

\guide{Return to the physical state.}
Two further comparisons will be useful. Write $h_{\rm sel}$ for
the list of potentials on the selected labels. Uniformly for
$|h_{\ell i}|\le\lambda+b+1$, the selected contribution to the energy
differs from $\tr(A\diag(h_{\rm sel}))$ by $O_L(g_N(\lambda+b+1))$.
Indeed the selected measurement matrix is $GAG/z$, within
$O(g_N)$ of $A$ in trace norm. Also
\begin{equation}\label{gu:entropy-transfer}
 |S(\sigma_A)-S(A)|\le O(g_N\log(R/g_N)).
\end{equation}
Indeed, by polar decomposition $\sigma_A$ has the nonzero spectrum
of $G^{1/2}AG^{1/2}/z$, which is within $O(g_N)$ of $A$ in trace
norm. Entropy continuity applies on their joint support of
dimension at most $2R$.

In particular, the local bound needed in
Theorem~\ref{jo:compression} holds. The selected contribution to
$J(\sigma_A)$ is $\lambda-H(\diag A)+o(1)$ by continuity on at most
$M$ coordinates. Outside $I_\ell$ write $\pi_{\ell i}=u_\ell y_{\ell i}$
and use \eqref{gu:relative-mass} and \eqref{gu:conditional-entropy}.
The total outside contribution is
\[
 \sum_\ell r_\ell\log r_\ell+
 \sum_\ell r_\ell\mathfrak c(B_\ell/r_\ell)+o(1)
 \le\chi+o(1),
\]
since $\sum_\ell r_\ell=L-1$. Thus
$J(\sigma_A)\le\lambda+\chi+o(1)$. Terms weighted by zero mass
are always taken to be zero.

\subsection{The rank-constrained Gibbs inequality preserves the mass}

Ordinary Gibbs optimization over the entire selected space would
sum the exponentials on $I_\ell$. This would count some of the
mass already present in the bulk. The rank constraint allows us to
retain exactly the exponentials on $J_\ell$.

\begin{lemma}[Rank and selected mass]\label{gu:rank-gibbs}
For a diagonal Hermitian matrix $D$ with ordered entries
$h_{(1)}\ge\cdots\ge h_{(m)}$ and a density matrix $A$ of rank
at most $r$,
\begin{equation}\label{gu:rank-gibbs-bound}
 \tr(AD)+S(A)\le\log\sum_{i=1}^{\min(r,m)}e^{h_{(i)}}.
\end{equation}
\end{lemma}
\begin{proof}
Apply Gibbs' variational formula on $\operatorname{supp}A$.
Each eigenvalue of the compression of $D$ is at most the corresponding
ordered eigenvalue of $D$, by the min--max principle. Summing their
exponentials proves the result.
\end{proof}

Fix $h_\ell$ with $\tau e^{h_\ell}=1$ and $h_\ell\ge-b-1$, where
$b=30\log\lambda$. In addition to the two coordinate cutoffs we
choose a spectral threshold $\nu$ for $H$ itself,
\begin{equation}\label{gu:cutoffs}
 J_\ell=\{h_{\ell i}>\lambda-40\log\lambda\},\quad
 I_\ell=\{h_{\ell i}>3\lambda/4\},\quad
 \nu=\lambda-60\log\lambda.
\end{equation}
The threshold $\nu$ is below the trace cutoff by $20\log\lambda$.
Even $L\lambda^{40}$ terms of height at most $\nu$ contribute only
$O_L(\lambda^{-20})$ to the normalized exponential trace. At the
same time $\nu$ lies well above the complementary bound
$3\lambda/4+8L$, leaving a spectral gap of order $\lambda$ for
compression.

Write $r=\sum_\ell|J_\ell|$ for the actual number of removed
coordinates. It can be much smaller than the budget $R$. Define
\[
 a_\ell=\tau(e^{h_\ell}{\bf1}_{J_\ell}),\quad
 \beta_\ell=1-a_\ell,\quad S=\sum_\ell a_\ell,\quad
 q_{\ell i}=e^{h_{\ell i}}\beta_\ell^{-1}
                       {\bf1}_{i\notin J_\ell}.
\]
Here $S$ denotes total removed mass, while $S(A)$ denotes entropy.
Since $|J_\ell|/N\le1/2$ eventually, the floor gives
$\beta_\ell\ge\frac12e^{-b-1}>0$. A single entry above the trace
cutoff already gives $a_\ell>\lambda^{-40}$.

If $r>0$, the largest $r$ entries among all capture coordinates are
exactly the entries of $J=\bigcup J_\ell$. Therefore
Lemma~\ref{gu:rank-gibbs}, applied to any coefficient state of rank
at most $r$, gives the exact mass relation
\begin{equation}\label{gu:exact-mass}
 \tr(A\diag(h_{\rm sel}))+S(A)
 \le\lambda+\log S.
\end{equation}
Indeed, the sum of those $r$ exponentials is $NS$. The intermediate
labels in $I_\ell\setminus J_\ell$ enlarge the space available for
compression without changing this sum.

\subsection{The empirical finite-block bridge}

\guide{Separate the energy into selected and outside terms.}
Assume $r>0$ and use $v_\ell=q_\ell/N$ as reference probability
vector. For the physical state $\sigma_A$ write
$D_{\rm diff}=\sum_\ell u_\ell D(y_\ell\Vert v_\ell)$.
Outside $I_\ell$ the identity
$h_{\ell i}=\log(Nv_{\ell i})+\log\beta_\ell$ gives
\[
 \sum_{i\notin I_\ell}\pi_{\ell i}h_{\ell i}
 =u_\ell\left[\sum_i y_{\ell i}\log(Ny_{\ell i})
       +\log\beta_\ell-D(y_\ell\Vert v_\ell)\right].
\]
The Gaussian expectation in the first term can fall short of its
pure-state value. Measure the total shortfall by
\begin{equation}\label{gu:impurity}
 G(A)=\sum_\ell r_\ell
       [c-\mathfrak c(B_\ell/r_\ell)]\ge0.
\end{equation}
Uniformly for the potential class and $\rank A\le r$, the frame
estimates give
\begin{align}
 \tr(H\sigma_A)
 ={}&\tr(A\diag(h_{\rm sel}))+\chi-G(A)
    +\sum_\ell r_\ell\log\beta_\ell-D_{\rm diff}
    +o(\lambda^{-2}).
 \label{gu:energy-decomposition}
\end{align}
The error is uniform because the potential and budget logarithms
are $O_L(\lambda)$ and all frame errors decay polynomially in $N$.
In this formula $G(A)$ is a scalar loss. The Gram matrix $G=V^*V$
has no argument.

\guide{Average the outside deficits of pure components.}
We must compare the mixed state and its pure components against
the same $v_\ell$. Take a spectral decomposition
$A=\sum_s w_sf_sf_s^*$, where the subscript $s$ indexes coefficient
eigenvectors. Map each $f_s$ through
$V$ followed by normalization. Its physical weight is
$\widetilde w_s=w_s\|Vf_s\|^2/z$.
This gives an exact decomposition of $\sigma_A$.
Let $u_{s\ell}$, $y_{s\ell}$ be the component's outside mass and
normalized distribution, and set
\[
 D_{\rm av}
 =\sum_s\widetilde w_s\sum_\ell
             u_{s\ell}D(y_{s\ell}\Vert v_\ell).
\]
The outside measures obey
$u_\ell y_\ell=\sum_s\widetilde w_s u_{s\ell}y_{s\ell}$.
Their masses satisfy the same relation after summation.
Consequently convexity gives $D_{\rm diff}\le D_{\rm av}$, and
all reference logarithms cancel in the exact identity
\[
 D_{\rm av}-D_{\rm diff}
 =\sum_s\widetilde w_s\sum_\ell u_{s\ell}
                   \sum_i y_{s\ell i}\log(Ny_{s\ell i})
  -\sum_\ell u_\ell\sum_i y_{\ell i}\log(Ny_{\ell i}).
\]
By \eqref{gu:pure-profile} the first sum equals
$c\sum_\ell u_\ell+O_L(e_N)$. By \eqref{gu:conditional-entropy}
the second equals
$\sum_\ell u_\ell\mathfrak c(B_\ell/r_\ell)+O_L(e_N)$.
Transferring $u_\ell$ to $r_\ell$ using \eqref{gu:relative-mass}
therefore gives
\begin{equation}\label{gu:average-identity}
 D_{\rm av}=G(A)+D_{\rm diff}+o(\lambda^{-2}).
\end{equation}
In transferring the weights one may use
$0\le D(y_{s\ell}\Vert v_\ell)\le b+1+c+e_N$.
Thus no inverse small-block mass occurs in this step.

\guide{Reserve part of the deficit for the entropy.}
Compression returns a small fraction $\zeta$ of $D_{\rm diff}$.
If $\zeta\le1/2$, \eqref{gu:average-identity} gives
\begin{equation}\label{gu:half-deficit}
 -G(A)-(1-\zeta)D_{\rm diff}
 \le-\tfrac12G(A)-\tfrac12D_{\rm av}+o(\lambda^{-2}).
\end{equation}
The first half controls mixing within blocks, while the second
retains information about the reference potentials. For the first
part let $A_j=E_jAE_j$ and
$\delta_A=\sum_j[\tr A_j-\lambda_{\max}(A_j)]$.
By \eqref{gu:gaussian-gap}, each summand in $G(A)$ is at least
$(r_\ell-\lambda_{\max}(B_\ell))/18$. As in
\eqref{mb:block-purity-payment},
$\lambda_{\max}(B_\ell)\le\sum_{j\ne\ell}\lambda_{\max}(A_j)$.
Each block is counted $L-1$ times, so
\[
 G(A)\ge\alpha\delta_A,\qquad
 \alpha=(L-1)/18.
\]
Selecting one leading eigenvector in each block and pinching gives
\[
 S(A)\le\log L+h(\delta_A)+\delta_A\log r.
\]
The leading subspace has dimension at most $L$ and the complement
compression has rank at most $\rank A\le r$. Thus even the latter
entropy is estimated in terms of the removed rank.
Set $\eta=1-t$ in this calculation. Maximizing
$\eta h(x)+x(\eta\log r-t\alpha/2)$ over $0\le x\le1$ gives
\begin{equation}\label{gu:entropy-payment}
 \eta S(A)-\tfrac t2G(A)
 \le\eta\log L+
   \eta\log(1+r e^{-t\alpha/(2\eta)})
 =\eta\log L+o(\lambda^{-2}).
\end{equation}
The last equality uses $r\le L\lambda^{40}$ and
$\eta\lambda\to\chi$.

\guide{Pass to a single branch.}
For a pure coefficient component define
$p_{sj}=\|E_jf_s\|^2$ and
$d_{s\ell}=D(y_{s\ell}\Vert v_\ell)$ whenever $p_{s\ell}<1$.
Relative mass transfer gives
$\widetilde w_s u_{s\ell}=w_s(1-p_{s\ell})(1+O(g_N))$.
The $d_{s\ell}$ are uniformly bounded by $b+1+c+e_N$, so summing
these errors costs $o(\lambda^{-2})$. Now expand
$1-p_{s\ell}=\sum_{j\ne\ell}p_{sj}$. The resulting expression is
an average with weights $w_sp_{sj}$, hence
\begin{align}
 \sum_\ell r_\ell\log\beta_\ell-\tfrac12D_{\rm av}
 ={}&\sum_s w_s\sum_j p_{sj}
       \sum_{\ell\ne j}(\log\beta_\ell-d_{s\ell}/2)
       +o(\lambda^{-2}) \notag\\
 \le{}&\sup_{\substack{s,j\\p_{sj}>0}}
       \left\{\log\prod_{\ell\ne j}\beta_\ell
                 -\tfrac12\sum_{\ell\ne j}d_{s\ell}\right\}
       +o(\lambda^{-2}).
 \label{gu:branch-reduction}
\end{align}
The restriction $p_{sj}>0$ ensures that all outside profiles in that
branch are defined. They satisfy the empirical scalar assumptions
uniformly, with probability space the $N$ coordinates and
$Y_{s\ell}=Ny_{s\ell}$.

\guide{Assemble the high trace estimate.}
Let $\Pi$ project onto at most $r$ eigenvectors of $H$ with
eigenvalues at least $\nu$. Every state in the selected span can be
written as $\sigma_A$ with the same rank, since $V$ is injective.
In \eqref{jo:high-trace} the combination $J-D_{\rm all}$ is exactly
$\tr(H\sigma_A)$. Substitute \eqref{gu:energy-decomposition}
and transfer the entropy by \eqref{gu:entropy-transfer}.
To see which terms combine, the exponent inside the supremum is
then bounded by
\[
 \begin{aligned}
 &t[\tr(A\diag(h_{\rm sel}))+S(A)]+t\chi\\
 &\quad+\left[\eta S(A)-\tfrac t2G(A)\right]
       +t\left[\sum_\ell r_\ell\log\beta_\ell-\tfrac12D_{\rm av}\right]
       +o(\lambda^{-2}),
 \end{aligned}
\]
where we used \eqref{gu:half-deficit}. Apply \eqref{gu:exact-mass},
\eqref{gu:entropy-payment} and \eqref{gu:branch-reduction} to the
three brackets, respectively. Including the prefactor from
Theorem~\ref{jo:compression} gives
\begin{equation}\label{gu:actual-head}
 \boxed{\quad
 \frac1N\tr(\Pi e^{tH})
 \le N^{t-1}S^t e^{t\chi+t\kappa/\lambda}
 \sup_{\substack{\|v\|=1,\,j\\\|E_jv\|^2>0}}
 \left\{
  \left(\prod_{\ell\ne j}\beta_\ell\right)^t
  e^{-(t/2)\sum_{\ell\ne j}d_\ell(v)}
 \right\}.
 \quad}
\end{equation}
Here $d_\ell(v)$ is the conditional pure deficit of the normalized
physical vector $Vv/\|Vv\|$. The supremum now ranges over all unit
coefficient vectors, as required after the supremum over $A$ in the
compression theorem.
For fixed $L$ and sufficiently large $N$, one may take
$\kappa=600L^2$.
To check the allowance, clipping above $3\lambda/4$ gives
$c_Q=3\lambda/4+8L$ by \eqref{app:coarse-cap}. Thus the gap
$\nu-c_Q\sim\lambda/4$ and $s_0\to1/4$ in
Theorem~\ref{jo:compression}. By \eqref{gu:conditional-moments}
$C_0\le4L$ eventually. Since $A_b=O_L(\log\lambda)$ and
$J_*-\nu=O_L(\log\lambda)$, the compression parameters satisfy
$D_*,\Gamma_*=O_L(\log\lambda)$,
$d=O_L((\log\lambda)^2/\lambda^2)$ and $G_0\ge\lambda/8$.
In particular $dD_*+h(d)+d\log r=o(1/\lambda)$, so
\eqref{jo:compression-parameters} gives
\[
 e_{\rm comp}\le(256L^2+1)/\lambda,\qquad
 \zeta=o(1).
\]
Dividing this allowance by $t\ge1/2$, then adding
$(\eta\lambda/t)\log L=\chi\log L+o(1)$ and the vanishing
frame/entropy remainders gives less than $600L^2$.
The same bound holds for either of any two fixed second-order
coefficients under consideration.

\subsection{An exact loss in the deterministic-spectra expectation}

The high trace has been estimated without sacrificing the diffuse
deficits. We now examine the bulk. Ordinary Golden--Thompson
bounds its expectation by a product of scalar moments. A single
extra step of the product formula retains a squared commutator.
After Haar averaging its contribution is a product of variances
for any chosen pair of bases. The coarse bound can discard this
gain, but the sharp argument for several bases in
Appendix~\ref{mbc:section} will use it.

Write $\tau=N^{-1}\operatorname{tr}$ and
$\operatorname{Var}_{\tau}(X)=\tau X^2-(\tau X)^2$ for a Hermitian
matrix $X$.

\begin{lemma}[The Haar pair deficit]\label{mbc:pair}
Let $N\ge2$ and $t>0$. Let $h_1,\ldots,h_L$ be deterministic
Hermitian matrices and $U_1,\ldots,U_L$ independent Haar unitaries.
Put
\[
 m_j=\tau e^{th_j},\qquad n_j=\tau e^{th_j/2},\qquad
 v_j=m_j-n_j^2.
\]
For any distinct $r,s$,
\begin{equation}\label{mbc:expectation}
 \mathbb E\tau\exp\left(t\sum_{j=1}^L U_jh_jU_j^*\right)
 \le
 \left(\prod_{j\ne r,s}m_j\right)
 \left(m_rm_s-\frac{N^2}{N^2-1}v_rv_s\right).
\end{equation}
\end{lemma}

\begin{proof}
First, for Hermitian $A,B$,
\begin{equation}\label{mbc:refined-GT}
 \operatorname{tr}e^{A+B}
 \le\operatorname{tr}(e^{A/2}e^{B/2})^2.
\end{equation}
One way to see this is to apply the Araki--Lieb--Thirring inequality
\cite{ArakiALT} to
$e^{A/(2n)}$ and $e^{B/(2n)}$ with parameters $n$ and $2$, giving
\[
 \operatorname{tr}
 (e^{A/(4n)}e^{B/(2n)}e^{A/(4n)})^{2n}
 \le
 \operatorname{tr}(e^{A/4}e^{B/2}e^{A/4})^2.
\]
Let $n\to\infty$ and use the Lie--Trotter formula and cyclicity.
For the improvement over ordinary Golden--Thompson, expand the
squared commutator and use cyclicity once more to obtain
\[
 \operatorname{tr}(e^Ae^B)
 -\operatorname{tr}(e^{A/2}e^{B/2})^2
 =\tfrac12\|[e^{A/2},e^{B/2}]\|_{\rm HS}^2.
\]

For completeness, the required Haar calculation is exact. If $X,Z$
are deterministic Hermitian matrices and $U$ is Haar, then
\begin{equation}\label{mbc:haar-fourth}
 \mathbb E\tau(XUZU^*XUZU^*)
 =\tau X^2\,\tau Z^2
  -\frac{N^2}{N^2-1}
       \operatorname{Var}_{\tau}(X)
       \operatorname{Var}_{\tau}(Z).
\end{equation}
Indeed, if $F$ denotes the tensor flip, unitary invariance gives
\[
 \mathbb E(U\otimes U)(Z\otimes Z)(U^*\otimes U^*)
 =\alpha I+\beta F,
\]
where, on writing $z_1=\tau Z$ and $z_2=\tau Z^2$,
\[
 \alpha=\frac{N^2z_1^2-z_2}{N^2-1},\qquad
 \beta=\frac{N(z_2-z_1^2)}{N^2-1}.
\]
For this fourth moment see also \cite{CollinsSniady}.
The two trace equations are
$N^2\alpha+N\beta=N^2z_1^2$ and $N\alpha+N^2\beta=Nz_2$,
obtained by testing against $I$ and $F$, respectively.
Contracting with $(X\otimes X)F/N$ gives
$\alpha\tau X^2+N\beta(\tau X)^2$, which is \eqref{mbc:haar-fourth}.

Integrate all bases other than $r,s$ successively. At each step,
ordinary Golden--Thompson and Haar integration give
\[
 \mathbb E_U\tau e^{A+tUhU^*}
 \le \tau e^A\,\tau e^{th}.
\]
For the remaining pair use \eqref{mbc:refined-GT}, conjugate by
$U_r^*$, and apply \eqref{mbc:haar-fourth} to
$X=e^{th_r/2}$ and $Z=e^{th_s/2}$. This proves the lemma.
\end{proof}

\subsection{Uniform control of the bulk with the pair deficit}

Lemma~\ref{mbc:pair} applies to deterministic spectra. Our
potentials can depend on the sampled bases. We first prove the
estimate simultaneously on a deterministic net and then extend it
to the whole constrained box. The key to a sufficiently strong
tail is to cap the trace function before applying concentration.

\begin{lemma}[Uniform bulk deficit]\label{mbc:bulk-net}
Fix a real $C$ and set
$t=(1+\chi/\lambda+C/\lambda^2)^{-1}$.
On an event whose probability tends to one, simultaneously for all
diagonal potentials satisfying
\[
 -30\log\lambda-1\le h_j^0\le\lambda-40\log\lambda,
 \qquad \tau e^{h_j^0}\le1,
\]
and all pairs $r\ne s$, one has
\begin{equation}\label{mbc:uniform-bulk}
 \tau\exp\left(t\sum_j U_jh_j^0U_j^*\right)
 \le \left(\prod_{j\ne r,s}m_j\right)
       \left(m_rm_s-\frac{N^2}{N^2-1}v_rv_s\right)
       +O_L(\lambda^{-16}),
\end{equation}
with $m_j,n_j,v_j$ as in Lemma~\ref{mbc:pair}.
The additional net failure probability is bounded by
\[
 2L^2\exp\{C_LN\log\lambda-c_{L,C}N\lambda^6\}
\]
for sufficiently large $N$, besides the existing coarse-cap event.
\end{lemma}

\begin{proof}
Write $H_0=\sum_j U_jh_j^0U_j^*$. On the synthesis event the
coarse cap gives
\[
 H_0\le(\lambda-40\log\lambda+8L)I.
\]
Put $K=\exp[t(\lambda-40\log\lambda+8L)]$ and consider the
unconditionally defined capped function
\[
 F(U)=\sqrt{\tau\min(e^{tH_0},K)}.
\]
Its Lipschitz constant is $O_L(\lambda\sqrt{K/N})=O_L(\lambda^{-19})$.
Indeed, for $f(x)=\min(e^{tx},K)$,
$|f'(x)|^2\le t^2K f(x)$ away from the kink. Summing over
eigenvalues and differentiating the square root bounds the
spectral gradient by $(t/2)\sqrt{K/N}$. The bound extends by
continuity across the kink, or by integrating along line segments
in the eigenvalue variables. Composition with
$U\mapsto\sum_jU_jh_j^0U_j^*$ costs $O_L(\lambda)$.
The exponent $40$ in the cutoff leaves three powers of $\lambda$
between this Lipschitz scale and the tolerance $\lambda^{-16}$.

Let $R_{rs}(h)$ denote the deterministic right-hand side of
\eqref{mbc:expectation}, without an error term. It satisfies
$0\le R_{rs}(h)\le1$, because $0<t\le1$ eventually and
$m_j\le(\tau e^{h_j^0})^t\le1$. Lemma~\ref{mbc:pair} and Jensen
give $\mathbb EF\le\sqrt{R_{rs}(h)}$.
Concentration at tolerance $\delta=\lambda^{-16}$ therefore yields
\[
 F^2\le R_{rs}(h)+3\delta
\]
outside probability at most $2\exp(-c_{L,C}N\lambda^6)$.

A supremum-norm $O(\delta)$-net in the indicated constrained box
has logarithmic size $O_L(N\log\lambda)$. Its centers can be chosen
inside the constrained set. The expression $R_{rs}$ is a polynomial
in the quantities $m_j$ and $n_j$, each bounded by one. Perturbing
every potential by at most $d$ changes these moments, and hence
$R_{rs}$, by $O_L(d)$ without division by a small moment.
If two potentials differ by at most $d$ in each entry, the
eigenvalues of their summed operators differ by at most $Ld$.
The corresponding traces therefore differ by a factor at most
$e^{tLd}$. Take the union over the net and all pairs, then
intersect with the coarse-cap event, where the cap is inactive.
This proves the assertion.
\end{proof}

\subsection{A global defective trace estimate}

Replace entries in $J_\ell$ by $-b-1$, obtaining $h_\ell^0$ and
$H_0=\sum_\ell U_\ell h_\ell^0U_\ell^*$.
Write $\lambda_j$ for eigenvalues in decreasing order. The
positive difference $H-H_0$ has rank at most $r$. Interlacing
gives $\lambda_{j+r}(H)\le\lambda_j(H_0)$ and hence
\[
 \tau e^{tH}\le\tau e^{tH_0}
                  +N^{-1}\sum_{j=1}^r e^{t\lambda_j(H)}.
\]
Among the first $r$ terms, those below $\nu$ contribute at most
$r e^{t\nu}/N=O_L(\lambda^{-20})$. The remaining sum is exactly
the high trace in \eqref{gu:actual-head}.

Apply Lemma~\ref{mbc:bulk-net} to the deterministic box containing
$h_\ell^0$, then evaluate its uniform event at these adaptive
potentials. Dropping its nonnegative variance product gives
\begin{equation}\label{gu:bulk}
 \tau e^{tH_0}
 \le\prod_\ell[\beta_\ell^t\tau q_\ell^t]
                  +O_L(\lambda^{-16}).
\end{equation}
Indeed, $\tau e^{th_\ell^0}=\beta_\ell^t\tau q_\ell^t+
|J_\ell|e^{-t(b+1)}/N$. The floor terms contribute only $O_L(r/N)$.
This proof and the later use of the strict pair deficit share a
single event uniform over the potentials.

Combining \eqref{gu:actual-head} and \eqref{gu:bulk} gives exactly
the empirical total-mass/max-branch model of
Proposition~\ref{mb:empirical-closure}, with half the KL deficit
retained and head allowance $\kappa=600L^2$.
The densities $q_\ell$ vanish on $J_\ell$. Every pure profile in a
retained branch also vanishes there because $J_\ell\subset I_\ell$,
so the relative entropies are finite. The scalar inequalities allow
nonnegative densities.
Alternatively apply them to $(1-\epsilon)q_\ell+\epsilon$ and pass
to the limit $\epsilon\downarrow0$.
Every nonzero $a_\ell>\lambda^{-40}$ exceeds $N^{-\theta}$ for
any fixed admissible scalar exponent $\theta$ once $N$ is large.
Since
\[
 \kappa-\chi\log(1-e^{-\chi})<600L^2+1,
\]
the scalar closure applies at both coefficients
$C=1024L^2$ and $C-1$. (The inequality
$-\chi\log(1-e^{-\chi})<1$ holds for every $\chi>0$.)
If $S=0$, the head is absent and Jensen controls the bulk directly.
For $S>0$ the scalar result bounds the sum of the two main terms
by one. We can now add the errors globally. In particular there is
no need to compare $\lambda^{-16}$ with the possibly much smaller
mass $S$ of a particular head. At coefficient $C-1$ we obtain
\begin{equation}\label{gu:defect}
 \log\tau e^{sH}\le O_L(\lambda^{-16}),\qquad
 s=\left(1+\chi/\lambda+(C-1)/\lambda^2\right)^{-1},
\end{equation}
uniformly over all normalized potentials with
$-30\log\lambda\le h_\ell\le\lambda$.
Only the exponent $s$ is needed for the final tightening.

\subsection{A deterministic transfer from a defective trace bound}
\label{audit:transfer-section}

The trace error is additive, whereas the desired entropy inequality
must hold even for states arbitrarily close to $I/N$. We use the
trace estimate at a slightly larger exponent $s$ to show that a
positive maximizer at $t$ would have very small output entropy.
Stationarity then places it in an operator-norm neighborhood of
$I/N$, where a quadratic estimate rules it out.

Two small parameters play different roles. Dividing the trace error
by $s-t$ gives an entropy bound. The radius $\eta$ of the local
argument is instead set by $1-t$. For two fixed second-order
coefficients these scales are respectively $\lambda^{-2}$ and
$\lambda^{-1}$. In this subsection $\eta$ is a free parameter
subject to \eqref{audit:finite-transfer-gates}.

Normalize $X=N\rho$ so $\tau X=1$, and write
$\mathcal E(X)=\tau(X\log X)=D(\rho\Vert I/N)$,
where $\tau=N^{-1}\operatorname{tr}$.
Assume the projection profile \eqref{tn:projection-profile} and the
general-position property that every proper subspace of dimension $d$
contains at most $d$ columns from the union of the measurement bases.
Assume also that, for every traceless Hermitian $Y$,
\begin{equation}\label{audit:quadratic-assumption}
 \sum_{\ell=1}^L\|\Delta_\ell Y\|_{\rm HS}^2
 \le(1+\omega)\|Y\|_{\rm HS}^2.
\end{equation}

\begin{proposition}[Removal of the trace defect]
\label{audit:defect-transfer}
Let $0<t<s\le1$, $b\ge\log2$, $v=e^{-b}$ and $\delta\ge0$.
Suppose that, for all real diagonal potentials with
$\tau e^{h_\ell}=1$ and $h_\ell\ge-bI$,
\begin{equation}\label{audit:trace-hypothesis}
 \log\tau\exp\left(s\sum_\ell U_\ell h_\ell U_\ell^*\right)
 \le\delta.
\end{equation}
Define
\[
 D_0=\delta-sL\log(1-v),\qquad
 \xi_0=\frac{D_0}{s-t}.
\]
If there is $0<\eta\le1/16$ such that
\begin{equation}\label{audit:finite-transfer-gates}
 t\le1-2\eta,\qquad
 b_L(\xi_0)\le\eta,\qquad
 a_L(\xi_0)+D_0\le\eta^2/50,\qquad
 \omega\le\eta/10,
\end{equation}
then every density matrix $\rho$ satisfies
\[
 t\sum_\ell D(\Delta_\ell\rho\Vert I/N)
 \le D(\rho\Vert I/N).
\]
Here $a_L,b_L$ are exactly the scalar functions in
\eqref{tn:ab-functions}.
\end{proposition}

\begin{proof}
\guide{Step 1. Find an interior maximizer.}
Suppose the conclusion fails. The continuous function
\[
 F_t(X)=t\sum_\ell\mathcal E(\Delta_\ell X)-\mathcal E(X)
\]
has a positive maximum $c_*$ on the compact set
$\{X\ge0:\tau X=1\}$.

We first show that its maximizer is positive definite. If its kernel
has dimension $d_0>0$, let $z_0$ be the total number of zero entries
among all dephasing outputs. Positivity says that each such entry
corresponds to a basis vector in the kernel. General position gives
$z_0\le d_0$. For $X_\epsilon=(1-\epsilon)X+\epsilon I$,
the entropy expansion at zero eigenvalues is
\[
 F_t(X_\epsilon)-F_t(X)
 =\frac{d_0-tz_0}{N}\epsilon\log(1/\epsilon)+O_X(\epsilon).
\]
Since $0<t<1$, this is positive for sufficiently small $\epsilon$,
a contradiction.

\guide{Step 2. Use the exponent difference.}
Differentiate along traceless Hermitian directions. Dephasing is
self-adjoint for the trace inner product and fixes its output
logarithm, so $t\sum_\ell\log(\Delta_\ell X)-\log X$ is scalar.
Thus the Euler equation is
\begin{equation}\label{audit:stationary-equation}
 \log X=tH-c_*I,
 \qquad H=\sum_\ell\log(\Delta_\ell X).
\end{equation}
The value of the scalar multiplier follows by multiplying the Euler
equation by $X$ and taking $\tau$. Put
$\xi=\sum_\ell\mathcal E(\Delta_\ell X)$.

Let $h_\ell$ be the diagonal logarithm of the $\ell$th output and
smooth its exponential by
\[
 e^{h_\ell^v}=(1-v)e^{h_\ell}+vI.
\]
Then $\tau e^{h_\ell^v}=1$,
$-bI\le h_\ell^v\le(\log N)I$, and
$h_\ell^v\ge h_\ell+\log(1-v)I$.
Write $H^v=\sum_\ell U_\ell h_\ell^vU_\ell^*$. By the trace
hypothesis \eqref{audit:trace-hypothesis} and Gibbs' variational
formula evaluated at $X$,
\[
 \delta\ge\log\tau e^{sH^v}
 \ge s\tau(XH^v)-\mathcal E(X)
 \ge s\xi-\mathcal E(X)+sL\log(1-v).
\]
Here $\tau(XH)=\xi$. Subtracting and adding $t\xi$ gives
\[
 c_*+(s-t)\xi+sL\log(1-v)\le\delta,
\]
and hence
\begin{equation}\label{audit:small-output}
 0<c_*\le D_0,\qquad 0\le\xi\le\xi_0.
\end{equation}
The smoothing cost is at most $2Lv$ since $v\le1/2$.
The factor $s-t$ has done its job. The remaining argument uses the
original, unsmoothed stationary equation.

\guide{Step 3. Turn the entropy bound into an operator bound.}
Apply the integrated estimate of Lemma~\ref{tn:layer-tightening}.
Put $M=\|\log X\|$ and write $H=A_+-A_-$, where
\[
 A_\pm=\sum_\ell U_\ell(h_\ell)_\pm U_\ell^*\ge0.
\]
All output logarithms lie in $[-M,M]$. Each entry of magnitude
greater than $r$ costs at least $q_-(r)$ in the sum of
$x\log x-x+1$ over the output densities. Hence there are at most
$Nz_\xi(r)$ such entries. Layer cake and
\eqref{tn:projection-profile} give
\[
 \|A_\pm\|\le M+\int_0^M F_L(z_\xi(r))\,dr
 \le(1+b_L(\xi))M+a_L(\xi).
\]
Since $-A_-\le H\le A_+$, the same bound holds for $\|H\|$
without a factor of two. This leading one is essential to absorb
the term linear in $M$. By monotonicity of $a_L,b_L$,
\eqref{audit:small-output} and \eqref{audit:stationary-equation},
\[
 M\le t(1+b_L(\xi_0))M+t a_L(\xi_0)+D_0.
\]
The deficit $1-t(1+b_L(\xi_0))$ is at least $\eta$ by
\eqref{audit:finite-transfer-gates}. Consequently
\[
 \|\log X\|\le\eta/50,
 \qquad \|X-I\|\le\eta/25.
\]

\guide{Step 4. Exclude a positive maximum near the identity.}
Set $d=\eta/25$ and $Y=X-I$. The second derivative of
$x\log x$ is $1/x$ and the linear term vanishes since $\tau Y=0$.
Taylor's integral formula therefore yields
\[
 \frac{\tau Y^2}{2(1+d)}\le\mathcal E(X)
 \le\frac{\tau Y^2}{2(1-d)}.
\]
Dephasing is an operator-norm contraction, so the same scalar
comparison applies to each output. By
\eqref{audit:quadratic-assumption},
\[
 \sum_\ell\mathcal E(\Delta_\ell X)
 \le\frac{1+d}{1-d}(1+\omega)\mathcal E(X)
 \le(1+\eta/2)\mathcal E(X).
\]
The last elementary bound holds for $0<\eta\le1/16$ and
$\omega\le\eta/10$. But $t(1+\eta/2)<1$, contradicting
$F_t(X)=c_*>0$.
\end{proof}

\begin{corollary}[Transfer between fixed second-order coefficients]
\label{audit:fixed-C-transfer}
Fix $\chi>0$ and real constants $C_1<C_2$. Set
\[
 s=\left(1+\frac\chi\lambda+\frac{C_1}{\lambda^2}\right)^{-1},
 \qquad
 t=\left(1+\frac\chi\lambda+\frac{C_2}{\lambda^2}\right)^{-1},
 \qquad \lambda=\log N.
\]
Suppose the uniform defective trace estimate at $s$ holds for
normalized potentials bounded below by $-30\log\lambda$, with
defect $O_L(\lambda^{-16})$. Then, on the same projection-profile
event and the quadratic event below, the exact entropy inequality at
$t$ holds for all sufficiently large $N$.
\end{corollary}
\begin{proof}
Use $v=\lambda^{-30}$ and $\eta=(1-t)/3$. The two relevant scales are
\[
 s-t=
 \frac{C_2-C_1}
 {\lambda^2(1+\chi/\lambda+C_1/\lambda^2)
              (1+\chi/\lambda+C_2/\lambda^2)}
 \asymp\lambda^{-2},
 \qquad \eta\asymp\lambda^{-1}.
\]
Thus $D_0=O_L(\lambda^{-16})$, including the smoothing loss
$O_L(\lambda^{-30})$. Division by $s-t$ costs two powers of
$\lambda$, giving $\xi_0=O_L(\lambda^{-14})$ for fixed coefficients.
Lemma~\ref{tn:ab-elementary} gives
\[
 a_L(\xi_0)=O_L(\lambda^{-7}(\log\lambda)^{3/2}),
 \qquad
 b_L(\xi_0)=O_L(\lambda^{-7}\sqrt{\log\lambda}).
\]
In particular $a_L(\xi_0)+D_0=o(\eta^2)$ and $b_L(\xi_0)=o(\eta)$,
so all scalar conditions in Proposition~\ref{audit:defect-transfer}
hold eventually. It remains to obtain $\omega\le\eta/10$. For
$B_{\ell m}=(|\langle u_{\ell i},u_{mj}\rangle|^2-1/N)_{i,j}$,
the block Gram estimate gives
$\omega\le(L-1)\max_{\ell<m}\|B_{\ell m}\|$.
Indeed, on traceless diagonal coordinates each diagonal Gram block
is the identity and the off-diagonal blocks are $B_{\ell m}$.
Bounding each off-diagonal form by the product of the two vector
norms times the largest block norm gives the factor $L-1$.
The centered form of \cite[Eq.~(21)]{Berkolaiko} is
\[
 \mathbb E\operatorname{tr}[(B_{\ell m}^*B_{\ell m})^2]
 =\frac{2(N-1)(N+4)}{(N+1)(N+2)(N+3)}\le\frac2N.
\]
Since $\|B\|^4\le\operatorname{tr}[(B^*B)^2]$, Markov's inequality
and a union bound over the pairs give
\[
 \mathbb P\{\omega>\eta/10\}
 \le\frac{2\binom L2}{N}
          \left(\frac{10(L-1)}\eta\right)^4
 =O_L(\lambda^4/N).
\]
No independence among the different relative-basis matrices is
needed. General position holds with probability one. Apply
Proposition~\ref{audit:defect-transfer}.
\end{proof}

\paragraph{Normalization in the trace split.}
The smoothing above is performed on the original stationary
potentials and preserves their exponential traces exactly. In the
earlier trace split, the removed potentials $h_\ell^0$ instead satisfy
$\tau e^{h_\ell^0}\le1$. The reference density
$q_\ell=e^{h_\ell}{\bf1}_{J_\ell^c}/\beta_\ell$ is formed from the
unremoved normalized potential $h_\ell$, so $\tau q_\ell=1$.
These normalizations must not be interchanged.

\paragraph{Completion of the coarse unrestricted theorem.}
Apply Corollary~\ref{audit:fixed-C-transfer} with
$C_1=1024L^2-1$ and $C_2=1024L^2$ to the uniform estimate
\eqref{gu:defect}. This proves \eqref{gu:upper} for every density
matrix. The synthesis failure is $O_L(N^{-4})$. The frame and
trace-net failures are smaller than every fixed inverse power of
$N$. Including the quadratic failure gives total failure
$O_L(\lambda^4/N)$. The scalar closure uses a uniform compactness
argument, so the resulting sufficient $N_0(L)$ is existential.

\section{Why mixing improves the two-basis coefficient}
\label{ma:section}

The rotation of Section~\ref{read:rotation} trades a small increase
in one entropy for a larger decrease in the other. We now make a
different change. Mix the rotated pure state with its dephasing in
the second basis. The second measurement then has \emph{exactly}
the same law on both components. The input entropy, however, gains
almost the full entropy of the binary mixing variable.

Write $\lambda=\log N$, $c=1-\gamma$, and
$v=\psi_1(2)=\pi^2/6-1$. For a state $\rho$ define
\[
 \epsilon(\rho)=
 \frac{D(\Delta_1\rho\Vert I/N)+D(\Delta_2\rho\Vert I/N)}
 {D(\rho\Vert I/N)}-1,
\]
when $\rho\ne I/N$. Thus $\varepsilon_N^*=\sup_\rho\epsilon(\rho)$.

\subsection{The cancellation in the ratio}

The numerator of $\epsilon(\rho)$ after putting everything over one
denominator is $J(\rho)-D(\rho\Vert I/N)$. Both parts lose a mixing
entropy. The next lemma shows that these two losses cancel up to
a small error. The denominator still feels the loss.

\begin{lemma}[Dephased-mixture amplification]\label{ma:lemma}
For any pure state $P=|\psi\rangle\langle\psi|$ and any $a\in(0,1)$,
put $b=1-a$, $\sigma=\Delta_2P$, $\rho=aP+b\sigma$, and
\[
 d=D(\sigma\Vert I/N),\qquad
 Q=D(\Delta_1P\Vert I/N)+d-\lambda,\qquad
 e=b\operatorname{tr}\sigma^2.
\]
If $aQ\ge h(e)$ and $\rho\ne I/N$, then
\begin{equation}\label{ma:deterministic-ratio}
 \boxed{\quad
 \lambda\epsilon(\rho)
 \ge
 \frac{\lambda[aQ-h(e)]}
 {a\lambda-h(a)+bd+h(e)}.
 \quad}
\end{equation}
Here $h$ denotes binary entropy. The assertion is deterministic and
requires no independence or randomness of the bases.
\end{lemma}
\begin{proof}

\guide{Recovering the mixing label.}
If the state is $P$, projection onto $P$ always succeeds. If the
state is its dephasing $\sigma$, it succeeds only with probability
$\tr(P\sigma)=\sum_i(p_{2i}^P)^2$. Thus the cost of confusing the
two labels is governed by a collision probability.

Consider the binary ensemble with weights $a,b$ and states $P,\sigma$.
Its Holevo information is $S(\rho)-bS(\sigma)$. Measuring
$\{P,I-P\}$ and guessing label $P$ on the first outcome has error
probability $e=b\operatorname{tr}(P\sigma)=b\operatorname{tr}\sigma^2$.
The binary Fano bound and data processing give
\[
 h(a)-h(e)\le S(\rho)-bS(\sigma)\le h(a).
\]
Consequently, for some $r\in[0,h(e)]$,
\begin{equation}\label{ma:quantum-mixture}
 D(\rho\Vert I/N)=a\lambda-h(a)+bd+r.
\end{equation}
\guide{The first measurement.}
Adjoining the mixing label can increase classical entropy by at most
$h(a)$. Applying this to the first measurement gives
\[
 D(\Delta_1\rho\Vert I/N)
 \ge aD(\Delta_1P\Vert I/N)+bD(\Delta_1\sigma\Vert I/N)-h(a).
\]
Since $\Delta_2\rho=\sigma$, subtracting
\eqref{ma:quantum-mixture} shows that the numerator of
$\epsilon(\rho)$ is at least
$aQ+bD(\Delta_1\sigma\Vert I/N)-r\ge aQ-h(e)$.
This quantity is nonnegative by assumption. The upper bound on the
denominator in \eqref{ma:quantum-mixture} therefore proves
\eqref{ma:deterministic-ratio}.
\end{proof}

\subsection{The rotated vector has low collision probability}

To use Lemma~\ref{ma:lemma} we need two estimates on the same vector.
The entropy calculation must be accurate to $o_{\mathbb P}(1/\lambda)$,
and the purity of the dephasing must tend to zero fast enough that
$h(e)$ is negligible at that scale.

\begin{theorem}[Mixed-state second-order competitor for $L=2$]
\label{ma:theorem}
Let $U_1,U_2$ be independent complex Haar bases. For every fixed
$a\in(0,1)$ and every $\zeta>0$,
\begin{equation}\label{ma:fixed-a-obstruction}
 \mathbb P\left\{
 \lambda[\lambda\varepsilon_N^*-c]
 \ge v+c\frac{h(a)-(1-a)c}{a}-\zeta
 \right\}\longrightarrow1.
\end{equation}
Optimizing $a$ gives $a_*=1-e^{-c}$ and hence
\begin{equation}\label{ma:optimized-obstruction}
 \boxed{\quad
 \mathbb P\left\{
 \lambda[\lambda\varepsilon_N^*-c]
 \ge v-c\log(1-e^{-c})-\zeta
 \right\}\longrightarrow1.
 \quad}
\end{equation}
The constant on the right is approximately $1.095135$, whereas the pure
rotated-projection obstruction is $v\approx0.644934$. The matching
upper bound in Appendix~\ref{opt:section} proves that the displayed
mixed-state constant is optimal.
\end{theorem}
\begin{proof}

\guide{The entropy term.}
We repeat the rotation with enough precision to control both sides
of the entropy expansion.

Rotate the first basis to the standard basis and put $P_0=e_1e_1^*$.
Let $p_i=|\langle u_{2i},e_1\rangle|^2$, $z_i=\log(Np_i)$, and
\[
 m_N=\sum_i p_i z_i,\qquad
 s_N=\sum_i p_i(z_i-m_N)^2,
 \qquad H=U_2\operatorname{diag}(z_i)U_2^*.
\]
The tangent $Z=(I-P_0)He_1$ has norm squared $s_N$. Define
\[
 \psi_t=\frac{e_1+tZ}{\sqrt{1+t^2s_N}},\qquad
 P_t=|\psi_t\rangle\langle\psi_t|,\qquad t=1/\lambda.
\]
In the second basis the probabilities are exactly
\begin{equation}\label{ma:perturbed-probabilities}
 p_i(t)=\frac{p_i[1+t(z_i-m_N)]^2}{1+t^2s_N}.
\end{equation}
The signs of $1+t(z_i-m_N)$ do not matter in this formula.

The Dirichlet representation $p_i=E_i/\sum_j E_j$, with independent
mean-one exponential $E_i$, gives
\[
 m_N=c+O_{\mathbb P}(N^{-1/2}),\qquad s_N\longrightarrow v,
 \qquad \sum_i p_i|z_i|^r=O_{\mathbb P}(1)
\]
for every fixed integer $r$. These follow from the usual law of large
numbers and finite moments of $E|\log E|^r$. The variance $v$ is the
variance of the logarithm under the size-biased gamma law of shape two.

Write $d_t=D(\Delta_2P_t\Vert I/N)$. Expanding
\eqref{ma:perturbed-probabilities} gives
\begin{equation}\label{ma:outside-deficit}
 d_t=m_N+2ts_N+O_{\mathbb P}(t^2)=c+o_{\mathbb P}(1).
\end{equation}
Here the expansion is valid even for very small probabilities. Indeed,
the elementary global bound
\[
 \left|(1+y)^2\log(1+y)^2-2y\right|
 \le C(y^2+|y|^3),\qquad y\in\mathbb R,
\]
with continuous value at $y=-1$, controls the nonlinear logarithmic
term. The linear part averages to zero because
$\sum_i p_i(z_i-m_N)=0$, and the displayed logarithmic moments control
the remainder.

In the first basis the leaked mass is
$\delta=t^2s_N/(1+t^2s_N)$, so
\[
 H(\operatorname{diag}P_t)\le h(\delta)+\delta\log(N-1).
\]
Consequently the pure-state quantity in Lemma~\ref{ma:lemma} satisfies
\begin{equation}\label{ma:pure-improvement}
 Q_t=d_t-H(\operatorname{diag}P_t)
 \ge c+\frac{v}{\lambda}+o_{\mathbb P}(1/\lambda).
\end{equation}

\guide{The collision term.}
By the same Dirichlet representation and finite moments of
$E^2|\log E|^r$,
\begin{equation}\label{ma:purity}
 N\operatorname{tr}[(\Delta_2P_t)^2]
 =\frac{N\sum_i p_i^2[1+t(z_i-m_N)]^4}{(1+t^2s_N)^2}
 \longrightarrow2.
\end{equation}
Thus $h(b\operatorname{tr}[(\Delta_2P_t)^2])
=O_{\mathbb P}(\lambda/N)=o_{\mathbb P}(1/\lambda)$.

\guide{Expanding the quotient.}
Apply Lemma~\ref{ma:lemma} to $P_t$ and
$\rho_{a,t}=aP_t+(1-a)\Delta_2P_t$. For fixed $a>0$ the condition
$aQ_t\ge h(e)$ holds with probability tending to one.
Divide both numerator and denominator in \eqref{ma:deterministic-ratio}
by $a\lambda$. With $g(a)=[h(a)-(1-a)c]/a$ this gives
\[
 \lambda\epsilon(\rho_{a,t})
 \ge\frac{c+v/\lambda+o_{\mathbb P}(\lambda^{-1})}
 {1-g(a)/\lambda+o_{\mathbb P}(\lambda^{-1})}
 =c+\frac{v+c\,g(a)}{\lambda}+o_{\mathbb P}(\lambda^{-1}).
\]
This proves \eqref{ma:fixed-a-obstruction}. To maximize the extra
term, differentiate $g$.
\[
 g'(a)=\frac{\log(1-a)+c}{a^2}.
\]
Its unique maximum occurs at $a_*=1-e^{-c}$, where
$g(a_*)=-\log a_*$. This proves \eqref{ma:optimized-obstruction}.
\end{proof}

The extra term agrees with the single active basis calculation
of Section~\ref{main:proof-route}. Here the mixture realizes it with
actual Haar measurements. A dephasing that preserves one diffuse
measurement need not preserve a second one. Appendix~\ref{mbc:section}
quantifies this obstruction.

\clearpage
\section{Localizing the state that could violate the trace bound}
\label{opt:section}

The upper bound in Appendix~\ref{gu:section} allows a large constant
in the second term. We now identify the tangent that gives the exact
cost of compressing the high part of the trace. There is a reason to
keep track of \emph{which} state nearly saturates the bound. The same
state will determine both the tangent in this appendix and the diffuse
profiles in Appendix~\ref{mbc:section}.

Use the abbreviations
\[
 \lambda=\log N,\quad c=1-\gamma,\quad
 \chi=(L-1)c,\quad a=(L-1)\psi_1(2),\quad
 A_L=a-\chi\log(1-e^{-\chi}).
\]
The conclusion is, for each fixed $L$ and each $\epsilon>0$,
\begin{equation}\label{opt:target}
 \mathbb P\left\{
 \lambda^2(\varepsilon_N^*-\chi/\lambda)
 \le A_L+\epsilon\right\}\longrightarrow1.
\end{equation}
For $L=2$ the mixture in Appendix~\ref{ma:section} supplies the matching
lower bound, hence gives convergence to
$\psi_1(2)-c\log(1-e^{-c})=1.0951353451\ldots$.
For $L\ge3$, Appendix~\ref{mbc:section} improves this upper
coefficient to $a$ by retaining the Haar pair deficit.

\guide{Order of the argument.}
Fix an arbitrary real $C$ in $t=(1+\chi/\lambda+C/\lambda^2)^{-1}$.
Assume a sequence of normalized potentials violates the trace estimate
by more than its allowed additive error. We first force the high Gibbs
state close to one coordinate. We then recompute its coupling at
that coordinate. Only after \eqref{audit:retained-sharp-head} will we
impose $C>A_L$. The proof for $L\ge3$ will return to that same
inequality with the weaker assumption $C>a$.

\subsection{A larger span gives a gap with leading coefficient one}

In the rank calculation \eqref{read:square} the cost of a squared
displacement was $\lambda$ times that displacement. Here it is the
gap between the high energy and the energy on the complement of the
capture span. A fixed fraction of $\lambda$ would change the final
coefficient. To see the full gap we lower the capture threshold.

Keep the trace cutoff
$J_\ell=\{h_{\ell i}>\lambda-40\log\lambda\}$
and the high eigenvalue threshold
$\nu=\lambda-60\log\lambda$.
Use instead the lower capture cutoff
\[
 I_\ell=\{h_{\ell i}>120\log\lambda\}.
\]
The support and rank budgets are
\[
 M=\lceil LN/\lambda^{120}\rceil,\qquad
 R=\lceil L\lambda^{40}\rceil,
 \qquad u=\lambda^{-30}.
\]
For large $N$, $R\le M<N$. The purification net has logarithmic size
$O_L(N\lambda^{-80}\log\lambda)$, while fourth-log-moment
concentration has exponent at least $c_LN\lambda^{-68}$.
The synthesis Gram error is $O_L(\lambda^{-30})$, and the absolute
frame entropy error is $O_L(\lambda^{-29})$.
The normalized conditional pure profiles still have entropy
$c+O_L(\lambda^{-29})$, square-root moment
$\sqrt\pi/2+o(1)$, and bounded weighted fourth logarithmic moment.
All these events are uniform over supports and purifications of
rank at most $R$.

Work on their intersection with the coarse all-scale synthesis event
and the uniform coordinate-tangent event
\begin{equation}\label{opt:tangent}
 \max_{\ell,i}\left\|
 (I-P_{\ell i})\sum_{m\ne\ell}
 U_m\diag\bigl(\log(N\diag(U_m^*P_{\ell i}U_m))\bigr)
 U_m^*P_{\ell i}\right\|_{\rm HS}
 \le\sqrt a+o(1).
\end{equation}
The latter is the rank-one coordinate-tangent estimate proved in Appendix~\ref{et:section}, with a tolerance tending to zero. The common event
has probability tending to one.

Let the normalized potentials satisfy
$-b-1\le h_\ell\le\lambda$, where $b=30\log\lambda$.
Let $P$ denote the capture span and $Q=I-P$.
The coarse cap gives
\[
 QHQ\le c_QQ,\qquad c_Q=120\log\lambda+8L,
 \qquad H=\sum_\ell U_\ell h_\ell U_\ell^*.
\]
Thus the spectral gap in high Gibbs-state compression is now
\[
 \nu-c_Q=\lambda-O_L(\log\lambda).
\]
The preliminary compression estimates still give
\begin{equation}\label{opt:prelim}
 D_{\rm all}(\Phi)=O_L(\log\lambda),\qquad
 \delta=O_L(\log^2\lambda/\lambda^2),
\end{equation}
where $\Phi$ is the normalized $P$-part of the actual high Gibbs
purification and $\delta$ is its mass in $Q$.
Their coarse error is $O_L(1/\lambda)$ and their conditional-KL
loss is $\zeta=O_L(\log\lambda/\lambda)$.

\subsection{The state selected by the high trace}

There are three different masses to track. The $a_\ell$ are masses
of the potential densities on the removed coordinates, the $p_j$
below are block masses of the coefficient state, and $\delta$ is
the part of the high Gibbs state outside the capture span. In
particular, $\beta_\ell$ below is a remaining potential mass, unrelated
to the rank minimum $\beta_k(\mathcal U)$.

Let $r=\sum_\ell|J_\ell|$ be the actual trace-removal rank,
$a_\ell=N^{-1}\sum_{J_\ell}e^{h_{\ell i}}$,
$\beta_\ell=1-a_\ell$, and $S=\sum_\ell a_\ell$.
Put
\[
 B=\prod_\ell\beta_\ell,\qquad
 w_j=\prod_{\ell\ne j}\beta_\ell,\qquad w_*=\max_jw_j.
\]
Replace the entries of $J_\ell$ by $-b-1$ to form $H_0$.
Let $\Pi$ select the eigenvectors among the largest $r$ eigenvalues
of $H$ whose eigenvalues are at least $\nu$.
If the high trace is nonzero, define
\[
 \rho_H=\Pi e^{tH}/\tr(\Pi e^{tH}).
\]
Use an eigenvector purification of this state in the compression
proof and let $\Phi$ be its normalized projection into $P$.
Write
$\sigma=\Phi\Phi^*=VAV^*/\tr(AV^*V)$
with normalized raw-synthesis coefficient matrix $A$.
Then $\rank A\le r$.

Keep this $A$ throughout. Taking a supremum over coefficient states
here would lose the link between the two uses of $A$.

Let $p_j=\tr(E_jA)$, $G(A)$ be the block Gaussian impurity, and
$D_{\rm diff}$ the actual conditional diffuse deficit.
Define the nonnegative rank-constrained Gibbs gap
\[
 D_{\rm sel}
 =\lambda+\log S-\tr(Ah_{\rm sel})-S(A)\ge0.
\]
The exact preserved mass comes from the top $r$ selected entries,
which are precisely the trace-removed entries.

Indeed Lemma~\ref{gu:rank-gibbs} bounds
$\tr(Ah_{\rm sel})+S(A)$ by the logarithm of the sum of those $r$
exponentials, which is $\log(NS)$. The larger support $I$ has not
increased this sum. Substituting the resulting identity in the
compression estimate, and applying the uniform frame comparison, gives
\begin{align}
 \log\left[N^{-1}\tr(\Pi e^{tH})\right]
 \le{}&(t-1)\lambda+t\chi+t\log S
       +t\sum_j p_j\log w_j \notag\\
 &+(1-t)S(A)
       -tD_{\rm sel}-tG(A)-t(1-\zeta)D_{\rm diff}
       +O_L(1/\lambda).
 \label{opt:retained}
\end{align}
The formula holds for every fixed second-order coefficient in
$t=(1+\chi/\lambda+C/\lambda^2)^{-1}$.
The entropy and energy Gram errors are $o(\lambda^{-2})$.

Here $\sum_jp_j\log w_j$ keeps the weight of each branch separate.
We will use the cost of replacing these weights by their maximum to
locate the dominant block.

\subsection{A violating trace has nonvanishing head mass}

The bulk trace net, with its unchanged trace cutoff, gives
\[
 \tau e^{tH_0}\le
 \prod_\ell \beta_\ell^t Q_\ell(t)+O_L(\lambda^{-16}),
 \qquad Q_\ell(t)=\tau q_\ell^t,
\]
where $q_\ell=e^{h_\ell}{\bf1}_{J_\ell^c}/\beta_\ell$.
The discarded part of the high trace sum is $O_L(\lambda^{-20})$.

The coarse head comparison of Appendix~\ref{gu:section}, including the half-deficit
entropy payment, is still valid at the new capture parameters with
a fixed allowance $\kappa_0(L)$.
The \emph{small-mass part} of the scalar proof excludes a sequence
of violating coarse models with $S\to0$, for every fixed real $C$.
The hypothesis $C>C_*$ is not needed for this part.

Indeed, after exact branch normalization, the one-head mass $a'$
tends to zero and is at least $\lambda^{-40}/L$.
Write $\eta=1-t$ and let $\omega=1/2$ be the retained fraction of
the branch deficit. If its scalar value is greater than one,
Jensen and $(1-a')^t\le1-ta'$ imply
\[
 a'^t e^{-\omega tD+t(\kappa_0-C)/\lambda}>ta'.
\]
Taking logarithms gives
\[
 \omega tD<
 -\log t+\eta\log(1/a')+t(\kappa_0-C)/\lambda
 =O_L(\log\lambda/\lambda).
\]
Thus $D\to0$. The uniform Hellinger comparison then forces at least
one diffuse factor to satisfy $Q_\ell\le e^{-d_0\eta}$ for a fixed
$d_0>0$. Meanwhile the power gain and the fixed-allowance factor
are at most
$O_L(\eta a'[1+\log(1/a')])=o(\eta)$.
The scalar value is therefore at most $1-d_0\eta+o(\eta)$, a
contradiction. This argument uses the actual polylogarithmic
lower mass cutoff and works for every fixed $C$.

Consequently, if there were a sequence of potentials and dimensions
for which
\begin{equation}\label{opt:trace-violation}
 \tau e^{tH}>1+D_{\rm tr}\lambda^{-16},
\end{equation}
with $D_{\rm tr}$ larger than the fixed bulk/low-head error allowance,
then, after passing to a subsequence,
\[
 S\ge s_0>0.
\]
Indeed, subtracting those total additive errors first gives a
coarse scalar model strictly greater than one. This strict inequality
is the input to the small-mass argument.
The high trace is nonzero, so its actual Gibbs state is defined.

\subsection{From four small deficits to a single coordinate}

The selected Gibbs gap tests the placement of the diagonal entries.
The impurity $G(A)$ tests the spectrum within blocks. The diffuse
relative entropy $D_{\rm diff}$ tests the conditional measurement laws.
The last deficit tests whether a block carries mass despite having a
smaller weight than the best branch.

Define the activity loss
\[
 D_{\rm act}=\log w_*-\sum_jp_j\log w_j\ge0
\]
and
\[
 T=D_{\rm sel}+G(A)+(1-\zeta)D_{\rm diff}+D_{\rm act}.
\]
Since $\rank A\le r\le L\lambda^{40}$,
$(1-t)S(A)=O_L(\log\lambda/\lambda)$.
The identity
$(t-1)\lambda+t\chi=-tC/\lambda$
turns \eqref{opt:retained} into
\[
 N^{-1}\tr(\Pi e^{tH})
 \le (S w_*)^t
 \exp\{O_L(\log\lambda/\lambda)-tT\}.
\]
The exact mass inequality is
\begin{equation}\label{opt:mass-identity}
 B+Sw_j=(1+\sum_{\ell\ne j}a_\ell)
                      \prod_{\ell\ne j}(1-a_\ell)\le1
 \quad\text{for every }j.
\end{equation}
Also $B\le e^{-S}\le e^{-s_0}$.

\guide{All four costs must be small.}
Put $x=Sw_*$ and $u=\log\lambda/\lambda$. Since $B\le e^{-s_0}$,
the bulk is bounded away from one. A violation therefore forces
$x^t$ to be bounded below by a positive constant. On $[0,1]$ we have
$y^t=y+O(1-t)$ uniformly, by integrating $-y^s\log y$ over
$t\le s\le1$. Combining the head and bulk bounds gives
\[
 1< B+x-x^t(1-e^{-tT})+O_{L,s_0}(u).
\]
Both $1-B-x$ and $x^t(1-e^{-tT})$ are nonnegative. It follows first
that $T\to0$, then that
\begin{equation}\label{opt:deficits}
 T=O_{L,s_0}(\log\lambda/\lambda),
 \qquad
 1-B-Sw_*=O_{L,s_0}(\log\lambda/\lambda).
\end{equation}

\guide{First locate a basis.}
Relabel so that $a_1=\max_j a_j$, hence $w_*=w_1$.
Then $a_1\ge s_0/L$. Put $R'=\sum_{j\ne1}a_j$.
Equation \eqref{opt:mass-identity} gives
$B+Sw_1\le(1+R')e^{-R'}$.

On the compact interval $0\le R'\le L$,
$1-(1+R')e^{-R'}$ is bounded below by a positive multiple of
$(R')^2$, as is clear by integrating $r e^{-r}$.

Thus $R'=O_{L,s_0}(\sqrt{\log\lambda/\lambda})$.
In particular, for large $N$ and $j\ne1$,
\[
 \frac{w_j}{w_1}=\frac{\beta_1}{\beta_j}
 \le1-\frac{s_0}{2L}.
\]
The activity part of \eqref{opt:deficits} now yields
\[
 1-p_1=O_{L,s_0}(\log\lambda/\lambda).
\]
The rank-free block impurity gap
$G(A)\ge (L-1)\delta_A/18$ gives the same order for $\delta_A$.
Consequently
\[
 \lambda_{\max}(A)\ge\lambda_{\max}(A_1)
 \ge p_1-\delta_A
 =1-O_{L,s_0}(\log\lambda/\lambda).
\]

To see the entropy consequence, let $d=1-\lambda_{\max}(A)$.
Isolate the largest eigenvalue and use the fact that the remaining
mass occupies at most $r$ dimensions. Then
$S(A)\le h(d)+d\log r$. Since $r\le L\lambda^{40}$, this gives
\begin{equation}\label{opt:entropy-small}
 S(A)=O_{L,s_0}(\log^2\lambda/\lambda)=o(1).
\end{equation}

\guide{Then locate a coordinate.}
Even a pure state in the first block could be spread over many
coordinates. Return to the exact selected Gibbs gap and put
\[
 q_N:=\lambda+\log S-\tr(Ah_{\rm sel})
 =D_{\rm sel}+S(A)
 =O_{L,s_0}(\log^2\lambda/\lambda).
\]
Write $z_i=e^{h_i}/(NS)$ for capture coordinates.
All $z_i\le1$ because the trace entries have total one, and every other
capture entry is at most $\lambda^{-40}/S$.
Since $\sum_i A_{ii}(-\log z_i)=q_N$, some $z_{i_*}\ge e^{-q_N}$.
For large $N$ it belongs to the trace set and exceeds $1/2$.
It is unique, and every other $z_i\le1/2$.
It follows that
\begin{equation}\label{opt:coordinate}
 1-A_{i_*i_*}\le q_N/\log2
 =O_{L,s_0}(\log^2\lambda/\lambda).
\end{equation}

Here we used only the individual bound on the other capture weights.
There is no need to normalize the sum of all the $z_i$ over the larger
capture set. Since $p_1\to1$, the coordinate $i_*$ belongs to block one.

\subsection{The sharp coupling constant}

After an ancillary unitary, the physical purification $\Phi$ is
within
$O_{L,s_0}(\log\lambda/\sqrt\lambda)$
in Hilbert--Schmidt norm of a coordinate pure purification.

\guide{Replace the logarithms before replacing the state.}
Norm closeness alone gives poor control of the field $H$ because
its entries can have size $\lambda$. We use $D_{\rm diff}$ to
replace the outside potentials by the empirical logarithms of
$\Phi$, and only then move $\Phi$ to the coordinate.

Use a separate logarithmic-comparison parameter
$b_{\rm rep}=200\log\lambda+2$.
It dominates both the floor size and the upper size of the normalized
outside reference potential, since
$h_{\ell i}-\log\beta_\ell\le151\log\lambda+O(1)$ outside $I_\ell$.
The logarithmic replacement lemma gives
\[
 \|QH\Phi-QH_{\rm emp}(\Phi)\Phi\|_{\rm HS}
 \le
 2\sqrt{L(b_{\rm rep}+1)D_{\rm diff}}
                  +O_L(1/b_{\rm rep})=o(1),
\]
by \eqref{opt:deficits}.
Here the empirical operator uses the normalized outside probabilities.
Its conditional normalization shifts can be removed after multiplying
by $Q$ because both $Q\Phi$ and $Q$ times each selected basis projection
are zero.

The fourth-moment gradient-continuity lemma from the fixed-rank proof
therefore transfers this field to the coordinate pure purification
with $o(1)$ error. It applies uniformly to the outside projected
purifications because their raw logarithmic fourth moments are bounded
because the conditional ones are bounded and
$\sup_{0<u\le1}u|\log u|^4<\infty$.
The row-norm truncation proof of this continuity lemma does not
depend on the number of ancillary columns, so its use here permits
the growing rank $r\le L\lambda^{40}$.
Since the capture complement $Q$ is contained in the orthogonal
complement of the coordinate vector, \eqref{opt:tangent} yields
\begin{equation}\label{opt:sharp-coupling}
 \Gamma:=\|QH\Phi\|_{\rm HS}\le\sqrt a+o(1).
\end{equation}

\guide{Compute the energy cost.}
In \eqref{opt:sharp-coupling}, $\Gamma$ denotes a coupling norm local
to this proof. With its sharp value in hand we can complete the
square as in \eqref{read:square}.

Now repeat only the final energy step of the actual Gibbs-state
compression, without a Young splitting of the sharp coupling.
By \eqref{opt:prelim}, the projected energy satisfies
$\tr(H\sigma)\ge\nu-o(1)$, and hence
$g=\tr(H\sigma)-c_Q=\lambda-O_L(\log\lambda)$.
More explicitly, the preliminary coupling is $O_L(\log\lambda)$. Thus
the exact energy expansion and $\tr(H\rho_H)\ge\nu$ give
$\tr(H\sigma)\ge\nu-O_L(\log^2\lambda/\lambda)$.
The positive term $\delta(\nu-c_Q)$ may be dropped in this lower
bound. The coarse height bound supplies the corresponding upper
order on $g$.
The exact two-block energy expansion gives
\[
 \tr(H\rho_H)
 \le\tr(H\sigma)+2\sqrt\delta\,\Gamma-g\delta
 \le\tr(H\sigma)+\Gamma^2/g.
\]
The ancillary mixture entropy obeys
$S(\rho_H)\le S(\sigma)+h(\delta)+\delta\log r$,
where the last two terms are
$O_L(\log^3\lambda/\lambda^2)=o(1/\lambda)$.
Thus
\begin{equation}\label{opt:sharp-compression}
 \log\tr(\Pi e^{tH})
 \le t\tr(H\sigma)+S(\sigma)
             +\frac{ta}{\lambda}+o(1/\lambda).
\end{equation}
Every original relative-entropy deficit remains in $\tr(H\sigma)$.
There is no remaining fractional loss of $D_{\rm diff}$ in this
final estimate.

\subsection{The sharp head estimate and the two possible conclusions}

We have reached the point where the coefficient matters. Up to here
the small-mass contradiction used a polylogarithmic lower mass cutoff
and a fixed allowance, so all estimates hold for each fixed real $C$.

Keeping the same actual coefficient state $A$ in
\eqref{opt:sharp-compression}, the exact energy decomposition and
selected Gibbs gap give
\begin{align}
 \tau(\Pi e^{tH})
 \le{}&(Sw_*)^t
 \exp\Bigl\{
       \frac{t(a-C)}\lambda+(1-t)S(A)\notag\\
 &\hspace{18mm}
       -t[D_{\rm sel}+G(A)+D_{\rm diff}+D_{\rm act}]
       +o(\lambda^{-1})\Bigr\}.
 \label{audit:retained-sharp-head}
\end{align}
Indeed,
$\sum_\ell r_\ell\log\beta_\ell
 =\sum_j p_j\log w_j=\log w_*-D_{\rm act}$ and
$(t-1)\lambda+t\chi=-tC/\lambda$.
All four displayed deficits are nonnegative, and the established
$S(A)=o(1)$ gives $(1-t)S(A)=o(\lambda^{-1})$.
Dropping them only at this stage yields the sharp head estimate used
in the endpoint argument of Appendix~\ref{mbc:section}.

\guide{The scalar conclusion.}
First use only the product bound for the bulk. This will give a
matching upper bound when $L=2$.

Use the exact mixture identity
$D_{\rm av}=G(A)+D_{\rm diff}+o(\lambda^{-2})$,
the rank-constrained selected Gibbs inequality, and
\eqref{opt:entropy-small}.
Equation \eqref{opt:sharp-compression} then bounds the high trace by
the total-mass/max-branch scalar expression of Appendix~\ref{mb:section} with
\[
 \kappa=a+o(1)
\]
and the full reverse-KL deficit retained. All empirical profile
assumptions remain uniform. If $C>A_L$, the scalar closure gives
a value at most one for sufficiently large $N$, contradicting
\eqref{opt:trace-violation}.

This proves the global defective trace estimate at every fixed
$C>A_L$. Apply it at $C=A_L+\epsilon/2$ and use a positive
stationary maximum at $C=A_L+\epsilon$.
The exponent slack is
$(\epsilon/2+o(1))/\lambda^2$.
Corollary~\ref{audit:fixed-C-transfer} eliminates the
$O_L(\lambda^{-16})$ defect, proving
\eqref{opt:target}.

\subsection{The two-basis moment conclusion}

\begin{corollary}[Two-basis convergence in moments]\label{opt:lp}
For two independent complex Haar bases, put $\lambda=\log N$,
$c=1-\gamma$ and
$A_2=\psi_1(2)-c\log(1-e^{-c})$.
Then $\lambda^2(\varepsilon_N^*-c/\lambda)\to A_2$ in $L^p$
for every fixed finite $p\ge1$. In particular,
$\mathbb E\varepsilon_N^*
=c/\lambda+A_2/\lambda^2+o(\lambda^{-2})$.
\end{corollary}
\begin{proof}
Write $X_N=\lambda^2(\varepsilon_N^*-c/\lambda)$.
The matching sharp upper and mixed-state lower bounds give convergence
in probability. A basis-vector test and data processing give $0\le\varepsilon_N^*\le1$,
so $|X_N|=O(\lambda^2)$ deterministically. The earlier coarse
all-state theorem bounds $X_N^+$ by a fixed constant outside an
event of probability $O(\lambda^4/N)$, whence every fixed positive
moment of its exceptional part tends to zero. For the negative part,
a prescribed vector $P$ of the first basis gives
$X_N\ge\lambda[D(\Delta_2P\Vert I/N)-c]$.
The right-hand side has mean $O(\lambda/N)$, and the prescribed
projection concentration bound implies
$\|X_N^-\|_q=O_q(\lambda^2/\sqrt N)\to0$
for every fixed finite $q$. Applying these estimates with $q>p$
proves uniform integrability of $|X_N|^p$ and therefore $L^p$
convergence. Taking expectations gives the expansion.
\end{proof}

\section{The unrestricted coefficient for three or more bases}
\label{mbc:section}

Suppose one basis carries a large coordinate. In each remaining basis
that coordinate looks like a random vector. For an exponential
variable $Y$ of mean one,
\[
 \operatorname{Var}(\sqrt Y)=\E Y-(\E\sqrt Y)^2=1-\pi/4.
\]
The product of two such variances will be the loss in the bulk
estimate. For $L=2$ there is only one remaining basis, so the pair
estimate cannot be used. For $L\ge3$ we will show that even the
profiles of a putative optimizer must retain this much variance
asymptotically.

Throughout this section, $L\ge3$ is fixed, the bases are independent
complex Haar bases, and
\[
 \lambda=\log N,\qquad
 \chi=(L-1)(1-\gamma),\qquad
 a=(L-1)\psi_1(2),\qquad
 d_*=(1-\pi/4)^2>0.
\]

\begin{theorem}[The sharp unrestricted constant for $L\ge3$]
\label{mbc:theorem}
For every fixed integer $L\ge3$,
\begin{equation}\label{mbc:limit}
 \lambda^2\left(\varepsilon_N^*-\frac\chi\lambda\right)
 \longrightarrow (L-1)\psi_1(2)
\end{equation}
in probability and in every finite $L^p$.
Consequently,
\[
 \mathbb E\varepsilon_N^*
 =\frac{(L-1)(1-\gamma)}{\log N}
  +\frac{(L-1)\psi_1(2)}{(\log N)^2}
  +o((\log N)^{-2}).
\]

\end{theorem}

The proof separates two scales. If a positive fraction of the mass
remains diffuse, an order-one loss contradicts the trace violation.
If that mass tends to zero, we use the sharp $1/\lambda$ term in
the high trace. We will not need to estimate how fast the mass vanishes.

\subsection{Passing the variance bound to a nearby density}

In the application $r_N$ is a profile obtained from a measurement and
$q_N$ is chosen by the optimizing potentials. We know the logarithmic
moment of $r_N$, but have only an $L^1$ comparison between them.
Powers below one are sufficiently regular for this purpose.

\begin{lemma}[Moments of a nearly pure diffuse profile]
\label{mbc:profile}
Let $q_N,r_N\ge0$ be densities for the normalized counting measure,
so $\tau q_N=\tau r_N=1$. Suppose
\[
 \tau|q_N-r_N|\longrightarrow0,\qquad
 \tau r_N\log r_N=O(1),\qquad
 \limsup\tau\sqrt{r_N}\le\sqrt\pi/2.
\]
If $t_N\to1$ with $0<t_N<1$, then
\[
 \tau q_N^{t_N}\longrightarrow1,\qquad
 \limsup\tau q_N^{t_N/2}\le\sqrt\pi/2.
\]
In particular,
\begin{equation}\label{mbc:variance}
 \liminf\left[\tau q_N^{t_N}
              -(\tau q_N^{t_N/2})^2\right]
 \ge1-\pi/4.
\end{equation}
\end{lemma}

\begin{proof}
Write $\eta=1-t$ and $\delta=\tau|q-r|$. For $0<p\le1$,
\[
 |\tau q^p-\tau r^p|\le\tau|q-r|^p\le\delta^p.
\]
Also $e^{-\eta\log x}\ge1-\eta\log x$ gives
\[
 1-\eta\tau r\log r\le\tau r^t\le1.
\]
These two facts prove the first conclusion.
For $p\in[1/4,1/2]$, the elementary bounds
\[
 x^p|\log x|\le4/e\quad(0<x\le1),\qquad
 x^p\log x\le(2/e)x\quad(x\ge1)
\]
show that
\[
 |\tau r^{t/2}-\tau\sqrt r|\le3\eta/e
 \qquad(t\ge1/2).
\]
Apply the first comparison with $p=t/2$ to conclude.
\end{proof}

\subsection{The part of localization valid for every coefficient}

Fix $C>a$. Work on the common events of Appendix~\ref{opt:section}
and Lemma~\ref{mbc:bulk-net}. Suppose a sequence of normalized
potentials satisfies \eqref{opt:trace-violation}. The localization
argument applies for this $C$, even when $C\le A_L$. We recall
the consequences in the order in which we will use them.

\guide{Mass and state.}
Use $a_j=\tau(e^{h_j}{\bf1}_{J_j})$, $\beta_j=1-a_j$,
$S=\sum_j a_j$, $B=\prod_j\beta_j$, and
$w_j=\prod_{\ell\ne j}\beta_\ell$. Pass to a subsequence on which
$S\ge s_0>0$ and label the largest $a_j$ by $a_1$. For the actual
high Gibbs state, \eqref{opt:deficits}--\eqref{opt:coordinate} give
\[
 \sum_{j\ne1}a_j=o(1),\qquad
 p_1=\tr(E_1A)\to1,\qquad
 D_{\rm diff}=o(1),\qquad S(A)=o(1).
\]
In particular the projected physical state $\sigma=\Phi\Phi^*$ is
within trace distance $o(1)$ of a coordinate projector $P_0$ in
basis one.

\guide{Trace.}
The mass relation \eqref{opt:mass-identity} gives
\begin{equation}\label{mbc:mass}
 B+Sw_1\le1.
\end{equation}

By interlacing, we can bound the full trace by the sum of the bulk
trace, the actual high trace and $O_L(\lambda^{-20})$. Dropping the
nonnegative deficits from \eqref{audit:retained-sharp-head} and using
$(1-t)S(A)=o(\lambda^{-1})$ yields
\begin{equation}\label{mbc:sharp-head}
 \tau(\Pi e^{tH})
 \le(Sw_1)^t
       \exp\left\{\frac{t(a-C)}\lambda+o(\lambda^{-1})\right\}.
\end{equation}

Its weaker consequence $\tau(\Pi e^{tH})\le (Sw_1)^t\exp(o(1))$
will suffice for the first case.

\subsection{A positive limiting diffuse mass gives a fixed loss}

Write
\[
 q_j=e^{h_j}{\bf1}_{J_j^c}/\beta_j.
\]
After passing to a subsequence, $a_1\to\alpha$ with
$\alpha\in(0,1]$, because $S\ge s_0$ and all the other head masses
tend to zero. Consequently
\[
 B\to1-\alpha,\qquad Sw_1\to\alpha.
\]

\guide{From the measured vector to the potential.}
For each $j\ne1$ the following comparison takes place on $N$
coordinates. Probability vectors such as $y_j$ sum to one, whereas
densities such as $q_j$ have average one.

Let $u_j$ be the physical measurement mass outside $I_j$, and let
$y_j$ be the normalized outside probability vector of $\sigma$.
The relative-mass frame estimate and $p_1\to1$ give $u_j\to1$.
Since $D_{\rm diff}=\sum_j u_jD(y_j\Vert q_j/N)\to0$, Pinsker gives
\[
 \tau|q_j-Ny_j|\longrightarrow0.
\]
The conditional logarithmic moment estimate already gives
$\sum_i y_{ji}\log(Ny_{ji})=O_L(1)$.
Moreover $\sigma\to P_0$ in trace norm, and both outside masses
tend to one. Hence $y_j$ is close in total variation to the
normalized outside profile of $P_0$. The uniform conditional
pure-profile event therefore gives
\[
 \limsup\frac1N\sum_i\sqrt{Ny_{ji}}\le\sqrt\pi/2.
\]
One may see the continuity directly from
$\tau|\sqrt r-\sqrt s|\le\sqrt{\tau|r-s|}$ for densities $r,s$.
Lemma~\ref{mbc:profile} now applies.

\guide{From one variance to a pair.}
Recall $m_j=\tau e^{t h_j^0}$, $n_j=\tau e^{t h_j^0/2}$ and
$v_j=m_j-n_j^2$. The potential $h_j^0$ agrees with $h_j$ outside
$J_j$ and is set to the floor on $J_j$. Since $|J_j|\le\lambda^{40}$,
the latter coordinates contribute $O_L(\lambda^{40}/N)$, giving
\[
 m_j=\beta_j^t\tau q_j^t+o(1),\qquad
 n_j=\beta_j^{t/2}\tau q_j^{t/2}+o(1).
\]
For $j\ne1$ we have $\beta_j\to1$, and thus
\[
 m_j\to1,\qquad \liminf v_j\ge1-\pi/4.
\]
There are at least two such bases. The deterministic bound factors as
\[
 R_{23}=\left(\prod_jm_j\right)
 \left[1-\frac{N^2}{N^2-1}\frac{v_2v_3}{m_2m_3}\right].
\]
The bracket is at most $1-d_*+o(1)$. Apply
Lemma~\ref{mbc:bulk-net} with $r=2,s=3$. The moment product satisfies
$\prod_jm_j\le B^t+o(1)$ by Jensen. The floor errors are in fact
smaller than the existing $\lambda^{-16}$ allowance. We obtain
\begin{equation}\label{mbc:strict-bulk}
 \tau e^{tH_0}\le(1-d_*+o(1))B^t+o(1).
\end{equation}
Together with the retained coarse head bound this gives
\[
 \limsup\tau e^{tH}
 \le (1-d_*)(1-\alpha)+\alpha.
\]
For $\alpha<1$ the right-hand side is strictly smaller than one,
contradicting the violation. We conclude that every hypothetical
violating sequence must satisfy
\begin{equation}\label{mbc:endpoint-masses}
 a_1\to1,\qquad B\to0,\qquad Sw_1\to1.
\end{equation}

\subsection{The endpoint needs no rate of convergence}

At this point the bulk may be too small to give a useful pair loss.
In compensation, the sharp high-trace estimate now acts on essentially
the whole mass.

Use the original bulk estimate $\tau e^{tH_0}\le B^t+O_L(\lambda^{-16})$
and the sharp head bound \eqref{mbc:sharp-head}. Put $d=C-a>0$.
By \eqref{mbc:mass},
\begin{align*}
 \tau e^{tH}
 &\le B^t+(1-B)^t
       \exp\{-td/\lambda+o(\lambda^{-1})\}
       +O_L(\lambda^{-16})\\
 &=B^t+(1-B)^t-d/\lambda+o(\lambda^{-1}),
\end{align*}
where \eqref{mbc:endpoint-masses} was used in the second line.

The power gain vanishes at this endpoint at the needed rate.
Indeed, for $0<x<1$ and $\eta=1-t$,
\[
 0\le x^t-x
   =\int_0^\eta x^{1-s}\log(1/x)\,ds
   \le\eta x^t\log(1/x).
\]
Since $B\to0$, $t\ge1/2$ eventually, and $\lambda\eta\to\chi$,
\[
 \lambda\,[B^t+(1-B)^t-1]\longrightarrow0.
\]
This estimate is uniform along all such endpoint sequences. It
does not require a rate for $B\to0$ or a lower bound on $B$.
Thus
\[
 \tau e^{tH}\le1-d/\lambda+o(\lambda^{-1})<1
\]
eventually, the final contradiction.

We have proved the uniform global defective trace estimate for
every fixed $C>a$. Apply it at $C=a+\epsilon/2$ and invoke
Corollary~\ref{audit:fixed-C-transfer} at $C=a+\epsilon$. This proves
\[
 \limsup_{\mathbb P}
 \lambda^2(\varepsilon_N^*-\chi/\lambda)\le a.
\]
The pure-state lower bound supplies the reverse inequality.

\guide{From probability to moments.}
The earlier coarse unrestricted estimate bounds the scaled variable
above by $1024L^2$ outside probability $O_L(\lambda^4/N)$, while its
deterministic upper bound is $O_L(\lambda^2)$. Its negative part is
dominated by the negative part of the corresponding pure-state
scaled variable, which already converges in every finite $L^p$.
These facts give uniform integrability of every finite power.
The convergence in probability just proved therefore upgrades to
every finite $L^p$, proving Theorem~\ref{mbc:theorem}.

\guide{Why the scalar model permits a larger value.}
In the scalar model the diffuse factors are multiplied. In the actual
Haar calculation the pair estimate \eqref{mbc:expectation} subtracts
a positive term from that product. Any fixed positive fraction of
$d_*=(1-\pi/4)^2$ would already separate the interior case from
the endpoint. Only the coefficient of the surviving high term needs
to be sharp.

\clearpage
\proofgroup{Uniform estimates}
\tocgroup{Reference material}

\section{A guide to the simultaneous probability estimates}
\label{audit:ledger}

The uniform estimates permit a change in the order of choice.
For example, one can take the tangent bound at the largest coordinate
of a Gibbs state depending on all $L$ bases. The reason is that
the tangent event already covers every coordinate. The same rule
applies to the support of a purification and to an adaptive tuple
of diagonal potentials. We form each net with deterministic labels
and centers, then take intersections of events. A union bound on
the failures requires no independence between these events.

\subsection{The geometric events and their rank budgets}

Put $\lambda=\log N$ and
\[
 P_4=32L(\log(NL)+8)^4,\qquad
 \mathcal H(M,R,u)=\log(M+1)+M\log(eLN/M)
                  +2MR\log(1+8P_4/u).
\]

\begin{center}
\small
\begin{tabular}{Y{0.20\textwidth}Y{0.34\textwidth}Y{0.35\textwidth}}
\toprule
Event & Simultaneous class & Failure allowance\\
\midrule
General position & All labeled column sets of size at most $N$ &
Zero for each finite $N,L$.\\[5pt]
All-scale synthesis & Every support of size $K$, for all $1\le K\le LN$ &
$e^{-5}(LN)^{-4}$, Proposition~\ref{cg:synthesis}.\\[5pt]
Raw mixed frames & Supports of size at most $M$, purifications of rank at most $R$ &
$\min\{1,(6L+2)\exp(\mathcal H-Nu^2/(12P_4^2))\}$,
\eqref{rt:frame-failure}.\\[5pt]
Normalized outside profiles & The same support and rank class,
the extra square-root test is for pure coefficient states &
The same bound with prefactor $8L+2$,
\eqref{ua:conditional-event-failure}.\\[5pt]
Coordinate tangents & All $L\binom Nk$ coordinate rank-$k$ projections &
Any chosen $\eta$, with radius \eqref{et:uniform-radius}.\\
\bottomrule
\end{tabular}
\end{center}

Zero-padding a purification covers all smaller ranks, but does not
remove the chosen rank budget. The normalized profile proof first
uses the norm-one complementary coefficient matrix
$E_\ell^\perp T/\sqrt{r_\ell}$ and only then normalizes its physical
outside mass. The latter is bounded away from zero by
\eqref{ua:outside-norms}. Thus no approximation error is divided by
an arbitrarily small block mass $r_\ell$.

The support and rank budgets depend on the target estimate.
\begin{center}
\small
\begin{tabular}{Y{0.22\textwidth}Y{0.23\textwidth}Y{0.23\textwidth}Y{0.19\textwidth}}
\toprule
Purpose & Support $M$ & Rank budget $R$ & Tolerance $u$\\
\midrule
Sharp rank profile & $\lfloor N/\lambda^{24}\rfloor$ &
$k$, including $k=o(\lambda)$ & $\lambda^{-6}$\\[5pt]
Coarse unrestricted bound & $\lceil LN^{1/4}\rceil$ &
$\lceil L\lambda^{40}\rceil$ & $N^{-3/16}$\\[5pt]
Sharp unrestricted localization & $\lceil LN/\lambda^{120}\rceil$ &
$\lceil L\lambda^{40}\rceil$ & $\lambda^{-30}$\\
\bottomrule
\end{tabular}
\end{center}
In the first regime the net logarithm is
$O_L(Nk\log\lambda/\lambda^{24})$ and the negative concentration
exponent has order $N/\lambda^{20}$. In the second these orders are
$N^{1/4}\lambda^{41}$ and $N^{5/8}/\lambda^8$. In the third they
are $N\lambda^{-80}\log\lambda$ and $N\lambda^{-68}$.
The concentration exponent dominates in all stated regimes, with
$R\le M<N$ for sufficiently large $N$. The resulting frame failure
is smaller than every fixed inverse power of $N$.

\subsection{The trace net and the final exact inequality}

The bulk trace event, Lemma~\ref{mbc:bulk-net}, is simultaneous over
all diagonal potential tuples in
$[-30\log\lambda-1,\lambda-40\log\lambda]^{LN}$ with exponential
mean at most one, and over every distinct pair of bases. Its
additional failure bound is
\[
 2L^2\exp\{C_LN\log\lambda-c_{L,C}N\lambda^6\},
\]
besides the synthesis event. Its random function is capped
\emph{unconditionally}. The cap is removed on the simultaneous
synthesis event. The Haar expectation calculation is therefore
applied to deterministic spectra, and the adaptive potentials are
substituted only after the net extension.

For the final step, define the quadratic excess $\omega$ by
\eqref{audit:quadratic-assumption}. At the threshold
$\omega\le\eta/10$, its failure is at most
\[
 \frac{2\binom L2}{N}
 \left(\frac{10(L-1)}\eta\right)^4.
\]
At fixed second-order coefficients, $\eta\asymp_L\lambda^{-1}$,
so this is $O_L(\lambda^4/N)$. The exact transfer is
Proposition~\ref{audit:defect-transfer}. Its two scales are
$s-t\asymp\lambda^{-2}$ and $\eta\asymp\lambda^{-1}$.
The defective estimate bounds the total output entropy before the
integrated logarithmic estimate is applied. The quadratic argument
then excludes a positive stationary maximum and removes the defect
entirely.

\subsection{Where the estimates enter the two proofs}

\guide{Rank profile.}
The first two events control the span of selected columns.
The raw frames then reduce the projected score to the functional
of Appendix~\ref{srs:section}. Its stability estimate is used in
the induction over adjacent ranks and in the subsequent tangent
comparison. The range $D\le1/(16k)$ concerns this stability step.
Bounds on the smallest nonzero eigenvalue have separate hypotheses.
For growing rank the induction runs through every $j\le k_N$ before
the actual leakage entropy is used in \eqref{gr:exact-scalar}.

\guide{Unrestricted ratio.}
Normalized outside profiles enter the compression estimate. The
Gibbs inequality uses the actual number of removed coordinates,
which preserves the selected mass. The scalar estimate and the
transfer give the coarse upper bound. For the sharp bound return
to \eqref{audit:retained-sharp-head}. For two bases use the scalar
comparison there. For three or more, apply the pair variance bound
before optimizing. In both cases the last step is the same transfer.

\guide{Expectation.}
For the rank minima the explicit upper comparison and a prescribed
projection control opposite tails. For the ratio the coarse upper
bound controls the positive tail, and the rank-one result controls
the negative tail. In each case these estimates provide the uniform
integrability needed to integrate the expansion.

\subsection*{Use of generative AI}
OpenAI's ChatGPT assisted with mathematical exploration, the development
and checking of proof arguments, and the drafting and editing of the
manuscript, including its \LaTeX{} source.

\clearpage
\proofgroup{References}\markboth{}{}

{\fontsize{9.5}{11}\selectfont}
\end{document}